\documentclass[11pt,reqno]{amsart}
\usepackage[a4paper,
twoside=false,
textwidth=460pt,
textheight=665pt,
]{geometry} 
\usepackage{amsmath,amssymb,amsthm, mathrsfs,appendix}
\usepackage{xcolor}
\usepackage{multirow}
\usepackage{float}
\usepackage{float}
\usepackage{graphicx}
\usepackage{tikz}
\usetikzlibrary{arrows.meta} 
\usetikzlibrary{positioning} 
\usepackage{xcolor}
\usepackage{pgfplots}
\usepackage{slashed}
\usepackage[T1]{fontenc}
\usepackage{enumerate}

\usepackage{indentfirst}
\usepackage[colorlinks,
            linkcolor=black,
            anchorcolor=black,
            citecolor=black
            ]{hyperref}

\newcommand{\into}{\hookrightarrow}

\newcommand{\dr}{\mathrm{d}r}
\newcommand{\ds}{\mathrm{d}s}
\newcommand{\dt}{\mathrm{d}t}
\newcommand{\dx}{\mathrm{d}x}

\newcommand\abs[1]{\left|#1\right|}
\newcommand\absf[1]{|#1|}
\newcommand\absb[1]{\big|#1\big|}
\newcommand\absB[1]{\Big|#1\Big|}
\newcommand\norm[1]{\left\|#1\right\|}
\newcommand\normf[1]{\|#1\|}

\newcommand{\mbs}{{\mathbf{s}}}

\DeclareMathOperator{\dive}{div}

\renewcommand{\AA}{\mathbb{A}}
\newcommand{\BB}{\mathbb{B}}
\newcommand{\CC}{\mathbb{C}}
\newcommand{\DD}{\mathbb{D}}
\newcommand{\EE}{\mathbb{E}}
\newcommand{\FF}{\mathbb{F}}
\newcommand{\GG}{\mathbb{G}}
\newcommand{\HH}{\mathbb{H}}
\newcommand{\II}{\mathbb{I}}

\newcommand{\KK}{\mathbb{K}}
\newcommand{\LL}{\mathbb{L}}
\newcommand{\MM}{\mathbb{M}}
\newcommand{\NN}{\mathbb{N}}

\newcommand{\PP}{\mathbb{P}}
\newcommand{\QQ}{\mathbb{Q}}
\newcommand{\RR}{\mathbb{R}}
\renewcommand{\SS}{\mathbb{S}}

\newcommand{\WW}{\mathbb{W}}

\newcommand{\YY}{\mathbb{Y}}

\newcommand{\fb}{\mathfrak{b}}

\newcommand{\sA}{\mathscr{A}}
\newcommand{\sB}{\mathscr{B}}
\newcommand{\sJ}{\mathscr{J}}
\newcommand{\sP}{\mathscr{P}}

\newcommand{\cA}{\mathcal{A}}
\newcommand{\cB}{\mathcal{B}}
\newcommand{\cC}{\mathcal{C}}
\newcommand{\cD}{\mathcal{D}}

\newcommand{\cE}{\mathcal{E}}

\newcommand{\cH}{\mathcal{H}}

\newcommand{\cM}{\mathcal{M}}

\newcommand{\cP}{\mathcal{P}}

\newcommand{\cQ}{\mathcal{Q}}
\newcommand{\cR}{\mathcal{R}}

\newcommand{\cT}{\mathcal{T}}

\newcommand{\cV}{\mathcal{V}}
\newcommand{\cW}{\mathcal{W}}

\newcommand{\eps}{\varepsilon}
\newcommand{\al}{\alpha}
\newcommand{\pa}{\partial}

\newcommand{\pt}{\partial_t}
\newcommand{\vp}{\varphi}
\newcommand{\D}{\nabla}
\newcommand{\rmd}{\,\mathrm{d}}
\newcommand{\rmdx}{\,\rmd x}
\newcommand{\twb}[1]{\bar{\bar{#1}}}
\newcommand{\otob}[1]{\tilde{\bar{#1}}}

\newcommand{\trho}{\tilde{\varrho}}

\newtheorem{Definition}{Definition}
\newtheorem{Theorem}{Theorem}[section]
\newtheorem{Lemma}{Lemma}[section]
\newtheorem{Proposition}{Proposition}
\newtheorem{Remark}{Remark}

\numberwithin{Remark}{section}
\numberwithin{Proposition}{section}
\numberwithin{Definition}{section}
\numberwithin{Lemma}{section}
\numberwithin{equation}{section}
\numberwithin{Theorem}{section}

\allowdisplaybreaks[4]

\title[degenerate compressible  Navier-Stokes equations]{Global well-posedness  of classical solutions to the vacuum free boundary problem of the 3D  degenerate compressible Navier-Stokes equations}
\date{\today}

\author{Jiawen Zhang}
\address[Jiawen Zhang]{School of Mathematical Sciences, Shanghai Jiao Tong University,
Shanghai 200240, P. R. China} \email{\tt zhangjiawen317@sjtu.edu.cn}

\author{Liang Zhao}
\address[Liang Zhao]{Department of Mathematics, National University of Singapore, Singapore 119076, Singapore}\email{\tt lz.sh.pde@gmail.com}

\author{Shengguo Zhu}
\address[Shengguo Zhu]{School of Mathematical Sciences, CMA-Shanghai  and MOE-LSC,  Shanghai Jiao Tong University, Shanghai 200240, P. R. China} \email{\tt  zhushengguo@sjtu.edu.cn}
\pgfplotsset{compat=1.18}

\begin{document}
\begin{abstract}
In this paper, we establish the global-in-time well-posedness of classical solutions to the vacuum free boundary problem of the three-dimensional barotropic Navier-Stokes equations for compressible fluids when viscosity coefficients are given as a constant multiple of the density's power ($\rho^\delta$ with $\delta>1$). The initial density $\rho_0$ is assumed to be small enough, and the initial velocity $u_0$ lies sufficiently close to a velocity field generated by the expanding compactly supported affine motions of ideal fluids, which was constructed by Sideris (Arch Rational Mech Anal 225:141-176, 2017). Since the momentum equations become degenerate both in the time evolution and spatial dissipation at the interface that separates the fluids and vacuum, it is challenging to provide an effective propagation mechanism for the regularity of the fluid velocity $u$ near the vacuum, especially in smooth function spaces. Based on an elaborate analysis of the intrinsic singular structure of this degenerate system, we are able to identify one class of admissible initial density profile and obtain the global well-posedness theory: the local sound speed $\rho_0^{(\gamma-1)/2}\in H^\mbs$ for integer $\mbs\geq 3$, which allows discontinuities in the first order derivatives of $\rho_0^{(\gamma-1)/2}$ across the moving boundary. It is shown that the solutions obtained here are smooth all the way up to the moving boundary when $\mbs\geq 4$. Moreover,   in contrast to the classical theory in the case of the constant viscosity, we show that one cannot obtain any global regular solution whose $L^\infty$ norm of the fluid velocity decays to zero as time goes to infinity. On the other hand, we state that the global-in-time energy estimates established in the well-posedness theory obtained here are uniform with respect to the viscosity coefficients, which yield the strong convergence of classical solutions of the degenerate compressible Navier-Stokes equations to that of the compressible Euler equations in $H^\mbs$ (for any integer $\mbs\geq 3$) for arbitrarily large time.

\end{abstract}
\maketitle

\tableofcontents

\section{Introduction}\label{Section1}
This paper concerns the vacuum free boundary problem ({\rm\textbf{VFBP}}) for  the three-dimensional (\text{3D}) barotropic  compressible  Navier-Stokes equations (\textbf{CNS})  with degenerate viscosities,
\begin{equation}\label{euler}
\begin{cases}
\rho_t+\dive_y (\rho u)=0 &\text{in }\Omega(t),\\[5pt]
(\rho u)_t+ \dive_y(\rho u\otimes u) + \nabla_y P =\dive_y \SS &\text{in }\Omega(t),\\[5pt]
\rho>0&\text{in }\Omega(t),\\[5pt]
\rho=0&\text{on }\Gamma(t),\\[5pt]
\mathcal{V}(\Gamma(t)) =u\cdot n(t)&\text{on }\Gamma(t),\\[5pt]
(\rho,u)=(\rho_0,u_0)&\text{in }\Omega_0:= \Omega(0).
\end{cases}
\end{equation}
Here, $t\geq 0$ denotes  the time, $y=(y^1,y^2, y^3)^{\top}$ the Eulerian spatial coordinate, $\rho\geq 0$ the density of the fluid, $u$ the Eulerian velocity of the fluid, $\Omega(t)\subset \mathbb{R}^3$  the changing domain occupied by the fluid, $\Omega_0$ the initial domain of $\Omega(t)$ which is diffeomorphic to the  open unit ball $\BB_1$ centered at the origin, $\Gamma(t):=\partial\Omega(t)$ the moving  boundary,   $ \cV(\Gamma(t))$ the normal velocity of $\Gamma(t)$, and $n(t)$ the outward unit  normal vector to $\Gamma(t)$, respectively. $P$ is the fluid pressure, and for polytropic gases, the constitutive relation is given by
\begin{equation}
\label{eq:1.2}
P(\rho)=A \rho^{\gamma} \qquad \mbox{with $A>0$ and $\gamma> 1$},
\end{equation}
where $A$ is an entropy constant and  $\gamma$ is the adiabatic exponent. Without loss of generality, we set $A=1$ in the rest of this paper. $\SS$ denotes the viscous stress tensor:
\begin{equation}\label{1.3}
\SS= 2\mu(\rho)D_y(u)+\lambda(\rho)\dive_y u\,\II_3,
\end{equation}
where $D_y(u)=\frac{1}{2}\big(\nabla_y u+(\nabla_y u)^\top\big)$ is the deformation tensor, $\II_3$ is the $3\times 3$ identity matrix,
\begin{equation}\label{degenerteviscosity}
\mu(\rho)=\nu\alpha \rho^\delta,\quad \lambda(\rho)=\nu\beta \rho^\delta
\end{equation}
for some constants $0<\nu\leq 1$ and $\delta\geq 0$, $\mu(\rho)$ is the shear viscosity coefficient, $\lambda(\rho) + \frac{2}{3}\mu(\rho)$ is the bulk viscosity coefficient, $(\alpha,\beta)$ are constants satisfying
\begin{equation}\label{kelaoxiusi}
\alpha>0,\quad 2\alpha+3\beta\geq 0.
\end{equation}
Moreover, we point out that $\eqref{euler}_3$ states that there is no vacuum inside the fluid;  $\eqref{euler}_4$ states that the density vanishes along $\Gamma(t)$; and $\eqref{euler}_5$ states that  $\Gamma(t)$ is moving with the speed equal to the normal velocity of the fluid.

The appearance of vacuum will cause the degeneracy of the time evolution in \textbf{CNS}, which makes the study on the multi-dimensional (MD) global well-posedness theory formidable \cite{ fu3, jensen1,  lions, MPI}. Actually, when the viscosity coefficients $(\mu,\lambda)$ and the heat conductivity coefficient $\kappa$  are all constants,  some counterintuitive behaviors of solutions with vacuum of \textbf{CNS} have been observed. On the one hand, for 3D classical solutions to the Cauchy problem,  let the support of $\rho_0$ be a bounded smooth domain $\Omega_*(0)$, and $\Omega_*(t)$ be the corresponding flow map of $\Omega_*(0)$. Then 
 \begin{align*}
 &\frac{\mathrm{d}}{\dt}\int_{\Omega_*(t)}\rho u \text{d}y=\int_{\Omega_*(t)}(\rho u)_t \text{d}y+\int_{\partial\Omega_*(t) } \rho u (u\cdot n_*) \text{d}S\\
 =& \int_{\Omega_*(t)}-\mathrm{div}_y(\rho u\otimes u+ P \mathbb{I}_3-\mathbb{S})\text{d}y= \int_{\partial\Omega_*(t) } \mathbb{S}\cdot n_*(t) \text{d}S=\mathbb{I}(t),
 \end{align*}
where  $n_*(t)$  is the  outward unit  normal vector of $\partial \Omega_*(t)$.
It is shown in Duan-Xin-Zhu \cite{DXZ1} and Xin-Zhu \cite{zz2}  that there exists some positive time $t$ such that $\mathbb{I}(t)\neq 0$, which means that the conservation of momentum can not be preserved. On the other hand,  it is shown in Hoff-Serre \cite{hoffserre}  that the one-dimensional (\text{1D}) weak solutions with vacuum of the \textbf{CNS} lose the continuous dependence on initial data. Actually, from a modeling point of view, these phenomena are not surprising.   The un-physical assumption of the constant transport coefficients $(\mu,\lambda,\kappa)$  makes the vacuum exert a force on the fluid through the vacuum boundary. Such a consideration leads to modeling the vacuum problem of the viscous fluids by \textbf{CNS} with viscosity and heat conductivity coefficients that are functions of the thermodynamical state rather than constants.

For rarefied gas, the \textbf{CNS} can be derived from the Boltzmann equation through the Chapman-Enskog expansion, cf. Chapman-Cowling \cite{chap}. Under some proper physical assumptions,  $(\mu,\lambda,\kappa)$ are functions of the absolute temperature $\theta$. In fact,  
for the cut-off inverse power force models, if the intermolecular potential varies as $\ell^{-\varkappa}$, where $\ell$ is the intermolecular distance and $\varkappa$ is a positive constant, then 
\begin{equation}\label{eq:1.6g}
(\mu,\lambda,\kappa)(\theta)=(b_1\theta^{\frac{1}{2}+\tilde b},b_2\theta^{\frac{1}{2}+\tilde b},b_3\theta^{\frac{1}{2}+\tilde b}) \ \ \text{with} \ \  \tilde b=\frac{2}{\varkappa} \in [0,\infty)
\end{equation}
for some constants $b_i$ $(i=1,2,3)$.
In particular (see \S 10 of \cite{chap}), for the ionized gas,
$\varkappa=1$ and $ \tilde b=2$;
for Maxwellian molecules,
$\varkappa=4$ and $ \tilde b=\frac{1}{2}$;
while for rigid elastic spherical molecules,
$\varkappa=\infty$  and $\tilde b=0$.
According to Liu-Xin-Yang \cite{taiping}, for isentropic and polytropic fluids, such a dependence is inherited through the laws of Boyle and Gay-Lussac:
\begin{equation*}
P=\cR\rho \theta=A\rho^\gamma \quad \text{for a constant } \cR>0,
\end{equation*}
{\it i.e.}, 
$\theta=A\cR^{-1}\rho^{\gamma-1}$, 
and  the viscosity coefficients become functions of $\rho$, taking the form $\eqref{degenerteviscosity}$.  Note that there exist other physical models satisfying the density-dependent viscosities assumption \eqref{degenerteviscosity}, such as the Korteweg system, the shallow water equations, the lake equations, and the quantum Navier-Stokes system, and so on (see \cite{bd6,jun}).

For the isentropic degenerate \textbf{CNS} ($\eqref{euler}_1$--$\eqref{euler}_2$ with \eqref{eq:1.2}--\eqref{kelaoxiusi} and $\delta>0$), $\eqref{euler}_2$ has the following double degenerate structure: 
\begin{equation}\label{dengshang}
\displaystyle
\underbrace{\rho(u_t+u\cdot \nabla_y u)}_{\text{degenerate time evolution}}+\nabla_y P= \underbrace{\dive (\rho^{\delta}(2\nu\alpha D_y(u)+\nu\beta\mathrm{div}_yu\mathbb{I}_N))}_{\text{degenerate spatial dissipation}},
\end{equation}
which implies that $\eqref{euler}_2$ is degenerate both in the time evolution and spatial dissipation near the vacuum, and makes it intricate to provide the effective propagation and mollification mechanisms for the regularity of the fluid velocity $u$ near the vacuum.
Fortunately, in a series of papers by  Bresch-Desjardins \cite{bd6,bd8}, it is shown that if $(\mu(\rho),\lambda(\rho))$ satisfy the relation $\lambda(\rho)=2(\mu'(\rho)\rho-\mu(\rho))$, one can obtain the well-known BD entropy estimate, which plays a key role in the development of the global existence of weak solutions with finite energy of  \textbf{CNS} in $\mathbb{R}^N$, see  Bresch-Vasseur-Yu \cite{bvy}, Guo-Jiu-Xin \cite{zhenhua}, Li-Xin \cite{lz}, Vasseur-Yu \cite{vayu} and so on. However, the regularities and uniqueness of such weak solutions with vacuum remain open,  which are very difficult due to the double degenerate structure shown in \eqref{dengshang}.  Recently, based on the study of the balance between the pressure and the spatial dissipation, the local well-posedness theory of the MD regular solutions with vacuum has been established in $\mathbb{R}^N$ by Li-Pan-Zhu \cite{sz3,sz333} and Xin-Zhu \cite{zz2}. Later, when $\delta> 1$ in \eqref{degenerteviscosity}, the global well-posedness of regular solutions with vacuum in $\mathbb{R}^3$ for a class of smooth initial data that are of small density but possibly large velocities in some homogeneous Sobolev spaces has been established by Xin-Zhu \cite{zz}. When $\delta=1$, in the domain
exterior to a ball,  Cao-Li-Zhu \cite{clz1} proved the global existence of \text{3D} spherically symmetric classical solutions with large data and far field vacuum with the help of BD entropy.

It is worth pointing out that in the derivation of the equations of compressible fluid mechanics, it is required that the fluid is non-dilute and can be described as a continuum, which means that we can not use these systems to study the dynamics of thermodynamical states and $u$  in the vacuum region. Then it is natural to deal with the vacuum problem for compressible fluids by the {\rm\textbf{VFBP}}. In fact, for the {\rm\textbf{VFBP}} of the isentropic compressible Euler equations ($\eqref{euler}_1$--$\eqref{euler}_2$ with \eqref{eq:1.2} and $\mathbb{S}=0$), 
\begin{equation}\label{inviscid}
\begin{cases}
\rho_t+\dive_y (\rho u)=0 &\text{in }\Omega(t),\\[2pt]
(\rho u)_t+ \dive_y(\rho u\otimes u) + \nabla_y P =0 &\text{in }\Omega(t),\\[2pt]
\rho>0&\text{in }\Omega(t),\\[2pt]
\rho=0&\text{on }\Gamma(t),\\[2pt]
\mathcal{V}(\Gamma(t)) =u\cdot n(t)&\text{on }\Gamma(t),\\[2pt]
(\rho,u)=(\rho_0,u_0)&\text{in }\Omega_0,
\end{cases}
\end{equation}
some significant progress on the well-posedness of smooth solutions has been obtained if the initial density profile satisfies the so-called  physical vacuum boundary condition:
\begin{equation}\label{physcialvacuucon}
    -\infty<\nabla_y \rho_0^{\gamma-1}\cdot  n(0)<0 \quad \text{on}\,\,\Gamma(0),
\end{equation}
which was first proposed by Liu \cite{Liu1996} when he studied the self-similar solutions to compressible Euler equations with damping. Under \eqref{physcialvacuucon}, the local existence of classical solutions to  \eqref{inviscid} was studied by Coutand-Lindblad-Shkoller \cite{Coutand2010},  Coutand-Shkoller \cite{coutand,Coutand2012}, and Jang-Masmoudi \cite{Jang2009,Jang2015}, respectively.

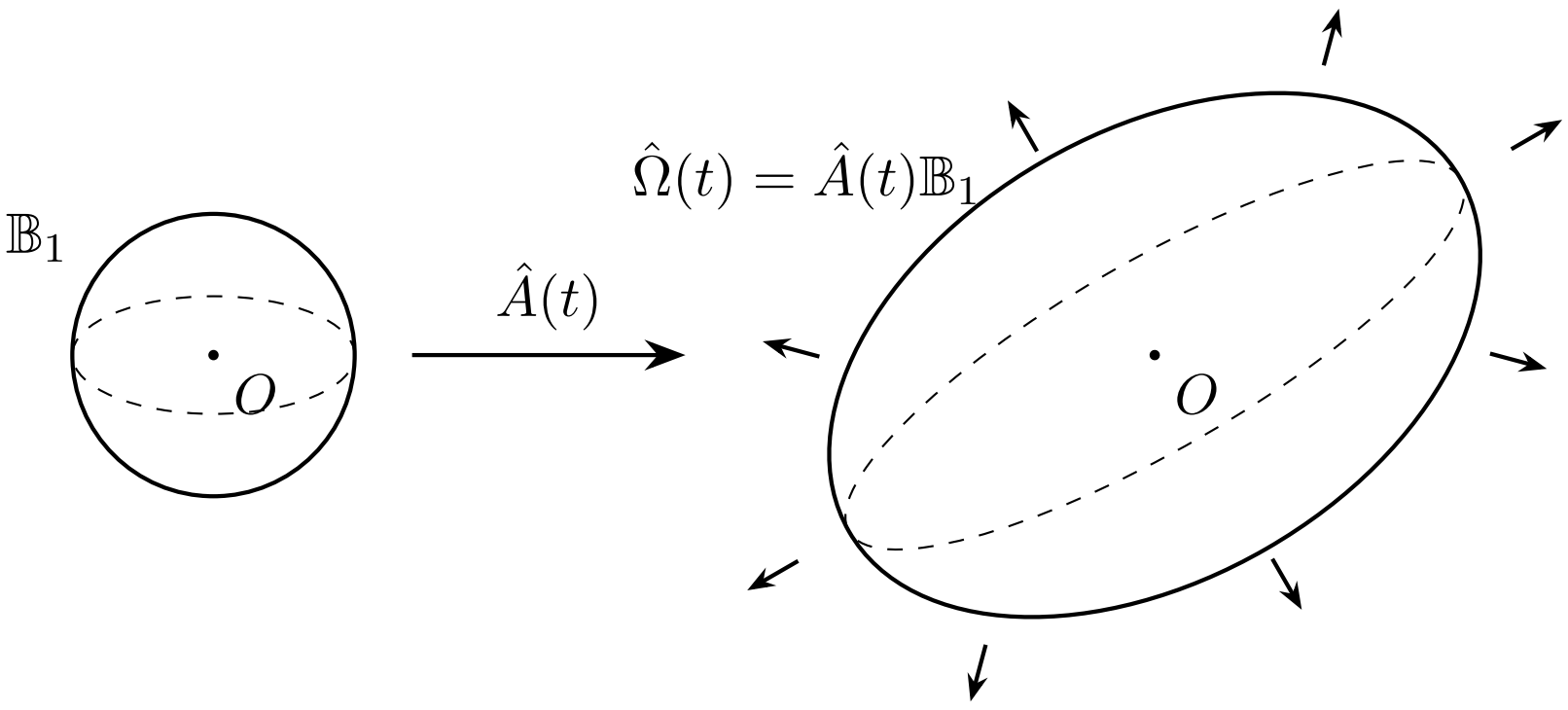
\begin{figure}[H]
\begin{tikzpicture}[scale=0.8]
\begin{scope}
\draw[thick] (0,0) circle (1.2cm);
\draw[dashed] (0,0) ellipse (1.2cm and 0.5cm);
\node at (-1.5,1) {$\BB_1$};
\filldraw (0,0) circle (1pt) node[below right] {$O$};
\end{scope}

\begin{scope}[xshift=8.cm, rotate=30] 
\draw[thick] (0,0) ellipse (3cm and 1.9cm); 
\draw[dashed] (0,0) ellipse (3cm and 0.8cm); 
\filldraw (0,0) circle (1pt) node[below right] {$O$};
\node at (-1.8,2.8) {$\hat\Omega (t)=\hat A(t)\BB_1$};
\foreach \angle in {0, 45, 90, 135, 180, 225, 270, 315} {\draw[thick, -{Stealth[scale=0.8]}] (\angle:3.5cm and 2cm) -- ++(\angle:0.5cm);}
\end{scope}

\begin{scope}[xshift=1.6cm]
\draw[thick, -{Stealth[scale=1.2]}, shorten >=2pt, shorten <=2pt] (0,0) -- (2.5,0); 
\node at (1.25,0.5) {$\hat A(t)$};
\end{scope}
\end{tikzpicture}
\caption{Expanding ellipsoid $\hat\Omega(t)$.}\label{fig:expanding-ellipsoid}
\end{figure}

However, the global well-posedness of classical solutions to the \textbf{VFBP} of the MD compressible flow is extremely difficult due to the degeneracies on the moving boundary. Recently, for the problem \eqref{inviscid}, Sideris \cite{sideris2} constructed a class of global-in-time affine motions whose support expands at a rate proportional to $t$ and has the geometry of an ellipsoid. Specifically, set $\Omega_0=\BB_1:=\{x\in \mathbb{R}^3: |x|\leq 1\}$, and denote 
\begin{equation}\label{sideris-affine}
y=\hat\eta(t,x)=\hat A(t)x
\end{equation}
for some $\hat A(t)\in \mathrm{GL}^+(3,\mathbb{R})$, where $\mathrm{GL}^+(3,\mathbb{R})$ denotes  the set of $3\times 3$ real matrices with positive determinant. As shown in Appendix \ref{appendix-affine solutions},  by substituting the ansatz \eqref{sideris-affine} into \eqref{inviscid} and then separating variables, we obtain a pair of profiles $(\hat\varrho,\hat U)(t,x):=(\rho, u)(t,\hat A(t)x)$, taking the following form:
\begin{equation}\label{hat rho-hat u-2}
\hat\varrho(t,x)=\frac{1}{\det\hat A(t)}\Big(\frac{\gamma-1}{2\gamma}\big(1-|x|^2\big)\Big)^\frac{1}{\gamma-1},\quad \hat U(t,x)=\hat A'(t)x,
\end{equation}
and also find that $\hat A(t)$ solves the the following initial value problem:
\begin{equation}\label{1.13}
\hat A''(t)=(\det \hat A(t))^{1-\gamma} \hat A(t)^{-\top},\quad (\hat A(0),\hat A'(0))\in \mathrm{GL}^+(3,\mathbb{R})\times \MM^3,
\end{equation}
where $\det\hat A(t)$ and $\hat A(t)^{-1}$ denote the determinant and inverse of $\hat A(t)$, respectively, and $\MM^3$ the set of $3\times 3$ real matrices.
We refer to $\hat A(t)$ as the deformation gradient, and  $\hat\eta(t,x)$ as the so-called affine motion. Then $\hat \Omega(t)=\hat A(t)\BB_1$ is the fluid region determined by affine motions, which is an ellipsoid, and its diameter grows linearly with time (see Figure~\ref{fig:expanding-ellipsoid}).

\smallskip

In \cite{jang}, Had\v{z}i\'{c}-Jang regarded  \eqref{inviscid} as a perturbation of \eqref{1.13},  and then established the global existence of the unique classical solution to \eqref{inviscid} when  $\gamma\in (1,\frac{5}{3}]$ (see Shkoller-Sideris \cite{sideris} when $\gamma>\frac{5}{3}$).  By separating the variables of the flow mapping and taking advantage of the expanding property of the affine motions, they recovered the dissipation mechanism of equations originally concealed in the Lagrangian reformulation. This indicates that the expansion of a gas is a mechanism that prevents the development of shock. We refer readers to \cite{Liu1997, Luo2014} and the references therein for some other related results.

In contrast to the fruitful development for the Euler flow, the study on the well-posedness of strong/classical solutions to the {\rm\textbf{VFBP}} of the degenerate isentropic \textbf{CNS} is very limited. On the one hand, by assuming  $\rho_0\in H^{7}$ and $u_0$ stays in   weighted $H^{8}$,  Li-Wang-Xin \cite{LWX2}  established the local existence of  classical solutions  satisfying \eqref{physcialvacuucon} to the two-dimensional (\text{2D}) shallow water equations ($\eqref{euler}_1$--$\eqref{euler}_2$ with \eqref{eq:1.2}--\eqref{kelaoxiusi}, $\gamma=2$, $\delta=1$ and $\beta=0$). On the other hand, under proper smallness assumptions and \eqref{physcialvacuucon}, Ou-Zeng \cite{OZ} established the global existence of the 1D strong solution by taking the effect of gravity force into account; Luo-Xin-Zeng \cite{LXZ3} established the global existence of strong solutions with small data of the 3D spherical symmetric compressible Navier-Stokes-Poisson system with degenerate viscosities. 
Recently,  no matter \eqref{physcialvacuucon} holds or not, Xin-Zhang-Zhu \cite{XZZ} established the global well-posedness of classical solutions to the \textbf{VFBP} of the 1D viscous Saint-Venant system ($\eqref{euler}_1$--$\eqref{euler}_2$ with \eqref{eq:1.2}--\eqref{kelaoxiusi}, $P(\rho)=\rho^2$ and $\SS=\rho D(u)$) with general  data. They developed some new global weighted $L^p$-estimates $(2\leq p\leq \infty)$  for the effective velocity that are different from the classical ones obtained in \cite{bd6,bd8,Kanel}.  Noting that the solutions obtained in \cite{LWX2,XZZ} are smooth (in Sobolev spaces) all the way up to the moving boundary, while the strong ones established in \cite{LXZ3,OZ} cannot. Some other related progress can also be found in \cite{Yang-Zhu} and the references therein.

It should be noted that even though many key progresses mentioned above on the well-posedness of the \textbf{VFBP} for the hydrodynamic equations involve \eqref{physcialvacuucon}, such a condition is not a necessary one for the corresponding problems of compressible Euler equations or \textbf{CNS}. Actually, \eqref{physcialvacuucon} is very crucial in the study of the \textbf{VFBP} for the damped  Euler equations or the compressible Euler-Possion equations. It has been observed that the Lane-Emden solutions of the steady gravitational Euler-Poisson system \cite{Jang2014} and the Barenblatt solutions of the damped Euler equations \cite{Barenblatt1953,Luo2016} do satisfy \eqref{physcialvacuucon} near the vacuum. This is because the non-trivial finite normal acceleration of the initial moving boundary of the fluid provided by \eqref{physcialvacuucon} is necessary to make the fluid have a balance between pressure and external forces, such as frictional, electric, or gravitational forces, near the vacuum boundary in these two models. However, for the compressible Euler equations or \textbf{CNS}, the motion of the fluid does not involve such kind of external forces. In particular, as illustrated in Zheng \cite{zheng}, there really exist some examples of solutions with vacuum to the compressible Euler equations that violate \eqref{physcialvacuucon} on the vacuum boundary. Consequently, \eqref{physcialvacuucon} is not a necessary requirement in the study on the vacuum problems of the compressible Euler equations or \textbf{CNS}. Especially, for the \textbf{VFBP} of \textbf{CNS}, due to the appearance of the viscous term, the motion of the vacuum free boundary is no longer determined solely by the pressure; the viscous effect will also engage in this physical process, which makes \eqref{physcialvacuucon} less important in the study of the well-posedness for \textbf{VFBP} of \textbf{CNS}.

Nevertheless, whether \eqref{physcialvacuucon} holds or not, it is still difficult to obtain the global-in-time well-posedness of classical solutions to the \textbf{VFBP} of the degenerate \textbf{CNS} in MD space, which remains open until the current paper.  On the one hand, in the derivation of the normal estimates for the Euler equations, the most fundamental argument is the div-curl type estimates of the hyperbolic systems. While for the degenerate  \textbf{CNS}, the structure of the momentum equations $\eqref{euler}_2$ has changed from hyperbolic equations to degenerate parabolic ones, which yields that the framework of inviscid flow is difficult to work with here. On the other hand, since the spatial dissipation degenerates at the vacuum, the standard regularity estimates theory of elliptic equations fails here. Moreover, in the study on the Cauchy problem of the degenerate  \textbf{CNS} with far field vacuum \cite{clz1,sz3,sz333,zz}, the higher the order of the density's derivatives, the faster the decay rate.  While for the \textbf{VFBP}, the higher the order of the density's derivatives, the slower the decay rate, and this may cause the singularity of the density near the moving boundary if the corresponding order is sufficiently high. This distinction implies that the analytical framework developed for Cauchy problems cannot be directly applied to the \textbf{VFBP} that we considered. Thus, new ideas and techniques are needed to achieve the global well-posedness of classical solutions to the \textbf{VFBP} of \eqref{euler}--\eqref{kelaoxiusi}. Fortunately, by exploiting the underlying intrinsic ``quasi-symmetric hyperbolic''-``degenerate elliptic'' coupled structure of \eqref{euler} in Lagrangian coordinates and some elaborate analysis involving the Eulerian derivatives, we are able to identify a class of initial data and establish the global well-posedness theory to the  \textbf{VFBP} of \eqref{euler}--\eqref{kelaoxiusi}. Specifically, the initial density $\rho_0$ is assumed to be small enough, and satisfies 
\begin{equation}\label{distance}
\begin{split}
&\rho_0>0 \ \ \text{in } \Omega_0,\quad  \rho_0=0  \ \ \text{on } \Gamma(0),\quad \big(\rho_0^\frac{\gamma-1}{2},\rho_0^\frac{\delta-1}{2}\big)\in H^\mbs(\Omega_0) \ \ \text{for any integer} \ \ \mbs\geq 3.
\end{split}
\end{equation}
Such an initial density profile allows discontinuities in the first-order derivatives of the local sound speed $\rho_0^{(\gamma-1)/2}$, for example, 
$$\rho_0^{(\gamma-1)/2}\sim \mathrm{dist}(y,\Gamma).$$
Moreover,  the initial velocity $u_0$ lies sufficiently close to a velocity field generated by the expanding compactly supported affine motions of ideal fluids, which was given in \cite{sideris2}.

\subsection{Notations}
We give some notations and conventions that are used in the rest of this paper.
First, given a vector or vector function $F$, its $i$-th element will be denoted by $F^i$. The set of all $3\times 3$ matrices over $\RR$ will be denoted by $\MM^3$. Given $\sA\in \MM^3$, its element at the $i$-th row and $j$-th column, determinant, trace, transpose, inverse (if it exists)  will be written as $\sA_i^j$, $\det \sA$, $\mathrm{tr}\,\sA$, $\sA^\top$, and $\sA^{-1}$, respectively, and $\sA^{-\top}:= (\sA^{-1})^\top$. The Euclidean norm of an element $\sA\in \MM^3$ is $|\sA|=\sqrt{\mathrm{tr}\,\sA \sA^\top}$. $\mathrm{GL}^+(3,\mathbb{R})$ denotes  the set of $3\times 3$ real matrices with positive determinant. $\delta_j^i$ ($i,j=1,2,3$) is the Kronecker symbol satisfying $\delta_j^i =1$, when $i = j$ and $\delta_{j}^i =0$, otherwise. $C\ll 1$ denotes that the quantity $C$ is much smaller than 1.

Second, any function space $X$ denotes $X(\BB_1)$ unless otherwise specified, $x=(x^1,x^2,x^3)\in \BB_1$ the spatial coordinates, and for $ k\in \NN^*$,
\begin{align*}
&W^{k,p}_0\!=\!\{f\!\in\! W^{k,p}\!:\!f|_{\partial\BB_1}\!=\!0\}, \ \ H^k\!=\!W^{k,2}, \ \ H^k_0\!=\!W^{k,2}_0, \ \ \abs{f}_p\!=\!\norm{f}_{L^p},\\
&\norm{f}_{k,p}=\norm{f}_{W^{k,p}},\ \ \norm{f}_k=\norm{f}_{H^k}, \ \|(f,g)\|_X=\|f\|_{X}+\|g\|_{X}.\\   
&X([0,T]; Y)=X([0,T]; Y(\BB_1)),\ \ \norm{f}_{X_t(Y)}=\norm{f}_{X([0,T];Y)}.
\end{align*}
Moreover, for $a\in (0,1)$, we define the fractional Sobolev spaces as follows:
\begin{align*}
& H^a:=\bigg\{f\in L^2:|f|_{H^a}^2:= \int_{\BB_1}\int_{\BB_1}\frac{|f(x)-f(z)|^2}{|x-z|^{3+2a}}\,\mathrm{d}x\mathrm{d}z<\infty\bigg\},\\
&\|f\|_{k+a}=\|f\|_{H^{k+a}}= \norm{f}_{H^{k}}+|f|_{H^{a}} \text{ for }k\in \NN.
\end{align*}

Next, we give the following notations on differential operators:
\begin{align*}
&f_{,\ell}=\partial_\ell f=\frac{\partial f}{\partial x^\ell},\quad \partial^\upsilon f=\partial_1^{\upsilon_1} \partial^{\upsilon_2}_{2}\partial^{\upsilon_3}_{3}f\text{ with  }\upsilon=(\upsilon_1,\upsilon_2,\upsilon_3)\in \NN^3,\\[6pt]
&\nabla f=(f_{,1},f_{,2},f_{,3})^\top,\quad \nabla^j f= \partial^\upsilon f \text{ with }|\upsilon|=j,\\[6pt]
&\partial_{\sA,\ell}f=\sA^k_\ell f_{,k}\text{ with the matrix }\sA=[\sA^k_{\ell}],\quad \partial_\sA^\upsilon=\partial_{\sA,1}^{\upsilon_1}\partial_{\sA,2}^{\upsilon_2}\partial_{\sA,3}^{\upsilon_3}f,\\[6pt] 
&\nabla_\sA f= (\partial_{\sA,1}f,\partial_{\sA,2}f,\partial_{\sA,3}f)^\top,\quad \nabla_\sA^j f=\partial^{\upsilon}_\sA f\text{ with }|\upsilon|=j,\\
&\Delta_\sA f=\sum_{\ell=1}^3 \partial_{\sA,\ell}\partial_{\sA,\ell}f,\quad \dive_{\sA} F=\sum_{\ell=1}^3\partial_{\sA,\ell} F^\ell=\sum_{\ell,k=1}^3 \sA_\ell^k F^\ell_{,k}.
\end{align*}

Finally, in what follows, we adopt the following summation convention unless stated otherwise: all repeated indices are summed from $1$ to $3$, {\it e.g.}, 
\begin{equation*}
F_i^kE_k^j=\sum_{k=1}^3F_i^kE_k^j, \quad F_{ik}E_{kj}=\sum_{k=1}^3F_{ik}E_{kj},\quad F^i_{k,i}=\sum_{i=1}^3 F^i_{k,i},\quad\cdots
\end{equation*}
We also use the following notations and conventions:
\begin{align*}
&\|f\|_{\sA,(m)}^2= \sum_{j=0}^m\big|(\det(\sA^{-1}))^\frac{1}{2}\D_\sA^j f\big|_2^2 \ \ \text{with non-singular matrix $\sA$,}\\[-4pt]
&[P,Q]=PQ-QP \ \ \text{for operators $P$ and $Q$}, \ \ \int f\,\mathrm{d}x=\int_{\BB_1}f\,\mathrm{d}x, \\
&{\rm{dist}}(y,\Gamma) \ \ \text{is the distance function from $y\in \bar \Omega_0$ to $\Gamma$},\\[6pt]
&{\rm{dist}}(x,\partial\BB_1) \ \ \text{is the distance  function from $x\in \bar \BB_1$ to $\partial\BB_1$}.
\end{align*}

\subsection{Lagrangian formulation}
First, we pull-back the {\rm\textbf{VFBP}} \eqref{euler} into the fixed domain $\BB_1$ via the flow mapping $y=\eta(t,x)$ solved by
\begin{equation}\label{flow mapping}
\eta_t(t,x)=u(t,\eta(t,x)) \ \ \text{for} \ \ t>0, \  \ \text{and} \ \  \eta(0,x)=\eta_0(x).
\end{equation}
Here, $\eta_0\in H^{\mbs+1}(\BB_1;\Omega_0)$ is a diffeomorphism, mapping from $\BB_1$ to $\Omega_0$.

Next, we introduce the notations:
\begin{align}
\varrho(t,x)  :=& \rho(t,\eta(t,x)) 
   \ \ (\text{Lagrangian density}),\notag\\[4pt]
U(t,x)  :=& u(t,\eta(t,x))= (U^1,U^2,U^3)
   \ \ (\text{Lagrangian velocity}),\notag\\[4pt]
\mathscr{B}  :=& (\nabla \eta)^{-1} 
   \ \ (\text{Inverse of the Jacobian matrix}),\label{not-1}\\[4pt]
\mathscr{J}  :=& \det \nabla \eta 
   \ \ (\text{Jacobian determinant}),\notag\\[4pt]
\fb  :=& \sJ\sB 
   \ \ (\text{cofactor matrix}),\notag\\
 \big(\varrho_0,U_0=&(U^1_0,U^2_0,U^3_0),\sB_0,\sJ_0,\fb_0\big):=(\varrho,U,\sB,\sJ,\fb)\big|_{t=0}.\notag
\end{align}
Due to $\sB\cdot\nabla \eta=\II_3$, the following differentiation formulas for $(\sB,\sJ,\fb)$ hold:
\begin{equation}\label{ptptpt}
\partial \sB_i^k=-\sB_\ell^k \partial \eta^\ell_{,s} \sB_i^s,\quad \partial \sJ= \sJ\sB^k_i \partial\eta^i_{,k},\quad \fb^i_{k,i}=0,
\end{equation}
where $\partial=\partial_t$ or $\partial=\partial_{j}$ for $j=1,2,3$.

With the above notations and the diffeomorphism $\eta_0$, by the chain rule and Lemma \ref{sobolev-embedding} in Appendix \ref{appendix A},  \eqref{distance} can be also written as 
\begin{equation}\label{distance2}
\begin{split}
&\varrho_0>0 \ \ \text{in } \BB_1,\quad  \varrho_0=0  \ \ \text{on } \partial\BB_1, \quad \big(\varrho_0^\frac{\gamma-1}{2},\varrho_0^\frac{\delta-1}{2}\big)\in H^\mbs \ \ \text{for any  integer $\mbs\geq 3$}.
\end{split}
\end{equation}
Consequently, based on \eqref{flow mapping}, the problem \eqref{euler}  can be transformed into
\begin{equation}\label{dacoro}
\begin{cases}
\varrho_t+ \varrho \dive_{\sB} U=0&\text{in }(0,T]\times\BB_1,\\[8pt]
\varrho U^i_t+ \partial_{\sB,i}(\varrho^\gamma)= \nu\varrho^\delta L_\sB(U)^i+\nu\partial_{\sB,\ell}(\varrho^\delta)\SS_\sB(U)^i_\ell &\text{in }(0,T]\times\BB_1,\\[6pt]
\eta_t=U&\text{in }(0,T]\times\BB_1,\\[6pt]
(\varrho,U,\eta)|_{t=0}=(\varrho_0,U_0,\eta_0)&\text{on } \BB_1,
\end{cases}
\end{equation}
where
\begin{equation}\label{LL-SS}
\begin{aligned}
\SS_\sB(U)_\ell^i&:=\alpha (\partial_{\sB,\ell} U^i+\partial_{\sB,i}U^\ell)+\beta\dive_{\sB}U\delta_{\ell}^i,\\
L_{\sB}(U)^i&:=\alpha\Delta_{\sB} U^i +(\alpha+\beta)\partial_{\sB,i}\dive_{\sB} U=\partial_{\sB,\ell}\SS_{\sB}(U)_\ell^i.
\end{aligned}
\end{equation}
As a direct consequence of \eqref{ptptpt}, one deduces from $\eqref{dacoro}_1$ that
\begin{equation}\label{1.25}
\varrho(t,x)=\tilde\varrho_0(x)\sJ(t,x)^{-1} \ \ \text{with} \ \ \tilde\varrho_0(x):=\varrho_0(x) \sJ_0(x).
\end{equation}

\subsection{Well-posedness theories of classical solutions to the problem \eqref{dacoro}} 
First, the classical solutions to \eqref{dacoro} can be defined as follows.
\begin{Definition}\label{definition-lag}
Let $T>0$ be a finite constant. A triple $(\varrho,U,\eta)(t,x)$ is called a classical solution in $[0,T]\times \bar \BB_1 $ to the problem \eqref{dacoro},  if
\begin{gather*}
\varrho, \hspace{2mm} \varrho_t, \hspace{2mm}  \nabla \varrho^\delta, \hspace{2mm} \nabla\rho^\gamma, \hspace{2mm} U, \hspace{2mm} U_t, \hspace{2mm} \nabla U, \hspace{2mm} \varrho^{\delta-1}L_\sB(U), \hspace{2mm}  \eta_t, \hspace{2mm} \sB  \in C((0,T]\times\bar\BB_1)
\end{gather*}  
satisfy the equations $\eqref{dacoro}_1${\rm--}$\eqref{dacoro}_3$ pointwisely in $(0,T]\times \BB_1 $, and match the initial data $\eqref{dacoro}_4$ continuously at the initial time $t=0$.
\end{Definition}

Now, we state the main results in Lagrangian coordinates. To simplify our statements, we introduce the parameter $b$ which is defined by $$b:=\frac{\delta-1}{\gamma-1}.$$
The local well-posedness of classical solutions to \eqref{dacoro} is given as follows.
\begin{Theorem}\label{theorem-local-1}
Assume that \eqref{distance2} hold, and  $(\gamma,\delta,\alpha,\beta)$ and $U_0$ satisfy
\begin{equation}\label{con-1}
\begin{gathered}
\gamma>1,\quad \delta>1,\quad \alpha>0,\quad 2\alpha+3\beta\geq 0,\quad 
U_0\in H^{\mbs},
\end{gathered}
\end{equation}
for any integer $\mbs\geq 3$. If any one of the following two conditions is satisfied:
\begin{align}
(C_1) \ 2\alpha+3\beta=0;\qquad (C_2) \ b\in \Big\{1,\frac{3}{2},\cdots,\frac{\mbs}{2}\Big\}\cup\Big[\frac{\mbs+1}{2},\infty\Big),\label{C2}
\end{align}
then there exist a time $T_*>0$ and a unique classical solution $(\varrho,U,\eta)(t,x)$ in $[0,T_*]\times \bar \BB_1 $ to  \eqref{dacoro}, satisfying for all $0< t\leq T_*$ and $\mbs'\in[0,1)$,
\begin{equation}\label{regular-U}
\begin{aligned}
&(\varrho^\frac{\gamma-1}{2},\varrho^\frac{\delta-1}{2},U)\in C([0,T_*];H^{\mbs-1+\mbs'})\cap L^\infty([0,T_*];H^\mbs),\\
&U_t\in C(0,T_*];H^{\mbs-3+\mbs'})\cap L^\infty([0,T_*];H^{\mbs-2}),\quad \varrho_0^\frac{\delta-1}{2}\nabla^{\mbs+1} U\in L^2([0,T_*];L^2),\\
&\absf{\nabla\eta(t)}_\infty+\absf{\sB(t)}_\infty\leq C,\quad C^{-1}\leq \inf_{x\in \bar\BB_1}\sJ(t,x)\leq \sup_{x\in \bar\BB_1}\sJ(t,x) \leq C,
\end{aligned}    
\end{equation}
where $C\geq 1$ is a constant which depends only on $(\alpha,\beta,\gamma,\delta,\mbs,\varrho_0,U_0,\eta_0)$. In particular, if $\min\{\delta,\gamma\}\in(1,3]$, then $\varrho\in C^1([0,T_*]\times \bar\BB_1)$.

Moreover, such a classical solution admits the boundary condition:
\begin{equation}\label{boundary1}
U(t,x)=U_0(x) \ \ \text{on} \  (0,T_*]\times \partial\BB_1 \ \ \text{for all $\delta\geq \frac{\gamma+1}{2}$}.
\end{equation}
\end{Theorem}

Next, we extend the local classical solution $(\varrho,U,\eta)$ obtained above to be a global one under some proper smallness assumption. It will be shown that the global classical solutions we studied can be regarded as a perturbation of the profiles $(\hat\varrho,\hat U,\hat\eta)$, {\it i.e.}, \eqref{hat rho-hat u-2}, constructed by Sideris \cite{sideris2}.  However, comparing with $\eqref{hat rho-hat u-2}_1$ and \eqref{1.25}, the decay rates of $(\varrho,\hat\varrho)$ near the vacuum boundary are different. The difference $|\varrho-\hat\varrho|$ can not be small in the sense of any Sobolev space, unless the sizes of  $(|\varrho|,|\hat\varrho|)$ are both small. Hence, it is necessary to explain here the terminology ``perturbation'' before stating the main results of the global well-posedness to \eqref{dacoro}.

On one hand,  according to \eqref{distance2}, the size of $\varrho$ can be measured in the sense of $\|(\varrho^\frac{\gamma-1}{2},\varrho^\frac{\delta-1}{2})\|_\mbs$. On the other hand,  to control the size of $\hat\varrho$, slightly different from the discussions in \eqref{sideris-affine}--\eqref{1.13}, we additionally introduce one small parameter $\varepsilon> 0$ and, for each $\varepsilon$, consider the flow mapping $\hat\eta_{(\varepsilon)}=\hat\eta_{(\varepsilon)}(t,x): \RR^+\times \BB_1\to \hat \Omega_{(\varepsilon)}(t)$, namely
\begin{equation}\label{affine-map}  
\begin{cases}
y_{(\varepsilon)}=\hat\eta_{(\varepsilon)}(t,x)=\hat A_{(\varepsilon)}(t)x & \text{in}\,\,\BB_1,\\[4pt]
\hat\eta_{(\varepsilon)}(0,x)=\hat\eta_0(x)=\hat A_0x &\text{on}\,\,\BB_1,
\end{cases}
\end{equation}
where $(\hat A_0,\hat A_{(\varepsilon)}(t))\in \mathrm{GL}^+(3,\RR)$. Plugging \eqref{affine-map} into \eqref{inviscid} and separating variables, one can derive a pair of profiles $(\hat\varrho_{(\varepsilon)},\hat U_{(\varepsilon)})$ similarly to  \eqref{hat rho-hat u-2}:
\begin{equation}\label{affine-ep-0}
\hat\varrho_{(\varepsilon)}(t,x)=\frac{\big(\varepsilon h_0(x)\big)^\frac{1}{\gamma-1}}{\det\hat A_{(\varepsilon)}(t)} \ \ \text{with} \ \ h_0(x)=\frac{\gamma-1}{2\gamma}(1-|x|^2),\quad \hat U_{(\varepsilon)}(t,x)=\hat A_{(\varepsilon)}'(t)x,
\end{equation}
and obtain the initial value problem of the matrix $\hat A_{(\varepsilon)}(t)$ similarly to \eqref{1.13}:
\begin{equation}\label{affine-ep}
\begin{cases}
\hat A_{(\varepsilon)}''(t) =\varepsilon(\det\hat A_{(\varepsilon)}(t))^{1-\gamma}\hat A_{(\varepsilon)}(t)^{-\top},\\[4pt]
(\hat A_{(\varepsilon)}(0),\hat A'_{(\varepsilon)}(0))=(\hat A_0,\hat A'_0)\in \mathrm{GL}^+(3,\RR)\times \MM^3.  
\end{cases}   
\end{equation}
The detailed calculations for the derivations of \eqref{affine-ep-0}--\eqref{affine-ep} can be found in  Appendix \ref{appendix-affine solutions}. It should be noted here that the initial data $(\hat A_0,\hat A'_0)$ are independent of the parameter $\varepsilon$.

Therefore, by introducing the parameter $\varepsilon$ and limiting the size of $\varepsilon$, we are able to ensure that the size of $\hat\varrho_{(\varepsilon)}$ is sufficiently small while satisfying $\hat\varrho_{(\varepsilon)}^{\gamma-1}\sim {\rm{dist}}(x,\partial\BB_1)$. Consequently, the terminology ``perturbation'' in our analysis can be \underline{formally} interpreted as follows:
\begin{itemize}
\item the sizes of $(\varrho,\hat\varrho_{(\varepsilon)})$ are both small in the following sense,
\begin{equation*}
\|(\varrho^\frac{\gamma-1}{2},\varrho^\frac{\delta-1}{2})\|_\mbs \ll 1 \ \ \text{and} \ \ |\hat\varrho_{(\varepsilon)}^{\gamma-1}|_{\infty}\ll 1;    
\end{equation*}
\item the difference between $U$ and $\hat U_{(\varepsilon)}$ is small in  $H^{\mbs}$, that is,
\begin{equation*}
\|U(t)-\hat U_{(\varepsilon)}(t)\|_{H^\mbs}=\|U(t)-\hat A_{(\varepsilon)}'(t)x\|_{H^\mbs}\ll 1;
\end{equation*}
\item the ``shapes'' of fluids domain $\Omega(t)$ and the reference domain $\hat\Omega_{(\varepsilon)}(t)$ are almost the same, that is,
\begin{equation*}
|\nabla\eta(t)-\nabla\hat \eta_{(\varepsilon)}(t)|_\infty=|\nabla\eta(t)-\hat A_{(\varepsilon)}(t)|_\infty\ll 1.
\end{equation*}
\end{itemize}

We assume that $(\hat A_0,\hat A'_0)\in \cA_\gamma$, where the class $\cA_\gamma$ is defined by  Definition \ref{A-gamma} in Appendix \ref{appendix-affine solutions}. Roughly speaking, $\cA_\gamma$ contains all possible initial values for $\eqref{affine-ep}$  such that $(\det\hat A_{(\varepsilon)}(t))^{1/3}$ increases linearly as $t\to \infty$ whose growth rate is  independent  of the parameter $\varepsilon$, and is not empty (see Lemma \ref{affine} in Appendix \ref{appendix-affine solutions}). The main result can be stated as follows.
\begin{Theorem}\label{theorem-global-1} 
Assume that \eqref{distance2}, \eqref{con-1} and $(C_1)$ $($or $(C_2)$$)$ hold. Let $\mbs\geq 3$ be any integer. Then there exists a constant $\varepsilon_0>0$ which is independent of $\nu$ and depends only on $(\alpha,\beta,\gamma,\delta,\mbs,\hat A_0,\hat A'_0,\Omega_0)$ {\rm (or additionally depending on $b$ when  $(C_2)$ holds)}, such that if $\varepsilon\in (0, \varepsilon_0]$ and $(\varrho_0, U_0,\eta_0)$ satisfy
\begin{align}
&(C_1): \ \big\|\big(U_0-\hat A'_0\hat A_0^{-1}\eta_0,\varrho_0^\frac{\gamma-1}{2},\sqrt{\nu} \varrho_0^\frac{\delta-1}{2}\big)\big\|_{\mbs} + |\hat A_0^{-1} \cdot \nabla\eta_0-\II_3|_{\infty}  \leq \sqrt{\varepsilon},\label{small-c1}\\
&(C_2): \ \big\|\big(U_0-\hat A'_0\hat A_0^{-1}\eta_0,\varrho_0^\frac{\gamma-1}{2}\big)\big\|_{\mbs}+|\hat A_0^{-1} \cdot \nabla\eta_0-\II_3|_{\infty}  \leq \sqrt{\varepsilon},\label{small-c2}   
\end{align}
then for arbitrarily large time $T>0$, the problem \eqref{dacoro} admits a unique classical solution $(\varrho,U,\eta)(t,x)$ in $[0,T]\times \bar\BB_1 $ satisfying 
\eqref{regular-U}{\rm--}\eqref{boundary1} with $T_*$ replaced by  $T$. Moreover,
\begin{enumerate}
\item[$\mathrm{i)}$] if  $(C_1)$ holds, then for all $t>0$,
\begin{align}
\big|\big(\hat A_{(\varepsilon)}^{-1}\!\!\cdot\!\nabla\eta\big)(t)-\II_3\big|_{\infty}\leq C\sqrt{\eps},\quad (1+t)^{\min\left\{\frac{3\gamma-3}{2},1\right\}}\big\|\big(U-\hat A_{(\varepsilon)}'\hat A_{(\varepsilon)}^{-1}\eta\big)(t)\big\|_{\mbs}\leq C\sqrt{\eps},\notag\\[8pt]
\big\|\varrho^\frac{\gamma-1}{2}(t)\big\|_{\mbs-1}+(1+t)^{\min\left\{\frac{5-3\gamma}{2},0\right\}}\big|\nabla^\mbs\varrho^\frac{\gamma-1}{2}(t)\big|_2\leq C\sqrt{\eps},\label{theorem-global-i}\\[5pt]
\nu \sum_{j=1}^{\mbs+1}\int_0^t (1+s)^{\min\{3\gamma-4,1\}}\absb{\varrho^\frac{\delta-1}{2}\nabla^j\big(U-\hat A_{(\varepsilon)}'\hat A_{(\varepsilon)}^{-1}\eta\big)}_2^2\,\ds\leq C\eps,\notag\\[5pt]
\sqrt{\nu} \big\|\varrho^\frac{\delta-1}{2}(t)\big\|_{\mbs-1}+\sqrt{\nu}(1+t)^{-p}\big|\nabla^{\mbs}\varrho^\frac{\delta-1}{2}(t)\big|_2\leq C\sqrt{\eps},\notag
\end{align}
where the constant $C>0$ depends only on $(\alpha,\beta,\gamma,\delta,\mbs,\hat A_0,\hat A'_0,\Omega_0)$ but does not depend on $\nu$, and  $p>0$ is a fixed constant such that
\begin{equation}\label{p1}
\frac{6\delta-\min\{3\gamma+1,6\}}{2}<p<\min\big\{3\delta-2,6\delta-\min\{3\gamma+1,6\}\big\};
\end{equation}
\item[$\mathrm{ii)}$] if $(C_2)$ holds, then $\eqref{theorem-global-i}_1${\rm--}$\eqref{theorem-global-i}_4$ hold for all $t>0$.
\end{enumerate}

In particular, if $\min\{\delta,\gamma\}\in(1,3]$, then $\varrho\in C^1([0,T]\times \bar\BB_1)$.
\end{Theorem}

Furthermore, in contrast to the classical theory \cite{KA2, mat}, the $L^\infty$-norm of $U$ of the solution obtained in Theorem \ref{theorem-global-1} does not decay to zero as  $t\rightarrow \infty$.
\begin{Theorem}\label{theorem-non-existence}
Assume $\absb{\int \sJ_0\varrho_0U_0\,\dx}>0$. Then there is no global classical  solution $U(t,x)$ obtained in Theorem \ref{theorem-global-1} satisfying 
\begin{equation}
\limsup_{t\to\infty}  \absf{U(t)}_\infty=0.
\end{equation}
\end{Theorem}

\subsection{Inviscid limit from the \textbf{CNS} to the Euler equations}

Based on the well-posedness theory obtained above, a natural follow-up question is to understand the relation between the regular solutions of inviscid flow and those of viscous flow with vanishing physical viscosities, especially for the ionized gas when $\delta>1$ that we studied above.

The idea of regarding inviscid flow as viscous flow with vanishing physical viscosity can date back to Hugoniot \cite{H1}, Rayleigh \cite{R2}, Stokes \cite{stoke}, and so on. For the Cauchy problem with strictly positive initial density,  many important progresses on the rigorous convergence analysis of vanishing physical viscosity limit from \textbf{CNS} or some artificial viscous fluid system to the  Euler equations have been obtained; we refer readers to  Bianchini-Bressan \cite{bianbu}, Chen-Perepelitsa \cite{chen3},   Germain-LeFloch \cite{Germain}, Gilbarg \cite{DG},  Hoff-Liu \cite{HL}, Klainerman-Majda \cite{KM}, and the references therein.

For the free boundary problem of the incompressible Navier-Stokes equations,  if the initial density is away from the vacuum, through a suitable functional framework based on conormal Sobolev spaces, Masmoudi-Rousset \cite{Mas-Rou}   justified the corresponding vanishing viscosity process for the strong solution in short time. Later, Mei-Wang-Xin \cite{Mei-Wang-Xin} established local well-posedness of strong solutions to the 3D isentropic \textbf{CNS}, which is independent of the viscosity and the surface tension,  and showed that the free boundary problem for the compressible Euler system with or without surface tension can be obtained as both the viscosity and the surface tension tend to zero. However, for the {\rm\textbf{VFBP}},  due to the strong degeneracy near the moving boundary, the well-posedness theories of classical solutions for the viscous and inviscid cases are often established in totally different frameworks, such as  \cite{LWX2,XZZ} for the viscous flow and \cite{Coutand2010, coutand, jang, Jang2009, Jang2015} for the inviscid flow. Hence, it is very hard to apply the arguments used in \cite{Mei-Wang-Xin} to study  the  inviscid  limit from the classical solutions of the degenerate \textbf{CNS}
to those of the Euler equations.

Now, with the notations given in \eqref{not-1}, the problem \eqref{inviscid} is written as
\begin{equation}\label{inviscid-lagrange}
\begin{cases}
\varrho_t+\varrho\dive_{\sB}U=0&\text{in }(0,T]\times\BB_1,\\[6pt]
\varrho U^i_t+ \partial_{\sB,i}(\varrho^\gamma)= 0 &\text{in }(0,T]\times\BB_1,\\[6pt]
\eta_t=U&\text{in }(0,T]\times\BB_1,\\[6pt]
(\varrho,U,\eta)|_{t=0}=(\varrho_0,U_0,\eta_0)&\text{on }\BB_1.
\end{cases}
\end{equation}

The classical solutions to  \eqref{inviscid-lagrange} can be defined as follows.
\begin{Definition}\label{definition-euler-eq}
Let $T>0$ be a constant. The triple $(\varrho,U,\eta)(t,x)$ is called a classical solution in $[0,T]\times \bar \BB_1 $ to the problem \eqref{inviscid-lagrange}, if
\begin{gather*}
(\varrho,U)\in C^1([0,T]\times\bar\BB_1), \ \ 
\eta\in C^1([0,T];C^1(\bar\BB_1))\cap C^2([0,T];C(\bar\BB_1)),   
\end{gather*}  
satisfies the equations $\eqref{inviscid-lagrange}_1${\rm--}$\eqref{inviscid-lagrange}_2$ pointwise in $(0,T]\times \BB_1 $, and takes the initial data $\eqref{inviscid-lagrange}_3$ continuously.
\end{Definition}

By the $\nu$-uniform estimates obtained in Theorem \ref{theorem-global-1}, one can carry out the global-in-time convergence analysis of \eqref{dacoro} as $\nu\to 0$.
\begin{Theorem}\label{theorem-global-conv}
Let $\nu\in(0,1]$ and $T>0$ be arbitrarily large time. Under the conditions of Theorem \ref{theorem-global-1}, denote by $(\varrho^\nu,U^\nu,\eta^\nu)$ the classical solution to problem \eqref{dacoro} in $[0,T]\times\bar\BB_1$ obtained therein. If initially $(\varrho^\nu, U^\nu,\eta^\nu)$ satisfies
\begin{enumerate}[1)]
    \item \quad $(\varrho^\nu, U^\nu,\eta^\nu)|_{t=0}=(\varrho_0,U_0,\eta_0)$, which is independent of $\nu$;
    \item \quad $\|\varrho_0^{\frac{\delta-1}{2}}\|_{\mbs-1}<\infty $ under $(C_1)$,
\end{enumerate}
then there exist functions $(\varrho,U,\eta)$ defined in $[0,T]\times \BB_1$ such that as $\nu\to 0$, up to subsequences,
\begin{equation}\label{w-conv-0}
\begin{aligned}
((\varrho^\nu)^{\frac{\gamma-1}{2}},U^\nu,\eta^\nu) \rightharpoonup& (\varrho^{\frac{\gamma-1}{2}}, U,\eta)  \quad \text{weakly*\,\,in}\,\,L^\infty([0,T];H^\mbs),\\
(\sJ^\nu,\sB^\nu) \rightharpoonup&(\sJ,\sB)  \,\,\,\,\,\,\,\quad\,\,\,\text{weakly*\,\,in}\,\,L^\infty([0,T];H^{\mbs-1}),
\end{aligned}
\end{equation}
where 
$
\sJ^\nu={\rm{det}}\D\eta^\nu$, $\sB^\nu=(\D\eta^\nu)^{-1}$,  $\sJ={\rm{det}}\D\eta$ and $ \sB=(\D\eta)^{-1}$.
Moreover, $(\varrho,U,\eta)$ is a classical solution to the {\rm{\textbf{VFBP}}} \eqref{inviscid-lagrange} of  Euler equations  satisfying $(\varrho,U,\eta)|_{t=0}=(\varrho_0,U_0,\eta_0)$.
\end{Theorem}

Based on Theorems \ref{theorem-global-1} and \ref{theorem-global-conv}, one can obtain the global-in-time well-posedness of \eqref{inviscid-lagrange}.

\begin{Theorem}\label{theorem-global-ce}
Let $\mbs\geq 3$ be any integer and $(\gamma,\varrho_0, U_0)$ satisfy 
\begin{equation}\label{con-2}
\gamma>1,\quad  
(\varrho_0^{\frac{\gamma-1}{2}},U_0)\in H^\mbs, \quad \varrho_0>0 \ \ \text{in } \BB_1,\quad  \varrho_0=0  \ \ \text{on } \partial\BB_1.
\end{equation}
Then there exists a positive constant $\varepsilon_0$ depending only on $(\gamma,\mbs,\hat A_0,\hat A_0',\Omega_0)$, such that if $\varepsilon\in (0, \varepsilon_0]$ and $(\varrho_0, U_0,\eta_0)$ satisfy
\begin{equation}\label{initial-small-coro1.1}
\begin{gathered}
\big\|\big(U_0-\hat A_0'\hat A_0^{-1}\eta_0,\varrho_0^\frac{\gamma-1}{2}\big)\big\|_{\mbs}+|\hat A_0^{-1}\!\!\cdot\!\nabla\eta_0-\II_3|_\infty \leq \sqrt{\varepsilon},
\end{gathered}
\end{equation} 
then for arbitrarily large time  $T>0$, the problem \eqref{inviscid-lagrange} admits a classical solution $(\varrho,U,\eta)(t,x)$ in $[0,T]\times \bar\BB_1 $ satisfying 
\begin{equation}\label{regular-U-ce}
\begin{gathered}
(\varrho^\frac{\gamma-1}{2},U)\in C([0,T];H^{\mbs'})\cap L^\infty([0,T];H^\mbs) \ \ \text{for} \ \ \mbs'\in [0,\mbs),\\
U_t\in C([0,T];H^{\mbs'-1})\cap L^\infty([0,T];H^{\mbs-1}) \ \ \text{for} \ \ \mbs'\in [1,\mbs),
\end{gathered}
\end{equation}
and  \eqref{boundary1} for all $\gamma>1$ with $T_*$ replaced by $T$. Moreover, for all $t>0$,
\begin{equation}\label{theorem-global-i-ce}
\begin{aligned}
\big|\big(\hat A_{(\varepsilon)}^{-1}\!\!\cdot\!\nabla\eta\big)(t)-\II_3\big|_{\infty}\leq C\sqrt{\varepsilon},\quad (1+t)^{\min\left\{\frac{3\gamma-3}{2},1\right\}}\big\|\big(U-\hat A_{(\varepsilon)}'\hat A_{(\varepsilon)}^{-1}\eta\big)(t)\big\|_{\mbs}\leq C\sqrt{\varepsilon},\\[4pt]
\big\|\varrho^\frac{\gamma-1}{2}(t)\big\|_{\mbs-1}+(1+t)^{\min\left\{\frac{5-3\gamma}{2},0\right\}}\big|\nabla^\mbs\varrho^\frac{\gamma-1}{2}(t)\big|_2\leq C\sqrt{\varepsilon},
\end{aligned}
\end{equation}
where $C>0$ is a constant depending only on $(\gamma,\mbs,\hat A_0,\hat A_0',\Omega_0)$. In particular, if $\gamma\in(1,3]$, then $\varrho\in C^1([0,T]\times \bar\BB_1)$. The solution is unique when $\mbs\geq 4$.
\end{Theorem}

We give some comments on the results and methodology of this paper.

\begin{Remark} We show that how to derive \eqref{boundary1} in Theorem \ref{theorem-local-1}. First, it follows from Definition \ref{definition-lag}, \eqref{flow mapping}{\rm--}\eqref{distance2} and Lemma \ref{sobolev-embedding} that 
\begin{equation}\label{eq117}
\begin{gathered}
\varrho^\frac{\gamma-1}{2},\ \nabla_\sB \varrho^\frac{\gamma-1}{2} \in C(\bar \BB_1),\quad \nabla_\sB U, \ \nabla^2_\sB U, \ U_t  \in  C([0,T_*]\times \bar \BB_1).
\end{gathered}
\end{equation}
Next, dividing $\varrho$ on both sides of $\eqref{dacoro}_1$ and using $(C_1)$ imply that
\begin{equation}\label{remark1.1}
U^i_t= \nu\varrho^{\delta-1} L_\sB(U)^i+\frac{2}{\gamma-1}\Big(\nu \delta\varrho^{\delta-\frac{\gamma+1}{2}} \SS_\sB(U)^i_\ell- \gamma\varrho^{\frac{\gamma-1}{2}}\delta_i^\ell\Big)\partial_{\sB,\ell}\varrho^\frac{\gamma-1}{2}. 
\end{equation}
Then  letting $x$ tend to $\Gamma$ in \eqref{remark1.1}, one obtains from $\delta\geq \frac{\gamma+1}{2}$ and  \eqref{eq117} that
\begin{equation}
U_t=0\ \  \text{for }(t,x)\in (0,T_*]\times \Gamma,
\end{equation}
which yields that $U=U_0$ for $(t,x)\in (0,T_*]\times \Gamma$.
\end{Remark}

\begin{Remark}\label{rmk1.2}
We give some examples of the admissible initial data concerned in Theorems \ref{theorem-local-1}--\ref{theorem-global-1} and \ref{theorem-global-conv}--\ref{theorem-global-ce}. The initial conditions imposed in Theorem \ref{theorem-local-1} are satisfied by  the class of initial data  given as 
\begin{equation}\label{above1}
\varrho_0(x):=C(1-|x|^2)^\frac{2}{\gamma-1},\quad U_0(x) \in H^\mbs,
\end{equation}
where $C>0$ denotes one generic constant.

Analogously, the initial data given in Theorem \ref{theorem-global-1} or  \ref{theorem-global-ce}, which enjoy the smallness, can be constructed as follows:
\begin{equation}\label{above2}
\varrho_0(x):=\varepsilon_1(1-|x|^2)^\frac{2}{\gamma-1}, \ \ U_0(x):=\varepsilon_2\mathfrak{U}_0(x)+\hat A_0'x,\quad \eta_0(x)=\hat{A}_0x,
\end{equation}
where $\mathfrak{U}_0\in H^\mbs$ is one generic function defined on $\BB_1$ and $(\varepsilon_1,\varepsilon_2)$ are sufficiently small positive constants.
\end{Remark}

\begin{Remark} We give some comments on the initial conditions of the affine solutions constructed in \cite{sideris2} to \eqref{inviscid}. For any constant matrices $(\hat A_0,\hat A_0')\in \cA_\gamma$ independent of $\eps$, Lemmas \ref{affine}--\ref{affine->5/3} in Appendix \ref{appendix-affine solutions}  imply that the time derivative of the unique solution $ \hat{A}_{(\eps)}(t)$ to \eqref{affine-ep} converges to one positive definite matrix when $t\to \infty$. From \eqref{affine-ep-0}, it holds that $\D\hat U_{(\eps)}(t,x)=\hat{A}_{(\eps)}'(t)$. Then one has that the eigenvalues of  $\D\hat U_{(\eps)}(t,x)$ are all positive for sufficiently large time, which indicates the long-time expanding tendency of the solution. This dispersive mechanism prevents the possible formation of mass concentration and is one of the key ingredients in establishing the existence of a global-in-time affine solution to \eqref{inviscid}.
\end{Remark}

\begin{Remark}
We give some comments on the energy space of $U$ and the smallness assumptions \eqref{small-c1}{\rm--}\eqref{small-c2}  in Theorem \ref{theorem-global-1}.  

Actually, if the integer $\mbs\geq 4$,  one can obtain from \eqref{regular-U} and Lemma \ref{sobolev-embedding} in Appendix \ref{appendix A} that $U\in C([0,T];C^2(\bar \BB_1))\cap C^1([0,T];C(\bar \BB_1))$. While if $\mbs=3$, the weak smoothing effect of $U$ in positive time ensures that terms $(U_t,U,\nabla U,\varrho^{\delta-1}L_\sB(U))\in C((0, T]\times \bar\BB_1)$ $($see \S 6$)$. In a word, such a choice of $H^\mbs$ is to ensure that the solution we obtained is a classical one in positive time.

Next, we make some comments on  \eqref{small-c1}{\rm--}\eqref{small-c2}. First, the smallness assumption on $\eta_0$ can be regarded as a shape characterization of the initial domains $\Omega_0=\eta_0(\BB_1)$ and $\hat\Omega_0=\hat A_0\BB_1$, which implies that $(\Omega_0,\hat\Omega_0)$ enjoy some similar geometries. If letting $\eta_0(x)=x+\mathbf{a}$ for some constant vector $\mathbf{a}\in \mathbb{R}^3$, we find that $(\Omega_0,\hat\Omega_0)$ are identical up to a translation $\mathbf{a}$. 

Second, for  the smallness assumption on $U_0$, we can use $\eta_0$ to transform \eqref{small-c1}{\rm--}\eqref{small-c2} defined on  $\BB_1$ to some conditions defined on  $\Omega_0$, and find that the initial velocity $u_0$ of the fluid described by \eqref{euler} is actually a small perturbation of the initial velocity $\hat A_0'\hat A_0^{-1}y$ of the affine motion defined on $\Omega_0$, i.e, $\|u_0 -\hat A_0'\hat A_0^{-1}y\|_{H^{\mbs}(\Omega_0)}\ll 1$. It is worth noting that   if choosing $U_0 (x) = \hat A_0'x$ and $\eta_0(x)=\hat A_0x+\mathbf{a}$, constraints of $(U_0,\eta_0)$ in \eqref{small-c1}{\rm--}\eqref {small-c2} are not required.

Finally, for the smallness assumption on $\varrho_0$, it is observed that, via the separation of variables and introducing an important small parameter $\varepsilon>0$, we can substitute \eqref{affine-map} into \eqref{inviscid} to get \eqref{affine-ep} and one background density $\hat\varrho_0=(\det\hat A_0)^{-1}(\varepsilon h_0)^{1/(\gamma-1)}$ with $h_0=\frac{\gamma-1}{2\gamma}(1-|x|^2)$ $($see Appendix \ref{appendix-affine solutions} for detailed calculations$)$  which possesses the small size as $\varepsilon\to0$ and satisfies the physical vacuum condition, {\it i.e.}, $\hat\varrho_0^{\gamma-1}\sim \varepsilon \mathrm{dist}(x,\partial\BB_1)$. On the other hand, \eqref{con-1} and \eqref{small-c1}{\rm--}\eqref{small-c2} indicate  that $\varrho_0$ does not satisfy the physical vacuum condition and $(\varrho_0,\hat \varrho_0)\to (0,0)$ as $\varepsilon\to 0$ with different decay modes. Therefore, we need to let $\varepsilon$ be small and actually treat \eqref{dacoro} as a perturbation of \eqref{affine-ep} when both sizes of $(\varrho_0,\hat\varrho_0)$ are sufficiently small.
\end{Remark}

\begin{Remark}
It follows from \eqref{distance2} $($or \eqref{distance}$)$ and \eqref{regular-U}  that  the  
stress free boundary  condition holds automatically, {\it i.e.}, for $t\in (0,T]$ and $y\in \Gamma(t)$,
\begin{equation*}
(\mathbb{S}-P\II_3)\cdot n(t)= \nu\Big(\alpha\rho^\delta\big(\nabla_y u+(\nabla_y u)^\top\big)+\beta\rho^\delta\dive_y u\,\II_3-\rho^\gamma \II_3\Big)\cdot n(t)=0.
\end{equation*}
\end{Remark}

\begin{Remark}
We give some comments on the conditions $(C_1)$ and $(C_2)$. Note that  Theorems \ref{theorem-local-1}--\ref{theorem-global-1} can be applied to some physical model, such as the ionized gas which corresponds to \eqref{degenerteviscosity} with $\delta=\frac{5}{2}(\gamma-1)$. In this case
$b=\frac{\delta-1}{\gamma-1}=\frac{5}{2}-\frac{1}{\gamma-1}$, and hence, for the case $(C_1)$, the admissible range of $\gamma$ is $\gamma>1$; while for the case $(C_2)$, the admissible range of $\gamma$ is
\begin{equation*}
\begin{aligned}
\mbs=3: \  \gamma=\frac{5}{3}, \ \  \gamma=2, \ \  \gamma\geq 3;\quad \  
\mbs\geq 4: \  \gamma=\frac{5}{3}, \ \  \gamma=2, \ \  \gamma=3.
\end{aligned}
\end{equation*}

In fact, in \S\ref{section-global-uniform}--\S\ref{section-global-uniform-c2}, under some new flow mapping and the rescaling of time variable $t\mapsto \tau$, the problem \eqref{dacoro} can be reformulated into a form in which some new damping effect is explicit; see \eqref{global-tau-case1}--\eqref{global-tau-case1-anti} for the case $(C_1)$ and \eqref{global-tau-case2}--\eqref{global-tau-case2-anti} for the case $(C_2)$. Among these, we need to handle the uniform estimate of the following term:
\begin{equation*}
\cT:=(2\alpha+3\beta) \hat \cQ_1(t)\varphi \partial_{\sA,k}\varphi,
\end{equation*}
where $\hat \cQ_1(t)$ is some function associated with the affine solution $\hat A_{(\varepsilon)}(t)$, $\sA$ is the inverse matrix of the gradient of the new flow mapping, and $\varphi\sim \varrho^\frac{\delta-1}{2}$. Certainly, under the condition $(C_1)$,  $\cT\equiv0$. While for the case $(C_2)$, this term should be treated by some quantity $\phi\sim \varrho^\frac{\gamma-1}{2}$ and the relation $\varphi\sim \phi^b$. Then $\cT$ can be rewritten in the form
\begin{equation*}
\cT =(2\alpha+3\beta) \hat \cQ_2(t)\phi^{2b-1}\partial_{\sA,k}\phi
\end{equation*}
with $\hat \cQ_2(t)$ naturally defined. Hence, to ensure $\phi^{2b-1}\in H^{\mbs}$, we restrict $2b-1\in [1,\mbs-1]$ to be some integer or any number $2b-1\geq \mbs$.
\end{Remark}

\begin{Remark}
It is worth pointing out that the solution $(\varrho,U,\eta)$ to \eqref{euler} obtained in Theorem \ref{theorem-global-1} and the solution $(\varrho,U,\eta)$   to \eqref{inviscid} obtained in Theorem \ref{theorem-global-ce} also satisfy the similar dispersive properties as those of affine solutions $(\hat{\varrho},\hat{U},\hat{\eta})$ to \eqref{inviscid} shown in \eqref{hat rho-hat u-2} or \eqref{affine-ep-0}. According to  \eqref{theorem-global-i}$_2$  and \eqref{theorem-global-i-ce}$_2$, one obtains that for large time,  the $H^\mbs$-norm of $U(t,x)$ is arbitrarily close to that of $\hat{U}=\hat A'_{(\varepsilon)}(t)x$.  In particular, the Frobenius norm of the difference of their Jacobian $\nabla U(t,x)-\hat A'_{(\varepsilon)}(t)$ tends to zero as $t\to\infty$.  Because the eigenvalues of a matrix are bounded by its Frobenius norm, one obtains that for sufficiently large $t$, the eigenvalues of $\nabla U(t,x)$ remain close to those of $\hat A'_{(\varepsilon)}(t)$. Since $\hat A'_{(\eps)}(t)$ is positive-definite for large time, so is $\nabla U(t,x)$.  Therefore, our solution $U$  also exhibits similar expanding behaviors.
\end{Remark}

The rest of this paper is organized as follows. In \S \ref{section2}, we outline the main strategies of the proof. \S \ref{section3}--\S \ref{section6} are devoted to  proving    the  local well-posedness  of the \textbf{CNS} stated in Theorem \ref{theorem-local-1}, which can be achieved as follows:

\begin{enumerate}
    \item reformulate \eqref{dacoro} into an initial boundary value problem for $U$ with an artificial degenerate viscosity  $\sJ^{1-\delta}(\trho_0^{\delta-1}+b\sigma\trho_0^{\gamma-1})L_\sB(U)$ in the momentum equations for some constant $\sigma>0$ (\S \ref{subsection3.1});
    \item construct global approximate solutions for the corresponding linearized problem with the artificial viscosity mentioned above by the Galerkin method (\S \ref{section-galerkin}--\S \ref{subsection3.3});
    \item for each $\sigma\in(0,1)$, establish the {\it a priori} estimates for the above solutions to the linear problems in a small time interval $[0,T^{'}_\sigma]$ for some $T^{'}_\sigma>0$ (\S \ref{section4});
    \item for each $\sigma\in(0,1)$,   
    prove the unique solvability of the corresponding nonlinear problem with the artificial  viscosity mentioned above in a small time interval $[0,T^{''}_\sigma]$ for some $T^{''}_\sigma \in (0,T^{'}_\sigma]$ through the classical Picard iteration (\S \ref{section5});
    \item for all $\sigma\in(0,1)$, prove that the life span of the  unique classical solution to  the corresponding nonlinear problem with the artificial  viscosity mentioned above has a uniform positive lower bound with respect to $\sigma$
    by establish some $\sigma$-uniform estimates,  and then pass to the limit $\sigma\to 0$ to recover the solution to \eqref{dacoro} (\S \ref{section6}).
\end{enumerate}
The global-in-time well-posedness of \textbf{CNS} stated in Theorem \ref{theorem-global-1} is proved  in \S \ref{section-global-uniform}--\S\ref{section-global-uniform-c2}. Take the case $(C_1)$  for example, when $\gamma\in(1,\frac{5}{3}]$,
\begin{enumerate}
    \item by introducing one new flow mapping $\xi(\tau,x)=\hat A_{(\eps)}^{-1}(t(\tau))\eta(t(\tau),x)$ with the proper rescaling of the time variable $t\mapsto \tau$, we reformulate  the problem \eqref{dacoro} into a good  form in which some new  damping effect is explicit (\S \ref{subsection-perturb-c1});
    \item we list some useful lemmas concerning parabolic estimates under Eulerian derivatives (\S \ref{section6-useful lemma});
    \item by taking advantage of the ``quasi-symmetric hyperbolic-degenerate elliptic'' coupled structure, we derive some uniform  {\it a priori} estimates with respect to the time and the viscosity parameter $\nu$ through the time weighted energy methods (\S \ref{subsection-global-C1-1}).
\end{enumerate}
  When $\gamma>\frac{5}{3}$, the case $(C_1)$ can be treated similarly in \S \ref{subsection-global-C1-2} by utilizing the anti-damping effect of the reformulated system. We can also similarly deal with the case $(C_2)$ in \S \ref{section-global-uniform-c2}. The global non-existence result stated in Theorem \ref{theorem-non-existence} is proved in \S\ref{section9}. The global-in-time vanishing viscosity limit $\nu\to 0$ for the problem \eqref{dacoro} stated in Theorem \ref{theorem-global-conv} and the global-in-time well-posedness theories for the Compressible Euler equations stated in Theorem \ref{theorem-global-ce} are proved in \S \ref{section9-old}. Finally, for the convenience of readers, we list some basic facts which are frequently used in this paper in Appendix \ref{appendix A}. The properties and long-time behaviors of the affine solutions to the inviscid flows are listed in Appendix \ref{appendix-affine solutions}.

\section{Main strategies}\label{section2}

Our main strategy and new ideas will be given in this section. To establish the global well-posedness theories of classical solutions to \eqref{dacoro} and the  inviscid limit from the 3D degenerate viscous flow to the inviscid flow, the main ingredients of the analysis consist of
\begin{itemize}
\item an enlarged reformulation to deal with the degenerate spatial dissipation in the local well-posedness theory;
\item construction of the viscous approximate solutions in a short time by introducing some  well-designed artificial degenerate viscosity in the momentum equations; 
\item  a further reformulation based on the introduction of one new flow mapping \\
$\xi(\tau,x)=\hat A_{(\eps)}^{-1}(t(\tau))\eta(t(\tau),x)$ and some  proper rescaling of the time variable $t\mapsto \tau$; 
\item utilizing the Eulerian derivatives $\nabla_\sA $ to  establish the   global uniform estimates; 
\item uncovering some damping  mechanism for the associated velocity $W$ defined as $W(\tau,x):=\xi_\tau(\tau,x)$
of the flow mapping $\xi(\tau,x)  $ from the time evolution term in momentum equations; 
\item estimates on the crossing derivatives from the degenerate spatial dissipation.
\end{itemize}

In the local well-posedness theory to  \eqref{dacoro}, for dealing with the double degeneracies shown in \eqref{dengshang} near the moving boundary, we introduce an enlarged reformulation and some well-designed artificial viscosity in the following two subsections.
\subsection{An enlarged reformulation}
In terms of $(U,\eta)$ and 
\begin{equation}\label{Phi-def}
\Psi:= \varrho^\frac{\delta-1}{2}=(\tilde\varrho_0\sJ^{-1})^{\frac{\delta-1}{2}},\quad \Phi:=\frac{2\sqrt{\gamma}}{\gamma-1} \varrho^\frac{\gamma-1}{2}=\frac{2\sqrt{\gamma}}{\gamma-1}(\tilde \varrho_0\sJ^{-1})^\frac{\gamma-1}{2}, 
\end{equation}
where $\tilde\varrho_0=\varrho_0\sJ_0$,  \eqref{dacoro} can be rewritten as

\begin{equation}\label{lagrange-case1}
\begin{cases}
\displaystyle \Psi_t+\frac{\delta-1}{2}\Psi\dive_\sB U=0&\text{in }(0,T]\times \BB_1,\\[4pt]
\displaystyle \Phi_t+\frac{\gamma-1}{2}\Phi\dive_\sB U=0&\text{in }(0,T]\times \BB_1,\\[4pt]
 \displaystyle U^{i}_t+\frac{\gamma-1}{2} \Phi \partial_{\sB,i}\Phi
= \nu\Big(\Psi^2 L_{\sB}(U)^i+\frac{\delta}{\delta-1}\partial_{\sB,\ell}(\Psi^2) \SS_\sB(U)^i_\ell\Big)&\text{in }(0,T]\times \BB_1,\\[4pt]
 \eta_t=U&\text{in }(0,T]\times \BB_1,\\
 \displaystyle(\Psi,\Phi,U,\eta)|_{t=0}=(\Psi_0,\Phi_0,U_0,\eta_0) &\text{on }\BB_1,
\end{cases}
\end{equation}
with
\[
\Psi_0=\varrho_0^\frac{\delta-1}{2},\quad \Phi_0=\frac{2\sqrt{\gamma}}{\gamma-1}\varrho_0^\frac{\gamma-1}{2}.
\]

When  $(C_2)$ holds,  {\it i.e.}, $b$ satisfies \eqref{C2}, $\eqref{dacoro}_2$ can be rewritten as
\begin{equation*}
\varrho\Big(U^{i}_t+ \frac{\gamma-1}{2} \Phi \partial_{\sB,i}\Phi\Big)
=\nu b^* \varrho\Big(\Phi^{2b} L_{\sB}(U)^i+\frac{\delta}{\delta-1}\partial_{\sB,\ell}(\Phi^{2b}) S_{\sB}(U)_\ell^i\Big),
\end{equation*}
where $b^*= 4^{-b} \gamma^{-b}(\gamma-1)^{2b}$. Then the problem \eqref{dacoro} can be rewritten as
\begin{equation}\label{lagrange-case2}
\begin{cases}
 \displaystyle\Phi_t + \frac{\gamma-1}{2}\Phi \dive_\sB U=0&\text{in }(0,T]\times \BB_1,\\
 \displaystyle U^{i}_t+ \frac{\gamma-1}{2} \Phi \partial_{\sB,i}\Phi
= \nu b^* \Big(\Phi^{2b} L_{\sB}(U)^i+\frac{\delta}{\delta-1}\partial_{\sB,\ell}(\Phi^{2b}) \SS_{\sB}(U)_\ell^i\Big)&\text{in }(0,T]\times \BB_1,\\
 \eta_t=U&\text{in }(0,T]\times \BB_1,\\[4pt]
 (\Phi,U,\eta)|_{t=0}=(\Phi_0,U_0,\eta_0) &\text{on } \BB_1.
\end{cases}
\end{equation}

The number of the unknowns in \eqref{lagrange-case1} has been enlarged compared with that of \eqref{dacoro}. The introduction of  $\Psi$ is to handle the crossing derivative terms in the momentum equations.
Since the degeneracy of the time evolution operators in $\eqref{lagrange-case1}_2$ and $\eqref{lagrange-case2}_2$ has been removed, the reformulations in \eqref{lagrange-case1}--\eqref{lagrange-case2} make the corresponding problem trackable.

\subsection{Introduction of some  artificial  viscosity} 
We take the case $(C_1)$ for example.
For solving  \eqref{lagrange-case1} locally in time, we first introduce the following nonlinear approximate problem, which corresponds to \eqref{lagrange-case1} with an extra perturbation on the viscosity coefficients,  
\begin{equation}\label{nonlinear-artificial}
\begin{cases}
 \displaystyle \eqref{lagrange-case1}_1 \ \text{and} \ \eqref{lagrange-case1}_2\text{in }(0,T]\times \BB_1,\\
\displaystyle   U^{i}_t+\frac{\gamma-1}{2} \Phi \partial_{\sB,i} \Phi
= \widetilde\Psi^2 L_{ \sB}(U)^i+\frac{\delta}{\delta-1} \partial_{ \sB,\ell}(\widetilde\Psi^2) \SS_{ \sB}(U)^i_\ell&\text{in }(0,T]\times \BB_1,\\
 \eta_t=U&\text{in }(0,T]\times \BB_1,\\
 (\Psi,\Phi,U,\eta)|_{t=0}=(\Psi_0,\Phi_0,U_0,\eta_0) &\text{on }\BB_1,
\end{cases}
\end{equation}
where $\widetilde\Psi= \sJ^\frac{1-\delta}{2} \big(\trho_0^{\delta-1}+b\sigma \trho_0^{\gamma-1}\big)^\frac{1}{2}$,
$\sigma\in (0,1)$ is a constant  and $\trho_0$ is defined as in \eqref{1.25}. Moreover, it follows  from \eqref{Phi-def} that  \eqref{nonlinear-artificial} can also  be written as
\begin{equation}\label{nonlinear-jianhua}
\begin{cases}
\quad \displaystyle U^{i}_t+ \Big(\frac{\trho_0^{\gamma-1}\fb_i^k}{\sJ^{\gamma}}\Big)_{,k}+\frac{\trho_0^{\gamma-2}\trho_{0,k}\fb_i^k}{\sJ^{\gamma}}- \Big((\trho_0^{\delta-1}+b\sigma \trho_0^{\gamma-1})\frac{\fb_\ell^k \SS_{\fb}(U)^i_{\ell}}{\sJ^{\delta+1}}\Big)_{,k}\\
 \displaystyle
=( \trho_0^{\delta-2} +\sigma \trho_0^{\gamma-2} )\frac{\trho_{0,k}\fb_\ell^k \SS_{\fb}(U)^i_{\ell}}{\sJ^{\delta+1}}&\text{in }(0,T]\times \BB_1,\\
\quad \eta_t=U&\text{in }(0,T]\times \BB_1,\\
\quad U|_{t=0}=U_0&\text{on } \BB_1.
\end{cases}
\end{equation}

Here, the introduction of the artificial  degenerate spatial dissipation 
$$
\Big(b\sigma \trho_0^{\gamma-1}\frac{\fb_\ell^k \SS_{\fb}(U)^i_{\ell}}{\sJ^{\delta+1}}\Big)_{,k}
+\sigma \trho_0^{\gamma-2} \frac{\trho_{0,k}\fb_\ell^k \SS_{\fb}(U)^i_{\ell}}{\sJ^{\delta+1}}
$$
in  $\eqref{nonlinear-jianhua}_1$ allows us to handle the estimates associated with the pressure terms 
\begin{equation*}
\Big(\frac{\trho_0^{\gamma-1}\fb_i^k}{\sJ^{\gamma}}\Big)_{,k}+\frac{\trho_0^{\gamma-2}\trho_{0,k}\fb_i^k}{\sJ^{\gamma}}
\end{equation*}
when giving the energy estimates of $U$. For example, let $(\sJ,\fb)=(1,\II_3)$ for simplicity. Applying $\nabla^\mbs U^i\nabla^\mbs$ to $\eqref{nonlinear-jianhua}_1$ and integrating  over $\BB_1$, one has 
\begin{equation}\label{2...4}
\begin{aligned}
&\frac{1}{2}\frac{\mathrm{d}}{\dt}|\nabla^\mbs U|_2^2+ \underline{\big|\tilde\varrho_0^\frac{\delta-1}{2} \nabla^{\mbs+1}U\big|_2^2}_{:=L_\delta} +b\sigma \underline{\big|\tilde\varrho_0^\frac{\gamma-1}{2} \nabla^{\mbs+1}U\big|_2^2}_{:=L_\gamma}\\
=&  \underline{\frac{2\gamma}{\gamma-1}\int \tilde\varrho_0^\frac{\gamma-1}{2}\nabla^\mbs(\tilde\varrho_0^\frac{\gamma-1}{2})_{,i} (\nabla^\mbs U^i)\,\mathrm{d}x}_{:=L_P} +(R),
\end{aligned}
\end{equation}
where $(R)$ contains the terms involving $\partial^{\upsilon}(\varrho_0^\frac{\gamma-1}{2})$ with $|\upsilon| \leq \mbs$ or generated by the spatial dissipation. The main obstacle here is estimating $L_P$ as no regularity is assumed for  $\nabla^\mbs(\tilde\varrho_0^\frac{\gamma-1}{2})_{,i}$. Fortunately, via integration by parts,
\begin{equation}\label{LP}
\begin{aligned}
L_P=& -\frac{2\gamma}{\gamma-1}\int \Big((\tilde\varrho_0^\frac{\gamma-1}{2})_{,i}(\nabla^\mbs U^i)+\tilde\varrho_0^\frac{\gamma-1}{2}(\nabla^\mbs \dive U))\nabla^\mbs(\tilde\varrho_0^\frac{\gamma-1}{2}\Big)  \,\mathrm{d}x\\
\leq& C\big\|\tilde\varrho^\frac{\gamma-1}{2}\big\|_{\mbs} \big(\big|\nabla^\mbs(\tilde\varrho^\frac{\gamma-1}{2})\big|_{\infty} |\nabla^\mbs U|_2 + L_\gamma^\frac{1}{2}\big) \leq C(\sigma)\big(|\nabla^\mbs U|_2^2 + 1\big) + \frac{b\sigma}{2}L_\gamma, 
\end{aligned}    
\end{equation}
where $C(\sigma)>0$ depends on $\sigma$. Combining \eqref{2...4} and \eqref{LP}, the $\mbs$-order energy estimate of $U$ then follows from Gr\"onwall's inequality. Note that \eqref{LP} cannot be handled with $L_\delta$, due to the lack of information relating to $\delta$ and $\gamma$.

Based on the above introduction of the artificial viscosities, the procedure for establishing the local well-posedness of \eqref{lagrange-case1} can be given as follows:
\begin{enumerate}
\item for each $\sigma\in(0,1)$, prove the unique solvability of \eqref{nonlinear-jianhua} in $[0,T_\sigma]\times \BB_1$ for some $T_\sigma>0$, which implies that of \eqref{nonlinear-artificial} in $[0,T_\sigma]\times \BB_1$ (\S \ref{section5});
\item for all $\sigma\in(0,1)$, by the  ``symmetric hyperbolic'' structure of partial first-order terms in \eqref{nonlinear-artificial}, prove that the life span of the unique classical solution to  \eqref{nonlinear-artificial} has a uniform positive lower bound with respect to $\sigma$,  and then pass to the limit $\sigma\to 0$ to recover the solution to \eqref{dacoro} locally in time (\S \ref{section6}).
\end{enumerate}

In the following several subsections, based on the reformulated problem \eqref{lagrange-case1}, we show our main ideas on establishing the global well-posedness theory for  \eqref{dacoro}. We point out that our desired global-in-time energy estimates for the solution are independent of the viscosity coefficients. For simplicity, we always take the case $(C_1)$ for example.
\subsection{A further  reformulation based on separation of variables}
First, the momentum equations $\eqref{lagrange-case1}_3$ can be treated as a perturbation of $\hat A_{(\varepsilon)}(t)$'s equation, namely $\eqref{affine-ep}_1$, when $\varrho_0$ is sufficiently small. Indeed, to explain this more brevity, let $\varrho_0$ take the form $\varrho_0= \varepsilon f_0$ for some fixed function $f_0$ satisfying \eqref{distance2} for given $(\cC_1,\cC_2)$. Then there exists a constant $C>0$ depending only on $(\cC_1,\cC_2,\mbs,\gamma,\delta)$, such that
$$\|\varrho_0^\frac{\gamma-1}{2}\|_\mbs^\frac{2}{\gamma-1}+\|\varrho_0^\frac{\delta-1}{2}\|_\mbs^\frac{2}{\delta-1}\leq C\varepsilon\to 0 \ \ \text{as} \ \ \varepsilon\to0.$$
With the above smallness assumption, and introducing the quantities $(\dot\Psi,\dot\Phi)$ with $\tilde\varrho_0$ in \eqref{Phi-def} replaced by $f_0(\eta_0(x))$, $\eqref{lagrange-case1}_3$ can be written as
\begin{equation}\label{210}
\begin{aligned}
U^{i}_t+\frac{\gamma-1}{2} \varepsilon^{\gamma-1}\dot\Phi \partial_{\sB,i}\dot\Phi= \nu\varepsilon^{\delta-1} \Big(\dot\Psi^2 L_{\sB}(U)^i\!+\!\frac{2\delta}{\delta-1}\dot\Psi \partial_{\sB,\ell}\dot\Psi \SS_\sB(U)^i_\ell\Big).
\end{aligned}
\end{equation}
If denoting by $U_{\varepsilon}(t,x)$ the solution of \eqref{210} and $\eta_{\varepsilon}(t,x)$ the corresponding flow mapping satisfying $(\eta_{\varepsilon})_t=U_\varepsilon$, and formally letting $\varepsilon \to 0$ in  \eqref{210} and $\eqref{affine-ep}_1$, then  both $\eta_\varepsilon(t,x)$ and $\hat A_{(\varepsilon)}(t)x$ converge to some solutions $(\bar\eta(t,x),\bar A(t))$ of the Burgers equations. Specifically, as $\varepsilon\to 0$,
\begin{equation}\label{211}
\left.\begin{matrix}
\eqref{210}\to \bar\eta_{tt}(t,x)=0\\[8pt]
\!\!\eqref{affine-ep}_1\to \bar A''(t)x=0
\end{matrix}\right\}\!\implies\!\text{perturbation: }|\eta_\varepsilon(t,x)-\hat A_{(\varepsilon)}(t)x|\ll 1.
\end{equation}

Now, motivated by Had\v{z}i\'c-Jang \cite{jang} and  \eqref{211}, we give a further reformulation to the system $\eqref{lagrange-case1}_1$--$\eqref{lagrange-case1}_4$. It is reasonable to speculate that the solution $\eta$ of $\eqref{lagrange-case1}_4$ possesses a similar form  with the affine motions $\hat\eta_{(\varepsilon)}(t,x)=\hat A_{(\varepsilon)}(t)x$. Thus, we introduce one new flow mapping $\xi(\tau,x)=\hat A_{(\varepsilon)}^{-1}(t(\tau))\eta(t(\tau),x)$ and rescale the time variable $t\mapsto \tau$ via
\begin{align}
&\frac{\mathrm{d}\tau}{\dt}=\frac{1}{\hat\mu} \ \ \text{with }\tau(0)=0\text{ and }\hat\mu(t)=(\det\hat A_{(\varepsilon)}(t))^{\frac{1}{3}}, \label{eq2.8}\\
&\xi_\tau(\tau,x)\!:=\!W(\tau,x)\!=\!\hat\mu(\vartheta)\hat A_{(\varepsilon)}^{-1}(\vartheta)\Big(U(\vartheta,x)\!-\!\hat A_{(\varepsilon)}'(\vartheta)\hat A_{(\varepsilon)}^{-1}(\vartheta)\eta(\vartheta,x)\Big)\Big|_{\vartheta=t(\tau)}.\notag
\end{align}
For the reader's convenience, we provide a roadmap of the coordinate changes used in the paper.

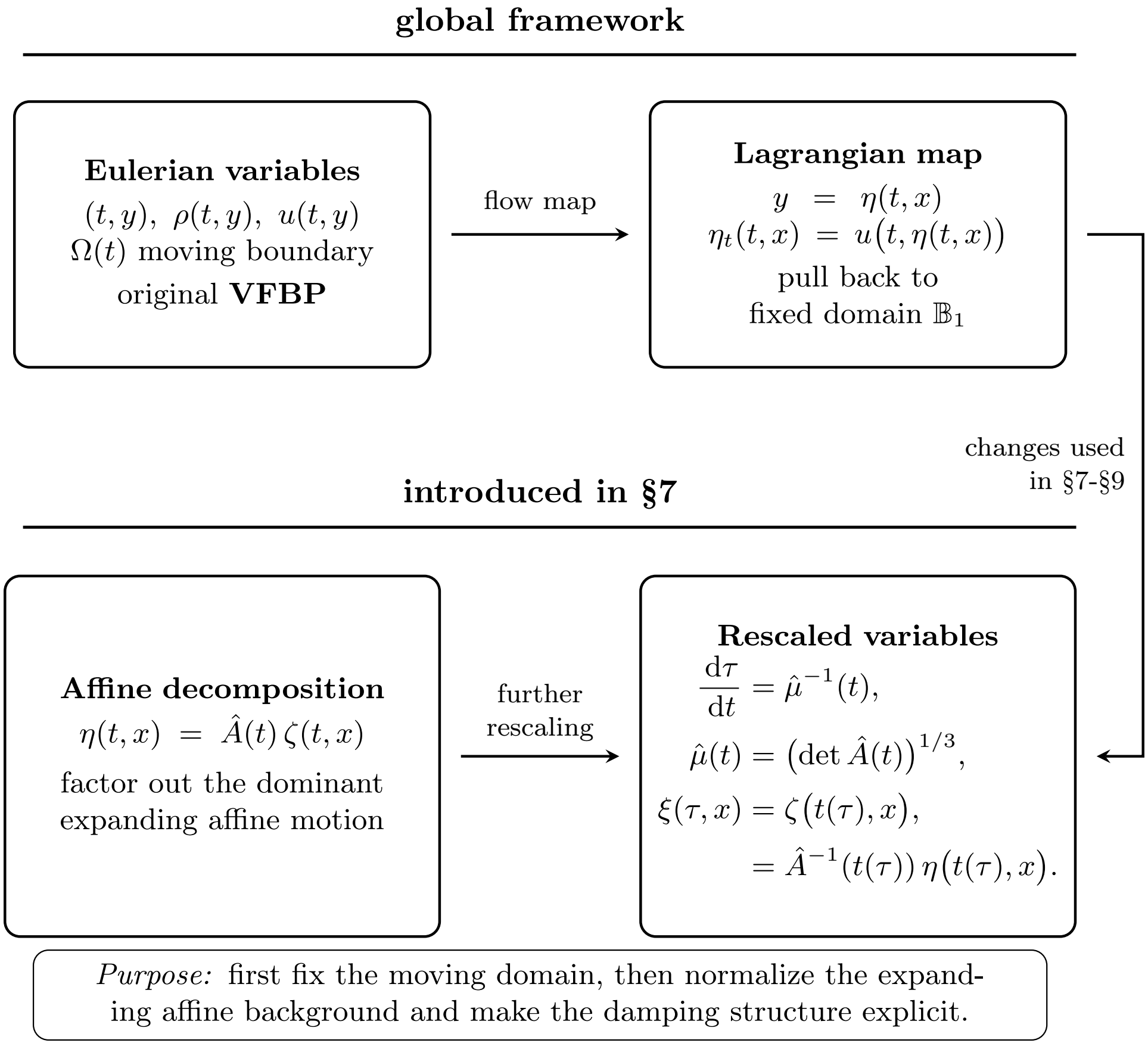
\begin{figure}[H]
\centering

\resizebox{0.8\textwidth}{!}{ 
\begin{tikzpicture}[x=1cm,y=1cm,font=\footnotesize,>=stealth]

\tikzset{
  topbox/.style={
    draw,
    rounded corners=1.6mm,
    thick,
    align=center,
    inner sep=4pt,
    text width=4.1cm,
    minimum height=2.8cm
  },
  bottombox/.style={
    draw,
    rounded corners=1.6mm,
    thick,
    align=center,
    inner sep=4pt,
    text width=4.3cm,
    minimum height=3.8cm
  },
  flow/.style={
    ->,
    thick,
    shorten <=6pt,
    shorten >=6pt
  }
}

\node[topbox, anchor=north] (E) at (0,0)
{\textbf{Eulerian variables}\\[2pt]
$(t,y),\ \rho(t,y),\ u(t,y)$\\
$\Omega(t)$ moving boundary\\[2pt]
original \textbf{VFBP}};

\node[topbox, anchor=north] (L) at (6.7,0)
{\textbf{Lagrangian map}\\[2pt]
$y=\eta(t,x)$\\
$\eta_t(t,x)=u\bigl(t,\eta(t,x)\bigr)$\\[2pt]
pull back to fixed domain $\mathbb{B}_1$};

\draw[flow] (E.east) -- (L.west);
\node[align=center] at (3.35,-1.08) {\scriptsize flow map};

\draw[line width=0.9pt] (-2.1,0.48) -- (9.0,0.48);
\node[font=\bfseries\small] at (3.35,0.82) {global framework};

\node[bottombox, anchor=north] (A) at (0,-5.0)
{\textbf{Affine decomposition}\\[2pt]
$\eta(t,x)=\hat A(t)\,\zeta(t,x)$\\[4pt]
factor out the dominant\\
expanding affine motion};

\node[bottombox, anchor=north] (R) at (6.7,-5.0)
{\textbf{Rescaled variables}\\[2pt]
$\begin{aligned}
\frac{\rmd\tau}{\rmd t} &= \hat\mu^{-1}(t),\\[1pt]
\hat\mu(t) &= \bigl(\det \hat A(t)\bigr)^{1/3},\\[1pt]
\xi(\tau,x) &= \zeta\bigl(t(\tau),x\bigr),\\[1pt]
&= \hat A^{-1}(t(\tau))\,\eta\bigl(t(\tau),x\bigr).
\end{aligned}$};

\draw[flow] (A.east) -- (R.west);
\node[align=center] at (3.35,-6.45) {\scriptsize further\\[-1pt]\scriptsize rescaling};

\draw[line width=0.9pt] (-2.1,-4.5) -- (9.0,-4.5);
\node[font=\bfseries\small] at (3.35,-4.15) {introduced in \S 7};

\draw[flow] (L.east) -- ++(0.8,0) |- (R.east);
\node[align=right, anchor=east] at (9.65,-3.85)
{\scriptsize changes used\\[-1pt]\scriptsize in \S 7-\S 9};

\node[
  draw,
  rounded corners=1.6mm,
  align=center,
  text width=10.4cm,
  inner sep=4pt,
  anchor=north
] at (3.35,-8.95)
{\textit{Purpose:} first fix the moving domain, then normalize the expanding affine background and make the damping structure explicit.};

\end{tikzpicture} 
}

\caption{Roadmap of the coordinate changes used in the paper.}
\end{figure}

Then according to the notations and the process of reformulations presented in \eqref{zeta-7.4}--\eqref{W0-xi0} of \S \ref{subsection-perturb-c1} (suppressing all the subscript $(\varepsilon)$ for simplicity), we can rewrite $\eqref{lagrange-case1}_1$--$\eqref{lagrange-case1}_4$ as the following system of quantities $(\varphi,\phi,W)$:
\begin{equation}\label{2.13}
\begin{cases}
\displaystyle \varphi_\tau+\frac{\delta-1}{2}\varphi \dive_\sA W=0,\\
\displaystyle\phi_\tau+\frac{\gamma-1}{2}\phi \dive_\sA W=0,\\
\displaystyle\hat\mu^{3\gamma-3}\big(W_\tau +\hat\mu^{-1}\hat\mu_\tau W\big)+\frac{\gamma-1}{2} \phi(\hat\Lambda\cdot\nabla_{\sA} \phi)
=\nu \hat\mu^{3\gamma-3\delta-1} \varphi^2 L_\sA(\hat\Lambda,W)+R(\varphi,W),
\end{cases}
\end{equation}
where $R(\varphi,W)$ denotes the remainder which contains $\varphi$ and $W$.

\subsection{Utilizing the Eulerian derivatives $\nabla_\sA $ to  establish the   global uniform estimates}
Our next goal is to establish the global well-posedness of the initial boundary value problem of  \eqref{2.13}. The key idea to fulfill this is utilizing the Eulerian derivatives $\nabla_\sA$ to accommodate the underlying ``symmetric hyperbolic'' structure of partial first-order terms in \eqref{2.13}. Denote
\begin{equation*}
\begin{gathered}
\cW:= (\phi,\hat\mu^\frac{3\gamma-3}{2} \hat O^1_i W^i,\hat\mu^\frac{3\gamma-3}{2} \hat O^2_i W^i,\hat\mu^\frac{3\gamma-3}{2} \hat O^3_i W^i)^\top,    
\end{gathered}
\end{equation*}
where $\hat O=\hat\mu^{-1}\hat A$. Then it follows from \eqref{2.13} and $\hat\Lambda=\hat O^{-1}\hat O^{-\top}$ that
\begin{equation}\label{WWW}
\cW_\tau\!+\!\frac{\gamma-1}{2}\hat\mu^\frac{3-3\gamma}{2}\AA_k(\phi)\partial_{\sA,k} \cW= \underline{\nu\varphi^2\hat\mu^\frac{3\gamma-6\delta+1}{2}\LL(W)}_{:=\cD_{\text{ell}}}\!\!+\!R(\varphi,\cW),
\end{equation}
where $R(\varphi,\cW)$ denotes the remainder which contains $\varphi$ and $\cW$,
\begin{equation*}
\AA_k(\phi)=\begin{pmatrix}
0 &  \displaystyle\phi (\hat O^{-1})^k_je_j\\
\\
\displaystyle\phi (\hat O^{-1})^k_je_j^\top& 0
\end{pmatrix}, \
\LL(W)=\begin{pmatrix}
0 \\
\hat O^{-1}L_\sA(\hat\Lambda,W)
\end{pmatrix}
\end{equation*}
and $e_j=(\delta_{j}^1, \delta_{j}^2, \delta_{j}^3)$, $j =1, 2, 3$. Here, $\AA_k(\phi)$ ($k=1,2,3$) are all symmetric.

Actually, if we establish the energy estimates of $\cW$ in a classical way by applying $\nabla^\mbs \cW\nabla^\mbs$ to \eqref{WWW} and then integrating the resulting equations over $\BB_1$, it seems very difficult to obtain the highest order estimates for $\cW$ due to the appearance of the following term:
\begin{equation}\label{2..12}
\frac{\gamma-1}{2}\hat\mu^\frac{3-3\gamma}{2}   \int \AA_k(\phi)(\nabla^\mbs\sA_k^j) \cW_{,j}\nabla^\mbs \cW\,\dx.
\end{equation}
Since $\nabla^\mbs\sA_k^j$ corresponds to the $(\mbs+1)$-order derivatives of $W$, {\it i.e.}, $\nabla^\mbs W^j_{,k}$, \eqref{2..12} cannot be uniformly bounded by some constant independent of $\nu$, since we need to use the dissipation term  $\cD_{\text{ell}}$ in \eqref{WWW} to handle it. The integration by parts can not address this issue, since one can not prevent  the appearance of $(\mbs+1)$-derivatives of $W$, {\it i.e.},
\begin{equation*} 
\int \AA_k(\phi)(\nabla^\mbs\sA_k^j) \cW_{,j}\nabla^\mbs \cW\dx
=\cdots-\int \AA_k(\phi)(\nabla^{\mbs-1}\sA_k^j) \cW_{,j}(\nabla\nabla^\mbs \cW)\dx.
\end{equation*}
Thus, it indicates that the Lagrangian coordinates are not quite suitable to study the hyperbolic structure in \eqref{WWW}.  

To solve this issue, we turn back to use the Eulerian derivatives $\nabla_\sA$ rather than the usual ones $\nabla$, which can be regarded as the ``Lagrangian version'' of the derivatives $\nabla_y$ associated with the Eulerian coordinate $y$ in the moving domain $\Omega(t)$. 
On the one hand, one finds that the Eulerian derivatives satisfy the chain rule, and are commutative (see Lemma \ref{commutative-derivatives} in Appendix \ref{appendix A}). On the other hand, the Green formula still holds for $\nabla_\sA$ (see Lemma \ref{green-formula}), {\it i.e.}, for $J=\det(\nabla\xi)$, any $f,h\in C^1(\bar\BB_1)$ and $i=1,2,3$, 
\begin{equation}\label{greem-sa}
\int (\partial_{\sA,i}f) h J\,\dx= \int_{\partial\BB_1} n_k \sA_i^kf h J\,\mathrm{d}S-\int f(\partial_{\sA,i} h) J\,\dx.
\end{equation}
Therefore, by \eqref{greem-sa}, we can establish the desired uniform  energy estimates for $\cW$ with respect to $\nu$ by applying $J\nabla_\sA^m \cW\nabla_\sA^m$ ($0\leq m\leq \mbs$) rather than $\nabla^m \cW\nabla^m$ to \eqref{WWW} and integrating the resulting equations over $\BB_1$. In order to carefully analyze the power of the time-weighted function $\hat\mu$, we work with \eqref{2.13} instead of \eqref{WWW} (see \S \ref{section-global-uniform}--\S\ref{section-global-uniform-c2}).

\subsection{Uncovering the damping mechanism concealed in the momentum equations}
We give a brief comment on the intrinsic damping mechanism for $W$ from the partial first-order terms in  \eqref{2.13}. After the time rescaling $t\mapsto \tau$ given in \eqref{eq2.8}, the time weight function $\hat\mu=\hat\mu(t(\tau))$ in \eqref{2.13} grows exponentially in $\tau$ by Lemma \ref{mu-Lambda-Gamma}, {\it i.e.}, $\hat\mu(t(\tau))\sim e^{c\tau}$ as $\tau \to \infty$ for some constant $c>0$.
Moreover, since $\hat\mu$ is explicitly shown in  $\eqref{2.13}_3$, the power of $\hat\mu$ will be an important indicator that demonstrates the damping mechanism of \eqref{2.13}. Specifically, if multiplying  $\eqref{2.13}_2$ by $J\nabla_\sA^m W^s\nabla_\sA^m$ ($0\leq m\leq \mbs$) and integrating the resulting equality over $\BB_1$, the leading order energy contribution associated with $\partial_\tau$-derivatives would take the form:
\begin{equation}\label{under}
\frac{1}{2}\frac{\mathrm{d}}{\mathrm{d}\tau}\big(\hat\mu^{3\gamma-3}\absf{\sqrt{J}\nabla^m_\sA W}_2^2\big)+\underline{\frac{5-3\gamma}{2}\hat\mu^{3\gamma-4}\hat\mu_\tau}\absf{\sqrt{J}\nabla^m_\sA W}_2^2.
\end{equation}

Then, if $1<\gamma\leq\frac{5}{3}$, the above underlined term would become a damping term, and thus imply that $\absf{\sqrt{J}\nabla^m_\sA W(\tau)}_2^2\leq Ce^{-c(3\gamma-3)\tau}$ as $\tau \to \infty$. Such an exponential decay acts as a medium for stabilization, which is vital in closing the high-order estimates and the boundedness of $(J,\sA,\nabla\xi)$. For example, if we impose an  {\it a priori} assumption that 
\begin{equation}\label{221144}
\absf{\nabla\xi_0^{-1} \cdot\nabla\xi(\tau)-\II_3}_\infty\leq \frac{1}{100},
\end{equation}
then via the process of energy integration, the following type of inequality would hold for some $p_1>0$,
\begin{equation}
\frac{\mathrm{d}}{\mathrm{d}\tau}\big(\hat\mu^{3\gamma-3}\absf{\sqrt{J}\nabla^m_\sA W}_2^2\big)\leq C\hat\mu^{-p_1}\big(\hat\mu^{3\gamma-3}\absf{\sqrt{J}\nabla^m_\sA W}_2^2\big),
\end{equation}
which, along with the Sobolev embedding theorem (Lemma \ref{sobolev-euler} in Appendix \ref{appendix A}), implies that $\absf{\nabla W(\tau)}_\infty \leq C\sqrt{\varepsilon} e^{-c(3\gamma-3)\tau}$ as $\tau \to \infty$ provided that the initial value $\absf{\sqrt{J}\nabla^m_\sA W}_2^2\big|_{\tau=0}$ are small enough with the size $O(\varepsilon)$. Thus,
\begin{equation*}
\absf{\nabla\xi_0^{-1}\cdot\nabla\xi(\tau)-\II_3}_\infty\leq C\int_0^\tau \absf{\nabla W(s)}_\infty\ds\leq C\sqrt{\varepsilon}\int_0^\tau e^{-c(3\gamma-3)s}\ds\leq C\sqrt{\varepsilon}.
\end{equation*}
Choosing $\varepsilon$ small enough so that $C\sqrt{\varepsilon}\leq \frac{1}{200}$, then the {\it a priori} assumption \eqref{221144} is closed, and we obtain the global uniform energy estimates of $W$.

While if $\gamma>\frac{5}{3}$, the underlined term in \eqref{under} would produce the so-called ``anti-damping'' effect described in \cite{jang}. Along the spirit of Shkoller-Sideris \cite{sideris}, we additionally multiply $\eqref{2.13}_2$--$\eqref{2.13}_3$ by $\hat\mu^{5-3\gamma}$ and instead consider
\begin{equation}\label{2.18}
\begin{cases}
\displaystyle\varphi_\tau+\frac{\delta-1}{2}\varphi \dive_\sA W=0,\\
\displaystyle \tilde\phi_\tau+\frac{3\gamma-5}{2}\hat\mu^{-1}\hat\mu_\tau\tilde\phi+\frac{\gamma-1}{2}\tilde\phi \dive_\sA W=0,\\
\displaystyle\hat\mu^2\big(W_\tau +\hat\mu^{-1}\hat\mu_\tau W\big)+\frac{\gamma-1}{2}\tilde\phi (\hat\Lambda\cdot\nabla_{\sA} \tilde\phi)
=\nu\hat\mu^{4-3\delta} \varphi^2 L_\sA(\hat\Lambda,W)+\tilde R(\varphi,W),
\end{cases}
\end{equation}
where $\tilde \phi:= \hat\mu^\frac{5-3\gamma}{2} \phi$. With this manipulation, if multiplying both sides of $\eqref{2.13}_2$ by $J\nabla_\sA^m W\nabla_\sA^m$ ($0\leq m\leq \mbs$) and integrating the resulting equality over $\BB_1$, the leading order energy contribution associated with $\partial_\tau$-derivatives would take the following form:
\begin{equation}\label{under'}
\frac{1}{2}\frac{\mathrm{d}}{\mathrm{d}\tau}\big(\hat\mu^{2}\absf{\sqrt{J}\nabla^m_\sA W}_2^2\big)+\underline{\Big(\hat\mu\hat\mu_\tau-\frac{1}{2}(\hat\mu^2)_\tau\Big)}_{\,=0}\absf{\sqrt{J}\nabla^m_\sA W}_2^2,
\end{equation}
which indicates that the anti-damping effect will not occur.

\subsection{Estimates on the crossing derivatives from  the degenerate spatial dissipation}
Now we give a brief explanation on how to handle the degenerate spatial dissipation in $\eqref{2.13}_3$ (or $\eqref{2.18}_3$). We take the case $(C_1)$ and $\gamma\in(1,\frac{5}{3}]$ for example. For simplicity, we extract only the most crucial part of the degenerate spatial dissipation in $\eqref{2.13}_3$, focusing solely on the order of the solution's derivatives and the time weight function $\hat\mu$. Then the degenerate spatial dissipation in $\eqref{2.13}_3$ can be formally written as
\begin{equation*}
\begin{aligned}
\cD:=&\nu\hat\mu^{3\gamma-3\delta-1} \big(\varphi^2 \Delta_\sA W+ \nabla_{\sA}(\varphi^2) \nabla_{\sA}W\big)
+ \nu(2\alpha+3\beta) \hat\mu^{3\gamma-3\delta-2} \hat\mu_\tau\varphi \nabla_{\sA}\varphi.
\end{aligned}
\end{equation*}
The complete form of $\cD$ refers to the right-hand side of \eqref{apdx.C-W} in \S\ref{section-global-uniform}.

Since $2\alpha+3\beta=0$ for the case $(C_1)$, $\cD$ can be further simplified to 
\begin{equation*}
\begin{aligned}
\cD=\nu\hat\mu^{3\gamma-3\delta-1} \big(\varphi^2 \Delta_\sA W+ \nabla_{\sA}(\varphi^2) \nabla_{\sA}W\big).
\end{aligned}
\end{equation*}
Subsequently, applying $J\nabla^m_\sA W\nabla^m_\sA$ ($0\leq m\leq \mbs$) to $\tilde\cD$ and integrating over $\BB_1$, by the  integration by parts, one has 
\begin{align}
\int J\nabla_\sA^m \cD \nabla_\sA^mW\,\mathrm{d}x
\leq& -\nu\hat\mu^{3\gamma-3\delta-1} \int J \varphi^2 |\nabla_\sA^{m+1} W|^2\,\mathrm{d}x \notag\\
&\quad + \underline{\nu\hat\mu^{3\gamma-3\delta-1} \int J \nabla_{\sA}^{m+1}(\varphi^2) \nabla_{\sA}W \nabla_\sA^m W\,\mathrm{d}x}_{:=I_0}\label{d1}\\
&\quad +C\nu\hat\mu^{3\gamma-3\delta-1} \sum_{j=1}^m\int J|\nabla_{\sA}^j(\varphi^2)||\nabla_{\sA}^{m-j+2}W||\nabla_{\sA}^m W|\,\dx\notag\\
\leq& \nu\hat\mu^{3\gamma-3\delta-1}\big(-\big|\sqrt{J} \varphi \nabla_\sA^{m+1} W\big|_2^2+C \|\varphi\|_{\sA,(\mbs)}^2\|W\|_{\sA,(\mbs)}^2\big) +I_0.\notag
\end{align}
Via integration by parts and the Fa\`a di Bruno formula (Lemma \ref{chain rule}),
\begin{equation}\label{d2}
\begin{aligned}
I_0\leq& \nu\hat\mu^{3\gamma-3\delta-1} \int J \varphi\nabla_{\sA}^{m+1}\varphi \nabla_{\sA}W \nabla_\sA^m W\,\mathrm{d}x+C\nu\hat\mu^{3\gamma-3\delta-1}\|\varphi\|_{\sA,(\mbs)}^2\|W\|_{\sA,(\mbs)}^2\\
\leq& -\nu\hat\mu^{3\gamma-3\delta-1} \int J \varphi\nabla_{\sA}^{m}\varphi \nabla_{\sA}W \nabla_\sA^{m+1} W\,\mathrm{d}x\\
&-\nu\hat\mu^{3\gamma-3\delta-1} \int J \nabla_{\sA}^{m}\varphi \nabla_\sA(\varphi \nabla_{\sA}W) \nabla_\sA^m W \,\mathrm{d}x+C\nu\hat\mu^{3\gamma-3\delta-1}\|\varphi\|_{\sA,(\mbs)}^2\|W\|_{\sA,(\mbs)}^2\\
\leq& \frac{\nu}{2}\hat\mu^{3\gamma-3\delta-1} \big|\sqrt{J} \varphi \nabla_\sA^{m+1} W\big|_2^2 +C\nu\hat\mu^{3\gamma-3\delta-1}\|\varphi\|_{\sA,(\mbs)}^2\|W\|_{\sA,(\mbs)}^2,
\end{aligned}
\end{equation}
where $\varsigma=(\varsigma_1,\cdots,\varsigma_{m+1})$ and $\upsilon=(\varsigma_1,2\varsigma_2,\cdots,(m+1)\varsigma_{m+1})$ are multi-indices. Substituting \eqref{d2} into \eqref{d1} leads to
\begin{equation}\label{d3}
\begin{aligned}
&\int J\nabla_\sA^m \cD \nabla_\sA^mW\,\mathrm{d}x
\leq \nu\hat\mu^{3\gamma-3\delta-1}\Big(-\frac{1}{2} \big|\sqrt{J} \varphi \nabla_\sA^{m+1} W\big|_2^2 +C \|\varphi\|_{\sA,(\mbs)}^2\|W\|_{\sA,(\mbs)}^2\Big).
\end{aligned}
\end{equation}

Finally, collecting \eqref{under}, \eqref{d3}, and the $H^\mbs$-estimates of $(\phi,\varphi)$ and other remaining estimates, we thus obtain the following type of inequality:
\begin{equation*} 
\frac{\mathrm{d}}{\mathrm{d}\tau} \cE(t) +\nu\sum_{m=0}^\mbs\big|\sqrt{J} \varphi \nabla_\sA^{m+1} W\big|_2^2\leq C\hat\mu^{-p}\cE(\tau), 
\end{equation*}
where $\cE(t):=\hat\mu^{3\gamma-3}\|W\|_{\sA,(\mbs)}^2+\|\phi\|_{\sA,(\mbs)}^2+\nu\|\varphi\|_{\sA,(\mbs)}^2$ and $(p,C)$ are some positive constant independent of $\nu$, which, along with Gr\"onwall's inequality, leads to the desired global uniform estimates for $(\phi,\varphi,W)$ with respect to $\nu$.

\section{Global existence to the linear problems with artificial viscosity}\label{section3}

In \S \ref{section3}--\S \ref{section5}, $C\geq 1$ will denote a generic constant which depends only on $(\alpha,\beta,\delta,\gamma,b,\mbs)$ and $(\eta_0,U_0)$, and may be different from line to line. Specially, $C(a_1,\cdots,a_k)$ denotes a generic positive constant that depends on $(C,a_1,\cdots,a_k)$. Further, since we only focus on the local well-posedness theory to the problems \eqref{lagrange-case1}--\eqref{lagrange-case2}, we always keep $\nu=1$  in \S \ref{section3}--\S \ref{section6}.

\subsection{The introduction of  artificial degenerate viscosities and the linearization} \label{subsection3.1}

In order to solve the nonlinear problems \eqref{lagrange-case1}--\eqref{lagrange-case2}, we first introduce the following two nonlinear problems, which  correspond to \eqref{lagrange-case1}--\eqref{lagrange-case2} with an extra perturbation on the viscosity coefficients, {\it i.e.}, 
\begin{equation}\label{nonlinear-N-case1}
(C_1):\begin{cases}
 \displaystyle \eqref{lagrange-case1}_1 \ \text{and} \ \eqref{lagrange-case1}_2&\text{in }(0,T]\times \BB_1,\\
\displaystyle U^{i}_t+\frac{\gamma-1}{2} \Phi \partial_{\sB,i} \Phi
= \widetilde\Psi^2 L_{ \sB}(U)^i+\frac{\delta}{\delta-1} \partial_{ \sB,\ell}(\widetilde\Psi^2) \SS_{ \sB}(U)^i_\ell&\text{in }(0,T]\times \BB_1,\\
 \eta_t=U&\text{in }(0,T]\times \BB_1,\\
 (\Psi,\Phi,U,\eta)|_{t=0}=(\Psi_0,\Phi_0,U_0,\eta_0) &\text{on }\BB_1,
\end{cases}
\end{equation}
and
\begin{equation}\label{nonlinear-N-case2}
(C_2):\begin{cases}
\displaystyle \eqref{lagrange-case2}_1&\!\text{in }(0,T]\times \BB_1,\\
\displaystyle U^{i}_t+ \frac{\gamma-1}{2}\Phi \partial_{\sB,i}\Phi 
= \widetilde\Phi^{2b} L_{\sB}(U)^i+\frac{\delta}{\delta-1}\partial_{\sB,\ell}(\widetilde\Phi^{2b}) \SS_{\sB}(U)_\ell^i &\!\text{in }(0,T]\times \BB_1,\\
 \eta_t=U &\!\text{in }(0,T]\times \BB_1,\\
 (\Phi,U,\eta)|_{t=0}=(\Phi_0,U_0,\eta_0) &\!\text{on } \BB_1,
\end{cases}
\end{equation}
where
\begin{equation}\label{psisigma}
\widetilde\Psi= \sJ^\frac{1-\delta}{2} \big(\trho_0^{\delta-1}+b\sigma \trho_0^{\gamma-1}\big)^\frac{1}{2},\quad \widetilde\Phi=\sJ^\frac{1-\gamma}{2}\big(\trho_0^{\delta-1} + b\sigma \trho_0^{\gamma-1} \big)^\frac{1}{2b},
\end{equation}
$\sigma\in (0,1)$ is a constant and $\trho_0$ is defined as in \eqref{1.25}. 

Then one gets from \eqref{Phi-def} that both \eqref{nonlinear-N-case1}--\eqref{nonlinear-N-case2} can be rewritten as the following nonlinear problem:
\begin{equation}\label{nonlinear-5}
(N):\begin{cases}
\quad \displaystyle U^{i}_t+ \Big(\frac{\trho_0^{\gamma-1}\fb_i^k}{\sJ^{\gamma}}\Big)_{,k}+\frac{\trho_0^{\gamma-2}\trho_{0,k}\fb_i^k}{\sJ^{\gamma}} \\
\displaystyle = \Big((\trho_0^{\delta-1}+b\sigma \trho_0^{\gamma-1})\frac{\fb_\ell^k \SS_{\fb}(U)^i_{\ell}}{\sJ^{\delta+1}}\Big)_{,k}+( \trho_0^{\delta-2} +\sigma \trho_0^{\gamma-2} )\frac{\trho_{0,k}\fb_\ell^k \SS_{\fb}(U)^i_{\ell}}{\sJ^{\delta+1}}&\text{in }(0,T]\times \BB_1,\\
\quad \eta_t=U &\text{in }(0,T]\times \BB_1,\\[4pt]
\quad (U,\eta)|_{t=0}=(U_0,\eta_0)&\text{on } \BB_1.
\end{cases}
\end{equation}
As a consequence, we consider the following corresponding linear problem:
\begin{equation}\label{linear}
(L):\begin{cases}
 \displaystyle \quad U^{i}_t+ \Big(\frac{\trho_0^{\gamma-1}\bar\fb_i^k}{\bar\sJ^{\gamma}}\Big)_{,k}+\frac{\trho_0^{\gamma-2}\trho_{0,k}\bar\fb_i^k}{\bar\sJ^{\gamma}} \\
\displaystyle = \Big((\trho_0^{\delta-1}+b\sigma \trho_0^{\gamma-1})\frac{\bar\fb_\ell^k \SS_{\bar\fb}(U)^i_{\ell}}{\bar\sJ^{\delta+1}}\Big)_{,k}+( \trho_0^{\delta-2} +\sigma \trho_0^{\gamma-2} )\frac{\trho_{0,k}\bar\fb_\ell^k \SS_{\bar\fb}(U)^i_{\ell}}{\bar\sJ^{\delta+1}}&\text{in }(0,T]\times \BB_1,\\
 U|_{t=0}=U_0&\text{on } \BB_1,
\end{cases}
\end{equation}
where $(\bar U,\bar \eta)$ are given functions such that for any $T>0$ and $t\in(0,T]$,
\begin{equation}\label{given-flow-map}
\begin{gathered}
\bar \eta (t,x)=\eta_0(x)+\int_0^t \bar U(s,x)\,\ds,\quad
(\bar U,\bar \eta)|_{t=0}=(U_0,\eta_0) \ \ \text{for }x\in \BB_1,\\
\bar U\in C([0,T];H^{\mbs'})\cap L^\infty([0,T];H^\mbs)\cap L^2([0,T];H^{\mbs+1}_{\trho_0^c}),
\end{gathered} 
\end{equation}
$c:=\min\Big\{\frac{\delta-1}{2},\frac{\gamma-1}{2}\Big\}$,
and $(\bar\sJ,\bar\sB,\bar\fb)$ denote the corresponding determinant, inverse matrix, and cofactor matrix of $\nabla\bar\eta$, respectively, {\it i.e.},
\begin{equation*} 
\bar\sJ=\det\nabla\bar\eta,\quad \bar\sB=(\nabla\bar\eta)^{-1},\quad \bar\fb=\bar\sJ\bar\sB.
\end{equation*}
Moreover, without loss of generality, we suppose for all $(t,x)\in [0,T]\times \bar \BB_1$,
\begin{equation}\label{up-lower}
\absf{\nabla\bar\eta(t)}_\infty+\absf{\bar\sB(t)}_\infty \leq C,\quad C^{-1}\leq \bar\sJ(t,x)\leq C.
\end{equation}

Now we study the global-in-time well-posedness theory for the linear problem \eqref{linear}. We first define weak solutions to \eqref{linear}.
\begin{Definition}\label{def3.1}
$U$ is said to be a weak solution in $[0,T]\times \BB_1$ to  \eqref{linear}, if
\begin{enumerate}
\item[$\mathrm{i)}$] $U\in L^\infty([0,T];L^2),\quad \trho_0^{c}\nabla U\in L^2([0,T];L^2);$ \vspace{3pt}
\item[$\mathrm{ii)}$]
for each $\psi=(\psi^1,\psi^2,\psi^3) \in C^1([0,T];C^1_c)$ and $t\in [0,T]$,
\begin{equation}\label{weak.F.}
\begin{aligned}
&\int U^i(t,x)\psi^i(t,x)\,\mathrm{d}x-\int U^i_0\psi^i(0,x)\,\mathrm{d}x+\int_0^t\int (\trho_0^{\delta-1}+b\sigma \trho_0^{\gamma-1})\frac{\bar\fb_\ell^k\SS_{\bar\fb}(U)^i_\ell}{\bar\sJ^{\delta+1}} \psi^i_{,k} \,\dx\mathrm{d}s\\
=&\int_0^t\int U^i\psi^i_t\,\dx\ds+\int_0^t\int (\trho_0^{\delta-2}+\sigma \trho_0^{\gamma-2})\frac{\trho_{0,k}\bar\fb_\ell^k\SS_{\bar\fb}(U)^i_\ell}{\bar\sJ^{\delta+1}} \psi^i\,\dx\mathrm{d}s\\
&-\int_0^t\int \frac{\trho_0^{\gamma-2}\trho_{0,k}\bar\fb_i^k}{\bar\sJ^{\gamma}}\psi^i\,\dx\mathrm{d}s+\int_0^t\int \frac{\trho_0^{\gamma-1}\bar\fb_i^k}{\bar\sJ^{\gamma}} \psi^i_{,k}\,\dx\mathrm{d}s.
\end{aligned}
\end{equation}
\end{enumerate}
\end{Definition}

Next, we define the strong solutions to the linear problem \eqref{linear}.
\begin{Definition}
$U$ is said to be a strong solution in $[0,T]\times \BB_1$ to \eqref{linear}, if $U$ satisfies $\eqref{linear}_1$ for {\it a.e.} $(t,x)\in (0,T)\times \BB_1$ and takes the initial data $\eqref{linear}_1$ continuously in the sense of $L^2$, {\it i.e.}, $|U(t)-U_0|_{2}\to 0$ as $t\to 0$.
\end{Definition}

The main result in this section on the global-in-time well-posedness of the linear problem \eqref{linear} can be stated as follows.
\begin{Lemma}\label{existence-linearize}
Let \eqref{con-1} and $(C_1)$ $($or $(C_2))$ hold.  Then for any $\sigma\in (0,1)$, the problem \eqref{linear} admits a unique strong solution $U$ in $[0,T]\times \bar \BB_1$ satisfying 
\begin{align*}
&U\in C([0,T];H^{\mbs'})\cap L^\infty([0,T];H^{\mbs}) \ \ \text{for} \ \ \mbs'\in [0,\mbs),\\
&\trho_0^c\nabla^{\mbs+1} U \in L^2([0,T];L^2), \  U_t\in L^2([0,T];H^{\mbs-1}), \ U_{tt}\in L^2([0,T];H^{\mbs-3}).
\end{align*}
\end{Lemma}

\subsection{Construction of approximate solutions in Galerkin scheme}\label{section-galerkin}

Hereinafter, we always assume that $(C_1)$ $($or $(C_2))$ holds. We first start with the Galerkin method by constructing solutions of certain finite-dimensional approximations to \eqref{linear}. By solving the eigenvalue problem $-\Delta l +l =\lambda l$ with Neumann boundary condition (see Chapter 9 of \cite{Sayas}), one can  choose a Hilbert basis $\{l_j\}_{j=1}^\infty$ of $H^1$ with $l_j\in C^\infty(\bar \BB_1)$, $\textbf{n}\cdot\nabla l_j|_{x\in \partial\BB_1}=0$ ($j\geq 1$), which is orthonormal in $L^2$ and orthogonal in $H^1$. Here $\textbf{n}=(\textbf{n}^1,\textbf{n}^2,\textbf{n}^3)$ is the outward unit  normal vector to  $\BB_1$.

Then the $n$-dimensional approximate solution $U_n=(U^1_n,U^2_n,U^3_n)$ in the Galerkin scheme can be defined by 
\begin{equation}
U_{n}^i(t,x)=\sum_{j=1}^n u_{n}^{ij}(t)l_j(x) \ \ \text{for} \ \  n\in \NN^*,
\end{equation}
where $u_{n}^{ij}(t)$ solves the initial value problem of the following ODE system:
\begin{align}
(u_{n}^{ij})'(t)+ \bar\YY_{i}(l_j)(t)
=&-\sum_{\ell=1}^3\Big(\alpha\bar\CC_{\ell\ell}(l_m,l_j)\delta_k^{i}+\alpha\bar\CC_{\ell i}(l_m,l_j) \delta_k^{\ell}+\beta\bar\CC_{i\ell}(l_m,l_j) \delta_k^{\ell}\Big) u_{n}^{km}(t)\label{mu-n}\\
&+\sum_{\ell=1}^3\Big(\alpha\bar\DD_{\ell\ell}(l_m,l_j)\delta_k^i+\alpha\bar\DD_{\ell i}(l_m,l_j)\delta_k^{\ell}+\beta\bar\DD_{i\ell}(l_m,l_j)\delta_k^{\ell}\Big)u_{n}^{km}(t),\notag
\end{align}
with the initial data
\begin{equation}\label{mu-n-initial}
u_{n}^{ij}(0)= (U_0^i,l_j), \ \ j=1,2,\cdots n.
\end{equation}
The coefficients $\bar{\YY}_{i}(l_j)(t)$, $\bar\CC_{rs}(l_m,l_j)(t)$ and $\bar{\DD}_{rs}(l_m,l_j)(t)$ are defined as
\begin{align*}
\bar{\YY}_{i}(l_j)(t)&=\int \frac{\trho_0^{\gamma-2}\trho_{0,k}\bar\fb_i^k}{\bar\sJ^{\gamma}}l_j\,\dx-\int \frac{\trho_0^{\gamma-1}\bar\fb_i^k}{\bar\sJ^{\gamma}} l_{j,k}\,\dx,\\
\bar\CC_{rs}(l_m,l_j)(t)&=\int (\trho_0^{\delta-1}+b\sigma \trho_0^{\gamma-1})\frac{\bar\fb_r^k \bar\fb_s^p l_{m,p}  l_{j,k}}{\bar\sJ^{\delta+1}} \,\dx,\\
\bar{\DD}_{rs}(l_m,l_j)(t)&=\int (\trho_0^{\delta-2}+\sigma \trho_0^{\gamma-2})\trho_{0,k}\frac{\bar\fb_r^k \bar\fb^p_s l_{m,p} l_j}{\bar\sJ^{\delta+1}}\,\dx.
\end{align*}

One can check from \eqref{given-flow-map}--\eqref{up-lower} that $(\bar\YY_{i}(l_j),(\bar\CC_{rs},\bar\DD_{rs})(l_m,l_j))\in C^1[0,T]$ for each $i,r,s\in\{1,2,3\}$ and $m,j\in \{1,\cdots,n\}$. Thus, based on the standard ODEs' theory, one can show the following existence result.
\begin{Lemma}\label{existence-mu}
Let $U_0\in L^2$. There exists a small time $T_{n}\in(0,T]$ which depends on $n$, such that \eqref{mu-n}{\rm--}\eqref{mu-n-initial} admits a unique solution $u_{n}^{ij}\in C^1[0,T_{n}]$ for all $i=1,2,3$ and $j=1,\cdots, n$. Consequently, $U_{n}(t,x)$ belongs to $C^1([0,T_{n}];C^\infty(\bar \BB_1))$ for each $n\in \NN^*$ and $0<\sigma<1$.
\end{Lemma}

\subsection{Galerkin's method: well-posedness of strong solutions to \eqref{linear}}\label{subsection3.3}

\subsubsection{Existence of weak solutions in $L^2$-space}

For simplicity, define 
\begin{equation}
D_\fb(F):=\Big(2\alpha\absB{\frac{\nabla_{\fb} F +  (\nabla_\fb F)^\top}{2}}^2+\beta(\dive_{\fb}F)^2\Big)^\frac{1}{2}.
\end{equation}

Now one can establish the existence theory for the weak solutions to  \eqref{linear}.
\begin{Proposition}\label{prop1}
Let $U_0\in L^2$. For any fixed $0<\sigma<1$, there exists a weak solution $U$ in $[0,T]\times \BB_1$ to the problem \eqref{linear}, such that for all $0\leq t\leq T$,
\begin{equation*}
\abs{U(t)}_2^2+\int_0^t \absf{\trho_0^{c}\nabla U}_2^2\, \ds
\leq  C(\sigma,T).
\end{equation*}
\end{Proposition}
\begin{proof}
\underline{\textbf{Step 1: Uniform estimates of $U_{n}$.}} First, multiplying both sides of \eqref{mu-n} by $u_{n}^{ij}$ and summing over $i=1,2,3$ and $j=1,\cdots,n$, one obtains from \eqref{up-lower}, H\"older's inequality and Young's inequality that
\begin{align}
&\frac{1}{2}\frac{\mathrm{d}}{\dt}\absf{U_{n}}_2^2+\underline{\int (\trho_0^{\delta-1}+b\sigma \trho_0^{\gamma-1})\frac{|D_{\bar\fb}  (U_n)|^2}{\bar\sJ^{\delta+1}} \,\dx}_{:=G_1}\notag\\
=&\int (\trho_0^{\delta-2}+\sigma \trho_0^{\gamma-2})\frac{\trho_{0,k}\bar\fb_\ell^k\SS_{\bar\fb}(U_n)^i_\ell}{\bar\sJ^{\delta+1}} U_n^i\,\dx-\int \frac{\trho_0^{\gamma-2}\trho_{0,k}\bar\fb_i^k}{\bar\sJ^{\gamma}}U^i_n\,\dx+\int \frac{\trho_0^{\gamma-1}\bar\fb_i^k}{\bar\sJ^{\gamma}} U^i_{n,k}\,\dx\label{zong}\\
\leq & C\!\int \!\Big((\trho_0^{\delta-2}\!+\!\sigma \trho_0^{\gamma-2}) |\nabla \trho_0||\nabla U_n| |U_n|\!+\!\trho_0^{\gamma-2}\big(|\nabla \trho_{0}||U_n|+\trho_0|\nabla U_n|\big)\Big)\dx\notag\\
\leq & C\big(\|\trho_0^\frac{\delta-1}{2}\|_\mbs+\|\trho_0^\frac{\gamma-1}{2}\|_\mbs\big)\big(\absf{\trho_0^{\frac{\delta-1}{2}} \nabla U_{n}}_2+ \sigma\absf{\trho_0^{\frac{\gamma-1}{2}} \nabla U_{n}}_2\big)|U_n|_2\notag\\
&+C\|\trho_0^\frac{\gamma-1}{2}\|_\mbs\absf{\trho_0^{\frac{\gamma-1}{2}} \nabla U_{n}}_2+C|U_n|_2\|\trho_0^\frac{\gamma-1}{2}\|_\mbs^2\notag\\
\leq & (8C)^{-1}(\absf{\trho_0^{\frac{\delta-1}{2}} \nabla U_{n}}_2^2+ \sigma\absf{\trho_0^{\frac{\gamma-1}{2}} \nabla U_{n}}_2^2)+C\absf{U_{n}}_2^2+C(\sigma).\notag
\end{align}
For $G_1$, one gets from \eqref{up-lower}, Lemma \ref{green-formula}, H\"older's inequality and Young's inequality that
\begin{align}
G_1&=\int\frac{\trho_0^{\delta-1}+b\sigma \trho_0^{\gamma-1}}{\bar\sJ^{\delta-1}}\big(\alpha  |\nabla_{\bar\sB}U_n|^2 +(\alpha+\beta) (\dive_{\bar\sB} U_n)^2\big) \,\dx\notag\\
&\quad +\alpha \int \frac{\trho_0^{\delta-1}+b\sigma \trho_0^{\gamma-1}}{\bar\sJ^{\delta-1}}(\partial_{\bar\sB,\ell} U_n^i)(\partial_{\bar\sB,i} U_n^\ell) \,\dx\notag\\
&=\int\frac{\trho_0^{\delta-1}+b\sigma \trho_0^{\gamma-1}}{\bar\sJ^{\delta-1}}\big(\alpha  |\nabla_{\bar\sB}U_n|^2 +(\alpha+\beta) (\dive_{\bar\sB} U_n)^2\big) \,\dx\notag\\
&\quad +\alpha \int \partial_{\bar\sB,i}\Big(\frac{\trho_0^{\delta-1}+b\sigma \trho_0^{\gamma-1}}{\bar\sJ^{\delta-1}}\Big)\big( (\dive_{\bar\sB}U_n)U_n^i-(\partial_{\bar\sB,\ell} U_n^i) U_n^\ell\big) \,\dx\label{G1-G2}\\
&\geq C^{-1}\big(|\trho_0^{\frac{\delta-1}{2}} \nabla U_n|_2^2\!+\!\sigma|\trho_0^{\frac{\gamma-1}{2}} \nabla U_n|_2^2\big) -C\!\int(\trho_0^{\delta-2}+\sigma \trho_0^{\gamma-2})\big(|\nabla \trho_{0}|\!+\!\trho_0|\nabla \bar\sJ|\big) |\nabla U_n| |U_n|\dx\notag\\
&\geq C^{-1}\big(|\trho_0^{\frac{\delta-1}{2}} \nabla U_n|_2^2+\sigma|\trho_0^{\frac{\gamma-1}{2}} \nabla U_n|_2^2\big)\notag\\
&\quad -C\big(\|\trho_0^\frac{\delta-1}{2}\|_\mbs+\|\trho_0^\frac{\gamma-1}{2}\|_\mbs\big)\big(\absf{\trho_0^{\frac{\delta-1}{2}} \nabla U_{n}}_2+ \sigma\absf{\trho_0^{\frac{\gamma-1}{2}} \nabla U_{n}}_2\big)|U_n|_2\notag\\
&\geq (2C)^{-1}\big(|\trho_0^{\frac{\delta-1}{2}} \nabla U_n|_2^2+\sigma|\trho_0^{\frac{\gamma-1}{2}} \nabla U_n|_2^2\big)+C|U_n|_2^2.\notag
\end{align}
Combining with \eqref{zong}--\eqref{G1-G2}, together with Gr\"onwall's inequality, yields 
\begin{equation}\label{315}
\sup_{t\in[0,T_n]}\absf{U_{n}}_2^2+\int_0^{T_n}\absf{\trho_0^{c}\nabla U_{n}}_2^2 \,\ds \leq C(\sigma,T)(|U_{n}(0)|_2^2+1)\leq C(\sigma,T),
\end{equation}
where one has used Bessel's inequality to get
\begin{equation*}
|U_{n}(0)|_2^2=\int \sum_{i,j=1}^n |u_n^{ij}(0) l_j|^2\,\dx=\int \sum_{i,j=1}^n |(U_0^i,l_j)l_j|^2\,\dx\leq |U_0|_2^2.
\end{equation*}

Now,  assuming contrarily that $T_n< T$ is the maximal life span of $u_{n}^{ij}$ in Lemma \ref{existence-mu}, then \eqref{315} implies that
\begin{equation*}
\absf{U_{n}(T_n)}_2\leq \limsup_{t\to T_n^-} \absf{U_{n}(t)}_2\leq C(\sigma,T)\implies U_{n}(T_n,x)\in L^2.
\end{equation*}
Thus, $u_{n}^{ij}(T_n)=\left(U_{n}^i(T_n),e_j\right)_{L^2\times L^2}$ can be regarded as a new initial value of \eqref{mu-n-initial}. Thanks to Lemma \ref{existence-mu}, there exists a small time $T_n'>0$, such that $u_n^{ij}$ uniquely exists on $[0,T_n+T_n']$, which contradicts to our assumption. Therefore, it follows from \eqref{315} that
\begin{equation}\label{315'}
\sup_{t\in[0,T]}\absf{U_{n}(t)}_2^2+\int_0^T \absf{\trho_0^{c}\nabla U_{n}}_2^2\,\ds\leq C(\sigma,T).
\end{equation}

\underline{\textbf{Step 2: Taking the limit as $n\to \infty$.}} By \eqref{315'} and the weak convergence arguments, for each $0<\sigma<1$, there exists a subsequence (still denote by) $U_{n}$ and functions $U\in L^\infty([0,T];L^2)$ and $\bar F\in L^2([0,T];L^2)$ such that
\begin{equation}\label{limit}
\begin{aligned}
U_{n}\rightharpoonup U \ \ &\text{weakly* in }L^\infty([0,T];L^2),\\
\trho_0^{c}\nabla U_{n} \rightharpoonup \bar F \ \ &\text{weakly in }L^2([0,T];L^2).
\end{aligned}
\end{equation}
Then by the definition of weak derivatives yields that $\bar F=\trho_0^c\nabla U$.

Set $\chi_m=(\chi_m^1,\chi_m^2,\chi_m^3)$ with $\chi_m^i(t,x)=\sum_{j=1}^m \mu_m^{ij}(t)l_j$ and $\mu_m^{ij}(t)\in C^1[0,T]$, $i=1,2,3$. Then for $n\geq m$, multiplying both sides of \eqref{mu-n} by $\mu_m^{ij}(t)$, summing over $i=1,2,3$, $j=1,\cdots,m$, and integrating the resulting equation over $[0,t]$ lead to
\begin{equation}
\begin{aligned}\label{Unsigma-chim}
&\int (U_{n}^i \chi_m^i)(t,x)\,\dx-\int (U_{n}^i\chi_m^i)(0,x)\,\dx+\int_0^t\int (\trho_0^{\delta-1}+b\sigma \trho_0^{\gamma-1})\frac{\bar\fb_\ell^k\SS_{\bar\fb}(U_n)^i_\ell}{\bar\sJ^{\delta+1}} \chi^i_{m,k} \,\dx\ds\\
=&\int_0^t\!\int U^i_n(\chi_m^i)_t\,\dx\ds+\int_0^t\!\int  (\trho_0^{\delta-2} \!+\!\sigma \trho_0^{\gamma-2} )\frac{\trho_{0,k}\bar\fb_\ell^k \SS_{\bar\fb}(U_n)^i_\ell}{\bar\sJ^{\delta+1}} \chi_{m}^i\,\dx\ds\\
&-\int_0^t\int \frac{\trho_0^{\gamma-2}\trho_{0,k}\bar\fb_i^k}{\bar\sJ^{\gamma}}\chi_m^i\,\dx\ds +\int_0^t\int \frac{\trho_0^{\gamma-1}\bar\fb_i^k}{\bar\sJ^{\gamma}} \chi^i_{m,k}\,\dx\ds.
\end{aligned}
\end{equation}

Next, letting $n\to \infty$, one deduces from \eqref{limit} and $U^i_n(0)\to U^i_0$ in $L^2$ that
\begin{equation}\label{Usigma-chim}
\begin{aligned}
&\int (U^i \chi_m^i)(t,x)\,\dx-\int U_0^i(x)\chi_m^i(0,x)\,\dx+\int_0^t\int (\trho_0^{\delta-1}+b\sigma \trho_0^{\gamma-1})\frac{\bar\fb_\ell^k\SS_{\bar\fb}(U)^i_\ell}{\bar\sJ^{\delta+1}} \chi^i_{m,k} \,\dx\ds\\
=&\int_0^t\int U^i(\chi_m^i)_t\,\dx\ds+\int_0^t\int  (\trho_0^{\delta-2} +\sigma \trho_0^{\gamma-2} )\frac{\trho_{0,k}\bar\fb_\ell^k \SS_{\bar\fb}(U)^i_\ell}{\bar\sJ^{\delta+1}} \chi_{m}^i\,\dx\ds\\
&-\int_0^t\int \frac{\trho_0^{\gamma-2}\trho_{0,k}\bar\fb_i^k}{\bar\sJ^{\gamma}}\chi_m^i\,\dx\ds+\int_0^t\int \frac{\trho_0^{\gamma-1}\bar\fb_i^k}{\bar\sJ^{\gamma}} \chi^i_{m,k}\,\dx\ds.
\end{aligned}    
\end{equation}

Finally, since any $\psi=(\psi^1,\psi^2,\psi^3)\in C^1([0,T];C^1_c)$ can be approximated by some sequence of $\{\chi_m\}_{m=1}^\infty$ in the sense of $C^1([0,T];H^1)$, one can take the limit as $m\to\infty$ in \eqref{Usigma-chim} to get the weak formulation \eqref{weak.F.}.

It completes the proof of Proposition \ref{prop1}.
\end{proof}

\subsubsection{Existence of the unique strong solution in $H^1$ space}
We first show that the weak solution obtained in Proposition \ref{prop1} is actually a strong one.
\begin{Proposition}\label{prop2}
Let $U_0\in H^1$ and let $U$ be the weak solution of \eqref{linear} obtained in Proposition \ref{prop1}. Then $U$ is a strong solution satisfying
\begin{align*}
&U\in C([0,T];H^{q})\cap L^\infty([0,T];H^{1}) \ \ \text{for} \ \ q\in [0,1),\\
&\trho_0^c\nabla^{2} U \in L^2([0,T];L^2),\quad U_t\in L^2([0,T];L^2),
\end{align*}
and for all $t\in [0,T]$,
\begin{equation*}
|\nabla U(t)|_2^2+\int_0^t \big(|\trho_0^c\nabla^2 U|_2^2+ |U_t|_2^2\big)\,\ds\leq C(\sigma,T).
\end{equation*}
Moreover, $U$ is  unique,  and for each $\psi=(\psi^1,\psi^2,\psi^3)\in L^2([0,T];H^1_0)$, 
\begin{align}
&\int_0^t\left<(U_{,j})_t,\psi\right>_{H^{-1}\times H^1_0}\ds\!+\!\int_0^t\!\int  (\trho_0^{\delta-1}\!+\!b\sigma \trho_0^{\gamma-1})\frac{\bar\fb_\ell^k\SS_{\bar\fb}(U_{,j})^i_\ell}{\bar\sJ^{\delta+1}} \psi^i_{,k} \dx\ds\notag\\
=&\int_0^t\int (\trho_0^{\delta-2}+\sigma \trho_0^{\gamma-2})\frac{\trho_{0,k}\bar\fb_\ell^k \SS_{\bar\fb}(U_{,j})^i_\ell}{\bar\sJ^{\delta+1}}  \psi^i\,\dx\ds\notag\\
&+\int_0^t\int \Big[\partial_j,(\trho_0^{\delta-2}+\sigma \trho_0^{\gamma-2})\frac{\trho_{0,k}\bar\fb_\ell^k \SS_{\bar\fb}(\cdot)^i_\ell}{\bar\sJ^{\delta+1}}\Big](U) \psi^i\,\dx\ds\label{wEAK.f-2}\\
&-\int_0^t\int\Big[\partial_j,(\trho_0^{\delta-1}+b\sigma \trho_0^{\gamma-1})\frac{\bar\fb_\ell^k\SS_{\bar\fb}(\cdot)^i_\ell}{\bar\sJ^{\delta+1}}\Big](U) \psi^i_{,k} \,\dx\ds\notag\\
&+\int_0^t\int \frac{\trho_0^{\gamma-2}\trho_{0,k}\bar\fb_i^k}{\bar\sJ^{\gamma}}\psi^i_{,j}\,\dx\ds+\int_0^t\int \Big(\frac{\trho_0^{\gamma-1}\bar\fb_i^k}{\bar\sJ^{\gamma}}\Big)_{,j} \psi^i_{,k}\,\dx\ds.\notag
\end{align}
\end{Proposition}
\begin{proof} The proof can be divided into the following four steps.

\underline{\textbf{Step 1: Uniform estimates of $\nabla U_n$.}} Multiplying \eqref{mu-n} by $(\lambda_j-1)u_{n}^{ij}$ and summing over $i=1,2,3$, $j=1,\cdots,n$,  by $-\Delta l_j=(\lambda_j-1)l_j$, one has
\begin{equation*}
\begin{aligned}
&-\int (U_{n}^i)_t\Delta U_{n}^i\,\dx- \int (\trho_0^{\delta-1}+b\sigma \trho_0^{\gamma-1})\frac{\bar\fb_\ell^k\SS_{\bar\fb}(U_n)^i_\ell}{\bar\sJ^{\delta+1}} \Delta U^i_{n,k}\,\dx\\
=&-\int  (\trho_0^{\delta-2}+\sigma \trho_0^{\gamma-2})\frac{\trho_{0,k}\bar\fb_\ell^k \SS_{\bar\fb}(U_n)^i_\ell}{\bar\sJ^{\delta+1}} \Delta U_n^i\,\dx-\int \frac{\trho_0^{\gamma-1}\bar\fb_i^k}{\bar\sJ^{\gamma}} \Delta U^i_{n,k}\,\dx+\int \frac{\trho_0^{\gamma-2}\trho_{0,k}\bar\fb_i^k}{\bar\sJ^{\gamma}}\Delta U_n^i\,\dx.
\end{aligned}    
\end{equation*}
Then one can deduce from $\textbf{n}\cdot\nabla l_j|_{\partial\BB_1}=0$, $\trho_0|_{\pa \BB_1}=0$, integration by parts, \eqref{up-lower}, Lemmas \ref{sobolev-euler}--\ref{equivalence-euler-lagrange}, H\"older's inequality and Young's inequality that
\begin{align}
&\frac{1}{2}\frac{\mathrm{d}}{\dt}\absf{\nabla U_{n}}_2^2+ \underline{\int  ( \trho_0^{\delta-1} +b\sigma \trho_0^{\gamma-1} )\frac{|D_{\bar\fb}(U_{n,p})|^2}{\bar\sJ^{\delta+1}}\,\dx}_{:=G_2}\notag\\
=&\underline{\int ( \trho_0^{\delta-2} +\sigma \trho_0^{\gamma-2})\frac{\trho_{0,k}\bar\fb_\ell^k \SS_{\bar\fb}(U_{n,p})^i_\ell}{\bar\sJ^{\delta+1}} U_{n,p}^i\,\dx}_{:=G_3}\notag\\
&+\underline{\int \Big(\frac{\trho_0^{\gamma-1}\bar\fb_i^k}{\bar\sJ^{\gamma}}\Big)_{,p} U^i_{n,kp}\,\dx+\int \frac{\trho_0^{\gamma-2}\trho_{0,k}\bar\fb_i^k}{\bar\sJ^{\gamma}} \Delta U_{n}^i\,\dx}_{:=G_4}\label{G1-G3}\\
&\underline{- \int \bigg(\Big(\frac{\trho_0^{\delta-1}}{\bar\sJ^{\delta+1}}+b\sigma\frac{\trho_0^{\gamma-1}}{\bar\sJ^{\delta+1}}\Big) \bar\fb_\ell^k\SS_{\bar\fb}(\cdot)^i_\ell\bigg)_{,p}(U_n) U^i_{n,kp}\,\dx}_{:=G_5}\notag\\
&\underline{+\int \bigg(\Big(\frac{\trho_0^{\delta-2}\trho_{0,k}}{\bar\sJ^{\delta+1}}+\sigma\frac{\trho_0^{\gamma-2}\trho_{0,k}}{\bar\sJ^{\delta+1}}\Big)\bar\fb_\ell^k \SS_{\bar\fb}(\cdot)^i_\ell\bigg)_{,p}(U_n) U_{n,p}^i\,\dx}_{:=G_6}.\notag
\end{align}

For $G_2$--$G_6$, it follows from the analogous calculations of $G_1$, \eqref{up-lower}, H\"older's inequality and Young's inequality that 
\begin{align}
G_2&\geq (2C)^{-1}\big(\absf{\trho_0^{\frac{\delta-1}{2}} \nabla^2 U_{n}}_2^2+ \sigma\absf{\trho_0^{\frac{\gamma-1}{2}}\nabla^2 U_{n}}_2^2\big),\notag\\
G_3&\leq (9C)^{-1}\big(\absf{\trho_0^{\frac{\delta-1}{2}}\nabla^2 U_{n}}_2^2+ \sigma\absf{\trho_0^{\frac{\gamma-1}{2}}\nabla^2 U_{n}}_2^2\big)+C\absf{\nabla U_{n}}_2^2,\notag\\
G_4&\leq C (1+ \absf{\nabla\bar\sB}_2+\absf{\nabla\bar\sJ}_2 +\|\trho_0^{\frac{\gamma-1}{2}}\|_\mbs)\absf{\trho_0^{\frac{\gamma-1}{2}} \nabla^2 U_n}_2\leq (9C)^{-1}\sigma\absf{\trho_0^{\frac{\gamma-1}{2}} \nabla^2 U_n}_2^2+C(\sigma),\notag\\
G_5&\leq C(1+\absf{\nabla\bar\sB}_\infty+\absf{\nabla\bar\sJ}_\infty+\|\trho_0^{\frac{\delta-1}{2}}\|_\mbs)\absf{\nabla U_n}_2\absf{\trho_0^{\frac{\delta-1}{2}} \nabla^2 U_n}_2\label{G1-G3'}\\
&\quad +C\sigma (1+\absf{\nabla\bar\sB}_\infty+\absf{\nabla\bar\sJ}_\infty+\|\trho_0^{\frac{\gamma-1}{2}}\|_\mbs)\absf{\nabla U_n}_2\absf{\trho_0^{\frac{\gamma-1}{2}} \nabla^2 U_n}_2\notag\\
&\leq (9C)^{-1}\big(\absf{\trho_0^{\frac{\delta-1}{2}} \nabla^2 U_{n}}_2^2+ \sigma\absf{\trho_0^{\frac{\gamma-1}{2}} \nabla^2 U_{n}}_2^2\big)+C\absf{\nabla U_{n}}_2^2,\notag\\
G_6&\leq C (1+ \absf{\nabla\bar\sB}_\infty+\absf{\nabla\bar\sJ}_\infty+\|\trho_0^{\frac{\delta-1}{2}}\|_\mbs+\|\trho_0^{\frac{\gamma-1}{2}}\|_\mbs)\absf{\nabla U_n}_2^2 \leq C\absf{\nabla U_{n}}_2^2.\notag
\end{align}
Consequently, it follows from \eqref{G1-G3}--\eqref{G1-G3'}, Lemma \ref{hilbert} and Gr\"onwall's inequality that
\begin{equation}\label{uniform-nabla u_n}
\sup_{t\in[0,T]}\absf{\nabla U_{n}}_2^2+\int_0^T \absf{\trho_0^c \nabla^2 U_{n}}_2^2 \,\ds\leq  C(\sigma,T).
\end{equation}

\underline{\textbf{Step 2: Taking the limit as $n\to\infty$.}}
Based on \eqref{uniform-nabla u_n}, the weak convergence arguments and the definition of weak derivatives, for each $\sigma\in (0,1)$, one can find a subsequence (still denoted by) $U_{n}$  such that
\begin{equation}\label{limit''}
\begin{aligned}
\nabla U_{n}\rightharpoonup \nabla U \ \ &\text{weakly* in }L^\infty([0,T];L^2),\\
\trho_0^c\nabla^2 U_{n} \rightharpoonup  \trho_0^c\nabla^2 U \ \ &\text{weakly in }L^2([0,T];L^2).
\end{aligned}
\end{equation}
By the lower semi-continuity of weak convergence, one gets from \eqref{uniform-nabla u_n} that
\begin{equation}\label{uniform-nabla u}
\sup_{t\in[0,T]}\absf{\nabla U}_2^2+\int_0^T \absf{\trho_0^c \nabla^2 U}_2^2\,\ds\leq  C(\sigma,T).
\end{equation}

Next, to get $U_t\in L^2([0,T];L^2)$, according to \eqref{weak.F.}, \eqref{uniform-nabla u} and  integration by parts, one has for all $\psi \in C^1_c((0,T)\times \BB_1)$, 
\begin{align}
\int_0^T\int U^i\psi^i_t\,\dx\dt=&-\int_0^T\int \Big((\trho_0^{\delta-1}+b\sigma \trho_0^{\gamma-1})\frac{\bar\fb_\ell^k\SS_{\bar\fb}(U)^i_\ell}{\bar\sJ^{\delta+1}}\Big)_{,k} \psi^i\,\dx\mathrm{d}t\notag\\
&-\int_0^T\int (\trho_0^{\delta-2}+\sigma \trho_0^{\gamma-2})\frac{\trho_{0,k}\bar\fb_\ell^k\SS_{\bar\fb}(U)^i_\ell}{\bar\sJ^{\delta+1}} \psi^i\,\dx\mathrm{d}t\label{Usigma-chim-2'}\\
&+\int_0^T\int \Big(\frac{\trho_0^{\gamma-2}\trho_{0,k}\bar\fb_i^k}{\bar\sJ^{\gamma}}\psi^i+\Big(\frac{\trho_0^{\gamma-1}\bar\fb_i^k}{\bar\sJ^{\gamma}}\Big)_{,k} \psi^i\Big)\,\dx\mathrm{d}t,\notag
\end{align}
which, along with H\"older's inequality, leads to
\begin{equation}\label{Usigma-chim-2''}
\begin{aligned}
\int_0^T\int U^i\psi^i_t\,\dx\dt&\leq C(\sigma,T)\int_0^T(1+\absf{\trho_0^c \nabla^2 U}_2+|\nabla U|_2)|\psi|_2\,\dt
\leq C(\sigma,T)\normf{\psi}_{L^2_t(L^2)}.
\end{aligned}
\end{equation}
Thus \eqref{Usigma-chim-2''}, together with the definition of weak derivatives and the density arguments, implies that $U$ has the weak derivative $U_t\in L^2([0,T];L^2)$ and 
\begin{equation}
\normf{U_t}_{L^2([0,T];L^2)}\leq C(\sigma,T).
\end{equation}

\underline{\textbf{Step 3: Uniqueness.}} Actually, according to \eqref{weak.F.} and the regularities of $U$, one can first show that \eqref{weak.F.} holds for any $\psi\in H^1([0,T];L^2)\cap L^2([0,T];H^1_0)$ via the standard density argument. Thus, letting $U_0=0$ without loss of generality and  setting $\psi=\trho_0^{10} U$ in \eqref{weak.F.}, one can get that 
\begin{equation}\label{along}
\begin{aligned}
&\frac{1}{2}|\trho_0^5 U(t)|_2^2+\int_0^t\int \trho_0^{10}(\trho_0^{\delta-1}+b\sigma \trho_0^{\gamma-1})\frac{|D_{\bar\fb}(U)|^2}{\bar\sJ^{\delta+1}} \,\dx\mathrm{d}s\\
=&-10\int_0^t\int (\trho_0^{\delta-1}+b\sigma \trho_0^{\gamma-1})\frac{\bar\fb_\ell^k\SS_{\bar\fb}(U)^i_\ell}{\bar\sJ^{\delta+1}} \trho_0^9 \trho_{0,k} U^i \,\dx\mathrm{d}s\\
&+\int_0^t\int (\trho_0^{\delta-2}+\sigma \trho_0^{\gamma-2})\frac{\trho_{0,k}\bar\fb_\ell^k\SS_{\bar\fb}(U)^i_\ell}{\bar\sJ^{\delta+1}} \trho_0^{10}U^i\,\dx\mathrm{d}s
-\int_0^t\int \frac{\trho_0^{\gamma-2}\trho_{0,k}\bar\fb_i^k}{\bar\sJ^{\gamma}}\trho_0^{10}U^i\,\dx\mathrm{d}s\\
&+\int_0^t\int \frac{\trho_0^{\gamma-1}\bar\fb_i^k}{\bar\sJ^{\gamma}} (\trho_0^{10}U^i_{,k}+10\trho_0^9\trho_{0,k}U^i)\,\dx\mathrm{d}s.
\end{aligned}
\end{equation}
Then based on the similar calculations of \textbf{Step 1} in Proposition \ref{prop1}, one has 
\begin{align}
|\trho_0^5 U(t)|_2^2\leq C(\sigma,T)\int_0^t |\trho_0^5 U|_2^2\,\mathrm{d}s \ \ \text{for all }t\in [0,T],\label{along'}
\end{align}
which, along with Gr\"onwall's inequality, leads to $\trho_0^5U=0$, that is, $U=0$ due to $\trho_0>0$ in $\BB_1$. The proof of uniqueness is completed.

\underline{\textbf{Step 4: Proof of \eqref{wEAK.f-2}.}}  To get \eqref{wEAK.f-2},  based on the integration by parts, one can simply replace $\psi$ by $\tilde\psi_{,j}$ with a new test function $\tilde\psi\in C^1([0,T]; C^\infty_c)$ in \eqref{weak.F.} and then use the regularities of $U$ to get that for $\tilde\psi\in C^1([0,T]; C^\infty_c)$,
\begin{align}
&-\int_0^t \int U_t^i\tilde\psi_{,j}^i\,\dx\ds+\int_0^t\int  (\trho_0^{\delta-1}+b\sigma \trho_0^{\gamma-1})\frac{\bar\fb_\ell^k\SS_{\bar\fb}(U_{,j})^i_\ell}{\bar\sJ^{\delta+1}} \tilde\psi^i_{,k} \,\dx\ds\notag\\
=&\int_0^t\int (\trho_0^{\delta-2}+\sigma \trho_0^{\gamma-2})\frac{\trho_{0,k}\bar\fb_\ell^k \SS_{\bar\fb}(U_{,j})^i_\ell}{\bar\sJ^{\delta+1}} \tilde\psi^i\,\dx\ds\notag\\
&+\int_0^t\int \Big[\partial_j, (\trho_0^{\delta-2}+\sigma \trho_0^{\gamma-2})\frac{\trho_{0,k}\bar\fb_\ell^k \SS_{\bar\fb}(\cdot)^i_\ell}{\bar\sJ^{\delta+1}}\Big] (U) \tilde\psi^i\,\dx\ds\label{wEAK.f-2'}\\
&-\int_0^t\int\Big[\partial_j, (\trho_0^{\delta-1}+b\sigma \trho_0^{\gamma-1})\frac{\bar\fb_\ell^k\SS_{\bar\fb}(\cdot)^i_\ell}{\bar\sJ^{\delta+1}}\Big] (U)\tilde\psi^i_{,k} \,\dx\ds\notag\\
&+\int_0^t\int \frac{\trho_0^{\gamma-2}\trho_{0,k}\bar\fb_i^k}{\bar\sJ^{\gamma}}\tilde\psi^i_{,j}\,\dx\ds+\int_0^t\int \Big(\frac{\trho_0^{\gamma-1}\bar\fb_i^k}{\bar\sJ^{\gamma}}\Big)_{,j} \tilde\psi^i_{,k}\,\dx\ds.\notag
\end{align}
Next, due to the fact that $C^1([0,T];C_c^\infty)$ is dense in $L^2([0,T];H_0^1)$, one can get from the regularities of $U$ that \eqref{wEAK.f-2'} holds for all $\tilde\psi\in L^2([0,T];H_0^1)$. Moreover,  since $U_t\in L^2([0,T];L^2)$, one also has $\nabla U_t\in L^2([0,T];H^{-1})$, and
$$-\!\int_0^t \int U_t^i\tilde\psi_{,j}^i\,\dx\ds\!=\!\int_0^t \big<(U_{,j})_t,\tilde\psi\big>_{H^{-1}\times H^1_0}\ds \ \ \text{for} \ \ \tilde\psi\in L^2([0,T];H_0^1),$$
which implies that \eqref{wEAK.f-2} holds for all $\tilde\psi\in L^2([0,T];H_0^1)$. The fact that $U\in C([0,T];H^q)$ for $q\in[0,1)$ is a direct consequence of Lemma \ref{Ablemma}. The details of the proof are quite standard, we leave them to readers.

The proof of Proposition \ref{prop2} is completed.
\end{proof}

\subsubsection{Existence of the unique strong  solution in $H^\mbs$ space}

With the help of Propositions \ref{prop1}--\ref{prop2}, we continue to improve the regularities of $U$. 
\begin{Proposition}\label{prop3}
Let $U_0\in H^m$ $(2\leq m\leq \mbs)$. Let $U$ be the unique strong solution of the linear problem \eqref{linear} satisfying
\begin{align*}
&U\in C([0,T];H^{q})\cap L^\infty([0,T];H^{m-1}) \ \ \text{for} \ \ q\in [0,m-1),\\
&\trho_0^c\nabla^{m} U \in L^2([0,T];L^2),\quad U_t\in L^2([0,T];H^{m-2}).
\end{align*}
Then $U$ is a strong solution of the linear problem \eqref{linear} satisfying 
\begin{align*}
&U\in C([0,T];H^{q})\cap L^\infty([0,T];H^{m}) \ \ \text{for} \ \ q\in [0,m),\\
&\trho_0^c\nabla^{m+1} U \in L^2([0,T];L^2),\quad U_t\in L^2([0,T];H^{m-1}).
\end{align*}
\end{Proposition}
\begin{proof}
\underline{\textbf{Step 1: Proof for $m=2$.}} We give the proof for Proposition \ref{prop3} when $m=2$, and the case when $3\leq m\leq \mbs$ can be treated schematically. Now, let $U_0\in H^2$ and let $U$ be the unique strong solution of the linear problem \eqref{linear} obtained in Proposition \ref{prop2}, satisfying
\begin{equation}\label{**}
\begin{aligned}
&U\in C([0,T];H^{q})\cap L^\infty([0,T];H^{1}) \ \ \text{for} \ \ q\in [0,1),\\
&\trho_0^c\nabla^{2} U \in L^2([0,T];L^2),\quad U_t\in L^2([0,T];L^{2}).
\end{aligned} 
\end{equation}

First, we formally apply $\partial_{a}$ ($a=1,2,3$) to both sides of $\eqref{linear}_1$ to get
\begin{equation}\label{eq-1}
\begin{aligned}
&\partial_tU^{i}_{,a}- \Big( ( \trho_0^{\delta-1} + b\sigma \trho_0^{\gamma-1} )\frac{\bar\fb_\ell^k \SS_{\bar\fb}(U_{,a})^i_{\ell}}{\bar\sJ^{\delta+1}}\Big)_{,k} + \bigg(\trho_0^{\gamma-1}\Big(\frac{\bar\fb_i^k}{\bar\sJ^{\gamma}}\Big)_{,a}\bigg)_{,k}+\trho_0^{\gamma-2}\trho_{0,k}\Big(\frac{\bar\fb_i^k}{\bar\sJ^\gamma}\Big)_{,a}\\
=& ( \trho_0^{\delta-2} +\sigma \trho_0^{\gamma-2} )\frac{\trho_{0,k}\bar\fb_\ell^k \SS_{\bar\fb}(U_{,a})^i_{\ell}}{\bar\sJ^{\delta+1}}+R_{(1)},
\end{aligned}
\end{equation}
where
\begin{align*}
R_{(1)}&= \Big( \Big[\partial_{a},(\trho_0^{\delta-1}+b\sigma \trho_0^{\gamma-1})\frac{\bar\fb_\ell^k \SS_{\bar\fb}(\cdot)^i_{\ell}}{\bar\sJ^{\delta+1}}\Big](U)\Big)_{,k}  +\Big[\partial_{a}, ( \trho_0^{\delta-2}+\sigma \trho_0^{\gamma-2})\frac{\trho_{0,k}\bar\fb_\ell^k \SS_{\bar\fb}(\cdot)^i_{\ell}}{\bar\sJ^{\delta+1}}\Big](U) \\
&\quad-\Big([\partial_{a },\trho_0^{\gamma-1}]\Big(\frac{\bar\fb_i^k}{\bar\sJ^{\gamma}}\Big)\Big)_{,k}-\frac{(\trho_0^{\gamma-2}\trho_{0,k})_{,a}\bar\fb_i^k}{\bar\sJ^{\gamma}}.
\end{align*}
One can check that $R_{(1)}\in L^2([0,T];L^2)$ due to \eqref{**}. Now, regarding \eqref{eq-1} as new equations of $\{\widetilde U_a^i\}_{i=1}^3:=\{U^i_{,a}\}_{i=1}^3$ for each fixed $a=1,2,3$ with the initial data $\widetilde U_a^i|_{t=0}=U_{0,a}^i\in H^1$, namely
\begin{equation}\label{eq-1''}
\begin{cases}
\displaystyle\quad (\widetilde U_a^i)_t + \Big(\trho_0^{\gamma-1}\Big(\frac{\bar\fb_i^k}{\bar\sJ^{\gamma}}\Big)_{,a}\Big)_{,k}+\trho_0^{\gamma-2}\trho_{0,k}\Big(\frac{\bar\fb_i^k}{\bar\sJ^{\gamma}}\Big)_{,a}\\
\displaystyle
=\Big( ( \trho_0^{\delta-1} + b\sigma \trho_0^{\gamma-1} )\frac{\bar\fb_\ell^k \SS_{\bar\fb}(\widetilde U_{a})^i_{\ell}}{\bar\sJ^{\delta+1}}\Big)_{,k}\\
\displaystyle \quad+ ( \trho_0^{\delta-2} +\sigma \trho_0^{\gamma-2} )\frac{\trho_{0,k}\bar\fb_\ell^k \SS_{\bar\fb}(\widetilde U_{a})^i_{\ell}}{\bar\sJ^{\delta+1}}+R_{(1)}&\text{in }(0,T]\times \BB_1,\\
\quad \displaystyle \widetilde U_a^i|_{t=0}=U_{0,a}^i\in H^1 &\text{on }\BB_1.
\end{cases}
\end{equation}
Note that equations $\eqref{linear}_1$ and $\eqref{eq-1''}$ possess almost the same form, except for the extra remaining term $R_{(1)}$ and 
\begin{equation}
\begin{aligned}
&\Big(\trho_0^{\gamma-1}\frac{\bar\fb_i^k}{\bar\sJ^{\gamma}}\Big)_{,k}+\trho_0^{\gamma-2}\trho_{0,k}\frac{\bar\fb_i^k}{\bar\sJ^{\gamma}} \text{ in $\eqref{linear}_1$}\\
\xrightarrow{\text{replaced by}} &\Big(\trho_0^{\gamma-1}\Big(\frac{\bar\fb_i^k}{\bar\sJ^{\gamma}}\Big)_{,a}\Big)_{,k}+\trho_0^{\gamma-2}\trho_{0,k}\Big(\frac{\bar\fb_i^k}{\bar\sJ^{\gamma}}\Big)_{,a}\text{ in $\eqref{eq-1''}_1$}.
\end{aligned}    
\end{equation}
However, both of these two changes are harmless to our analysis, since $R_{(1)}\in L^2([0,T];L^2)$ and the regularities of $(\bar\fb,\bar\sJ)$ have already been given in \eqref{given-flow-map}.

Consequently, one can deduce from the similar calculations given in Proposition \ref{prop1} that the problem \eqref{eq-1''} admits a  weak solution $\widetilde U^i_a$ satisfying
\begin{equation}
\widetilde U_a \in L^\infty([0,T];L^2),\quad \trho_0^c \nabla \widetilde U_a\in L^2([0,T];L^2),
\end{equation}
and the following integral equality holds for $\psi\in C^1([0,T];C^1_c)$ and $t\in [0,T]$,
\begin{align}
&\int \widetilde U_{a}^i\psi^i(t,x)\,\dx-\int U_{0,a}^i\psi^i(0,x)\,\dx+\int_0^t\int ( \trho_0^{\delta-1} + b\sigma \trho_0^{\gamma-1} )\frac{\bar\fb_\ell^k \SS_{\bar\fb}(\widetilde U_{a})^i_{\ell}}{\bar\sJ^{\delta+1}}\psi^i_{,k}\,\dx\ds\notag\\
=&\int_0^t\int \widetilde U_{a}^i\psi^i_t\,\dx\ds+\int_0^t\int ( \trho_0^{\delta-2} +\sigma \trho_0^{\gamma-2} )\frac{\trho_{0,k}\bar\fb_\ell^k \SS_{\bar\fb}(\widetilde U_{a})^i_{\ell}}{\bar\sJ^{\delta+1}}\psi^i \,\dx\ds \label{weak-eq-1}\\
&-\int_0^t\int \Big(\trho_0^{\gamma-2}\trho_{0,k}\Big(\frac{\bar\fb_i^k}{\bar\sJ^{\gamma}}\Big)_{,a}-R_{(1)}\Big) \psi^i\,\dx\ds+ \int_0^t\int \trho_0^{\gamma-1}\Big(\frac{\bar\fb_i^k}{\bar\sJ^{\gamma}}\Big)_{,a} \psi^i_{,k}\,\dx\ds .\notag
\end{align}

Next, following the same proof of  Proposition \ref{prop2}, the above obtained solution $\widetilde U_a$ is unique and actually a strong solution to \eqref{eq-1''}, which enjoys the following regularities:
\begin{equation}
\begin{aligned}
&\widetilde U_a \in C([0,T];H^q)\cap L^\infty([0,T];H^1) \ \ \text{for} \ \ q\in [0,1),\\
&\trho_0^c \nabla^2 \widetilde U_a\in L^2([0,T];L^2),\quad (\widetilde U_a)_t \in L^2([0,T];L^2),
\end{aligned}
\end{equation}
and for each $\psi=(\psi^1,\psi^2,\psi^3)\in L^2([0,T];H^1_0)$ and  $t\in [0,T]$,
\begin{align}
&\int_0^t\big<(\widetilde U_{a,j})_t,\psi\big>_{H^{-1}\times H^1_0}\ds\!+\!\int_0^t\!\int  (\trho_0^{\delta-1}\!+\!b\sigma \trho_0^{\gamma-1})\frac{\bar\fb_\ell^k\SS_{\bar\fb}(\widetilde U_{a,j})^i_\ell}{\bar\sJ^{\delta+1}} \psi^i_{,k} \,\dx\ds\notag\\
=&\int_0^t\int (\trho_0^{\delta-2}+\sigma \trho_0^{\gamma-2})\frac{\trho_{0,k}\bar\fb_\ell^k \SS_{\bar\fb}(\widetilde U_{a,j})^i_\ell}{\bar\sJ^{\delta+1}}  \psi^i\,\dx\ds\notag\\
&+\int_0^t\int \Big[\partial_j,(\trho_0^{\delta-2}+\sigma \trho_0^{\gamma-2})\frac{\trho_{0,k}\bar\fb_\ell^k \SS_{\bar\fb}(\cdot)^i_\ell}{\bar\sJ^{\delta+1}}\Big](\widetilde U_a) \psi^i\,\dx\ds\label{wEAK.f-4}\\
&-\int_0^t\int\Big[\partial_j,(\trho_0^{\delta-1}+b\sigma \trho_0^{\gamma-1})\frac{\bar\fb_\ell^k\SS_{\bar\fb}(\cdot)^i_\ell}{\bar\sJ^{\delta+1}}\Big](\widetilde U_a) \psi^i_{,k} \,\dx\ds\notag\\
&+\int_0^t\int \Big(\trho_0^{\gamma-2}\trho_{0,k}\Big(\frac{\bar\fb_i^k}{\bar\sJ^{\gamma}}\Big)_{,a}-R_{(1)}\Big)\psi^i_{,j}\,\dx\ds+\int_0^t\int \Big(\trho_0^{\gamma-1}\Big(\frac{\bar\fb_i^k}{\bar\sJ^{\gamma}}\Big)_{,a}\Big)_{,j} \psi^i_{,k}\,\dx\ds.\notag
\end{align}

Now, we only need to show that $\widetilde U_a=U_{,a}$ for {\it a.e.} $(t,x)\in (0,T)\times \BB_1$. Indeed, via integration by parts and the density argument, one can get from \eqref{weak-eq-1} that for each $\psi\in  L^2([0,T];H^1_0)$,

\begin{equation}\label{weak-eq-12}
\begin{aligned}
&\int_0^t\int (\widetilde U_{a}^i)_t\psi^i\,\dx\ds+\int_0^t\int ( \trho_0^{\delta-1} + b\sigma \trho_0^{\gamma-1} )\frac{\bar\fb_\ell^k \SS_{\bar\fb}(\widetilde U_{a})^i_{\ell}}{\bar\sJ^{\delta+1}}\psi^i_{,k}\,\dx\ds\\
=& \int_0^t\int ( \trho_0^{\delta-2} +\sigma \trho_0^{\gamma-2} )\frac{\trho_{0,k}\bar\fb_\ell^k \SS_{\bar\fb}(\widetilde U_{a})^i_{\ell}}{\bar\sJ^{\delta+1}}\psi^i \,\dx\ds \\
&-\int_0^t\int \Big(\trho_0^{\gamma-2}\trho_{0,k}\Big(\frac{\bar\fb_i^k}{\bar\sJ^{\gamma}}\Big)_{,a}-R_{(1)}\Big) \psi^i\,\dx\ds+ \int_0^t\int \trho_0^{\gamma-1}\Big(\frac{\bar\fb_i^k}{\bar\sJ^{\gamma}}\Big)_{,a} \psi^i_{,k}\,\dx.
\end{aligned}
\end{equation}

Compared with \eqref{wEAK.f-2} and \eqref{weak-eq-12} if Letting $\widehat U=\widetilde U_a-U_{,a}$, one can get from  integration by parts that for all $\psi=(\psi^1,\psi^2,\psi^3)\in L^2([0,T]; H^1_0)$,
\begin{equation}\label{weak-eq-1''}
\begin{aligned}
&\int_0^t\big<\widehat U_t,\psi\big>_{H^{-1}\times H^1_0}\ds+\int_0^t\int ( \trho_0^{\delta-1} + b\sigma \trho_0^{\gamma-1} )\frac{\bar\fb_\ell^k \SS_{\bar\fb}(\widehat U)^i_{\ell}}{\bar\sJ^{\delta+1}}\psi^i_{,k}\,\dx\ds\\
=&\int_0^t \int ( \trho_0^{\delta-2} +\sigma \trho_0^{\gamma-2} )\frac{\trho_{0,k}\bar\fb_\ell^k \SS_{\bar\fb}(\widehat U)^i_{\ell}}{\bar\sJ^{\delta+1}}\psi^i \,\dx\ds.  
\end{aligned}    
\end{equation}
Taking $\psi=\trho_0^{20}\widehat U\in L^2([0,T];H^1_0)$ into the above equality, along with the similar calculations in \eqref{along}--\eqref{along'}, yields that $\trho_0^{10}\widehat U\equiv 0$, {\it i.e.}, $\widetilde U^i_{a}= U^i_{,a}$ $(a=1,2,3)$. Therefore,  for $q\in [0,2)$,
\begin{equation}
\begin{aligned}
&U \in C([0,T];H^q)\cap L^\infty([0,T];H^2) \, \quad \trho_0^c \nabla^3 U\in L^2([0,T];L^2),\quad U_t \in L^2([0,T];H^1).
\end{aligned}
\end{equation}

\underline{\textbf{Step 2: Proof for $3\leq m\leq \mbs$.}} To further improve the regularity of $U$, one can just recursively follow the above discussions. Assume that $U_0\in H^{m}$ $(3\leq m\leq \mbs)$, and assume that we have already obtained the strong solution $U$ to \eqref{linear} with the regularities, for $q\in [0,m-1)$,
\begin{equation}\label{342}
\begin{aligned}
U \in C([0,T];H^q)\cap L^\infty([0,T];H^{m-1}),\ 
\trho_0^c \nabla^{m} U\in L^2([0,T];L^2),\  U_t \in L^2([0,T];H^{m-2}).
\end{aligned}
\end{equation}
Our goal is to show that, for $q\in [0,m)$,
\begin{equation}\label{343}
\begin{aligned}
U \in C([0,T];H^q)\cap L^\infty([0,T];H^{m}),\ \ \trho_0^c \nabla^{m+1} U\in L^2([0,T];L^2),\ \  U_t \in L^2([0,T];H^{m-1}).
\end{aligned}
\end{equation}

Indeed, formally applying $\partial_{a_1\cdots a_{m-1}}$  ($3\leq m\leq \mbs$) to both sides of $\eqref{linear}_1$, and replacing $U_{,a_1\cdots a_{m-1}}$ by $\widetilde U_{a_1\cdots a_{m-1}}$ to treat the resulting problem as a new problem of $\widetilde U_{a_1\cdots a_{m-1}}$ with the initial data $\widetilde U_{a_1\cdots a_{m-1}}|_{t=0}=U_{0,a_1\cdots a_{m-1}}\in H^1$, one can get that
\begin{equation}\label{eq-1k}
\begin{cases}
\displaystyle\quad (\widetilde U_{a_1\cdots a_{m-1}}^i)_t + \Big(\trho_0^{\gamma-1}\Big(\frac{\bar\fb_i^k}{\bar\sJ^{\gamma}}\Big)_{,a_1\cdots a_{m-1}}\Big)_{,k}\\
\displaystyle=\Big( ( \trho_0^{\delta-1} + b\sigma \trho_0^{\gamma-1} )\frac{\bar\fb_\ell^k \SS_{\bar\fb}(\widetilde U_{a_1\cdots a_{m-1}})^i_{\ell}}{\bar\sJ^{\delta+1}}\Big)_{,k}+ ( \trho_0^{\delta-2} +\sigma \trho_0^{\gamma-2} )\frac{\trho_{0,k}\bar\fb_\ell^k \SS_{\bar\fb}(\widetilde U_{a_1\cdots a_{m-1}})^i_{\ell}}{\bar\sJ^{\delta+1}}\\
\displaystyle\quad -\trho_0^{\gamma-2}\trho_{0,k}\Big(\frac{\bar\fb_i^k}{\bar\sJ^{\gamma}}\Big)_{,a_1\cdots a_{m-1}}+R_{(m-1)}\qquad\qquad\qquad\qquad\qquad\qquad\qquad \text{in }(0,T]\times \BB_1,\\
\quad \displaystyle \widetilde U_{a_1\cdots a_{m-1}}^i|_{t=0}=U_{0,a_1\cdots a_{m-1}}^i\in H^1 \qquad\qquad\qquad\qquad\qquad\qquad\qquad\quad\text{on }\BB_1,
\end{cases}
\end{equation}
where
\begin{align*}
R_{(m-1)}&= \Big( \Big[\partial_{a_1\cdots a_{m-1}},(\trho_0^{\delta-1}+b\sigma \trho_0^{\gamma-1})\frac{\bar\fb_\ell^k \SS_{\bar\fb}(\cdot)^i_{\ell}}{\bar\sJ^{\delta+1}}\Big](U)\Big)_{,k}\\
&\quad +\Big[\partial_{a_1\cdots a_{m-1}}, ( \trho_0^{\delta-2}+\sigma \trho_0^{\gamma-2})\frac{\trho_{0,k}\bar\fb_\ell^k \SS_{\bar\fb}(\cdot)^i_{\ell}}{\bar\sJ^{\delta+1}}\Big](U) \\
&\quad-\Big([\partial_{a_1\cdots a_{m-1}},\trho_0^{\gamma-1}]\Big(\frac{\bar\fb_i^k}{\bar\sJ^{\gamma}}\Big)\Big)_{,k}-\big[\partial_{a_1\cdots a_{m-1}},\trho_0^{\gamma-2}\trho_{0,k}\big]\Big(\frac{\bar\fb_i^k}{\bar\sJ^{\gamma}}\Big).
\end{align*}

Now, based on \eqref{342}, one can check that $R_{(m-1)}\in L^2([0,T];L^2)$, and \eqref{eq-1''} and \eqref{eq-1k} possess the similar structure. Consequently, one can follow the proof of \textbf{Step 1} to get \eqref{343}.  Since the proof is repetitive, one omits the details for simplicity.
\end{proof}

\subsubsection{Proof of Lemma \ref{existence-linearize}} Finally, we turn to prove Lemma \ref{existence-linearize}. According to Proposition \eqref{prop3}, one only needs to show that $$U_{tt}\in L^2([0,T];H^{\mbs-3}).$$
Indeed, since $\eqref{linear}_1$ holds for {\it a.e.} $(t,x)\in (0,T)\times \BB_1$, one has that 
\begin{equation}\label{354pro}
\begin{aligned}
U^{i}_t&= \Big((\trho_0^{\delta-1}+b\sigma \trho_0^{\gamma-1})\frac{\bar\fb_\ell^k \SS_{\bar\fb}(U)^i_{\ell}}{\bar\sJ^{\delta+1}}\Big)_{,k}+( \trho_0^{\delta-2} +\sigma \trho_0^{\gamma-2} )\frac{\trho_{0,k}\bar\fb_\ell^k \SS_{\bar\fb}(U)^i_{\ell}}{\bar\sJ^{\delta+1}}\\
&\quad -\Big(\frac{\trho_0^{\gamma-1}\bar\fb_i^k}{\bar\sJ^{\gamma}}\Big)_{,k}-\frac{\trho_0^{\gamma-2}\trho_{0,k}\bar\fb_i^k}{\bar\sJ^{\gamma}} \ \ \text{for {\it a.e.} }(t,x)\in (0,T)\times \BB_1.
\end{aligned}
\end{equation}
According to \eqref{given-flow-map} and the regularities of $U$, that is, 
\begin{equation*} 
\begin{aligned}
U \in C([0,T];H^{\mbs'})\cap L^\infty([0,T];H^{\mbs}) \ \ \text{for} \ \ \mbs'\in [0,\mbs),\\
\trho_0^c \nabla^{\mbs+1} U\in L^2([0,T];L^2),\quad U_t \in L^2([0,T];H^{\mbs-1}),
\end{aligned}
\end{equation*}
one can check that all terms in the right-hand side of \eqref{354pro} belong to $H^1([0,T];H^{\mbs-3})$, which thus leads to $U_t\in H^1([0,T];H^{\mbs-3})$. 

The proof of Lemma \ref{existence-linearize} is completed. \qed 

\section{Uniform estimates to the linear  problems with artificial viscosity} \label{section4}

This section is devoted to establishing the uniform estimates for $U$. Here, to better accommodate the Picard iteration scheme in \S\ref{section5}, we shall consider the linear problem \eqref{linear} with the equation of flow mapping $\eta$, namely
\begin{equation}\label{linear'}
(L'):\begin{cases}
\quad \displaystyle U^{i}_t+ \Big(\frac{\trho_0^{\gamma-1}\bar\fb_i^k}{\bar\sJ^{\gamma}}\Big)_{,k}+\frac{\trho_0^{\gamma-2}\trho_{0,k}\bar\fb_i^k}{\bar\sJ^{\gamma}} \\
\displaystyle=\Big((\trho_0^{\delta-1}+b\sigma \trho_0^{\gamma-1})\frac{\bar\fb_\ell^k \SS_{\bar\fb}(U)^i_{\ell}}{\bar\sJ^{\delta+1}}\Big)_{,k}+( \trho_0^{\delta-2} +\sigma \trho_0^{\gamma-2} )\frac{\trho_{0,k}\bar\fb_\ell^k \SS_{\bar\fb}(U)^i_{\ell}}{\bar\sJ^{\delta+1}}&\text{in }(0,T]\times \BB_1,\\
\quad \eta_t=U&\text{in }(0,T]\times \BB_1,\\[4pt]
\quad (U,\eta)|_{t=0}=(U_0,\eta_0)&\text{on } \BB_1.
\end{cases}
\end{equation}
Of course, Lemma \ref{existence-linearize} still holds for the problem \eqref{linear'}, since we can first solve $U$ from $\eqref{linear'}_1$ and $\eqref{linear'}_3$ via Lemma \ref{existence-linearize} and then obtain $\eta$ from the linear equation $\eqref{linear'}_2$.

Now, suppose that \eqref{con-1} and $(C_1)$ $($or $(C_2))$ hold. We fix  a sufficiently large constant $c_0>1$ defined as 
\begin{equation}\label{s4-c0}
c_0:=2+\normf{U_0}_{\mbs}.
\end{equation}
Let $T>0$ be a fixed constant, and assume that there exist some time $T_*\in (0,T]$ and constant $c_1\geq c_0>1$ such that for all $t\in [0,T_*]$,
\begin{equation}\label{39}
\begin{aligned}
&\normf{\bar U(t)}_\mbs^2+ \sum_{m=0}^\mbs\int_0^{T_*} \absb{\trho_0^c\nabla^{m+1} \bar U}_2^2\,\ds\leq c_1^2,\\
&\abs{\sJ_0^{-1}\bar \sJ(t) -1}_\infty+\absf{\sB_0\cdot\nabla\bar\eta(t)-\II_3}_\infty\leq  \frac{1}{10}, \ \ \absf{\bar\sB(t)\cdot\nabla\eta_0}_\infty \leq \frac{10}{9}.
\end{aligned}
\end{equation}
Here, $(c_1,T_*)$ will be determined later, which depend only on $(c_0,T)$ and $(\eta_0,\alpha,\beta,\gamma,\delta,\sigma,\mbs)$. Our goal is to prove that $(U,\sJ,\sB,\nabla\eta)$ admit the same estimates of $(\bar U,\bar \sJ,\bar \sB,\nabla\bar \eta)$ as in \eqref{39} with these constants $(c_1,T_*)$. 

Certainly, it follows from $\eqref{39}_2$ that there exists a constant $C>1$ depending only on $\eta_0$, such that for all $t\in [0,T_*]$,
\begin{equation}\label{useful3}
C^{-1}\leq \bar \sJ(t,x)\leq C,\quad \absf{\nabla\bar\eta(t)}_\infty+\absf{\bar\sB(t)}_\infty\leq C.
\end{equation}
The above estimates will be frequently used in our subsequent analysis. Besides, for simplicity, denote by $\sP(s)\geq 1$ the generic continuous and strictly increasing function on $[0,\infty)$ which may be different from line to line.

\subsection{Uniform estimates of $U$}

The goal of this subsection is to prove that on a small time interval $[0,T_*]$ to be determined, it holds that
\begin{equation}\label{s4-0}
\normf{U(t)}_{\mbs}^2+\sum_{m=0}^\mbs\int_0^t\absb{\trho_0^c\nabla^{m+1} U}_2^2\,\ds\leq C(\sigma)c_0^2.
\end{equation}
\subsubsection{Some useful lemmas.} We first list some lemmas that are useful in establishing the uniform estimates of $U$. 
\begin{Lemma}\label{lemma-useful}
The following estimates hold:
\begin{equation*}
\absf{\trho_0^c \nabla \cM}_\infty+
\sum_{j=0}^{\mbs-2}\absf{\nabla^j \cM}_6+
\absf{\nabla^{\mbs-1} \cM}_2+
\absf{\trho_0^c\nabla^{\mbs} \cM}_2\leq C\sP(c_1),
\end{equation*}
where $\cM$ can be any one of the following quantities:
\begin{equation*}
\cM\in \Big\{\bar\sJ, \bar\fb, \frac{\bar\fb}{\bar\sJ^{p}}, \frac{\bar\fb\otimes \bar\fb}{\bar\sJ^{p}}:p\in\RR\Big\}.
\end{equation*}
\end{Lemma}
\begin{proof}
The proof can be easily achieved by using \eqref{39}, $\bar\fb=\bar\sJ\bar\sB$, Lemma \ref{sobolev-embedding} and the following identities:
\begin{equation}
\begin{aligned}
&\bar\sJ_{,k}=\bar\fb^i_j \bar\eta^j_{,ik},\quad \bar\fb_{j,k}^i =\bar\sJ^{-1}\bar\eta^p_{,qk}(\bar\fb^q_p \bar\fb^i_{j}-\bar\fb^i_p \bar\fb^q_j),\quad \bar\eta^i_{,j} (t,x)= \eta_{0,j}^i + \int_0^t \bar U^i_{,j}(s,x)\,\ds.
\end{aligned}
\end{equation}
We omit the proof here and leave it to readers.
\end{proof}

\begin{Lemma}\label{c4-lem2} For integers $1\leq j\leq \mbs+1$, define
    \begin{equation*}
        \PP_j^c:=\D^j(\trho_0^{2c})-2\trho_0^c\D^j\trho_0. 
    \end{equation*}
Then it holds that for any $2\leq p\leq 6$, 
\begin{equation}
\begin{aligned}
    |\PP_2^c|_\infty+\sum_{j=3}^\mbs|\PP_j^c|_p+|\PP_{\mbs+1}^c|_2\leq C\|\trho_0^c\|_\mbs^2.
\end{aligned}
\end{equation}
\end{Lemma}
\begin{proof} By H\"older's inequality, it holds that $\PP_1^c=0$ and 
\begin{equation}\label{c4lem2-1}
\begin{aligned}
    |\PP_2^c|_\infty\leq &C|\D\trho_0^c|_\infty^2\leq C\|\trho_0^c\|_\mbs^2,\\
    |\PP_{\mbs+1}^c|_2\leq&  C|\D\trho_0^c|_\infty|\D^\mbs \trho_0^c|_2+C\sum_{\ell=2}^{\mbs-1}|\D^\ell \trho_0^c|_3|\D^{\mbs+1-\ell}\trho_0^c|_6\leq C\|\trho_0^c\|_\mbs^2.
\end{aligned}
\end{equation}
For integers $j\in [3,\mbs]$, notice that $\PP_j^c$ consists of terms of the following type:
\[
\D^\ell \trho_0^c\D^{j-\ell}\trho_0^c,\quad 1\leq \ell\leq j-1.
\]
On the one hand,  among the indices $\ell$ and $j-\ell$, there is at most one index that will exceed $\mbs-2$ if $\mbs\geq 5$, otherwise
\[
\ell+(j-\ell)>2\mbs-4\Longrightarrow j> 2\mbs-4,
\]
which contradicts $j\leq \mbs$ since $2\mbs-4> \mbs$. Hence at least one of the terms $\D^\ell\trho_0^c$ and $\D^{j-\ell}\trho_0^c$ is $L^\infty$ bounded. On the other hand, $\ell$ and $j-\ell$ are both less than $\mbs-1$, so that $\D^\ell\trho_0^c$ and $\D^{j-\ell}\trho_0^c$ both belong to $H^1$. These imply that for integers $\mbs\geq 5$,
\begin{equation}\label{c4lem2-2}
|\PP_j^c|_p\leq C\|\trho_0^c\|_\mbs^2,\quad 2\leq p\leq 6\quad \text{and}\quad 3\leq j\leq \mbs.
\end{equation}

It remains to study the case $\mbs=3$ and $\mbs=4$. For $\mbs=3$,
\begin{equation}\label{c4lem2-3}
|\PP_3^c|_p\leq C|\D\trho_0^c|_\infty|\D^2\trho_0^c|_p\leq C\delta_{3}^\mbs\|\trho_0^c\|_\mbs^2.
\end{equation}
For $\mbs=4$, it holds that
\begin{equation}\label{c4lem2-4}
\begin{aligned}
|\PP_3^c|_p\leq& C|\D\trho_0^c|_\infty|\D^2\trho_0^c|_p\leq C\delta_{4}^\mbs\|\trho_0^c\|_\mbs^2,\\
|\PP_4^c|_p\leq& C|\D\trho_0^c|_\infty|\D^3\trho_0^c|_p+C|\D^2\trho_0^c|_\infty|\D^2\trho_0^c|_p\leq C\delta_{4}^\mbs\|\trho_0^c\|_\mbs^2.\\
\end{aligned}
\end{equation}
Collecting \eqref{c4lem2-1}--\eqref{c4lem2-4} ends the proof. 
\end{proof}

\subsubsection{Establishing the estimate \eqref{s4-0}.}Applying $\nabla^m$ ($m\in[0,\mbs]$) to both sides of \eqref{linear'}$_1$ yields
\begin{equation}\label{linear-2}
\begin{aligned}
&\nabla^m U^{i}_t + \bigg(\trho_0^{\gamma-1}\nabla^m\Big(\frac{\bar\fb_i^k}{\bar\sJ^{\gamma}}\Big) \bigg)_{,k}-\Big((\trho_0^{\delta-1}+b\sigma \trho_0^{\gamma-1})\frac{\bar\fb_\ell^k \SS_{\bar\fb}(\nabla^m U)^i_{\ell}}{\bar\sJ^{\delta+1}}\Big)_{,k}\\
=&( \trho_0^{\delta-2} +\sigma \trho_0^{\gamma-2} )\frac{\trho_{0,k}\bar\fb_\ell^k \SS_{\bar\fb}(\nabla^m U)^i_{\ell}}{\bar\sJ^{\delta+1}}+ \bigg((\trho_0^{\delta-1}+b\sigma \trho_0^{\gamma-1}) \Big[\nabla^m,\frac{\bar\fb_\ell^k \SS_{\bar\fb}(\cdot)^i_{\ell}}{\bar\sJ^{\delta+1}}\Big](U)\bigg)_{,k} +R_{(m)}^i, 
\end{aligned}
\end{equation}
where $R_{(m)}=(R^1_{(m)},R^2_{(m)},R^3_{(m)})^\top$ with
\begin{align*}
R_{(m)}^i&=\Big([\nabla^m,\trho_0^{\delta-1}+b\sigma \trho_0^{\gamma-1}]\frac{\bar\fb_\ell^k \SS_{\bar\fb}(U)_{\ell}^i}{\bar\sJ^{\delta+1}}\Big)_{,k}+\Big[\nabla^m,(\trho_0^{\delta-2} +\sigma \trho_0^{\gamma-2})\frac{\trho_{0,k}\bar\fb_\ell^k \SS_{\bar\fb}(\cdot)^i_{\ell}}{\bar\sJ^{\delta+1}}\Big](U)\\
&\quad -\bigg([\nabla^m,\trho_0^{\gamma-1}]\Big(\frac{\bar\fb_i^k}{\bar\sJ^{\gamma}}\Big)\bigg)_{,k}+\nabla^m\Big(\frac{\trho_0^{\gamma-2}\trho_{0,k}\bar\fb_i^k}{\bar\sJ^{\gamma}}\Big) .
\end{align*}
Then, it follows from \eqref{39}--\eqref{useful3}, Lemmas \ref{lemma-useful} and \ref{sobolev-embedding}, H\"older's inequality and Young's inequality that 
\begin{align}
|R^i_{(0)}|_2&\leq C\|\trho_0^{\frac{\gamma-1}{2}}\|_\mbs^2 \leq C,\notag\\
|R^i_{(m)}|_2&\leq C\sum_{j=1}^m \sum_{\ell=0}^{m-j} \bigg||\nabla^{j+1} \trho_0^{2c}| \absf{\nabla^\ell\cM} |\nabla^{m-j-\ell+1} U|\bigg|_2\notag\\[-3pt]
&\quad + C\sum_{j=1}^m \sum_{\ell=0}^{m-j} \bigg||\nabla^{j} \trho_0^{2c}|\absf{\nabla^{\ell+1}\cM} |\nabla^{m-j-\ell+1} U|\bigg|_2\notag\\[-3pt]
&\quad + C\sum_{j=1}^m \sum_{\ell=0}^{m-j} \bigg||\nabla^{j} \trho_0^{2c}|\absf{\nabla^{\ell}\cM} |\nabla^{m-j-\ell+2} U|\bigg|_2\label{411}\\[-3pt]
&\quad + C\sum_{j=1}^m \sum_{\ell=0}^{j} \bigg||\nabla^{\ell+1} \trho_0^{2c}|\absf{\nabla^{j-\ell}\cM} |\nabla^{m-j+1} U|\bigg|_2\notag\\[-3pt]
&\quad+ C\sum_{j=1}^m  \Big(\Big||\nabla^{j+1} \trho_0^{\gamma-1}| \absf{\nabla^{m-j}\cM}\Big|_2+\Big||\nabla^{j} \trho_0^{\gamma-1}| \absf{\nabla^{m-j+1}\cM}\Big|_2\Big)\notag\\[-3pt]
&\quad +C\sum_{j=0}^m \Big||\nabla^{j+1} \trho_0^{\gamma-1}| \absf{\nabla^{m-j}\cM}\Big|_2
\leq\ C\sP(c_1)\normf{U}_\mbs,\quad\text{for}\,\,1\leq m\leq \mbs-1,\notag
\end{align}

\begin{equation}\label{412}
\begin{aligned}
\absB{\trho_0^c\Big[\nabla^m,\frac{\bar\fb_\ell^k \SS_{\bar\fb}(\cdot)^i_{\ell}}{\bar\sJ^{\delta+1}}\Big](U)}_2
\leq& C(1-\delta_m^{\mbs})\bigg(|\D^{\mbs-1}\cM|_2|\D U|_\infty+\sum_{j=1}^{\mbs-2}|\D^{j}\cM|_6|\D^{m-j+1}U|_3\bigg)\\
&+\delta_m^{\mbs}|\trho_0^c\D^\mbs\cM|_2|\D U|_\infty+\delta_m^\mbs\sum_{j=2}^{\mbs-1}|\trho_0^c \D^j\cM|_6|\D^{m-j+1}U|_3\\
&+\delta_m^\mbs|\trho_0^c\D\cM|_\infty|\D^\mbs U|_2\leq  C\sP(c_1)\|U\|_\mbs.
\end{aligned}
\end{equation}

Next, multiplying \eqref{linear-2} by $\nabla^m U^i$, integrating the resulting equality over $\BB_1$ and summing over $i$ for $1\leq i\leq 3$ yield
\begin{align}
&\frac{1}{2}\frac{\mathrm{d}}{\dt}|\nabla^m U|_2^2+ \int  ( \trho_0^{\delta-1} +b\sigma \trho_0^{\gamma-1} )\frac{|D_{\bar\fb}(\nabla^m U)|^2}{\bar\sJ^{\delta+1}}\,\dx\notag\\
=& \int ( \trho_0^{\delta-2} +\sigma \trho_0^{\gamma-2} )\frac{\trho_{0,k}\bar\fb_\ell^k \SS_{\bar\fb}(\nabla^m U)^i_{\ell}}{\bar\sJ^{\delta+1}} \nabla^m U^i\,\dx\\
&- \int  (\trho_0^{\delta-1}+b\sigma \trho_0^{\gamma-1}) \Big[\nabla^m,\frac{\bar\fb_\ell^k \SS_{\bar\fb}(\cdot)^i_{\ell}}{\bar\sJ^{\delta+1}}\Big](U) \nabla^m U^i_{,k}\,\dx\notag\\
&+ \int \trho_0^{\gamma-1}\nabla^m\Big(\frac{\bar\fb_i^k}{\bar\sJ^\gamma}\Big) \nabla^mU^i_{,k}\,\dx+ \int R_{(m)}^i \nabla^m U^i \,\dx.\notag
\end{align}

Then according to the calculations of $G_1$ in \eqref{G1-G2}, \eqref{39}--\eqref{useful3}, \eqref{411}--\eqref{412}, Lemma \ref{lemma-useful}, H\"older's inequality and Young's inequality, one has
\begin{align}
&\frac{\mathrm{d}}{\dt}|\nabla^m U|_2^2+ \absf{\trho_0^c \nabla^{m+1} U}_2^2 \notag\\
\leq &C(\sigma)\absf{\trho_0^c\nabla^{m+1} U}_2\absf{\nabla^m U}_2+C(\sigma) \absB{\trho_0^c\Big[\nabla^m,\frac{\bar\fb_\ell^k \SS_{\bar\fb}(\cdot)^i_{\ell}}{\bar\sJ^{\delta+1}}\Big](U)}_2 \absf{\trho_0^c\nabla^{m+1}U}_2\label{414-0}\\
&+C(\sigma) \absf{\trho_0^c\nabla^{m}\cM}_2 \absf{\trho_0^c\nabla^{m+1} U}_2+(1-\delta_m^{\mbs})\absf{R_{(m)}}_2\absf{\nabla^m U}_2+\underline{\delta_m^{\mbs}\int R_{(\mbs)}^i\D^\mbs U^i\rmdx}_{:=G_8}\notag\\
\leq& \frac{1}{8}\absf{\trho_0^c\nabla^{m+1} U}_2^2+ C(\sigma)\sP(c_1)(\normf{U}_\mbs^2+1)+G_8.\notag
\end{align}

It remains to estimate $G_8$. One has
\begin{align*}
G_8=&\sum_{r=1}^3\sum_{j=1}^\mbs \sum_{\ell=0}^{\mbs-j}G_{8,r}^{j,\ell}+\frac{1}{\delta-1}\sum_{j=1}^\mbs \sum_{\ell=0}^{j}G_{8,4}^{j,\ell} \notag+ \sum_{r=5}^6\sum_{j=1}^\mbs G_{8,r}^{j}+\frac{1}{\gamma-1}\sum_{j=0}^sG_{8,7}^{j},\notag
\end{align*}
where
\begin{align*}
    G_{8,1}^{j,\ell}:=&\int \D^{j}(\trho_0^{\delta-1}+b\sigma\trho_0^{\gamma-1})_{,k}\D^\ell(\bar{\fb}_q^k\sJ^{-1-\delta}\SS_{\bar\fb}(\cdot)_q^i)(\D^{\mbs-j-\ell}U)\D^{\mbs}U^i\rmdx,\\
G_{8,2}^{j,\ell}:=&\int \D^{j}(\trho_0^{\delta-1}+b\sigma\trho_0^{\gamma-1})\D^{\ell}(\bar{\fb}_q^k\sJ^{-1-\delta}\SS_{\bar\fb}(\cdot)_q^i)_{,k}(\D^{\mbs-j-\ell}U)\D^{\mbs}U^i\rmdx,\\[-3pt]
G_{8,3}^{j,\ell}:=&\int \D^{j}(\trho_0^{\delta-1}+b\sigma\trho_0^{\gamma-1})\D^\ell(\bar{\fb}_q^k\sJ^{-1-\delta}\SS_{\bar\fb}(\cdot)_q^i)(\D^{\mbs-j-\ell}U_{,k})\D^{\mbs}U^i\rmdx,\\[-3pt]
G_{8,4}^{j,\ell}:=&\int \D^{j}(\trho_0^{\delta-1}+b\sigma\trho_0^{\gamma-1})_{,k}\D^{j-\ell}(\bar{\fb}_q^k\sJ^{-1-\delta}\SS_{\bar\fb}(\cdot)_q^i)(\D^{\mbs-j}U)\D^{\mbs}U^i\rmdx, \notag\\[-3pt]
G_{8,5}^{j}:=&\int \D^j(\trho_0^{\gamma-1})_{,k}\D^{\mbs-j}(\bar\fb_i^k\bar\sJ^{-\gamma})\D^{\mbs}U^i\rmdx,\\
G_{8,6}^{j}:=&\int \D^j(\trho_0^{\gamma-1})\D^{\mbs-j}(\bar\fb_i^k\bar\sJ^{-\gamma})_{,k}\D^{\mbs}U^i\rmdx,\\[-3pt]
G_{8,7}^{j}:=&\int \D^j(\trho_0^{\gamma-1})_{,k}\D^{\mbs-j}(\bar\fb_i^k\bar\sJ^{-\gamma})\D^{\mbs}U^i\rmdx.\notag
\end{align*}
While the precise structure of this summand is not very important, rather the derivative count is the focus. Hence one concludes that the integrands in  $\{G_{8,q}^{j,\ell}\}_{q=1}^4$ and $\{G_{8,q}^j\}_{q=5}^7$ have the form of
\begin{align*}
    G_{8,r}^{j,\ell}:&G_{8,r,I}^{j,\ell}+G_{8,r,II}^{j,\ell},\quad 1\leq r\leq 4,\\
       G_{8,5}^j:& \underline{\trho_0^c\D^{j+1}\trho_0^c\D^{\mbs-j}\cM\D^\mbs U}_{:=G_{8,5,I}^j}+\underline{\PP_{j+1}^c\D^{\mbs-j}\cM\D^\mbs U}_{:=G_{8,5,II}^j},\\
        G_{8,6}^j:& \underline{\trho_0^c\D^{j}\trho_0^c\D^{\mbs-j+1}\cM\D^\mbs U}_{:=G_{8,6,I}^j}+\underline{\PP_{j}^c\D^{\mbs-j+1}\cM\D^\mbs U}_{:=G_{8,6,II}^j},\\
        G_{8,7}^j:& \underline{\trho_0^c\D^{j+1}\trho_0^c\D^{\mbs-j}\cM\D^\mbs U}_{:=G_{8,7,I}^j}+\underline{\PP_{j+1}^c\D^{\mbs-j}\cM\D^\mbs U}_{:=G_{8,7,II}^j},
\end{align*}
where
\begin{align*}
G_{8,1,I}^{j,\ell}&:=\trho_0^c\D^{j+1}\trho_0^c\D^\ell \cM\D^{\mbs-j-\ell+1}U\D^\mbs U,\ \
G_{8,1,II}^{j,\ell}:=\PP_{j+1}^c \D^\ell \cM\D^{\mbs-j-\ell+1}U\D^\mbs U,\\
G_{8,2,I}^{j,\ell}&:=\trho_0^c\D^{j}\trho_0^c\D^{\ell+1} \cM\D^{\mbs-j-\ell+1}U\D^\mbs U,\ \ 
G_{8,2,II}^{j,\ell}:=\PP_{j}^c \D^{\ell+1} \cM\D^{\mbs-j-\ell+1}U\D^\mbs U,\\
G_{8,3,I}^{j,\ell}&:=\trho_0^c\D^{j}\trho_0^c\D^\ell \cM\D^{\mbs-j-\ell+2}U\D^\mbs U,\ \ 
G_{8,3,II}^{j,\ell}:=\PP_{j}^c \D^\ell \cM\D^{\mbs-j-\ell+2}U\D^\mbs U,\\
G_{8,4,I}^{j,\ell}&:=\trho_0^c\D^{\ell+1}\trho_0^c\D^{j-\ell} \cM\D^{\mbs-j+1}U\D^\mbs U,\ \
G_{8,4,II}^{j,\ell}:=\PP_{\ell+1}^c \D^{j-\ell} \cM\D^{\mbs-j+1}U\D^\mbs U.
\end{align*}

\noindent \underline{\bf Step 1: Estimates for $\{G_{8,q,I}^{j,\ell}\}_{q=1}^4$.} We claim that for integers $j,\ell$ satisfying
\begin{equation}\label{index-c4}
1\leq j\leq \mbs+1,\quad 0\leq \ell\leq \mbs,\quad j+\ell\leq \mbs+1,
\end{equation}
it holds that for any $\omega\in(0,1)$,
    \begin{equation}\label{est-c4-1}
    \begin{aligned}
        \KK_{j,\ell}&:=\int \trho_0^c\D^{j}\trho_0^c\D^\ell\cM\D^{\mbs-j-\ell+2}U\D^\mbs U\rmdx
        \leq \omega|\trho_0^c\D^{\mbs+1}U|_2^2+C(\omega)\sP(c_1)\|U\|_\mbs^2.
    \end{aligned}
    \end{equation}

 We will prove \eqref{est-c4-1} in several cases as follows.

\noindent{\underline{\bf Case 1: $\ell=0$.}} In this case,
\begin{align}\label{c4lem3}
\KK_{j,0}=&\int \trho_0^c \D^j\trho_0^c \cM\D^{\mbs-j+2}U\D^\mbs U\rmdx.
\end{align}
We will prove by induction on $j$. For the base case $j=1$, it follows from H\"older's inequality that
\begin{equation}\label{l0j1}
\begin{aligned}
|\KK_{1,0}|&\leq C|\trho_0^c\D^{\mbs+1}U|_2|\D\trho_0^c|_\infty|\cM|_\infty|\D^\mbs U|_2
\leq \omega|\trho_0^c\D^{\mbs+1}U|_2^2+C(\omega)\sP(c_1)\|U\|_\mbs^2.
\end{aligned}
\end{equation}
Now suppose \eqref{est-c4-1} holds for $j=k$ and $\ell=0$ with $1\leq k\leq \mbs$. Then for the case $j=k+1$,
\begin{equation}
\begin{aligned}\label{l0jmid_to_s+1}
\KK_{k+1,0}=&\int \trho_0^c \D^{k+1}\trho_0^c \cM\D^{\mbs-k+1}U\D^\mbs U\rmdx\\
=&-\int\D(\trho_0^c\cM) \D^{k}\trho_0^c \D^{\mbs-k+1}U\D^\mbs U\rmdx-\int\trho_0^c \D^{k}\trho_0^c \cM\D^{\mbs-k+2}U\D^\mbs U\rmdx\\
&- \int\trho_0^c \D^{k}\trho_0^c \cM\D^{\mbs-k+1}U\D^{\mbs+1} U\rmdx:= \sum_{i=1}^3\bar{\KK}_i^k,
\end{aligned}
\end{equation}
which, along with H\"older's inequality and Young's inequality, yields that
\begin{align*}
|\bar{\KK}_1^k|\leq &C|\D(\trho_0^c\cM)|_\infty(\delta_{1}^k|\D\trho_0^c|_\infty|\D^{\mbs}U|_2^2+\delta_{\mbs}^k|\D^\mbs\trho_0^c|_2|\D U|_\infty|\D^\mbs U|_2)\\
&+C|\D(\trho_0^c\cM)|_\infty(1-\delta_{1}^k-\delta_{\mbs}^k)|\D^k\trho_0^c|_6|\D^{\mbs-k+1}U|_3|\D^\mbs U|_2)\leq C\sP(c_1)\|U\|_\mbs^2,\\
|\bar{\KK}_3^k|\leq& C|\trho_0^c\D^{\mbs+1}U|_2|\cM|_\infty(\delta_{1}^k|\D\trho_0^c|_\infty|\D^{\mbs}U|_2+\delta_{\mbs}^k|\D^\mbs\trho_0^c|_2|\D U|_\infty)\\
&+C(1-\delta_{1}^k-\delta_{\mbs}^k)|\trho_0^c\D^{\mbs+1}U|_2|\cM|_\infty|\D^k\trho_0^c|_3|\D^{\mbs-k+1}U|_6\\
\leq& \omega|\trho_0^c\D^{\mbs+1}U|_2^2+C(\omega)\sP(c_1)\|U\|_\mbs^2,
\end{align*}
substituting which into \eqref{l0jmid_to_s+1} and noticing that $\bar{\KK}_2^k$ is exactly of the form $\KK_{k,0}$, one has proved \eqref{est-c4-1} for $1\leq j\leq \mbs+1$ and $\ell=0$. 

\noindent{\underline{\bf Case 2: $\ell=\mbs$.}} In this case, $j=1$. Hence it follows from H\"older's inequality and Young's inequality that
\begin{equation}\label{lsj1}
|\KK_{1,\mbs}|\leq C|\D\trho_0^c\D U|_\infty |\trho_0^c\D^\mbs \cM|_2|\D^\mbs U|_2\leq C(\omega)\sP(c_1)\|U\|_\mbs^2.
\end{equation}

\noindent{\underline{\bf Case 3: $\ell=\mbs-1$.}} In this case, $j=1$ or $j=2$. Hence
\begin{align}\label{ls-1j12-0}
\KK_{j,\mbs-1}=&\int \trho_0^c\D^j\trho_0^c\D^{\mbs-1}\cM\D^{3-j} U\D^\mbs U\rmdx\notag\\
=&-\int \D^{\mbs-2}\cM\D\trho_0^c\D^j\trho_0^c\D^{3-j}U\D^\mbs U\rmdx-\int \D^{\mbs-2}\cM\trho_0^c\D^{j+1}\trho_0^c\D^{3-j}U\D^\mbs U\rmdx\\
&-\int \D^{\mbs-2}\cM\trho_0^c\D^j\trho_0^c\D^{4-j}U\D^\mbs U\rmdx-\int \D^{\mbs-2}\cM\trho_0^c\D^j\trho_0^c\D^{3-j}U\D^{\mbs+1} U\rmdx:=\sum_{i=4}^7\bar\KK_j^i,\notag
\end{align}
which, along with H\"older's inequality and Young's inequality, yields that
\begin{align*}
\bar\KK_j^4\leq & C|\D^{\mbs-2}\cM|_6|\D^\mbs U|_2|\D\trho_0^c|_\infty|\D^{j}\trho_0^c|_6|\D^{3-j} U|_6\leq C\sP(c_1)\|U\|_\mbs^2,\notag\\
\bar\KK_j^5\leq &C\delta_{3}^\mbs|\D^3 U|_2|\D\cM\trho_0^c|_\infty(\delta_{j}^1|\D^2\trho_0^c|_6|\D^2 U|_3+\delta_{j}^2|\D^3\trho_0^c|_2|\D U|_\infty)\\
&+C(1-\delta_{3}^\mbs)|\trho_0^c|_\infty|\D^{\mbs-2}\cM|_6|\D^\mbs U|_2|\D^{j+1}\trho_0^c|_6|\D^{3-j}U|_6\leq C\sP(c_1)\|U\|_\mbs^2,\\
\bar\KK_j^6\leq&C\delta_{3}^\mbs|\trho_0^c\D\cM|_\infty|\D^3 U|_2(\delta_{j}^1|\D\trho_0^c|_\infty|\D^3 U|_2+\delta_{j}^2|\D^2\trho_0|_6|\D^2 U|_3)\notag\\
&+C(1-\delta_{3}^\mbs)|\D^{\mbs-2}\cM|_6|\trho_0^c|_\infty|\D^j\trho_0^c|_6|\D^{4-j} U|_6|\D^\mbs U|_2\leq C\sP(c_1)\|U\|_\mbs^2,\\
\bar\KK_j^7\leq &C|\trho_0^c\D^{\mbs+1} U|_2|\D^{\mbs-2}\cM|_6|\D^{3-j} U|_6|\D^j\trho_0^c|_6\leq \omega|\trho_0^c\D^{\mbs+1}U|_2^2+C(\omega)\sP(c_1)\|U\|_\mbs^2.\notag
\end{align*}
Substituting the above into \eqref{ls-1j12-0} yields 
\begin{equation}\label{ls-1j12}
    |\KK_{j,\mbs-1}|\leq \omega|\trho_0^c\D^{\mbs+1}U|_2^2+C(\omega)\sP(c_1)\|U\|_\mbs^2,\quad \text{for\,\,}j=1,2.
\end{equation}

\noindent\underline{\bf Case 4: $1\leq\ell\leq\mbs-2$.} In this case, $1\leq j\leq \mbs$. We will prove by induction on $j$. First, when $j=1$, one obtains from H\"older's inequality that 
\begin{align*}
\KK_{1,\ell}=& \int \trho_0^c\D\trho_0^c \D^\ell\cM \D^{\mbs-\ell+1}U\D^\mbs U\rmd x\\
=& \delta_{\ell}^1\int \trho_0^c\D\trho_0^c \D^\ell\cM \D^{\mbs-\ell+1}U\D^\mbs U\rmd x+(1-\delta_{\ell}^1)\int\trho_0^c\D\trho_0^c \D^{\ell}\cM \D^{\mbs-\ell+1}U\D^\mbs U\rmdx\\
\leq& C\delta_{\ell}^1|\trho_0^c\D\trho_0^c\D\cM|_\infty|\D^\mbs U|_2^2+C(1-\delta_{\ell}^1)|\trho_0^c\D\trho_0^c|_\infty|\D^\ell \cM|_6|\D^{\mbs-\ell+1}U|_3|\D^\mbs U|_2\leq C\sP(c_1)\|U\|_\mbs^2.
\end{align*}
Now suppose that \eqref{est-c4-1} holds for $j=k$ with the integer $1\leq k\leq \mbs-1$ and all $\ell$ within the reasonable range, we want to prove that \eqref{est-c4-1} also holds for $j=k+1$. Indeed, one has
\begin{align}\label{s4-mid-1}
    \KK_{k+1,\ell}=&\int \trho_0^c\D^{k+1}\trho_0^c\D^\ell \cM \D^{\mbs-k-\ell+1}U\D^\mbs U\rmdx\notag\\
    =&-\int\D\trho_0^c\D^k\trho_0^c\D^\ell\cM\D^{\mbs-k-\ell+1}U\D^\mbs U\rmdx-\int\trho_0^c\D^k\trho_0^c\D^{\ell+1}\cM\D^{\mbs-k-\ell+1}U\D^\mbs U\rmdx\notag\\
    &-\int\trho_0^c\D^k\trho_0^c\D^{\ell}\cM\D^{\mbs-k-\ell+2}U\D^\mbs U\rmdx\\
    &-\int\trho_0^c\D^k\trho_0^c\D^{\ell}\cM\D^{\mbs-k-\ell+1}U\D^{\mbs+1} U\rmdx:=\sum_{i=8}^{11}\bar{\KK}_{k,\ell}^{i},\notag
\end{align}
which, along with H\"older's inequality and Young's inequality, implies that
\begin{equation}
\begin{aligned}\label{s4-mid-2}
    \bar{\KK}_{k,\ell}^8\leq& C|\D\trho_0^c|_\infty|\D^k\trho_0^c|_6|\D^\ell\cM|_6|\D^{\mbs-k-\ell+1}U|_6|\D^\mbs U|_2\leq C\sP(c_1)\|U\|_\mbs^2,\\
    \bar{\KK}_{k,\ell}^{11}\leq& C|\trho_0^c\D^{\mbs+1}U|_2|\D^k\trho_0^c|_6|\D^\ell \cM|_6|\D^{\mbs-k-\ell+1}U|_6\leq \omega|\trho_0^c\D^{\mbs+1}U|_2^2+C(\omega)\sP(c_1)\|U\|_\mbs^2.
\end{aligned}
\end{equation}
In $\bar\KK_{k,\ell}^9$, we set $\ell'=\ell+1$ such that $2\leq \ell'\leq \mbs-1$, then 
\[
\bar\KK_{k,\ell}^9=\int\trho_0^c \D^k\trho_0^c \D^{\ell'}\cM\D^{\mbs-k-\ell'+2}U\D^\mbs U\rmdx.
\]
Then $\bar\KK_{k,\ell}^9$ is of the form $\KK_{k,\ell'}$ for $2\leq\ell'\leq \mbs-2$ (of course there are no such terms if $\mbs=3$) and of the form $\KK_{k,\mbs-1}$ for $\ell'=\mbs-1$, which have already been studied in {\bf Case 3}. The term $\bar{\KK}_{k,\ell}^{10}$ is exactly of the form $\KK_{k,\ell}$. Thus one concludes that \eqref{est-c4-1} holds for all $1\leq j\leq \mbs$ and $1\leq \ell\leq \mbs-2$ such that $j+\ell\leq \mbs+1$.  

Notice that $\{G_{8,q,I}^{j,\ell}\}_{q=1}^4$ have the form of $\KK_{j,\ell}$ in \eqref{est-c4-1}, one has
\begin{equation}\label{s4-est-1}
\begin{aligned}
     &\sum_{j=1}^\mbs\int \Big(\sum_{q=1}^3\sum_{\ell=0}^{\mbs-j}G_{8,q,I}^{j,\ell}+\frac{1}{\delta-1}\sum_{\ell=0}^{j}G_{8,4,I}^{j,\ell} \Big)\rmdx\\ 
    \leq&\ C\omega |\trho_0^c\D^{\mbs+1} U|_2^2+C(\omega)\sP(c_1)(1+\|U\|_\mbs^2).
\end{aligned}
\end{equation}

\noindent\underline{\bf Step 2: Estimates for $\{G_{8,q,I}^j\}_{q=5}^7$.} We claim that for integer $1\leq j\leq \mbs+1$ and any $\omega\in(0,1)$, it holds that
    \begin{equation}\label{est-c4-3}
        \begin{aligned}
        \HH_{j}&:=\int \trho_0^c\D^{j}\trho_0^c\D^{\mbs+1-j}\cM\D^\mbs U\rmdx
        \leq \omega|\trho_0^c\D^{\mbs+1}U|_2^2+C(\omega)\sP(c_1)(1+\|U\|_\mbs^2).
    \end{aligned}
    \end{equation}    

We prove \eqref{est-c4-3} by induction. For $j=1$, 
\[
|\HH_1|\leq C|\D\trho_0^c|_\infty|\trho_0^c\D^\mbs\cM|_2|\D^\mbs U|_2\leq C(\omega)\sP(c_1)(1+\|U\|_\mbs^2).
\]
Now suppose that \eqref{est-c4-3} holds for $j=k$ with $1\leq k\leq \mbs$, we want to prove that \eqref{est-c4-3} also holds for $j=k+1$. Indeed, 
\begin{align}\label{c4lem3-mid-1}
\HH_{k+1}=&\ \int \trho_0^c\D^{k+1}\trho_0^c\D^{\mbs-k}\cM\D^\mbs U\rmdx\notag\\
=&-\int \D \trho_0^c\D^{k}\trho_0^c\D^{\mbs-k}\cM\D^\mbs U\rmdx-\int \trho_0^c\D^{k}\trho_0^c\D^{\mbs-k+1}\cM\D^\mbs U\rmdx\\
&-\int \trho_0^c\D^{k}\trho_0^c\D^{\mbs-k}\cM\D^{\mbs+1} U\rmdx:=\sum_{i=1}^3\bar{\HH}_k^i,\notag
\end{align}
in which
\begin{align*}
    |\bar{\HH}_k^1|\leq& C|\D\trho_0^c|_\infty|\D^\mbs U|_2(\delta_{k}^\mbs|\D^\mbs\trho_0^c|_2|\cM|_\infty+(1-\delta_{k}^\mbs-\delta_{k}^1)|\D^k\trho_0^c|_6|\D^{\mbs-k}\cM|_3)\\
    &+C\delta_{k}^1|\D\trho_0^c|_\infty^2|\D^{\mbs-1}\cM|_2|\D^\mbs U|_2\leq  C\sP(c_1)(1+\|U\|_\mbs^2),\\
    |\bar{\HH}_k^3|\leq& C|\trho_0^c\D^{\mbs+1}U|_2(\delta_{k}^\mbs|\D^\mbs \trho_0^k|_2|\cM|_\infty+(1-\delta_{k}^1-\delta_{k}^\mbs)|\D^k\trho_0^c|_6|\D^{\mbs-k}|_3)\\
    &+C\delta_{k}^1|\trho_0^c\D^{\mbs+1}U|_2|\D\trho_0|_\infty|\D^{\mbs-1}\cM|_2\leq \omega|\trho_0^c\D^{\mbs+1}U|_2^2+C(\omega)\sP(c_1).
\end{align*}
Since $\bar\HH_k^2$ has the same form as $\HH_k$, substituting the above into \eqref{c4lem3-mid-1} yields that \eqref{est-c4-3} holds for $j=k+1$ and thus the proof of \eqref{est-c4-3} is completed.

One can check that $\{G_{8,q,I}^j\}_{q=5}^7$ have the form of $\HH_{j}$ defined in \eqref{est-c4-3}. Hence one obtains that
\begin{equation}\label{s4-est-2}
\begin{aligned}
&\int \Big(\sum_{j=1}^\mbs\sum_{q=5}^6 G_{8,q,I}^{j}+\frac{1}{\gamma-1}\sum_{j=0}^\mbs G_{8,7,I}^j\Big)\rmdx
\leq C\omega |\trho_0^c\D^{\mbs+1} U|_2^2+C(\omega)\sP(c_1)(1+\|U\|_\mbs^2).
\end{aligned}
\end{equation}

\noindent\underline{\bf Step 3: Estimates for $\{G_{8,q,II}^{j,\ell}\}_{q=1}^4$.} We claim that if indices $(j,\ell)$ satisfy \eqref{index-c4}, then 
\begin{equation}\label{s4-claim1}
    \EE_{j,\ell}:=\int \PP_j^c\D^\ell\cM\D^{\mbs-j-\ell+2}U\D^\mbs U\rmd x\leq C\sP(c_1)\|U\|_\mbs^2.
\end{equation}
Indeed, one obtains from Lemmas \ref{c4-lem2} and \ref{sobolev-embedding}, H\"older's inequality and Young's inequality that
\begin{align*}
\EE_{2,\ell}\leq &\ C\delta_{\ell}^0|\PP_2^c\cM|_\infty|\D^\mbs U|_2^2+C\delta_{\ell}^{\mbs-1}|\PP_2^c\D U|_\infty|\D^{\mbs-1}\cM|_2|\D^\mbs U|_2\\
&\quad\quad \ \ +C(1-\delta_{\ell}^0-\delta_{\ell}^{\mbs-1})|\PP_2^c|_\infty|\D^\ell \cM|_6|\D^{\mbs-\ell}U|_3|\D^\mbs U|_2\leq  C\sP(c_1)\|U\|_\mbs^2,\\
\EE_{j,\ell}\leq &\ C|\PP_j^c|_6|\D^\ell\cM|_6|\D^{\mbs-j-\ell+2} U|_6|\D^\mbs U|_2\leq C\sP(c_1)\|U\|_\mbs^2\quad\text{for}\,\,3\leq j\leq \mbs,\\
\EE_{\mbs+1,0}\leq &\  C|\PP_{\mbs+1}^c|_2|\cM\D U|_\infty|\D^\mbs U|_2\leq C\sP(c_1)\|U\|_\mbs^2,
\end{align*}
which proves \eqref{s4-claim1}. Since $\{G_{8,q,II}^{j,\ell}\}_{q=1}^4$ are all of the form $\EE_{j,\ell}$, one gets
\begin{equation}\label{s4-est-3}
   \sum_{j=1}^\mbs\int \Big(\sum_{\ell=0}^{\mbs-j}\sum_{q=1}^3 G_{8,q,II}^{j,\ell}+\frac{1}{\delta-1}\sum_{\ell=0}^j  G_{8,4,II}^{j,\ell}\Big)\rmdx\leq C\sP(c_1)\|U\|_\mbs^2. 
\end{equation}

\noindent \underline{\bf Step 4: Estimates for $\{G_{8,q,II}^j\}_{q=5}^7$.}  We also claim that for $1\leq j\leq \mbs+1$,
\begin{equation}\label{s4-claim2}
    \FF_{j,\ell}:=\int \PP_j^c\D^{\mbs-j+1}\cM\D^\mbs U\rmd x\leq C\sP(c_1)(1+\|U\|_\mbs^2).
\end{equation}
Indeed, one obtains from Lemma \ref{c4-lem2}, H\"older's inequality and Young's inequality that
\begin{align*}
    \FF_{2,\ell}\leq& C|\PP_2^c|_\infty|\D^{\mbs-1} \cM|_2|\D^{\mbs} U|_2\leq C\sP(c_1)(1+\|U\|_\mbs^2),\\
    \FF_{j,\ell}\leq& C|\PP_j^c|_6|\D^{\mbs-j+1} \cM|_3|\D^\mbs U|_2\leq C\sP(c_1)(1+\|U\|_\mbs^2)\quad\text{for}\,\,3\leq j\leq \mbs,\\
    \FF_{\mbs+1,0}\leq & C|\PP_{\mbs+1}^c|_2|\cM|_\infty|\D^\mbs U|_2\leq C\sP(c_1)(1+\|U\|_\mbs^2),
\end{align*}
which proves  \eqref{s4-claim2}. Since $\{G_{8,q,II}^{j,\ell}\}_{q=5}^7$ are all of the form $\FF_{j,\ell}$, one has 
\begin{equation}\label{s4-est-4}
   \int \Big(\sum_{j=1}^\mbs\sum_{q=5}^6 G_{8,q,II}^{j,\ell}+\frac{1}{\gamma-1}\sum_{j=0}^\mbs G_{8,7,II}^{j,\ell}\Big)\rmdx\leq C\sP(c_1)(1+\|U\|_\mbs^2). 
\end{equation}

Collecting estimates \eqref{s4-est-1}, \eqref{s4-est-2}, \eqref{s4-est-3} and \eqref{s4-est-4}, one obtains that 
\begin{equation}\label{G8000}
    |G_8|\leq C\omega\absf{\trho_0^c\nabla^{m+1} U}_2^2+ C(\sigma, \omega)\sP(c_1)(\normf{U}_\mbs^2+1).
\end{equation}
Substituting \eqref{G8000} into \eqref{414-0}, choosing $\omega<\frac{1}{8C}$, and summing the resulting estimate over $m$ for $0\leq m\leq \mbs$ yield that
\begin{equation*}
\frac{\mathrm{d}}{\dt}\normf{U}_\mbs^2+ \frac{1}{2}\sum_{m=0}^\mbs\absf{\trho_0^c \nabla^{m+1}U}_2^2\leq C(\sigma)\sP(c_1)(\normf{U}_\mbs^2+1),  
\end{equation*}
which, along with Gr\"onwall's inequality, gives 
\begin{equation}\label{s4-fin-1} 
\begin{aligned}
&\normf{U(t)}_\mbs^2+ \sum_{m=0}^\mbs\int_0^t\absf{\trho_0^c \nabla^{m+1}U}_2^2
\leq e^{C(\sigma)\sP(c_1)t}(\normf{U_0}_\mbs^2+C(\sigma)\sP(c_1)t)\leq C(\sigma)c_0^2 
\end{aligned}
\end{equation}
provided $0\leq t\leq T_1:=(1+C(\sigma)\sP(c_1))^{-1}$. 

This completes the proof of \eqref{s4-0}. \hfill $\square$

\subsection{Uniform estimates of $(\sJ,\sB,\nabla\eta)$}
First, integrating $\eqref{linear'}_2$ over $[0,t]$ and then taking $(\sB_0)_{k}^j\partial_j$ of the resulting equality give
\begin{equation*}
(\sB_0)_{k}^j \eta^i_{,j} (t,x)= \delta_{k}^i+ \int_0^t (\sB_0)_{k}^j U^i_{,j}(s,x)\,\ds,
\end{equation*}
which, along with \eqref{39} and Lemmas \ref{sobolev-embedding} and \ref{detA-detB}, leads to
\begin{align*}
&\abs{\sJ_0^{-1}\!\sJ(t)\! -\!1}_\infty\!\leq\! C\!\sum_{j=1}^3\Big(\absf{\sB_0}_\infty\!\int_0^t\! \absf{\nabla U}_\infty\ds\Big)^j\! \leq \!C(\sigma)\sum_{j=1}^3 t^jc_0^j\leq \frac{1}{20},\notag\\
&\absf{\sB_0\cdot\nabla \eta(t)-\II_3}_\infty\leq \absf{\sB_0}_\infty \int_0^t \absf{\nabla U}_\infty\,\ds\leq C(\sigma)t c_0\leq \frac{1}{20},
\end{align*}
for all $0\leq t\leq T_2:=\min\{T_1,(1+50C(\sigma)c_0)^{-1}\}$.

Next, for the estimate of $\sB$, one gets from the above that $|\nabla\eta|_\infty\leq C$ for some constant $C>0$ depending only $(C(\sigma),\eta_0)$, then
\begin{equation}\label{s4-fin-3}
\begin{aligned}
\absf{\sB(t)\cdot\nabla\eta_0}_\infty&=\big|\big(\II_3-(\II_3-\sB_0\cdot\nabla\eta)\big)^{-1}\big|_\infty
\leq   \sum_{j=0}^\infty  \big|(\II_3-\sB_0\cdot\nabla \eta)^j\big|_\infty \leq \frac{10}{9}.
\end{aligned}
\end{equation}
Here, one has used the following identity for matrix $\cA$: 
\begin{equation*}
(\II_3-\cA)^{-1}=\sum_{j=0}^\infty \cA^j \quad (\cA^j:=\underbrace{\cA\cdot\cA\cdot\ldots\cdot \cA}_{\text{$j$-times}}) 
\end{equation*}
holds for $|\cA|_\infty<1$ in the sense of the Euclidean norm $|\cdot|$ of matrices.

\subsection{Choosing $(c_1,T_*)$}
Now, based on \eqref{s4-fin-1}--\eqref{s4-fin-3}, one can set
\begin{equation}\label{define-c_1-T_*}
c_1=\sqrt{C(\sigma)}c_0,\quad T_*=\min\{(1+C(\sigma)\sP(c_1))^{-1},(1+50C(\sigma)c_0)^{-1}\}
\end{equation}  
to obtain the uniform estimates
\begin{equation} 
\begin{aligned}
&\normf{U(t)}_\mbs^2+ \sum_{m=0}^\mbs\int_0^t\absf{\trho_0^c \nabla^{m+1}U}_2^2\rmd s \leq  c_1^2, \\
&\abs{\sJ_0^{-1}\!\sJ(t) -1}_\infty\!+\!\absf{\sB_0\cdot\nabla \eta(t)-\II_3}_\infty\leq \frac{1}{10}, \ 
\absf{\sB(t)\cdot\nabla\eta_0}_\infty\leq \frac{10}{9}.
\end{aligned}
\end{equation}
 
\section{Local existence to the nonlinear problems with artificial viscosity}\label{section5}
This section aims to show the following theorem.
\begin{Theorem}\label{existence-sigma}
Suppose that \eqref{con-1} and $(C_1)$ $($or $(C_2))$ hold. Then for any $0<\sigma<1$, there exists a time $T^*>0$ depending  on $(\eta_0,U_0,\alpha,\beta,\delta,\gamma,\sigma,\mbs)$, such that the nonlinear  problem \eqref{nonlinear-5} admits a unique classical solution $U$ in $[0, T^*] \times\BB_1$ satisfying
\begin{equation}\label{U-sigma}
\begin{aligned}
&(\eta,U)\in\ C([0,T^*];H^{\mbs'})\cap L^\infty([0,T^*];H^\mbs)\,\,\text{for}\,\,\,\mbs'\in[0,\mbs),\ \ \trho_0^c\nabla^{\mbs+1} U\in\ L^2([0,T^*];L^2),
\end{aligned}
\end{equation}
where $c$ is defined as in \eqref{given-flow-map}, and for all $0\leq t\leq T^*$,
\begin{equation}\label{J-sigma-uniform-}
\absf{\sJ_0^{-1}\sJ(t)-1}_\infty+\absf{\sB_0 \cdot\nabla\eta(t)-\II_3}_\infty\leq \frac{1}{10},\quad \absf{\sB(t)\cdot\nabla\eta_0}_\infty\leq \frac{10}{9}.
\end{equation}
\end{Theorem}

\begin{proof}
The proof is based on the classical iteration scheme and the existence results for the linear problem \eqref{linear} obtained in \S \ref{section3}--\S\ref{section4}. 

\underline{\textbf{Step 1: Construction of the iterative sequence.}} Let $c_0$  be defined as in \eqref{s4-c0}. Consider the following problem
\begin{equation}\label{para-5}
\begin{cases}
    X_t= \dive(\trho_0^{2c} \nabla X)&\text{in}\,\,\,(0,T]\times \BB_1,\\
    X|_{t=0}=U_0&\text{on}\,\,\,\BB_1.
\end{cases}
\end{equation}
Noting that, compared with the linear problem \eqref{linear} in \S \ref{section3}, the structure of \eqref{para-5} is much easier, which means that one can obtain the following unique classical solution $U^{(0)}$ to the problem \eqref{para-5} via the same Galerkin method presented in \S \ref{section3} such that
\begin{equation}\label{eq5.1}
\begin{aligned}
&U^{(0)}\in C([0,T]; H^\mbs)\cap L^\infty([0,T^*];H^{\mbs'})\,\,\,\text{for}\,\,\,\mbs'\in[0,\mbs),\ \ \trho_0^c\D^{\mbs+1} U^{(0)}\in L^2([0,T];L^2).
\end{aligned}
\end{equation}
Consequently, defining $(c_1,T_*)$ as in \eqref{define-c_1-T_*} and the flow mapping $\eta_0$ as
\begin{equation}\label{eta00}
\eta^{(0)}(t,x)=\eta_0(x)+\int_0^t U^{(0)}(s,x)\,\ds, \quad\text{for}\,\,(t,x)\in[0,T_*]\times \BB_1,
\end{equation}
one can find a small time $0<T^{*}\leq T_*$ such that for all $t\in [0, T^{*}]$, 
\begin{equation}\label{uniform-U^0}
\begin{aligned}
&\|U^{(0)}(t)\|_\mbs^2+ \sum_{m=0}^\mbs\int_0^t|\trho_0^c\D^{m+1} U^{(0)}|_2^2\,\rmd s\leq c_1^2,\\
&\absf{\sJ_0^{-1}\sJ^{(0)}(t)-1}_\infty\!+\!\absf{\sB_0 \cdot\nabla\eta^{(0)}(t)-\II_3}_\infty\leq\frac{1}{10},\quad\absf{\sB^{(0)}(t)\cdot\nabla\eta_0}_\infty\leq \frac{10}{9}.
\end{aligned}    
\end{equation}

The solution sequence $\WW^{(k)}:=(U^{(k)},\eta^{(k)},\sJ^{(k)},\sB^{(k)},\fb^{(k)})$ can be defined as follows. Set $(\bar U,\bar \eta,\bar \sJ,\bar \sB,\bar \fb)=\WW^{(0)}$ in \eqref{linear'}. Then from Lemma \ref{existence-linearize}, there exists a unique classical solution $U^{(1)}$ to the problem \eqref{linear}, and sequentially exists $(\eta^{(1)},\sJ^{(1)},\sB^{(1)},\fb^{(1)})$ by the similar definition of the flow mapping \eqref{eta00}. It follows from a similar process in \S\ref{section4} that \eqref{uniform-U^0} also holds for $\WW^{(1)}$. For given $\WW^{(k)}$, define $\WW^{(k+1)}$ by solving the following problem
\begin{equation}\label{inductive-1}
\begin{cases}
\quad \eta^{(k+1)}_t=U^{(k+1)}&\text{in }(0,T]\times \BB_1,\\
\displaystyle\quad(U^{(k+1)})^{i}_t-\Big( ( \trho_0^{\delta-1} +b\sigma \trho_0^{\gamma-1} )\frac{(\fb^{(k)})_\ell^q \SS_{\fb^{(k)}}(U^{(k+1)})^i_{\ell}}{(\sJ^{(k)})^{\delta+1}}\Big)_{,q}\\[3mm]
= \displaystyle ( \trho_0^{\delta-2} +\sigma \trho_0^{\gamma-2} )\frac{\trho_{0,q}(\fb^{(k)})_\ell^q \SS_{\fb^{(k)}}(U^{(k+1)})^i_{\ell}}{(\sJ^{(k)})^{\delta+1}} -\Big(\frac{\trho_0^{\gamma-1}(\fb^{(k)})_i^q}{(\sJ^{(k)})^{\gamma}}\Big)_{,q}-\frac{\trho_0^{\gamma-2}\trho_{0,q}(\fb^{(k)})_i^q}{(\sJ^{(k)})^{\gamma}}&\text{in }(0,T]\times \BB_1,\\[8pt]
\quad (\eta^{(k+1)},U^{(k+1)})|_{t=0}=(\eta_0,U_0)&\text{on }\BB_1. 
\end{cases}
\end{equation}
Then, based on a similar process in \S\ref{section4}, one obtains a sequence of $\WW^{(k)}$ satisfying \eqref{uniform-U^0}, that is, for all $t\in[0,T^*]$ and all $k\geq 0$,
\begin{equation}\label{uniform bounds2}
\begin{aligned}
&\|U^{(k)}(t)\|_\mbs^2+ \sum_{m=0}^\mbs\int_0^t|\trho_0^c\D^{m+1} U^{(k)}|_2^2\,\rmd s\leq c_1^2,\\
&\absf{\sJ_0^{-1}\sJ^{(k)}(t)-1}_\infty\!+\!\absf{\sB_0 \cdot\nabla\eta^{(k)}(t)-\II_3}_\infty\leq\frac{1}{10}, \quad \absf{\sB^{(k)}(t)\cdot\nabla\eta_0}_\infty\leq \frac{10}{9}.
\end{aligned}
\end{equation}

\underline{\textbf{Step 2: Convergence of $\WW^{(k)}$.}}
Define
\begin{align*}
&\twb{\WW}^{(k+1)}:=(\twb{U}^{(k+1)},\twb{\eta}^{(k+1)},\twb{\sJ}^{(k+1)},\twb{\sB}^{(k+1)},\twb{\fb}^{(k+1)}):=\WW^{(k+1)}-\WW^{(k)}.
\end{align*}
Then according to \eqref{inductive-1}, one obtains that $\twb{\eta}^{(k)}$ satisfies
\begin{equation}\label{error5.1-eta}
\twb{\eta}^{(k)}_t=\twb{U}^{(k)}\quad \text{in }(0,T]\times \BB_1,
\end{equation}
and $\twb{U}^{(k+1)}$ satisfies
\begin{align}\label{error5.1-U}
&(\twb{U}^{(k+1)})^{i}_t+ \Big(\frac{\trho_0^{\gamma-1}(\twb{\fb}^{(k)})_i^q}{(\sJ^{(k)})^{\gamma}}\Big)_{,q}+\frac{\trho_0^{\gamma-2}\trho_{0,q}(\twb{\fb}^{(k)})_i^q}{(\sJ^{(k)})^{\gamma}}+\Big(\frac{\trho_0^{\gamma-1}(\fb^{(k-1)})_i^q}{(\sJ^{(k)})^{\gamma}}-\frac{\trho_0^{\gamma-1}(\fb^{(k-1)})_i^q}{(\sJ^{(k-1)})^{\gamma}}\Big)_{,q}\notag\\
&+\Big(\frac{\trho_0^{\gamma-2}\trho_{0,q}(\fb^{(k-1)})_i^q}{(\sJ^{(k)})^{\gamma}}-\frac{\trho_0^{\gamma-2}\trho_{0,q}(\fb^{(k-1)})_i^q}{(\sJ^{(k-1)})^{\gamma}}\Big)\\
=& \twb{F}^{(k)}-\twb{F}^{(k-1)}+\twb{G}^{(k)}-\twb{G}^{(k-1)}\quad \text{in }(0,T]\times \BB_1,\notag
\end{align}
with the initial data
\begin{equation}\label{error5.1-initial}
(\twb{\eta}^{(k)},\twb{U}^{(k+1)})|_{t=0}=(0,0)\quad \text{on }\BB_1.
\end{equation}
Here $\twb{F}^{(k)}$ and $\twb{G}^{(k)}$ are defined as

\begin{equation*}
\begin{aligned}
\twb{F}^{(k)}&:= \Big((\trho_0^{\delta-1}+b\sigma \trho_0^{\gamma-1})\frac{(\fb^{(k)})_\ell^q \SS_{\fb^{(k)}}(U^{(k+1)})^i_{\ell}}{(\sJ^{(k)})^{\delta+1}}\Big)_{,q},\\
\twb{G}^{(k)}&:= (\trho_0^{\delta-2}+\sigma \trho_0^{\gamma-2})\frac{\trho_{0,q}(\fb^{(k)})_\ell^q \SS_{\fb^{(k)}}(U^{(k+1)})^i_{\ell}}{(\sJ^{(k)})^{\delta+1}}.
\end{aligned}
\end{equation*}

First, via direct calculations, one can check from \eqref{uniform bounds2} that
\begin{align}\label{someest-5}
&|\trho_0^c\twb{\sB}^{(k)}|_2=|\trho_0^c\sB^{(k)}\D\twb{\eta}^{(k)}\sB^{(k-1)}|_2 \leq C|\sB^{(k)}|_\infty|\sB^{(k-1)}|_\infty|\trho_0^c \D\twb{\eta}^{(k)}|_2,\notag\\
&|\trho_0^c\twb{\sJ}^{(k)}|_2\leq  C(|\D\eta^{(k)}|_\infty^2+|\D\eta^{(k-1)}|_\infty^2)|\trho_0^c\D \twb{\eta}^{(k)}|_2\leq C|\trho_0^c\D \twb{\eta}^{(k)}|_2,\\
&|\trho_0^c\twb{\fb}^{(k)}|_2\leq C|\sB^{(k)}|_\infty|\trho_0^c\twb{\sJ}^{(k)}|_2\!+\!C|\sJ^{(k-1)}|_\infty|\trho_0^c\twb{\sB}^{(k)}|_2\!\leq\! C|\trho_0^c\D \twb{\eta}^{(k)}|_2.\notag
\end{align}

Applying $\trho_0^{2c}\D\twb{\eta}^{(k)}\D$ and  $(\twb{U}^{(k+1)})^i$ to both sides of \eqref{error5.1-eta} and \eqref{error5.1-U}, respectively, then integrating the resulting equality over $\BB_1$, it follows from \eqref{uniform bounds2}, H\"older's inequality and Young's inequality that
\begin{align}
\frac{\rmd}{\rmd t}|\trho_0^c\D\twb{\eta}^{(k)}|_2^2 \leq& \frac{C}{\twb{\mu}}|\trho_0^c\D\twb{\eta}^{(k)}|_2^2+\twb{\mu}|\trho_0^c\D \twb{U}^{(k)}|_2^2,\notag\\
\frac{1}{2}\frac{\rmd}{\rmd t}|\twb{U}^{(k+1)}|_2^2 =&\int ((\twb{U}^{(k+1)})^i)_{,q}\frac{\trho_0^{\gamma-1}}{(\sJ^{(k)})^\gamma}(\twb{\fb}^{(k)})_i^q\rmdx+\int ((\twb{U}^{(k+1)})^i)_{,q} \trho_0^{\gamma-1}(\fb^{(k-1)})_i^q\twb{\sJ}_\gamma \rmdx\notag\\
&-\int (\twb{U}^{(k+1)})^i\trho_0^{\gamma-2}\trho_{0,q}\frac{(\twb{\fb}^{(k)})^q_i}{(\sJ^{(k)})^\gamma}\rmdx\label{est5-u}-\int (\twb{U}^{(k+1)})^i\trho_0^{\gamma-2}\trho_{0,q}(\fb^{(k-1)})_i^q \twb{\sJ}_\gamma\rmdx\\
&+R_F+\int (\twb{U}^{(k+1)})^i(\twb{G}^{(k)}-\twb{G}^{(k-1)})\rmdx\notag\\
\leq& \frac{C}{\twb{\mu}_1}|(\trho_0^c\D\twb{\eta}^{(k)},\twb{U}^{(k+1)})|_2^2+\twb{\mu}_1|\trho_0^c\D \twb{U}^{(k+1)}|_2^2+R_F,\notag
\end{align}
where $\twb{\mu},\twb{\mu}_1\in(0,1]$ are sufficiently small constants to be determined and
\begin{align*}
\twb{\sJ}_\gamma&=(\sJ^{(k)})^{-\gamma}\!-\!(\sJ^{(k-1)})^{-\gamma}, \ \ R_F:=\int (\twb{U}^{(k+1)})^i(\twb{F}^{(k)}\!-\!\twb{F}^{(k-1)})\rmdx.
\end{align*}
For $R_F$, it follows from \eqref{uniform bounds2}, H\"older's inequality and Young's inequality that
\begin{align}\label{est5-f}
&\int (\twb{U}^{(k+1)})^i(\twb{F}^{(k)}-\twb{F}^{(k-1)})\rmdx\notag\\
= &-\int ((\twb{U}^{(k+1)})^i)_{,q} \sJ_\delta^{(k)}(\fb^{(k)})_\ell^q \SS_{\fb^{(k)}}(\twb{U}^{(k+1)})^i_{\ell}\rmdx\notag\\
&-\int ((\twb{U}^{(k+1)})^i)_{,q} \Big(\sJ_\delta^{(k)}-\sJ_\delta^{(k-1)}\Big)(\fb^{(k)})_\ell^q \SS_{\fb^{(k)}}(U^{(k)})^i_{\ell}\,\dx\\
\leq &-\int \Big(\frac{\trho_0^{\delta-1}}{(\sJ^{(k)})^{\delta+1}}+b\sigma\frac{\trho_0^{\gamma-1}}{(\sJ^{(k)})^{\delta+1}}\Big)|D_{\fb^{(k)}}(\twb{U}^{(k+1)})|^2\rmdx+ \frac{C}{\twb{\mu}}|\trho_0^c\D\twb{\eta}^{(k)}|_2^2+\twb{\mu}|\trho_0^c\D \twb{U}^{(k+1)}|_2^2,\notag
\end{align}
where
\[
\sJ_\delta^{(k)}:=\frac{\trho_0^{\delta-1}}{(\sJ^{(k)})^{\delta+1}}+b\sigma\frac{\trho_0^{\gamma-1}}{(\sJ^{(k)})^{\delta+1}}.
\]
Thus, combining \eqref{est5-u}--\eqref{est5-f}, according to \eqref{uniform bounds2}, through a similar computation as that for $G_1$ in \eqref{G1-G2}, one obtains that there exists a constant $\twb{c}_0>0$ depending only on $C$ such that
\begin{equation}\label{est5-fin}
\begin{aligned}
&\frac{\rmd}{\rmd t}(|\trho_0^c\D\twb{\eta}^{(k)}|_2^2+|\twb{U}^{(k+1)}|_2^2)+\twb{c}_0|\trho_0^c\D \twb{U}^{(k+1)}|_2^2 \\
\leq & \frac{C}{\twb{\mu}_1}|(\trho_0^c\D\twb{\eta}^{(k)},\twb{U}^{(k+1)})|_2^2+C\twb{\mu}_1|\trho_0^c\D \twb{U}^{(k+1)}|_2^2+\twb{\mu}|\trho_0^c\D\twb{U}^{(k)}|_2^2,
\end{aligned}
\end{equation}
which, by choosing 
$$\twb{\mu}_1=\min\Big\{\frac{\twb{c}_0}{2C},\frac{1}{2}\Big\}$$
leads to
\begin{equation}\label{est5-2}
\begin{aligned}
&\frac{\rmd}{\rmd t}(|\trho_0^c\D\twb{\eta}^{(k)}|_2^2+|\twb{U}^{(k+1)}|_2^2)+\frac{\twb{c}_0}{2}|\trho_0^c\D \twb{U}^{(k+1)}|_2^2
\leq C|(\trho_0^c\D\twb{\eta}^{(k)},\twb{U}^{(k+1)})|_2^2+\twb{\mu}|\trho_0^c\D\twb{U}^{(k)}|_2^2.
\end{aligned}
\end{equation}

Thus, applying  Gr\"onwall's inequality to \eqref{est5-2}, one has
\begin{equation}\label{est5-3}
\begin{aligned}
&\sup_{t\in [0,T^{*}]}\big(|\trho_0^c\D\twb{\eta}^{(k)}|_2^2+|\twb{U}^{(k+1)}|_2^2\big)+\int_0^{T^{*}}|\trho_0^c\D\twb{U}^{(k+1)}|_2^2\,\dt
\leq C\twb{\mu}\int_0^{T^{*}}|\trho_0^c\D\twb{U}^{(k)}|_2^2\,\dt.
\end{aligned}
\end{equation}
Then letting $\twb{\mu}$ be sufficiently small and summing over $k$ from $1$ to $\infty$ yield
\begin{equation*} 
\sum_{k=1}^\infty \Big(\sup_{t\in[0,T^{*}]}|(\trho_0^c\D\twb{\eta}^{(k)},\twb{U}^{(k)})|_2^2+\int_0^{T^*}|\trho_0^c\D \twb{U}^{(k)}|_2^2\rmd t\Big)\leq C<\infty,
\end{equation*}
which implies that $\{(\trho_0^c\D\eta^{(k)},U^{(k)})\}_{k\geq 0}$ and $\{\trho_0^c\D U^{(k)}\}_{k\geq 0}$ are Cauchy sequences with respect to their corresponding norms,  and hence there exist limit functions $(\eta,U)$ such that $\eta_t=U$ and $\{(\eta^{(k)},U^{(k)})\}_{k\geq 0}$ converges to $(\eta,U)$ in the following strong sense as $k\to\infty$,
\begin{equation}\label{conv-series}
\begin{aligned}
(\trho_0^c \D\eta^{(k)}, U^{(k)}) \to (\trho_0^c \nabla\eta, U) \ \ &\text{in }L^\infty([0,T];L^2),\\
\trho_0^c \D U^{(k)} \to  \trho_0^c \D U  \ \ &\text{in }L^2([0,T];L^2).
\end{aligned}
\end{equation}
On the other hand, one can obtain from \eqref{ptptpt}, $\eqref{inductive-1}_1$ and \eqref{uniform bounds2} that 
\begin{equation}
\sup_{t\in[0,T^*]}\big(\|\eta^{(k)}_t\|_{\mbs}+\|(\sJ^{(k)},\sB^{(k)},\fb^{(k)})_t\|_{\mbs-1}\big)\leq Cc_1,
\end{equation}
which, along with \eqref{uniform bounds2}, \eqref{conv-series} and Lemma \ref{Ablemma}   that the solution sequence $\{(U^{(k)},\eta^{(k)},\sJ^{(k)},\sB^{(k)},\\
\fb^{(k)})\}_{k\geq 0}$ converges to the limit $(U,\eta,\sJ,\sB,\fb)$ in the following strong sense as $k\to \infty$,
\begin{equation}\label{conv-5-2}
\begin{aligned}
(U^{(k)},\eta^{(k)})\to (U,\eta) \ \ &\text{in } L^\infty([0,T^{*}];H^{\mbs-1}),\\
(\sJ^{(k)},\sB^{(k)},\fb^{(k)})\to (\sJ,\sB,\fb) \ \ &\text{in } L^\infty([0,T^{*}];H^{\mbs-2}).
\end{aligned}
\end{equation}

Certainly, one can check that $(\sJ,\sB,\fb)$ is the Jacobian determinant, inverse matrix and cofactor matrix generated by $\eta$, respectively. Due to the lower-continuity of weak convergence, $(U,\eta,\sJ,\sB,\fb)$ also satisfy \eqref{uniform bounds2}, then together with \eqref{conv-5-2}, one can pass to the limit $k\to \infty$ in \eqref{inductive-1} and deduce that $(U,\eta,\sJ,\sB,\fb)$ satisfies $\eqref{nonlinear-5}_1$ in the sense of distributions. So the existence of a classical solution is proved.

\underline{\textbf{Step 3: Uniqueness and time continuity.}} Let $(U_i,\eta_i)$, $i=1,2$, be two solutions to \eqref{nonlinear-5} and $(\sJ_i,\sB_i,\fb_i)$ be the corresponding determinant, inverse matrix and cofactor matrix of $\nabla\eta_i$, which satisfy \eqref{uniform bounds2}. Set 
\[
(\otob{U},\otob{\eta},\otob{\sJ},\otob{\sB},\otob{\fb})=(U_1-U_2,\eta_1-\eta_2,\sJ_1-\sJ_2,\sB_1-\sB_2,\fb_1-\fb_2).
\]
Analogous to \eqref{error5.1-eta}--\eqref{error5.1-initial}, $(\otob{U},\otob{\eta})$ in $(0,T]\times \BB_1$ satisfy
\begin{equation*}\label{error5.3-eta}
\otob{\eta}_t=\otob{U},
\end{equation*}
and
\begin{align*}\label{error5.3-u}
&((\otob{U})^{i})_t+ \Big(\frac{\trho_0^{\gamma-1}(\otob{\fb})_i^q}{\sJ_1^{\gamma}}\Big)_{,q}+\Big(\frac{\trho_0^{\gamma-1}(\fb_2)_i^q}{\sJ_1^{\gamma}}-\frac{\trho_0^{\gamma-1}(\fb_2)_i^q}{\sJ_2^{\gamma}}\Big)_{,q}\\[3mm]
=&-\frac{\trho_0^{\gamma-2}\trho_{0,q}(\fb_1)_i^q}{\sJ_1^{\gamma}} -\frac{\trho_0^{\gamma-2}\trho_{0,q}(\fb_2)_i^q}{\sJ_2^{\gamma}}+\bigg(\Big(\frac{\trho_0^{\delta-1}}{\sJ_1^{\delta+1}}+b\sigma\frac{\trho_0^{\gamma-1}}{\sJ_1^{\delta+1}}\Big)(\fb_1)_\ell^q \SS_{\fb_1}(U_1)^i_{\ell}\bigg)_{,q}\\[3mm]
&-\displaystyle\bigg(\Big(\frac{\trho_0^{\delta-1}}{\sJ_2^{\delta+1}}+b\sigma\frac{\trho_0^{\gamma-1}}{\sJ_2^{\delta+1}}\Big)(\fb_2)_\ell^q \SS_{\fb_2}(U_2)^i_{\ell}\bigg)_{,q}+\Big(\frac{\trho_0^{\delta-2}\trho_{0,q}}{\sJ_1^{\delta+1}}+\sigma\frac{\trho_0^{\gamma-2}\trho_{0,q}}{\sJ_1^{\delta+1}}\Big)(\fb_1)_\ell^q \SS_{\fb_1}(U_1)^i_{\ell} \\
&-\displaystyle\Big(\frac{\trho_0^{\delta-2}\trho_{0,q}}{\sJ_2^{\delta+1}}+\sigma\frac{\trho_0^{\gamma-2}\trho_{0,q}}{\sJ_2^{\delta+1}}\Big)(\fb_2)_\ell^q \SS_{\fb_2}(U_2)^i_{\ell},
\end{align*}
with the initial data
\begin{equation*}
\quad (\otob{\eta},\otob{U})|_{t=0}=(0,0)\quad\text{on } \BB_1.
\end{equation*}
Using the same arguments as in the derivation of \eqref{est5-u}--\eqref{est5-fin}, one obtains that there exists a constant $\otob{c}>0$ depending only on $C$ such that
\begin{equation}
    \begin{aligned}
        \frac{\rmd}{\rmd t}|(\trho_0^c\D\otob{\eta},\otob{U},\otob{\eta})|_2^2+\otob{c}|\trho_0^c\D\otob{U}|_2^2\leq C|(\trho_0^c\D\otob{\eta},\otob{U},\otob{\eta})|_2^2,
    \end{aligned}
\end{equation}
which, along with Gr\"onwall's inequality, yields $(\otob{\eta},\otob{U})=0$. Hence it holds that $(\otob{\sJ},\otob{\sB},\otob{\fb})=0$, which results in the uniqueness of solutions. 

The time continuity can be obtained via the same arguments as in \S \ref{section3} and \S \ref{section4}. The proof of Theorem \ref{existence-sigma} is completed.
\end{proof}

\section{Local existence to the nonlinear problems with physical viscosity}\label{section6}

In this section, we will extend the local-in-time well-posedness of the nonlinear problem \eqref{nonlinear-5} in Theorem \ref{existence-sigma} to the more general case, and give the proof for Theorem \ref{theorem-local-1}. Additionally, in this section, $C\geq 1$ will denote a generic constant depending only on $(\eta_0,U_0,\alpha,\beta,\delta,\gamma,\mbs)$, which may be different from line to line. Specially, $C(a_1,\cdots,a_k)$ denotes a generic positive constant depending on $(C,a_1,\cdots,a_k)$.

First, according to Theorem \ref{existence-sigma}, one can find a time $T^*_\sigma>0$ depending solely on $(\alpha,\beta,\delta,\gamma,\sigma,\mbs)$ and $(\eta_0,U_0)$, such that there exists a unique classical solution $U_\sigma$ to \eqref{nonlinear-5} satisfying \eqref{U-sigma}--\eqref{J-sigma-uniform-}. Here, we add the subscript $\sigma$ on $(T^*,U)$ to emphasize the dependence on the parameter $\sigma\in (0,1)$. Consequently, $(\eta_\sigma,\sJ_\sigma,\sB_\sigma,\fb_\sigma)$ can be defined naturally as follows:
\begin{equation}\label{601}
\begin{gathered}
\partial_t\eta_{\sigma}(t,x)=U_\sigma(t,x) \ \ \text{with} \ \ \eta_\sigma(0,x)=\eta_0(x),\\
\sJ_\sigma=\det \nabla\eta_\sigma,\quad \sB_\sigma=(\nabla\eta_\sigma)^{-1},\quad \fb_\sigma=\sJ_\sigma \sB_\sigma.  
\end{gathered} 
\end{equation}
Besides, due to the equivalence between \eqref{nonlinear-N-case1} (or \eqref{nonlinear-N-case2}) and \eqref{nonlinear-5}, one can also obtain the quantities $(\Phi_{\sigma},\Psi_{\sigma})$, that is,
\begin{equation}\label{602}
\Phi_\sigma=\frac{2\sqrt{\gamma}}{\gamma-1}(\trho_0\sJ_\sigma^{-1})^{\frac{\gamma-1}{2}},\quad \Psi_\sigma=(\trho_0\sJ_\sigma^{-1})^{\frac{\delta-1}{2}}.
\end{equation}

Define the energy function as
\begin{equation*}
\begin{aligned}
\cE_\sigma (t)=\|\Psi_\sigma(t)\|_{\sB_\sigma,(\mbs)}^2+ \|\Phi_\sigma(t)\|_{\sB_\sigma,(\mbs)}^2+ \|U_\sigma(t)\|_{\sB_\sigma,(\mbs)}^2.
\end{aligned}    
\end{equation*}

The main result in this section is stated as follows.
\begin{Theorem}\label{existence-nonlinear}
Suppose that \eqref{con-1} and $(C_1)$ $($or $(C_2))$ hold. Then there exists a time $T_{**}>0$ which depends only on $(\eta_0,U_0,\alpha,\beta,\delta,\gamma,\mbs)$ and does not depend on $\sigma$, such that \eqref{lagrange-case1} $($or \eqref{lagrange-case2}$)$ admits a unique classical solution $U$ in $[0, T_{**}] \times\BB_1$ satisfying
\begin{equation}\label{6.01}
\begin{aligned}
&U\in C([0,T_{**}];H^{\mbs'})\cap L^\infty([0,T^*];H^\mbs)\,\,\,\text{for}\,\,\,\mbs\in[0,\mbs),\\ 
&\trho_0^{c}\nabla^{\mbs+1} U\in L^2([0,T_{**}];L^2), 
\end{aligned}
\end{equation}
and for all $0\leq t\leq T_{**}$,  
\begin{equation}\label{6.02}
\begin{gathered}
\cE(t):=\|\Psi(t)\|_{\sB,(\mbs)}^2+ \|\Phi(t)\|_{\sB,(\mbs)}^2+ \|U(t)\|_{\sB,(\mbs)}^2\leq C\cE(0),\\
\absf{\sJ_0^{-1}\sJ(t)-1}_\infty+\absf{\sB_0\cdot\nabla\eta(t)-\II_3}_\infty\leq \frac{1}{10},\quad \absf{\sB(t)\cdot\nabla\eta_0}_\infty\leq \frac{10}{9},
\end{gathered}
\end{equation}
where the constant $C>0$ depends only on $(\alpha,\beta,\delta,\gamma,\mbs)$, and $(\eta,\sJ,\sB,\Phi,\Psi)$ are naturally defined by \eqref{601}{\rm--}\eqref{602} without the subscript $\sigma$.
\end{Theorem}

For simplicity, we only give the proof under $(C_1)$, and the proof under case $(C_2)$ can be dealt with similarly.

\subsection{$\sigma$-uniform estimates}

Before establishing the uniform estimates, we {\it a priori} assume that there exists a 
suitable small time $T_{**}>0$ such that 
\begin{equation}\label{cE-sigma-a priori-bound}
\cE_\sigma(t)\leq 2\cE_\sigma(0) \ \ \text{for all }0\leq t\leq \otob{T}:=\min\{T^{*}_\sigma,T_{**}\}.
\end{equation}
Here, $T_{**}$ will be determined later, depending only on $(\eta_0,\rho_0,u_0,\alpha,\beta,\delta,\gamma,\mbs)$. 

\subsubsection{$\sigma$-uniform estimates for $\Psi_\sigma$} We first establish the estimates for $\Psi_\sigma$. 
\begin{Lemma}\label{uni-psi}
It holds that for all $t\in[0,\otob{T}]$, $\omega\in(0,1)$  and integers $m\in[0,\mbs]$,
\begin{equation*}
\frac{\mathrm{d}}{\dt}|\sJ_\sigma^{\frac{1}{2}}\D_{\sB_\sigma}^m\Psi_\sigma|_2^2\leq  C(\omega)\sum_{j=2}^3\cE_\sigma(t)^\frac{j}{2}+\omega \absb{\sJ_\sigma^\frac{1}{2}\Psi_\sigma\nabla_{\sB_\sigma}^{m+1} U_\sigma}_2^2 .
\end{equation*}
\end{Lemma}
\begin{proof}
For simplicity, we omit $\sigma$ in the subscript of all above quantities in this proof. Applying $\sJ\nabla_\sB^m \Psi\nabla_\sB^m$ $(0\leq m\leq \mbs)$ to both sides of $\eqref{nonlinear-N-case1}_1$ and integrating the resulting equality over $\BB_1$, it follows from Lemmas \ref{sobolev-euler} and \ref{lemma-com}, H\"older's inequality and Young's inequality that
\begin{equation}\label{psi-k0}
\begin{aligned}
&\frac{1}{2}\frac{\mathrm{d}}{\dt} \absb{\sJ^\frac{1}{2}\nabla_\sB^m\Psi}_2^2 +\underline{\frac{\delta-1}{2}\int \nabla_\sB^m\big(\Psi\dive_\sB U) \nabla_\sB^m \Psi\sJ\,\dx}_{:=\mathbf{K}_0^m}\\
= &\frac{1}{2}\int |\nabla_\sB^m \Psi|^2\dive_\sB U \sJ\,\dx-\int\sJ[\D_\sB^m,\pt]\Psi\D_\sB^m \Psi\rmdx\\
\leq& C \absf{\nabla_\sB U}_\infty\|\Psi\|_{\sB,(\mbs)}^2+C(1-\delta_{0}^m)\|U\|_{\sB,(\mbs)}\|\Psi\|_{\sB,(m)}^2\leq C\cE(t)^\frac{3}{2}.
\end{aligned}
\end{equation}
For $\mathbf{K}_0^m$, it follows from Lemma \ref{lemma-com} that for all $0<\omega<1$,
\begin{equation}\label{K0}
\begin{aligned}
\mathbf{K}_0^m&\leq C\Big|\int\! \Psi\D_\sB^m\dive_\sB U\D_\sB^m\Psi\sJ\dx\Big| +C\Big|\int \sJ\D_\sB^m \Psi[\D_\sB^m,\Psi]\dive_\sB U\dx\Big|\\
&\leq C \absb{\sJ^\frac{1}{2}\Psi\nabla_\sB^{m+1} U}_2\|\Psi\|_{\sB,(m)} +C\|U\|_{\sB,(\mbs)}\|\Psi\|_{\sB,(\mbs)}^2 \\
&\leq \frac{\omega}{2}\absb{\sJ^\frac{1}{2}\Psi\nabla_\sB^{m+1} U}_2^2+C(\omega)\big(\cE(t)+\cE(t)^\frac{3}{2}\big).
\end{aligned}    
\end{equation}

Substituting \eqref{psi-k0} into \eqref{K0} leads to the desired result of this lemma.
\end{proof}

\subsubsection{$\sigma$-uniform estimates for $(\Phi_\sigma,W_\sigma)$}

\begin{Lemma}\label{lemma-6-2}
It holds that for $0\leq t\leq \otob{T}$ and integers $0\leq m\leq \mbs$,
\begin{equation*}
\frac{\mathrm{d}}{\dt}|\sJ_\sigma^{\frac{1}{2}}\D_{\sB_\sigma}^m(\Phi_\sigma,U_\sigma)|_2^2+\absb{\sJ_\sigma^\frac{1}{2}(\Psi_\sigma,\sqrt{\sigma}\Phi_\sigma)\nabla_{\sB_\sigma}^{m+1} U_\sigma}_2^2\leq C\sum_{j=2}^4\cE_\sigma(t)^\frac{j}{2}.
\end{equation*}
\end{Lemma}
\begin{proof}
For simplicity, we omit $\sigma$ in the subscript of all above quantities in this proof. Applying $(\sJ\nabla_\sB^m\Phi\nabla_\sB^m,\sJ \nabla_\sB^mU\nabla_\sB^m)$ ($0\leq m\leq \mbs$) to both sides of $\eqref{nonlinear-N-case1}_2$--$\eqref{nonlinear-N-case1}_3$ and integrating the resulting equality over $\BB_1$, respectively, one can obtain from \eqref{J-sigma-uniform-}, Lemmas \ref{sobolev-euler} and \ref{lemma-com}, H\"older's inequality and Young's inequality that
\begin{align}
&\frac{1}{2}\frac{\mathrm{d}}{\dt}\big(\absb{\sJ^\frac{1}{2}\nabla_\sB^m \Phi}_2^2+\absb{\sJ^\frac{1}{2}\nabla_\sB^m U}_2^2\big)\underline{-\!\int \widetilde\Psi^2\nabla_\sB^m (L_{\sB}( U)^i) \nabla_\sB^m U^i \sJ\dx}_{:=\mathbf{K}_1^m}\notag\\
=&\frac{1}{2}\int (\absf{\nabla_\sB^m\Phi}^2+\absf{\nabla_\sB^mU}^2)\dive_\sB U\sJ\,\dx+\frac{2\delta}{\delta-1}\int \widetilde\Psi \partial_{\sB,\ell}\widetilde\Psi \nabla_\sB^m(\SS_\sB( U)^i_\ell) \nabla_\sB^m U^i\sJ\,\dx\notag\\
&-\int\sJ(\D_\sB^m\Phi[\D_\sB^m,\pt]\Phi+\D_\sB^m U^i[\D_\sB^m,\pt]U^i)\rmdx+\underline{\int [\nabla_\sB^m,\widetilde\Psi^2](L_\sB(U)^i)\nabla_\sB^m U^i\sJ\,\dx}_{:=\mathbf{K}_2^m}\notag\\
&\underline{-\frac{\gamma-1}{2}\int \big(\nabla_\sB^m(\Phi \dive_\sB U)\nabla_\sB^m \Phi+\nabla_\sB^m(\Phi\partial_{\sB,i}\Phi) \nabla_\sB^m U^i\big)\sJ\,\dx}_{:=\mathbf{K}_{3}^m}\label{morder-local-uniform}\\
&+\underline{\int \frac{\delta}{\delta-1}[\nabla_\sB^m,\partial_{\sB,\ell}\widetilde\Psi^2](\SS_\sB(U)^i_\ell)\nabla_\sB^m U^i\sJ\,\dx}_{:=\mathbf{K}_{4}^m}\notag\\
\leq &C\| U\|_{\sB,(\mbs)}\big(\|\Phi\|_{\sB,(m)}^2+\|U\|_{\sB,(m)}^2\big)+C|\D_\sB\widetilde\Psi|_\infty\|U\|_{\sB,(m)}\absb{\sJ^\frac{1}{2}\widetilde\Psi\nabla_\sB^{m+1} U}_2+\sum_{i=2}^4 \mathbf{K}_i^m\notag\\[-5pt]
\leq &C\big(\cE(t)^\frac{3}{2}+\cE(t)^2\big)+\frac{\alpha}{8}\absb{\sJ^\frac{1}{2}\widetilde\Psi\nabla_\sB^{m+1} U}_2^2+\sum_{i=2}^4 \mathbf{K}_i^m.\notag
\end{align}
For $\mathbf{K}_1^m$, it follows from Lemmas \ref{commutative-derivatives}--\ref{green-formula}, H\"older's inequality and Young's inequality that
\begin{align}
\mathbf{K}_1^m&= \alpha\int \widetilde\Psi^2 |\nabla_\sB^{m+1}U|^2 \sJ\,\dx+(\alpha+\beta)\int \widetilde\Psi^2 (\nabla_\sB^{m}\dive_{\sB}U)^2 \sJ\,\dx\notag\\
&\quad + \alpha \int \partial_{\sB,\ell} \widetilde\Psi^2\partial_{\sB,\ell}(\nabla_\sB^mU^i)\nabla_\sB^mU^i \sJ\,\dx\label{K1}\\
&\quad + (\alpha+\beta) \int \partial_{\sB,i} \widetilde\Psi^2\dive_{\sB}(\nabla^m_\sB U)\nabla_\sB^mU^i \sJ\,\dx\notag\\
&\geq \alpha\absb{\sJ^\frac{1}{2}\widetilde\Psi\nabla_\sB^{m+1} U}_2^2 -C\absf{\nabla_\sB\widetilde\Psi}_\infty\|U\|_{\sB,(m)}\absb{\sJ^\frac{1}{2}\widetilde\Psi\nabla_\sB^{m+1} U}_2\geq \frac{\alpha}{2}\absb{\sJ^\frac{1}{2}\widetilde\Psi\nabla_\sB^{m+1} U}_2^2-C\cE(t)^2.\notag
\end{align}

For $\mathbf{K}_3^m$, it follows from Lemmas \ref{sobolev-euler}, \ref{commutative-derivatives}--\ref{green-formula} and \ref{lemma-com}, H\"older's inequality and Young's inequality that
\begin{align}\label{K3m}
\mathbf{K}_3^m &= \frac{\gamma-1}{2}\int \Big(\partial_{\sB,i}\Phi\big(\nabla_\sB^m \Phi \nabla_\sB^m U^i\big)\!+\![\nabla_\sB^m,\Phi](\dive_\sB U)\nabla_\sB^m \Phi\Big)\sJ\dx\notag\\
&\quad-\frac{\gamma-1}{2}\int [\nabla_\sB^m,\Phi](\partial_{\sB,i}\Phi)\nabla_\sB^m U^i \sJ\,\dx\\
&\leq C\|\Phi\|_{\sB,(\mbs)}(\|U\|_{\sB,(\mbs)}\!+\!\|\Phi\|_{\sB,(\mbs)})(|\nabla_{\sB}^m \Phi|_{2}\!+\!|\nabla_{\sB}^m U|_{2})\leq C\cE(t)^\frac{3}{2}.\notag
\end{align}

For $\mathbf{K}_2^m$ and $\mathbf{K}_4^m$, note that $\mathbf{K}_2^0=\mathbf{K}_4^0=0$, we only calculate them for $1\leq m\leq \mbs$. It follows from Lemmas \ref{green-formula} and \ref{lemma-com}--\ref{fklem}, H\"older's inequality and Young's inequality that for $1\leq m\leq \mbs-1$, 
\begin{equation}\label{KM2,4tos-1}
\begin{aligned}
\mathbf{K}_2^m \leq&  C|\D_\sB^m U|_2|[\D_\sB^m,\widetilde{\Psi}^2]L_\sB(U)^i|_2\leq  C\|\widetilde\Psi\|_{\mbs}^2\|U\|_{\sB,(\mbs)}^2\leq C\cE(t)^2,\\
\mathbf{K}_4^m \leq& C|\D_\sB^m U|_2|[\D_\sB^m,\pa_{\sB,\ell}\widetilde\Psi^2](\SS_\sB(U)_\ell^i)|_2
\leq C\|\D^2\widetilde\Psi^2\|_{\sB,(m-1)}\|U\|_{\sB,m}^2\leq C\cE(t)^2.
\end{aligned}
\end{equation}

We then treat $(\mathbf{K}_2^\mbs,\mathbf{K}_4^\mbs)$. Notice that
\begin{align*}
    \mathbf{K}_2^\mbs=&\sum_{j=1}^\mbs\underline{2\int \widetilde\Psi \D_\sB^j\widetilde\Psi L_\sB(\D_\sB^{\mbs-j}U)^i\D_\sB^\mbs U^i\sJ\rmdx}_{:=\mathbf{K}_{2,I}^{\mbs,j}}\\
    &+\sum_{j=1}^\mbs\underline{\int (\D_\sB^j\widetilde\Psi^2-2\widetilde\Psi \D_\sB^j\widetilde\Psi) L_\sB(\D_\sB^{\mbs-j}U)^i\D_\sB^\mbs U^i\sJ\rmdx}_{\mathbf{K}_{2,II}^{\mbs,j}},\\
    \mathbf{K}_4^\mbs=&\sum_{j=1}^\mbs\underline{2\int \widetilde\Psi \D_\sB^{j}\pa_{\sB,\ell}\widetilde\Psi \SS_\sB(\D_\sB^{\mbs-j}U)_\ell^i\D_\sB^\mbs U^i\sJ\rmdx}_{:=\mathbf{K}_{4,I}^{\mbs,j}}\\
    &+\underline{\int (\D_\sB^{j}\pa_{\sB,\ell}\widetilde\Psi^2-2\widetilde\Psi \pa_{\sB,\ell}\D_\sB^j\widetilde\Psi) \SS_\sB(\D_\sB^{\mbs-j}U)_\ell^i\D_\sB^\mbs U^i\sJ\rmdx}_{\mathbf{K}_{4,II}^{\mbs,j}}.
\end{align*}
The precise structures of these summand are not very important, rather the derivative count is the focus. Notice $\mathbf{K}_{2,I}^{\mbs,j}$ and $\mathbf{K}_{4,I}^{\mbs,j}$ are of the following type:
\begin{equation}\label{def-QQ}
\QQ_j:=\int \sJ\D_\sB^\mbs U\widetilde\Psi\D_\sB^j\widetilde\Psi\D_\sB^{\mbs+2-j}U\rmdx, \quad 1\leq j\leq \mbs+1.
\end{equation}
We claim that 
\begin{equation}\label{est-QQ}
|\QQ_j|\leq \omega|\sJ^{\frac{1}{2}}\widetilde\Psi\D_\sB^{\mbs+1} U|_2^2+C(\omega)(\cE(t)^2+\cE^{\frac{3}{2}}(t)),
\end{equation}
for all $\omega\in (0,1)$. Indeed, for $j=1$, it follows from \eqref{cE-sigma-a priori-bound}, Lemma \ref{sobolev-euler}, H\"older's inequality and Young's inequality that
\begin{equation}\label{Q1}
|\QQ_1|\leq  \omega|\sJ^{\frac{1}{2}}\widetilde\Psi\D_\sB^{\mbs+1} U|_2^2+C(\omega)|\D_\sB \widetilde\Psi|_\infty^2|\D_\sB^\mbs U|_2^2\leq \omega|\sJ^{\frac{1}{2}}\widetilde\Psi\D_\sB^{\mbs+1} U|_2^2+C(\omega)\cE(t)^2.
\end{equation}
Now suppose \eqref{est-QQ} holds for $j=k$ with integers $k\in[1,\mbs]$, we want to prove that \eqref{est-QQ} also holds for $j=k+1$. In fact, from Lemma \ref{green-formula}, H\"older's inequalty and Young's inequality, it holds that
\begin{align}\label{start-Q}
    \QQ_{k+1}=&-\int \sJ\D_\sB^{\mbs+1} U \widetilde\Psi\D_{\sB}^{k}\widetilde\Psi\D_\sB^{\mbs-k+1}U\rmdx-\int \sJ\D_\sB^\mbs U \D_\sB\widetilde\Psi\D_{\sB}^{k}\widetilde\Psi\D_\sB^{\mbs-k+1}U\rmdx\notag\\
    &-\underline{\int\sJ \D_\sB^\mbs U \widetilde\Psi\D_{\sB}^{k}\widetilde\Psi\D_\sB^{\mbs-k+2}U\rmdx}_{:=\tilde{\mathbb{Q}}_1^k}\\
    \leq &\omega|\sJ^{\frac{1}{2}}\widetilde\Psi\D_\sB^{\mbs+1} U|_2^2+\tilde{\mathbb{Q}}_1^k+C(\omega)\Big(|\D_\sB\widetilde\Psi|_\infty|\D_\sB^\mbs U|_2|\D_\sB^k\widetilde\Psi\D_\sB^{\mbs-k+1}U|_2+|\D_\sB^k\widetilde\Psi\D_\sB^{\mbs-k+1}U|_2^2\Big). \notag
\end{align}
One obtains from  Lemmas \ref{sobolev-euler} and \ref{lemma-com}, and H\"older's inequality that for all integers $k\in [1,\mbs]$, it holds that
\begin{equation*}
\begin{aligned}
|\D_\sB^k\widetilde \Psi\D_\sB^{\mbs-k+1}U|_2\leq& C\delta_{k}^1|\D_\sB\widetilde \Psi|_\infty|\D_\sB^\mbs U|_2+(1-\delta_{k}^1\!-\!\delta_{k}^\mbs)|\D_\sB^k\widetilde \Psi|_3|\D_\sB^{\mbs-k+1}U|_6\\
&+C\delta_{k}^\mbs|\D_\sB^\mbs \widetilde \Psi|_2|\D_\sB U|_\infty\leq  C\|\widetilde \Psi\|_{\sB,(\mbs)}\|U\|_{\sB,(\mbs)},
\end{aligned}    
\end{equation*} 
substituting which into \eqref{start-Q}, and using \eqref{cE-sigma-a priori-bound},  Lemma \ref{sobolev-euler}, H\"older's inequality and Young's inequality, one has
\[
\QQ_{k+1}\leq \omega|\sJ^{\frac{1}{2}}\widetilde\Psi\D_\sB^{\mbs+1} U|_2^2+C(\omega)(\cE(t)^2+\cE^{\frac{3}{2}}(t))+\tilde\QQ_1^k.
\]
Since $\tilde\QQ_1^k$ has the same form of $\QQ_k$, one has thus proved the claim \eqref{est-QQ}.

One can check that $\mathbf{K}_{2,I}^{\mbs,j}$ and $\mathbf{K}_{4,I}^{\mbs,j}$ are of the forms $\QQ_j$ and $\QQ_{j+1}$ defined in \eqref{def-QQ}, respectively and $\mathbf{K}_{2,II}^{\mbs,j}$ and $\mathbf{K}_{2,II}^{\mbs,j}$ are of the forms $\EE_{j,0}$ and $\EE_{j+1,0}$ defined in \eqref{s4-claim1}, respectively with $\PP_j^c$ being replaced by $\D_\sB^j\widetilde\Psi^2-2\widetilde\Psi \D_\sB^j\widetilde\Psi$. Hence, it follows from a similar approach that
\begin{equation}\label{K2s-K4s}
    |\mathbf{K}_2^\mbs|+|\mathbf{K}_4^\mbs|\leq \frac{\al}{8}|\sJ^{\frac{1}{2}}\widetilde\Psi\D_\sB^{\mbs+1} U|_2^2+C(\cE(t)^2+\cE^{\frac{3}{2}}(t)).
\end{equation}
Substituting \eqref{K1}--\eqref{KM2,4tos-1} and \eqref{K2s-K4s} into \eqref{morder-local-uniform}, and choosing $\omega$ sufficiently small lead to the desired result of this lemma. 
\end{proof}

\subsubsection{Closing energy estimates}\label{subsub-}
Collecting the estimates in Lemmas \ref{uni-psi}--\ref{lemma-6-2}, there exists a positive constant $C$ which is independent of $\sigma$ and depends only on $(\alpha,\beta,\delta,\gamma,\mbs)$ such that for all $0\leq t\leq \otob{T}$,
\begin{equation}\label{dt-cE}
\frac{\mathrm{d}}{\dt}\cE_\sigma(t) +\frac{\al}{8}\sum_{j=1}^{\mbs+1}\Big(\absb{\Psi_{\sigma}\nabla_{\sB_{\sigma}}^{j} U_{\sigma}}_2^2+\sigma\absb{\Phi_{\sigma}\nabla_{\sB_{\sigma}}^{j} U_{\sigma}}_2^2\Big)\leq C\sum_{j=2}^4 \cE_{\sigma}(t)^\frac{j}{2}.
\end{equation}
Integrating \eqref{dt-cE} over $[0,t]$ gives
\begin{equation*}
\cE_{\sigma}(t)\leq \cE(0)+Ct\sup_{s\in[0,t]} \sum_{j=2}^4 \cE_{\sigma}(s)^\frac{j}{2}, 
\end{equation*}
which, along with the {\it a priori} bound \eqref{cE-sigma-a priori-bound}, yields that 
\begin{equation}\label{close}
\cE_{\sigma}(t)\leq \cE(0)+4C\otob{T}\sum_{j=2}^4 \cE(0)^\frac{j}{2}= \frac{3}{2}\cE(0),
\end{equation}
for all $0\leq t\leq \otob{T}=\min\{T^{*}_\sigma,T_{**}\}$, provided 
\begin{equation}\label{T_*-define}
T_{**}=\frac{1}{8C\big(1+\cE(0)^\frac{1}{2}+\cE(0)\big)}.
\end{equation}

Now, we extend the solution $U_{\sigma}$ obtained in Theorem \ref{existence-sigma} from the time interval $[0,T^{*}_\sigma]$ to $[0,T_{**}]$ which is independent of $0<\sigma<1$. Indeed, assuming that $\overline T^*$ is the maximal life span of the local-in-time solution $U_{\sigma}$ and letting $\overline T^*<T_{**}$ without of loss generality, then according to  \eqref{close}, one has
\begin{equation}\label{cE-sigma-leq-C}
\sup_{t\in [0,\overline T^*)}\cE_\sigma (t)\leq 2\cE(0).
\end{equation}
Next, one can show the following lemma.
\begin{Lemma}\label{lemma-equiv-sigma}
It holds that
\begin{align}\label{equiv-sigma}
\sup_{t\in [0,\overline{T}^*)}\normf{F_{\sigma}}_\mbs&\leq  C(T_{**})\sup_{t\in [0,\overline{T}^*)}\sum_{j=1}^\mbs \absb{\sJ^\frac{1}{2}_{\sigma}\nabla_{\sB_\sigma}^j F_{\sigma}}_2,\notag\\
\sum_{j=1}^{\mbs+1} \int_0^{\overline{T}^*}\absf{\trho_0^c\nabla^{j} U_{\sigma}}_2^2\,\ds&\leq C(T_{**})\sum_{j=1}^{\mbs+1} \int_0^{\overline{T}^*}\absb{ \Psi_{\sigma}\nabla_{\sB_{\sigma}}^{j} U_{\sigma}}_2^2\,\ds,\\
\sum_{j=1}^{\mbs+1} \int_0^{\overline{T}^*}\absf{\trho_0^c\nabla^{j} U_{\sigma}}_2^2\,\ds&\leq C(T_{**})\sum_{j=1}^{\mbs+1} \int_0^{\overline{T}^*}\absb{\Phi_{\sigma}\nabla_{\sB_{\sigma}}^{j} U_{\sigma}}_2^2\,\ds,\notag
\end{align}
where $F_{\sigma}$ can be any one of the quantities in $(\Psi_{\sigma},\Phi_{\sigma},U_{\sigma})$, and  $C(T_{**})>0$ is a constant independent of $\sigma$ and  depends only on $(\eta_0,\alpha,\beta,\gamma,\delta,\mbs,T_{**})$.
\end{Lemma}
\begin{proof}
Since \eqref{J-sigma-uniform-} holds, we start with the second order estimates. Indeed, on the one hand, one has the following inequality:
\begin{equation}\label{lemma-equiv-sigma-1}
\absf{\nabla^2\eta_{\sigma}}_2\leq C+\int_0^t \absf{\nabla^2 U_{\sigma}}_2\,\ds;
\end{equation}
on the other hand, it follows from \eqref{J-sigma-uniform-} and Lemmas \ref{sobolev-euler}--\ref{equivalence-euler-lagrange} that
\begin{equation}\label{lemma-equiv-sigma-2}
\begin{aligned}
\absf{\nabla^2 F_{\sigma}}_2&\leq C\big(\absf{\nabla_{\sB_{\sigma}}^2 F_{\sigma}}_2+\absf{\nabla^2\eta_{\sigma}}_2\absf{\nabla_{\sB_{\sigma}} F_{\sigma}}_\infty\big)
\leq C(1+\absf{\nabla^2\eta_{\sigma}}_2)\sum_{j=1}^\mbs \absb{\sJ^\frac{1}{2}_{\sigma}\nabla_{\sB_{\sigma}}^j F_{\sigma}}_2.
\end{aligned}
\end{equation}
Thus, one can obtain from \eqref{T_*-define}--\eqref{cE-sigma-leq-C} and \eqref{lemma-equiv-sigma-1}--\eqref{lemma-equiv-sigma-2} that
\begin{equation*} 
\absf{\nabla^2\eta_\sigma}_2\leq C+ CT_{**}+C\int_0^t \absf{\nabla^2 \eta_\sigma}_2\,\ds,
\end{equation*}
which, along with Gr\"onwall's inequality and \eqref{lemma-equiv-sigma-2} with $F_{\sigma}=U_{\sigma}$, yields 
\begin{equation}
\begin{aligned}
&\sup_{t\in [0,\overline T^*)}\absf{\nabla^2\eta_{\sigma}}_2\leq C(T_{**}),\quad \sup_{t\in [0,\overline T^*)}\absf{\nabla^2 U_{\sigma}}_2\leq C(T_{**})\sup_{t\in [0,\overline T^*)}\sum_{j=1}^\mbs \absb{\sJ^\frac{1}{2}_{\sigma}\nabla_{\sB_{\sigma}}^j U_{\sigma}}_2.
\end{aligned}
\end{equation}
Consequently, the estimates of $(\nabla^2\Psi_{\sigma},\nabla^2\Phi_{\sigma})$ follow easily by \eqref{lemma-equiv-sigma-2}.

The proof for the estimates of $(\nabla^k \Psi_{\sigma},\nabla^k \Phi_{\sigma},\nabla^k U_{\sigma})$ for $k\in[2,\mbs]$, and $\eqref{equiv-sigma}_2$--$\eqref{equiv-sigma}_3$ is similar as the above, we omit the proof for brevity.
\end{proof}

As a consequence, based on Lemma \ref{lemma-equiv-sigma}, one can get from \eqref{cE-sigma-leq-C} and the weak convergence that for any time sequence $0<t_k<\overline T^*$ with $t_k\to \overline T^*$, there exist a subsequence $t_{k_\ell}$ and functions $\Psi_{\sigma}(\overline T^*,x)$, $\Phi_{\sigma}(\overline T^*,x)$ and $U_{\sigma}(\overline T^*,x)$ such that
\begin{equation*}
\begin{aligned}
&(\Psi_{\sigma},\Phi_{\sigma},U_{\sigma})(t_{k_\ell},x) \rightharpoonup (\Psi_{\sigma},\Phi_{\sigma},U_{\sigma})(\overline T^*,x) \ \ \text{weakly in } H^\mbs,
\end{aligned}
\end{equation*}
which, along with the lower semi-continuity of the weak convergence and \eqref{cE-sigma-leq-C}, leads to
\begin{equation*}
\cE_\sigma(\overline T^*)\leq \liminf_{t_{k_\ell}\to \overline{T}^*}\cE_\sigma (t_{k_\ell})\leq 2\cE(0).
\end{equation*}
This means that $\Psi_{\sigma}(\overline T^*,x)$, $\Phi_{\sigma}(\overline T^*,x)$ and $U_{\sigma}(\overline T^*,x)$ satisfy all the initial assumptions in Theorem \ref{existence-sigma}. Consequently, by Theorem \ref{existence-sigma}, there exists a positive time $T^*_0$ such that $U_{\sigma}$ becomes the unique classical solution of \eqref{nonlinear-N-case1} on time interval $[0,\overline T^*+T^*_0]$, which contradicts to the maximality of $\overline T^*$. Therefore, $\overline T^*=T_{**}$.

\subsection{Taking the limit as $\sigma\to 0$}
From Lemmas \ref{lemma-equiv-sigma} and \ref{equivalence-euler-lagrange}, and Theorem \ref{existence-sigma}, there exists a time $T_{**}>0$ which depends only on $(\varrho_0,U_0,\alpha,\beta,\delta,\gamma,\mbs)$, such that for each $0<\sigma<1$, the problem \eqref{nonlinear-N-case1} admits a unique classical solution $U_{\sigma}$ in $[0,T_{**}]\times\BB_1$ satisfying the uniform estimate
\begin{equation}\label{6..18}
\begin{aligned}
&\sup_{t\in [0, T_{**}]}\Big(\|\Psi_{\sigma}(t)\|_\mbs^2+\|\Phi_{\sigma}(t)\|_\mbs^2+\|U_{\sigma}(t)\|_\mbs^2\Big)\\
&+\sum_{j=1}^{\mbs+1}\int_0^{T_{**}}\Big(\absf{(\trho_0^{\frac{\delta-1}{2}}\nabla^{j} U_{\sigma}}_2^2+\sigma\absf{\trho_0^{\frac{\gamma-1}{2}}\nabla^{j} U_{\sigma}}_2^2\Big)\,\ds\leq C(T_{**}),
\end{aligned}
\end{equation}
where $C(T_{**})>0$ depends only on $(\eta_0,U_0,\alpha,\beta,\delta,\mbs,\gamma,T_{**})$. Then, via the weak convergence arguments, one can find a subsequence (still denote by) $\{U_{\sigma}\}_{\sigma>0}$, a function $U$ and $(\Phi,\Psi)$ naturally defined such that
\begin{equation}\label{weak-sigma-}
(\Psi_{\sigma},\Phi_{\sigma},U_{\sigma}) \rightharpoonup (\Psi,\Phi,U) \ \ \text{weakly* in } L^\infty([0,T_{**}];H^\mbs),
\end{equation}
as well as for $1\leq j\leq \mbs+1$,
\begin{equation}\label{weak-sigma-2}
\begin{aligned}
\trho_0^{\frac{\delta-1}{2}}\nabla^j U_{\sigma} \rightharpoonup \trho_0^{\frac{\delta-1}{2}} \nabla^j U \ \ &\text{weakly  in } L^2([0,T_{**}];L^2),\\
\sqrt{\sigma} \trho_0^{\frac{\gamma-1}{2}} \nabla^j U_{\sigma} \rightharpoonup 0 \ \ &\text{weakly  in } L^2([0,T_{**}];L^2).
\end{aligned}
\end{equation}
In addition, \eqref{cE-sigma-leq-C} without the subscript $\sigma$ holds due to the lower semi-continuity of weak convergence.

Next, it follows from $\eqref{nonlinear-N-case1}_1$, \eqref{6..18} and Lemma \ref{sobolev-euler} that
\begin{align*}
\sum_{k=0}^{\mbs-1}\absf{\nabla_{\sB_\sigma}^k(\Phi_\sigma)_t}_2&\leq C\sum_{k=0}^{\mbs-1}\absf{\nabla_{\sB_\sigma}^k(\Phi_\sigma\dive_{\sB_\sigma}U_\sigma)}_2\\
&\leq C\sum_{k=1}^{\mbs-1}\sum_{j=0}^{k-1} \absf{\nabla_{\sB_\sigma}^j\Phi_\sigma}_\infty\absf{\nabla_{\sB_\sigma}^{k-j+1} U_\sigma}_2+C\sum_{k=0}^{\mbs-1}\absf{\nabla_{\sB_\sigma}^k\Phi_\sigma}_2\absf{\nabla_{\sB_\sigma}  U_\sigma}_\infty\leq C(T_{**}),\notag
\end{align*}
which, along with $\eqref{weak-sigma-}_1$, the same proof of Lemmas \ref{lemma-equiv-sigma} and \ref{Ablemma}, leads to
\begin{equation}
\Psi_{\sigma} \to \Psi \ \ \text{in }C([0,T_*];H^{\mbs-1}) \ \ \text{as }\sigma\to 0.
\end{equation}
Based on $\eqref{nonlinear-N-case1}_2$ and the above discussion, one can also obtain that
\begin{equation}
\Phi_{\sigma} \to \Phi \ \ \text{in }C([0,T_*];H^{\mbs-1}) \ \ \text{as }\sigma\to 0.
\end{equation}

Thus, by passing  to the limit $\sigma\to 0$ in \eqref{nonlinear-N-case1}, one shows that \eqref{lagrange-case1} holds for $U$, and hence, completes the proof of Theorem \ref{existence-nonlinear}.

\subsection{Proof of Theorem \ref{theorem-local-1}} Define
\begin{equation*}
\varrho(t,x):=\Big(\dfrac{\gamma-1}{2\sqrt{\gamma}}\Phi(t,x)\Big)^\frac{2}{1-\gamma}=\trho_0(x) \sJ^{-1}(t,x).
\end{equation*}
It follows from \eqref{Phi-def} that
\begin{equation}\label{phi-psi}
\Phi(t,x)=\frac{2\sqrt{\gamma}}{\gamma-1}\varrho(t,x)^\frac{\gamma-1}{2},\quad \Psi(t,x)=\varrho(t,x)^\frac{\delta-1}{2}.
\end{equation}

Thus, based on \eqref{phi-psi} and $\varrho\sJ=\varrho_0\sJ_0$, one can replace the quantities $(\Phi,\Psi)$ in \eqref{lagrange-case1}--\eqref{lagrange-case2} by $\varrho$ to recover \eqref{dacoro}.

It remains to prove that  $(\varrho,U,\eta)$ is a classical solution to \eqref{dacoro} as defined in Definition \ref{definition-lag} when $\mbs=3$. The following lemma will be used in our proof. 
\begin{Lemma}\cite{b-r-F}\label{lemm6.1} Let the function $f(t,x)\in L^2([0,T];L^2)$, then there exists a sequence $\tilde s_k$ such that
\[
\tilde s_k\to 0,\quad \text{and}\quad \tilde s_k|f(x,\tilde s_k)|_2^2\to 0,\quad \text{as}\,\, k\to \infty.
\]
    
\end{Lemma}

By the classical Sobolev embedding theorem, it is clear that
\[
(\varrho,\varrho_t,\D\varrho^\delta,\D\varrho^\gamma,U,\D U,\eta_t)\in C([0,T_*]\times\bar\BB_1),
\]
so it remains to prove that
\[
(U_t,\varrho^{\delta-1}L_{\sB} (U))\in C([0,T_*]\times\bar\BB_1).
\]
From \eqref{lagrange-case1} and the regularities of $\Phi$ and $\Psi$, one obtains that $(\Phi,\Psi)\in C^1([0,T_*]\times\bar{\BB}_1)$.

\noindent \underline{{\bf Step 1: The continuity of $U_t$.}} We differentiate  \eqref{lagrange-case1}$_3$ (with $\nu=1$) with respect to $t$ to obtain
\begin{equation}
\begin{aligned}\label{s6-fin-eq}
    &U^{i}_{tt}+\frac{\gamma-1}{4} \pa_{\sB,i}\pt(\Phi^2)+\frac{\gamma-1}{4} [\pt,\pa_{\sB,i}]\Phi^2\\
    =&\Psi^2 L_{\sB}(U_t)^i+\underline{\pt(\Psi^2 L_{\sB}(U)^i)-\Psi^2 L_{\sB}(U_t)^i}_{:=\GG_1}+ \frac{\delta}{\delta-1}\partial_{\sB,\ell}(\Psi^2) \SS_\sB(U_t)^i_\ell\\
   &+\frac{\delta}{\delta-1}\underline{\pt(\partial_{\sB,\ell}(\Psi^2) \SS_\sB(U)^i_\ell)-\partial_{\sB,\ell}(\Psi^2) \SS_\sB(U_t)^i_\ell}_{:=\GG_2},
\end{aligned}
\end{equation}
which, along with the regularities of $(\Psi,\Phi,\sB,U,\sJ,\eta)$, yields that
\begin{equation}\label{s6-regu1}
    \D^2 U_t, U_{tt}\in L^2([0,T_*];L^2).
\end{equation}
Applying $\sJ\D_\sB^2 U_t^i\D_\sB^2 $ to \eqref{s6-fin-eq} and integrating over $\BB_1$, one obtains from \eqref{J-sigma-uniform-}, Lemmas \ref{sobolev-euler} and \ref{lemma-com}, H\"older's inequality and Young's inequality that
\begin{align*}
&\frac{1}{2}\frac{\rmd}{\rmd t}|\sJ^{\frac{1}{2}}\D_\sB^2 U_t|_2^2\underline{-\int\sJ\Psi^2\D_\sB^2(L_\sB(U_t)^i)\D_\sB^2U_t^i\rmdx}_{:=\GG_3}\\
=&\frac{1}{2}\int \dive_\sB U\sJ |\D^2_\sB U_t|^2\rmdx-\int \sJ \D_\sB^2 U_t^i [\D_\sB^2, \pt]U_t^i\rmdx\\
&\underline{-\frac{\gamma-1}{2}\int\sJ\Phi\D_\sB^2\pa_{\sB,i}\pt\Phi\D_\sB^2 U_t^i\rmdx}_{:=\GG_4}-\frac{\gamma-1}{2}\int\sJ[\D_\sB^2\pa_{\sB,i},\Phi]\pt\Phi\D_\sB^2 U_t^i\rmdx\\
&+\underline{\int\sJ [\D_\sB^2,\Psi^2]L_\sB(U_t)^i \D_\sB^2 U_t^i\rmdx}_{:\GG_5}
+\underline{\int\sJ\D_\sB^2\GG_1\D_\sB^2 U_t^i\rmdx}_{:=\GG_6}\\
&+\underline{\int\sJ\D_\sB^2\GG_2\D_\sB^2 U_t^i\rmdx}_{:=\GG_7}-\underline{\frac{\gamma-1}{4}\int\sJ\D_\sB^2 ([\pt,\pa_{\sB,i}]\Phi^2) \D_\sB^2 U_t^i \rmdx}_{:=\GG_8}\\
&+\frac{\delta}{\delta-1}\underline{\int\sJ\D_\sB^2(\partial_{\sB,\ell}(\Psi^2) \SS_\sB(U_t)^i_\ell)\D_\sB^2 U_t^i\rmdx}_{:=\GG_9}\\
\leq& C|\D_\sB U|_\infty|\D_\sB^2 U_t|_2^2+C|\D_\sB^2 U_t|_2\|U\|_{\sB,(3)}\|U_t\|_{\sB,(2)}\\
&+C\|\D_\sB \Phi\|_{\sB,(2)}\|\pt\Phi\|_{\sB,(2)}|\D_\sB^2 U_t|_2+\sum_{j=4}^9\GG_j\leq C(1+|\D_\sB^2U_t|_2^2)+\sum_{j=4}^9\GG_j.
\end{align*}
It follows similarly from \eqref{K1} that
\begin{align}\label{s6-G3}
    \GG_3\geq& \frac{\al}{2}|\sJ^{\frac{1}{2}}\Psi\D_\sB^3U_t|_2^2-C|\D_\sB^2 U_t|_2^2.
\end{align}
We keep $\GG_4$ for the moment. By using a similar argument as those presented in \eqref{est-QQ} and Lemma \ref{c4lem3}, one obtains from Lemmas \ref{sobolev-euler}--\ref{equivalence-euler-lagrange} and \ref{green-formula}, H\"older's inequality and Young's inequality that for any $\omega\in(0,1)$ and integers $j\in[1,3]$, it holds that 
\begin{equation}
\begin{aligned}\label{est-G-s6}
 &\Big|\int\sJ\D_\sB^j(\Psi^2)\D_\sB^{4-j}U_t\D_\sB^2 U_t\rmdx\Big|
 \leq \omega|\sJ^{\frac{1}{2}}\Psi\D_\sB^3 U_t|_2^2+C(\omega)(1+|\D_\sB^2 U_t|_2^2).
\end{aligned}
\end{equation}
It follows that
\begin{align}\label{s6-G5}
|\GG_5|\leq&\frac{\al}{16}|\sJ^{\frac{1}{2}}\Psi\D_\sB^3 U_t|_2^2+C(1+|\D_\sB^2 U_t|_2^2).
\end{align}

For $\GG_6$ and $\GG_7$, one obtains from \eqref{pt-commu-eplct-fml}, Lemmas \ref{sobolev-euler}--\ref{equivalence-euler-lagrange} and \ref{green-formula}, H\"older's inequality and Young's inequality 
\begin{equation}
\begin{aligned}
|\GG_6|\leq& C|\pt\Psi|_\infty|\Psi\D_\sB^4 U|_2|\D_\sB^2 U_t|_2+C|[\D_\sB^2,\Psi\pt\Psi]\D_\sB^2 U|_2|\D_\sB^2 U_t|_2\notag\\
&+C\sum_{j=1}^2|\D_\sB^2(\Psi^2)|_6|\D_\sB^j U|_6|\D_\sB^{3-j}U|_6|\D_\sB^2 U_t|_2\notag\\
&+C|\D_\sB(\Psi^2)|_\infty|\D_\sB^2 U_t|_2(|\D_\sB^3U|_2|\D_\sB U|_\infty+|\D_\sB^2 U|_3|\D_\sB^2 U|_6)\notag\\
&+C|\Psi\D_\sB^2 U_t|_2\big(|\Psi\D_\sB^3 U|_6|\D_\sB^2 U|_3+|\D_\sB U|_\infty|\Psi\D_\sB^4 U|_2\big)\notag\\
&+C|\Psi\D_\sB^4 U|_2|\D_\sB^2 U|_6|\Psi\D_\sB^2 U_t|_2+C|\D_\sB^3 U|_2|\Psi\D_\sB^3 U|_6|\Psi\D_\sB^2 U_t|_3\notag\\
\leq& C(1+|\D_\sB^2 U_t|_2^2)+C|\Psi\D_\sB^4 U|_2^2+\frac{\al}{16}|\sJ^\frac{1}{2}\Psi\D_\sB^3U_t|_2^2,\notag\\
|\GG_7|\leq& C\|\pt\Psi\|_{\sB,(2)}\|\D_\sB\Psi\|_{\sB,(2)}\|\D_\sB U\|_{\sB,(2)}|\D_\sB^2 U_t|_2\notag\\
&+C\|\Psi\|_{\sB,(2)}\|\D_\sB U\|_{\sB,(2)}\|[\D_\sB,\pt]\Psi\|_{\sB,(2)}|\D_\sB^2 U_t|_2\notag\\
&+C\underline{\int\sJ\Psi\D_\sB^2\pa_{\sB,\ell}\pt\Psi\SS_\sB(U)_\ell^i\D_\sB^2 U_t^i\rmdx}_{:=\GG_{10}}\notag\\
&+C\int\sJ[\D_\sB^2,\Psi\SS_\sB(U)_\ell^i]\pa_{\sB,\ell}\pt\Psi\SS_\sB(U)_\ell^i\D_\sB^2 U_t^i\rmdx\notag\\
&+C\|\Psi\|_{\sB,(2)}\|\D_\sB U\|_{\sB,(2)}^2\|\D_\sB\Psi\|_{\sB,(2)}^2|\D_\sB^2 U_t|_2\leq C(1+|\D_\sB^2 U_t|_2^2)+C\GG_{10},\notag
\end{aligned}   
\end{equation}
where 
\begin{align}\label{s6-G10}
    \GG_{10}=&-\int\sJ\pa_{\sB,\ell}(\Psi\SS_\sB(U)_\ell^i)\D_\sB^2\pt\Psi\D_\sB^2U_t^i\rmdx-\int\sJ\Psi\SS_\sB(U)_\ell^i\D_\sB^2\pt\Psi\pa_{\sB,\ell}\D_\sB^2U_t^i\rmdx\notag\\
    \leq & C|\Psi\SS_\sB(U)_\ell^i|_\infty|\D_\sB^2\pt\Psi|_2|\D_\sB^2 U_t|_2+\omega|\sJ^\frac{1}{2}\Psi\D_\sB^3 U_t|_2^2+C|\D_\sB U|_\infty^2|\D_\sB^2\pt\Psi|_2^2\\
    \leq& C(1+|\D_\sB^2 U_t|_2^2)+\omega|\sJ^\frac{1}{2}\Psi\D_\sB^3 U_t|_2^2.\notag
\end{align}
For $\GG_8$, it follows from \eqref{pt-commu-eplct-fml}, Lemmas \ref{sobolev-euler}--\ref{equivalence-euler-lagrange} and \ref{green-formula}, H\"older's inequality and Young's inequality that
\begin{align}\label{s6-G8}
    \GG_8\leq C\|\D_\sB U\|_{\sB,(2)}\|\D_\sB\Psi\|_{\sB,(2)}|\D_\sB^2 U_t|_2\leq C(1+|\D_\sB^2 U_t|_2^2).
\end{align}
We then treat $\GG_9$. By using \eqref{est-G-s6}, one has 
\begin{equation}\label{s6-G9}
\GG_9=\sum_{j=0}^2\bar\beta_j\int\sJ\D_\sB^2 U_t^i\D_\sB^{j+1}(\Psi^2)\D_\sB^{2-j}\SS_\sB (U_t)_\ell^i\rmdx\leq \frac{\al}{16}|\sJ^{\frac{1}{2}}\Psi\D_\sB^3 U_t|_2^2+C(1+|\D_\sB^2 U_t|_2^2),
\end{equation}
where $\{\bar{\beta}_j\}_{j=0}^2$ are binomial constants. Combining \eqref{s6-G5}--\eqref{s6-G9} yields that
\begin{equation}\label{s6-est-01}
\begin{aligned}
&\frac{1}{2}\frac{\rmd}{\rmd t}|\sJ^{\frac{1}{2}}\D_\sB^2 U_t|_2^2+\frac{\al}{4}|\Psi\D_\sB^3 U_t|_2^2
    \leq C(1+|\D_\sB^2 U_t|_2^2+|\Psi\D_\sB^4 U|_2^2)+\GG_4.
\end{aligned}
\end{equation}

Next, differentiating \eqref{lagrange-case1}$_2$ with respect to $t$ yields
\begin{equation*} 
    \Phi_{tt}+\frac{\gamma-1}{2}\Phi_t\dive_\sB U+\frac{\gamma-1}{2}\Phi[\dive_\sB,\pt]U+\frac{\gamma-1}{2}\Phi\dive_\sB U_t=0.
\end{equation*}
Applying $\sJ\D_\sB^2\Phi_t\D_\sB^2$ to above and integrating the resulting equation over $\BB_1$, one obtains from \eqref{J-sigma-uniform-}, Lemmas \ref{sobolev-euler} and \ref{lemma-com}, H\"older's inequality and Young's inequality that
\begin{align}\label{s6-est-02}
\frac{1}{2}\frac{\rmd}{\rmd t}|\sJ^{\frac{1}{2}}\D_\sB^2\Phi_t|_2^2
=&\frac{1}{2}\int \sJ\dive_\sB U|\D_\sB^2 \Phi_t|^2\rmdx-\int\sJ\D_\sB^2 \Phi_t[\D_\sB^2,\pt]\Phi_t\rmdx\notag\\
&-\frac{\gamma-1}{2}\int\sJ\D_\sB^2\Phi_t\D_\sB^2\Big((\Phi_t\dive_\sB U)+(\Phi[\dive_\sB,\pt]U)\Big)\rmdx\notag\\
&\underline{-\frac{\gamma-1}{2}\int\sJ\D_\sB^2\Phi_t\Phi\D_\sB^2\dive_\sB U_t\rmdx}_{:=\GG_{11}}\\
&-\frac{\gamma-1}{2}\int\sJ\D_\sB^2\Phi_t[\D_\sB^2,\Phi]\dive_\sB U_t\rmdx\notag \\
\leq& C|\dive_\sB U|_\infty|\D_\sB^2 \Phi_t|_2^2+C|\D_\sB^2 \Phi_t|_2\|U\|_{\sB,(3)}\|\Phi_t\|_{\sB,(2)}\notag\\
&+\!C |\D_\sB^2 \Phi_t|_2\big(\|\Phi_t\|_{\sB,(2)}\|\dive_\sB U\|_{\sB,(2)}+\|\D_\sB U\|_{\sB,(2)}^2\|\Phi\|_{\sB,(2)}\big)\notag\\
&+\!\GG_{11}\!\!+\!C|\D_\sB^2 \Phi_t|_2\|\D_\sB \Phi\|_{\sB,(2)}\|\D_\sB U_t\|_{\sB,(1)}\!\leq \! \GG_{11}\!+\!C(1\!+\!|\D_\sB^2 U_t|_2^2).\notag
\end{align}
By using Lemmas \ref{sobolev-embedding}--\ref{equivalence-euler-lagrange}, and H\"older's inequality, one obtains
\begin{align}\label{s6-g4g11}
\GG_4+\GG_{11}=&-\frac{\gamma-1}{2}\int\sJ\Phi\pa_{\sB,i}(\D_\sB^2\Phi_t\D_\sB^2 U_t^i)\rmdx\notag\\
=&\frac{\gamma-1}{2}\int\sJ\pa_{\sB,i}\Phi(\D_\sB^2\Phi_t\D_\sB^2 U_t^i)\rmdx\\
\leq& C|\D_\sB\Phi|_\infty|\D_\sB^2 \Phi_t|_2|\D_\sB^2 U_t|_2\leq C(1+|\D_\sB^2 U_t|_2^2).\notag
\end{align}
Collecting \eqref{s6-est-01}--\eqref{s6-g4g11}, one has
\begin{equation}
\begin{aligned}\label{s6-est-03}
    &\frac{1}{2}\frac{\rmd}{\rmd t}|\sJ^{\frac{1}{2}}\D_\sB^2(\Phi_t,U_t)|_2^2+\frac{\al}{4}|\Psi\D_\sB^3 U_t|_2^2
    \leq C(1+|\D_\sB^2 U_t|_2^2+|\Psi\D_\sB^4 U|_2^2).
\end{aligned}
\end{equation}
Multiplying both sides of \eqref{s6-est-03} with $s$ and integrating the resulting equation over $(\tilde\tau,t)$ for any given $\tilde\tau\in(0,t)$, one obtains
\begin{equation}\label{s6-est-111}
    t|\sJ^{\frac{1}{2}}\D_\sB^2(\Phi_t,U_t)|_2^2+\int_{\tilde\tau}^t s|\Psi\D_\sB^3 U_t|_2^2\ \rmd s\leq C\tilde\tau|\D_\sB^2 (\Phi_t,U_t)|_2^2+C(1+t).
\end{equation}
Using Lemma \ref{lemm6.1} to $\sJ^{\frac{1}{2}}\D_\sB^2(\Phi_t,U_t)$, there exists a sequence $\tilde s_k$ such that
\[
\tilde s_k\to 0,\quad\text{and}\quad \tilde s_k|\sJ^{\frac{1}{2}}\D_\sB^2(\Phi_t,U_t)|_2^2\to 0 \ \ \text{as} \ \ k\to \infty.
\]
Choosing $\tilde\tau=\tilde s_k\to 0$ in \eqref{s6-est-111}, one has
\[
t|\sJ^{\frac{1}{2}}\D_\sB^2(\Phi_t,U_t)|_2^2+\int_0^t s|\Psi \D_\sB^3 U_t|_2^2\rmd s\leq C(1+t),
\]
which implies that
\begin{equation}\label{s6-regu4}
t^{\frac{1}{2}}U_t\in L^\infty([0,T_*];H^2).
\end{equation}

According to the classical Sobolev embedding:
\begin{equation}\label{s6-embed}
L^\infty([0,T];H^1)\cap H^1([0,T];H^{-1})\hookrightarrow C([0,T];L^4),
\end{equation}
one obtains from \eqref{s6-regu1} and \eqref{s6-regu4} that $tU_t\in C([0,T_*];W^{1,4})$, and hence $U_t\in C((0,T_*]\times\bar\BB_1)$. 

\noindent \underline{\textbf{Step 2: The continuity of $\varrho^{\delta-1}L_\sB(U)$.}} From the equations \eqref{dacoro}$_2$, the regularities \eqref{6.01} and \eqref{s6-regu4}, one obtains that
\[
t\varrho^{\delta-1}L_\sB(U)\in L^\infty([0,T_*];H^2).
\]
Due to $\pt(\varrho^{\delta-1}L_\sB(U))\in L^2([0,T_*];L^2)$, one obtains similarly from \eqref{s6-embed} that 
$$t\varrho^{\delta-1}L_\sB(U)\in C([0,T_*];W^{1,4}),$$
which implies $\varrho^{\delta-1}L_\sB(U)\in C((0,T_*]\times \bar{\BB}_1)$.

The proof of Theorem \ref{theorem-local-1} is completed. 

\section{Global existence to the nonlinear problem without bulk viscosity}{}\label{section-global-uniform}

In \S \ref{section-global-uniform}--\S\ref{section9-old}, $C\geq 1$ will denote a generic constant that depends only on $(\alpha,\beta,\delta,\gamma,\mbs,\hat A_0,\hat A_0',\Omega_0)$, which may be different from line to line. The matrices $(\hat A_0,\hat A_0')$ are defined in Appendix \ref{appendix-affine solutions}.
Specially, $C(l_1,\cdots,l_k)\geq 1$ denotes a generic constant depending on $(C,l_1,\cdots,l_k)$. Besides, let 
$$\hat\eta_{(\varepsilon)}(t,x)=\hat A_{(\varepsilon)}(t)x$$
be the affine motion defined as in Appendix \ref{appendix-affine solutions}. For simplicity, we adopt notations in Appendix \ref{appendix-affine solutions} with the subscript $(\varepsilon)$ omitted in  \S \ref{section-global-uniform}--\S\ref{section9-old}.

\subsection{Reformulation via affine motions}\label{subsection-perturb-c1}
For establishing the global well-posedness to the problem \eqref{dacoro} under $(C_1)$, one crucial step is to find a suitable reformulation for \eqref{dacoro}. Motivated by the separable form of the affine motion $\hat\eta(t,x)=\hat A(t)x$ and the idea of Had\v{z}i\'c-Jang \cite{jang}, it is a natural way to let $\eta(t,x)=\hat A(t)\zeta(t,x)$ with unknown flow mapping $\zeta(t,x)$, satisfying
\begin{equation}\label{zeta-7.4}
\zeta_t(t,x)=V(t,x) \ \ \text{with} \ \ \zeta|_{t=0}=\zeta_0=\hat A_0^{-1}\eta_0,
\end{equation}
where $V=V(t,x)$ denotes the associated velocity of the flow mapping $\zeta$.

Consequently, we introduce the notations 
\begin{alignat}{2}
\sA&:=(\nabla\zeta)^{-1}&&\quad (\text{inverse of the Jacobian matrix}),\label{aA-J}\\
J&:=\det\nabla\zeta&&\quad (\text{Jacobian determinant}),\label{aA-J'}
\end{alignat}
then the relations between $(U,\sB,\sJ)$ (defined in \eqref{not-1}) and $(V,\sA,J)$ can be summarized as follows:
\begin{equation}
\begin{aligned}
U^i =& \hat A_j^i V^j+(\hat A_j^i)' \zeta^j,\quad \sB^i_j =(\hat A^{-1})^k_j\sA^i_k,\quad \sJ = J\det \hat A,\\
U_t^i =&\hat A_j^i V_t^j +2(\hat A_j^{i})'V^j +(\hat A_j^{i})''\zeta^j=\hat A_j^i V_t^j +2(\hat A_j^{i})'V^j +\varepsilon(\det\hat A)^{1-\gamma}(\hat A^{-1})_i^j\zeta^j,
\end{aligned}
\end{equation}
and hence, $(\Phi,\Psi)$ (defined in \eqref{Phi-def}) and $(L_\sB(U),\SS_\sB(U))$ (defined in \eqref{LL-SS}) take the following forms:
\begin{equation}\label{notation1}
\begin{aligned}
&\Phi=\frac{2\sqrt{\gamma}}{\gamma-1}(\det\hat A)^\frac{1-\gamma}{2}(\tilde\varrho_0J^{-1})^\frac{\gamma-1}{2},\quad \Psi=(\det\hat A)^\frac{1-\delta}{2}(\tilde\varrho_0J^{-1})^\frac{\delta-1}{2},\\[-4pt]
&L_\sB(U)^i= \alpha (\hat A^{-1})^m_\ell (\hat A^{-1})^p_\ell\hat A_q^i\sA^k_m(\sA^j_pV^q_{,j})_{,k}+(\alpha+\beta)(\hat A^{-1})^m_i\sA^k_m (\sA^j_q V^q_{,j})_{,k},\\
&\SS_{\sB}(U)^i_\ell=\alpha (\hat A^{-1})_\ell^p \hat A_q^i\sA_p^j V^q_{,j}+\alpha (\hat A^{-1})_i^p \hat A_q^\ell\sA_p^j  V^q_{,j}+\beta \sA_p^j V^p_{,j}\delta_{\ell}^i\\
&\quad \quad\quad\quad+\alpha (\hat A^{-1})_\ell^p (\hat A_p^{i})'+\alpha (\hat A^{-1})_i^p (\hat A_p^{\ell})'+\beta (\hat A^{-1})_j^p (\hat A_p^{j})' \delta^i_\ell.
\end{aligned}
\end{equation}

Next, to further simplify the notations, we set
\begin{equation}
\begin{aligned}
&\phi=\frac{2\sqrt{\gamma}}{\gamma-1}(\tilde\varrho_0J^{-1})^\frac{\gamma-1}{2},\quad \varphi=(\tilde\varrho_0J^{-1})^\frac{\delta-1}{2}, \\[-4pt]
&\hat A=\hat\mu \hat O \text{ with }\hat\mu=(\det\hat A)^\frac{1}{3},\quad \hat\Pi^s_\ell=(\hat O^{-1})_i^s(\hat O_\ell^i)', \\
&\hat\Lambda^{s\ell}=(\det\hat A)^\frac{2}{3}(\hat A^{-1})_i^s(\hat A^{-1})_i^\ell=(\hat O^{-1})_i^s(\hat O^{-1})_i^\ell,\quad \hat\Xi^{s\ell}=\alpha\Lambda^{\ell p} \hat\Pi^s_p+\alpha 
\hat\Lambda^{sp} \hat\Pi^\ell_p+\beta \hat\Lambda^{s\ell}\hat\Pi^p_p, 
\end{aligned}
\end{equation}
and
\begin{equation}\label{notation2} 
\begin{aligned}
&L_{\sA}(\hat\Lambda,V)^s=\alpha\hat\Lambda^{mp} \partial_{\sA,m}\partial_{\sA,p}V^s+(\alpha+\beta) \hat\Lambda^{sm} \partial_{\sA,m}\dive_{\sA}V,\\
&\SS_{\sA}(\hat\Lambda,V)^{sk}=\alpha\hat\Lambda^{kp} \partial_{\sA,p}V^s+\alpha\hat\Lambda^{sp}\partial_{\sA,p}V^k+\beta\hat\Lambda^{sk} \dive_{\sA} V.
\end{aligned}    
\end{equation}
Then \eqref{lagrange-case1}$_3$ can be rewritten as
\begin{equation}\label{V-case1}
\begin{aligned}
& V_t^s +2\hat\mu^{-1}\hat\mu' V^s+2\hat\Pi^s_j V^j +\varepsilon \hat\mu^{1-3\gamma} \hat\Lambda^{sj}\zeta^j+\frac{\gamma-1}{2} \hat\mu^{1-3\gamma} \hat\Lambda^{sk}\phi  \partial_{\sA,k} \phi\\
=&\nu \hat\mu^{1-3\delta} \Big(\varphi^2 L_\sA(\hat\Lambda,V)^s+\frac{2\delta}{\delta-1}\varphi \partial_{\sA,k}\varphi \SS_\sA(\hat\Lambda,V)^{sk}\Big)\\
&+ \frac{2\delta\nu}{\delta-1}\hat\mu^{1-3\delta} \varphi \partial_{\sA,k}\varphi\big((2\alpha+3\beta)\hat\mu^{-1}\hat\mu'\hat\Lambda^{sk} + \hat\Xi^{sk}\big).
\end{aligned}
\end{equation}

Now, rescale the time variable $t\mapsto \tau$ via 
\begin{equation}\label{tau2}
\frac{\mathrm{d}\tau}{\dt}=\frac{1}{\hat\mu}>0 \ \ \text{with} \ \ \tau(0)=0.
\end{equation}
Since $\tau'(t)>0$ for all $t\in [0,\infty)$, $\tau(t)$ is strictly increasing on $[0,\infty)$, and inverse function theorem implies that $\tau(t)$ and its inverse function $t(\tau)$ are bijective for $t\in [0,\infty)$ and $\tau\in [0,\infty)$, respectively. With this new time variable $\tau$, we introduce the flow mapping $\xi=\xi(\tau,x)$ and the corresponding velocity $W=W(\tau,x)$ such that
\begin{equation}\label{notation3''}
\xi(\tau,x)=\zeta (t(\tau),x),\quad 
\xi_\tau(\tau,x)=W(\tau,x)  \ \text{ with } \ \xi|_{\tau=0}=\xi_0=\zeta_0,
\end{equation}
and further let
\begin{equation}\label{notation3}
\hat\Gamma^s_\ell=(\hat O^{-1})_i^s(\hat O_\ell^i)_\tau=\hat\mu\hat\Pi^s_\ell, \ \ \hat\digamma^{s\ell}=\alpha\Lambda^{\ell p} \hat\Gamma^s_p+\alpha 
\hat\Lambda^{sp} \hat\Gamma^\ell_p+\beta \hat\Lambda^{s\ell}\hat\Gamma^p_p=\hat\mu\hat\Xi^{s\ell}.
\end{equation}
Then, multiplying both sides of \eqref{V-case1} by $\hat\mu^{3\gamma-1}$, the equation of $W$ becomes
\begin{align}\label{apdx.C-W}
&\hat\mu^{3\gamma-3}\big(W_\tau^s +\hat\mu^{-1}\hat\mu_\tau W^s+2\hat\Gamma^s_j W^j\big) +\varepsilon \hat\Lambda^{sj}\xi^j+\frac{\gamma-1}{2}\hat\Lambda^{sk}\phi  \partial_{\sA,k} \phi\notag\\
=&\nu \hat\mu^{3\gamma-3\delta-1} \Big(\varphi^2 L_\sA(\hat\Lambda,W)^s+\frac{2\delta}{\delta-1}\varphi \partial_{\sA,k}\varphi \SS_\sA(\hat\Lambda,W)^{sk}\Big)\\
&+ \frac{2\delta\nu}{\delta-1}\hat\mu^{3\gamma-3\delta-1} \varphi \partial_{\sA,k}\varphi\big((2\alpha+3\beta)\hat\mu^{-1}\hat\mu_\tau\hat\Lambda^{sk} + \hat\digamma^{sk}\big).\notag
\end{align}

Finally, we derive the equation for $\phi$. By \eqref{notation1}--\eqref{notation2}, it holds that
\begin{align*}
\Phi_t=&\pa_t(\hat\mu^{\frac{3(1-\gamma)}{2}}\phi)=\hat\mu^{\frac{3(1-\gamma)}{2}-1}\big(\phi_\tau+\frac{3(1-\gamma)}{2}\hat\mu_\tau\hat\mu^{-1}\phi\big),\\
\dive_\sB U=&\sA_m^k(\hat A^{-1})_i^m(\hat A_j^iV^j_{,k}+(\hat A_j^i)_t\zeta^j_{,k})=\hat\mu^{-1}(\dive_\sA W+\text{tr}(\hat A^{-1}\hat A_\tau)).
\end{align*}
Then based on the above and $\eqref{lagrange-case1}_2$ in \S\ref{section2}, one obtains
\begin{align*}
\phi_\tau+\frac{\gamma-1}{2}\phi\dive_\sA W&=\hat\mu^{\frac{3\gamma-1}{2}}\Phi_t+\frac{3(\gamma-1)}{2}\hat\mu_\tau\hat\mu^{-1}\phi+\frac{\gamma-1}{2}\phi\dive_\sA W\notag\\
&=\hat\mu^{\frac{3\gamma-1}{2}}\Phi_t+\dfrac{\gamma-1}{2}\phi\text{tr}(\hat A^{-1}\hat A_\tau)+\frac{\gamma-1}{2}\phi\dive_\sA W\label{eq::phi}\\
&=\hat\mu^{\frac{3\gamma-1}{2}}\Big(\Phi_t+\dfrac{\gamma-1}{2}\Phi\dive_\sB U\Big)=0, \notag
\end{align*}
where we have used
\[
3\hat\mu_\tau\hat\mu^{-1}=3((\det \hat A)^{\frac{1}{3}})_\tau\hat\mu^{-1}=\hat\mu^{-3}(\det A)_\tau=\text{tr}(\hat A^{-1}\hat A_\tau).
\]
Based on $\eqref{lagrange-case1}_1$, similar calculations can be applied to $\Psi$, which leads to
\begin{equation}\label{6666phi-psi}
\varphi_\tau+ \frac{\delta-1}{2} \varphi \dive_{\sA}W=0.
\end{equation}
Under the above rescaling, the initial values of $(\phi,\varphi,\xi,W)$ are
\begin{equation}\label{W0-xi0}
\begin{gathered}
\phi_0:=\phi|_{\tau=0}=\frac{2\sqrt{\gamma}}{\gamma-1}\hat\mu(0)^\frac{3\gamma-3}{2}\varrho_0^\frac{\gamma-1}{2} ,\quad \varphi_0:=\varphi|_{\tau=0}= \hat\mu(0)^\frac{3\delta-3}{2}\varrho_0^\frac{\delta-1}{2} ,\\
W_0:=W|_{\tau=0}=\hat\mu(0)\hat A_0^{-1}(U_0-\hat A_0'\hat A_0^{-1}\eta_0),\quad \xi_0:=\xi|_{\tau=0}=\hat A_0^{-1}\eta_0.    
\end{gathered}
\end{equation}

To sum up, collecting \eqref{notation3''} and \eqref{apdx.C-W}--\eqref{W0-xi0}, the problem \eqref{dacoro} can be eventually reformulated to the equations of $(\varphi,\phi,W,\xi)$ in $[0,\bar\tau]\times \BB_1$:
\begin{equation}\label{global-tau-case1}
\begin{cases}
\displaystyle \quad\varphi_\tau+\frac{\delta-1}{2}\varphi \dive_\sA W=0,\\
\displaystyle \quad \phi_\tau+\frac{\gamma-1}{2}\phi \dive_\sA W=0,\\
\displaystyle\quad\hat\mu^{3\gamma-3}\big(W_\tau^s\! +\!\hat\mu^{-1}\hat\mu_\tau W^s+2\hat\Gamma^s_j W^j\big)\!+\!\varepsilon \hat\Lambda^{sj}\xi^j\!+\!\frac{\gamma-1}{2}\hat\Lambda^{sk}\phi  \partial_{\sA,k} \phi\\
\displaystyle=\nu \hat\mu^{3\gamma-3\delta-1} \varphi^2 L_\sA(\hat\Lambda,W)^s \!+\!\frac{2\delta\nu}{\delta-1}\hat\mu^{3\gamma-3\delta-1}\varphi \partial_{\sA,k}\varphi \SS_\sA(\hat\Lambda,W)^{sk}\\
\displaystyle\quad+ \frac{2\delta\nu(2\alpha+3\beta)}{\delta-1}\hat\mu^{3\gamma-3\delta-1} \hat\mu^{-1}\hat\mu_\tau\hat\Lambda^{sk}\varphi \partial_{\sA,k}\varphi+ \frac{2\delta\nu}{\delta-1}\hat\mu^{3\gamma-3\delta-1} \hat\digamma^{sk}\varphi \partial_{\sA,k}\varphi,\\
\displaystyle \quad \xi_\tau=W,\\
\quad (\varphi,\phi,W,\xi)|_{\tau=0}=(\varphi_0,\phi_0,W_0,\xi_0) \ \ \text{ on }  \ \ \BB_1.
\end{cases}
\end{equation}

For $\gamma\in\left(\frac{5}{3},\infty\right)$, we multiply both sides of $\eqref{global-tau-case1}_2$ and $\eqref{global-tau-case1}_3$ by $\hat\mu^{\frac{5-3\gamma}{2}}$ and $\hat\mu^{5-3\gamma}$, respectively, and consider the following problem in $[0,\bar\tau]\times \BB_1$:
\begin{equation}\label{global-tau-case1-anti}
\begin{cases}
\displaystyle \quad\eqref{global-tau-case1}_1,\\[3pt]
\displaystyle \quad \tilde \phi_\tau + \frac{3\gamma-5}{2}\hat\mu^{-1}\hat\mu_\tau \tilde \phi+ \frac{\gamma-1}{2}\tilde \phi \dive_{\sA}W=0,\\
\displaystyle\quad\hat\mu^2\big(W_\tau^s\! +\!\hat\mu^{-1}\!\hat\mu_\tau W^s\!\!+\!2\hat\Gamma^s_j W^j\big)\!+\!\varepsilon \hat\mu^{5-3\gamma}\hat\Lambda^{sj}\xi^j\!\!+\!\frac{\gamma-1}{2}\hat\Lambda^{sk}\tilde\phi  \partial_{\sA,k} \tilde\phi\\
\displaystyle=\nu \hat\mu^{4-3\delta} \varphi^2 L_\sA(\hat\Lambda,W)^s +\frac{2\delta\nu}{\delta-1} \hat\mu^{4-3\delta}\varphi \partial_{\sA,k}\varphi \SS_\sA(\hat\Lambda,W)^{sk}\\
\displaystyle\quad+ \frac{2\delta\nu(2\alpha+3\beta)}{\delta-1}\hat\mu^{4-3\delta} \hat\mu^{-1}\hat\mu_\tau\hat\Lambda^{sk}\varphi \partial_{\sA,k}\varphi+ \frac{2\delta\nu}{\delta-1}\hat\mu^{4-3\delta}  \hat\digamma^{sk}\varphi \partial_{\sA,k}\varphi,\\
\displaystyle \quad \xi_\tau=W,\\
\quad (\varphi,\tilde\phi,W,\xi)|_{\tau=0}=(\varphi_0,\tilde\phi_0,W_0,\xi_0) \ \  \text{ on } \ \  \BB_1,
\end{cases}
\end{equation}
where $\tilde \phi:= \hat\mu^\frac{5-3\gamma}{2} \phi$ and $\tilde \phi_0:= \hat\mu(0)^\frac{5-3\gamma}{2} \phi_0$. 

It should be noted here that, according to Theorem \ref{existence-nonlinear}, there exists a time $T_{**}>0$ such that the problem \eqref{lagrange-case1} admits a unique classical solution $U$ in $[0,T_{**}]\times \BB_1$. Then  $(\Phi,\Psi,\sJ,\sB,\eta)$ can be naturally defined in $[0,T_{**}]\times \BB_1$. As a consequence, based on the above reformulations and the time rescaling $t\mapsto \tau$, there exists a unique time $\tau_{**}=\tau(T_{**})$, such that the problem \eqref{global-tau-case1} or \eqref{global-tau-case1-anti} holds in $[0,\tau_{**}]\times \BB_1$. Therefore, hereinafter, we always let $\bar\tau$ be any positive time, satisfying  $\bar\tau\in(0,\tau_{**}]$.

In summary, the rest of \S \ref{section-global-uniform} is organized as follows:
\begin{enumerate}
\item some useful lemmas and estimates which will be used later (\S \ref{section6-useful lemma});
\item global well-posedness to \eqref{global-tau-case1} for $\gamma\in \left(1,\frac{5}{3}\right]$ under $(C_1)$ (\S \ref{subsection-global-C1-1});
\item global well-posedness to \eqref{global-tau-case1-anti} for $\gamma\in\left(\frac{5}{3},\infty\right)$ under $(C_1)$ (\S \ref{subsection-global-C1-2}).
\end{enumerate}

\subsection{Some useful lemmas}\label{section6-useful lemma}

Before establishing the global-in-time uniform estimates, we give some useful lemmas. First, define the operator 
\begin{equation}\label{lambda-D}
|D_\sA(\hat\Lambda,F)|^2:=\alpha\hat\Lambda^{mp}(\hat\Lambda^{-1})^{si} \partial_{\sA,p} F^s \partial_{\sA,m} F^i+(\alpha +\beta) (\dive_{\sA}F)^2,
\end{equation}
and define
\begin{equation}\label{lambda-norm}
|F|_{2,\hat\Lambda^{-1}}:=\int (\hat\Lambda^{-1})^{ij} F^i F^j\,\dx.
\end{equation}
Then one has the following result.
\begin{Lemma}\label{D_A}
It holds that
\begin{equation*}
C^{-1}|F|_2\leq |F|_{2,\hat\Lambda^{-1}}\leq C|F|_2,\quad \mathfrak{c}_0\absf{\nabla_{\sA} F}^2\leq |D_\sA(\hat\Lambda,F)|^2,
\end{equation*}   
where $\mathfrak{c}_0>0$ is a constant depending only on $(\alpha,\gamma,\mbs,\hat A_0,\hat A_0')$.
\end{Lemma}
\begin{proof}
The first inequality follows easily from Lemma \ref{mu-Lambda-Gamma}. Next, since $\hat\Lambda$ is a symmetric and positive definite, $\hat\Lambda$ has the following decomposition:
\begin{equation*}
\hat\Lambda^{mp}=\lambda_\ell\hat Q^m_\ell \hat Q^p_\ell,
\end{equation*}
where $\hat Q$ is an orthogonal matrix and $\lambda_{\ell}>0$ ($\ell=1,2,3$) denotes the eigenvalues of $\hat\Lambda$. Set
\begin{equation*}
\tilde\sA_\ell^k:=\hat Q^m_\ell\sA^k_m,\quad \tilde F^q:= \hat Q^m_q F^m. 
\end{equation*}
Then one can deduce from Lemma \ref{mu-Lambda-Gamma} that
\begin{align*}
&\hat\Lambda^{mp}(\hat\Lambda^{-1})^{si} \partial_{\sA,p} F^s \partial_{\sA,m} F^i=\hat\Lambda^{mp}(\hat\Lambda^{-1})^{si} \sA^k_m\sA^j_p F^s_{,j}F^i_{,k}\\
=&\frac{\lambda_\ell}{\lambda_q}(\hat Q^m_\ell\sA^k_m)(\hat Q^p_\ell \sA^j_p)(\hat Q^s_q F^s_{,j})(\hat Q^i_q F^i_{,k})=\frac{\lambda_\ell}{\lambda_q}(\tilde\sA_\ell^j \tilde F^q_{,j})^2\geq C^{-1} |\nabla_{\tilde\sA} \tilde F|^2,
\end{align*}
which leads to
\begin{equation*}
|D_\sA(\hat\Lambda,F)|^2\geq C^{-1}\alpha\absf{\nabla_{\tilde\sA}\tilde F}^2+(\alpha+\beta)(\dive_{\sA} F)^2.
\end{equation*}
Since $\alpha+\beta>0$ and $|\hat Q|=|\hat Q^{-1}|=\sqrt{3}$, one can obtain the second inequality.

The proof of Lemma \ref{D_A} is completed.
\end{proof}

To derive the uniform estimates, we introduce the following quantities:
\begin{equation}\label{def-X1,X2,Z}
\begin{aligned}
X_1(\tau)&:= \normf{\phi(\tau)}_{\sA,(\mbs)}^2+\hat\mu^{3\gamma-3}\normf{W(\tau)}_{\sA,(\mbs)}^2 +\varepsilon\|\xi(\tau)\|_{\sA,(\mbs)}^2,\\
X_2(\tau)&:= \hat\mu^{3\gamma-5}\normf{\tilde\phi(\tau)}_{\sA,(\mbs-1)}^2+\absf{\sqrt{J}\nabla_{\sA}^\mbs\tilde\phi(\tau)}_{2}^2+\hat\mu^2 \normf{W(\tau)}_{\sA,(\mbs)}^2 \\
&\quad +\varepsilon\hat\mu^{5-3\gamma}\|\xi(\tau)\|_{\sA,(\mbs)}^2,\quad 
Z(\tau):=|\nabla\xi(\tau)-\II_3|_\infty^2,
\end{aligned}
\end{equation}
and we define $\widetilde X_i(\tau)$ ($i=1,2$), which shares the same definition as $X_i(\tau)$ ($i=1,2$) except for replacing $\|W(\tau)\|_{\sA,(\mbs)}$ with $\sum_{m=0}^\mbs |\sqrt{J}\nabla_{\sA}^mW|_{2,\hat\Lambda^{-1}}$.

Then one can get from  Lemma \ref{D_A} that for $i=1,2$,
\begin{equation}\label{614-0}
C^{-1} \widetilde X_i(\tau)\leq X_i(\tau) \leq C \widetilde X_i(\tau)  \ \ \text{for all } \tau\in [0,\bar\tau],    
\end{equation}
and get from $\hat A_0\in \mathrm{GL}^+(3,\RR)$ and coordinate transformation that
\begin{equation}\label{614}
\begin{aligned} 
X_i(0)&\leq C\big(\|\phi_0\|_{\sA_0,(\mbs)}^2+\normf{W_0}_{\sA_0,(\mbs)}^2+\varepsilon\|\xi_0\|_{\sA_0,(\mbs)}^2\big)\\
&\leq C\big(\|\phi_0\|_{\sA_0,(\mbs)}^2+\normf{W_0}_{\sA_0,(\mbs)}^2+\varepsilon|J_0(1+|\xi_0|^2)|_1\big)\\
&\leq C\big(\|\phi_0\|_{\sA_0,(\mbs)}^2+\normf{W_0}_{\sA_0,(\mbs)}^2+\varepsilon|\Omega_0|+\varepsilon|\sqrt{\sJ_0}\eta_0|_2^2 \big)\\
&\leq C\big(\|\phi_0\|_{\sA_0,(\mbs)}^2+\normf{W_0}_{\sA_0,(\mbs)}^2+\varepsilon\big).
\end{aligned}
\end{equation}
Moreover, if $Z^\frac{1}{2}(\tau)\leq \frac{1}{100}$ for all $\tau\in (0,\bar\tau]$, it follows from Lemma \ref{detA-detB} that
\begin{align}
|\nabla\xi(\tau)|_\infty\leq Z(\tau)^\frac{1}{2}+\sqrt{3}\leq \frac{1}{100}+\sqrt{3},\notag\\
|\sA(\tau)|_\infty=|(\II_3-(\II_3-\nabla\xi(\tau))^{-1}|_\infty\leq \sum_{j=0}^\infty Z(\tau)^\frac{j}{2}\leq \frac{100}{99},\label{615}\\
|J(\tau)-1|_\infty\leq 9(|\nabla\xi(\tau)|_\infty^2+3)Z^\frac{1}{2}(\tau)\leq \frac{18}{25}.\notag
\end{align}

The following lemma shows the equivalence between the Eulerian derivatives and the Lagrangian ones.
\begin{Lemma}\label{equivalence}
Suppose that $X_i(\tau)+Z(\tau)\leq 10^{-4}$ $(i=1,2)$ for all $\tau\in (0,\bar\tau]$. Then it holds that for all $\tau\in (0,\bar\tau]$ and integers $j\in[0,\mbs]$,
\begin{equation}\label{58}
\absf{\nabla^j\xi(\tau)}_2\leq C \ \ \text{and}  \ \ \absf{\nabla^j W(\tau)}_2\leq
\begin{cases}
C\hat\mu(\tau)^\frac{3-3\gamma}{2}X_1^\frac{1}{2}&\text{for }i=1,\\
C\hat\mu(\tau)^{-1}X_2^\frac{1}{2}&\text{for }i=2.
\end{cases}
\end{equation}
Therefore, norms $\|\cdot\|_{\sA,(j)}$ and $\|\cdot\|_{j}$ are equivalent.  
\end{Lemma}
\begin{proof}
We only give the proof for the case $i=1$ and the $L^2$-boundedness for $(\nabla^\mbs\xi,\nabla^\mbs W)$, the $L^2$-boundedness for $(\nabla^j\xi,\nabla^j W)$ $(0\leq j\leq \mbs-1)$ and the case when $i=2$ can be obtained analogously. Now, suppose that \eqref{58} are valid for $(\nabla^j\xi,\nabla^j W)$ $(0\leq j\leq \mbs-1)$. Due to 
\begin{equation}\label{510}
\absf{\nabla^\mbs \xi(\tau)}_2\leq \absf{\nabla^\mbs \xi_0}_2+\int_0^\tau \absf{\nabla^\mbs W(\tau)}_2\,\ds,
\end{equation}
it follows from \eqref{615}--\eqref{58} and Lemmas \ref{sobolev-euler}--\ref{equivalence-euler-lagrange} that
\begin{equation} 
\begin{aligned}
\absf{\nabla^\mbs \xi}_2&\leq C+\int_0^\tau \absf{\nabla^\mbs W}_2\,\ds
\leq C+C\int_0^\tau \absf{\nabla^\mbs \xi}_2 \absf{\nabla_\sA W}_\infty\,\ds+C\sum_{j=2}^\mbs \int_0^\tau  \absf{\nabla_\sA^j W}_2 \,\ds \\
&\leq C+C\int_0^\tau \hat\mu^\frac{3-3\gamma}{2}\absf{\nabla^\mbs\xi}_2  \,\ds.
\end{aligned}
\end{equation}
Then Lemma \ref{mu-Lambda-Gamma} and Gr\"onwall's inequality implies $\absf{\nabla^\mbs\xi}_2\leq C$ for all $\tau\in (0,\bar\tau]$, which, along with \eqref{ptptpt}, implies the $H^{\mbs-1}$-boundedness of $\sA$. Consequently, by Lemma \ref{equivalence-euler-lagrange}, one can get $\absf{\nabla^\mbs W}_2\leq C\hat\mu^{\frac{3-3\gamma}{2}}X_1^\frac{1}{2}$, and deduce the equivalence of norms $\|\cdot\|_{\sA,(j)}$ and $\|\cdot\|_{j}$ for all $j\in[0,\mbs]$.
\end{proof}

\subsection{Global well-posedness under \texorpdfstring{$(C_1)$}{} for \texorpdfstring{$\gamma\in \left(1,\frac{5}{3}\right]$}{}}\label{subsection-global-C1-1} Set 
\begin{equation}\label{energy-E}
\begin{aligned}
Y_1(\tau)&:= \nu\normf{\varphi(\tau)}_{\sA,(\mbs-1)}^2+\nu\hat\mu^{-p_1}\absf{\sqrt{J}\nabla_{\sA}^\mbs \varphi(\tau)}_2^2,\\
\end{aligned}
\end{equation}
where $p_1>0$ is a fixed constant such that
\begin{equation}\label{p1-special}
0<\frac{6\delta-3\gamma-1}{2}<p_1<\min\{3\delta-2,6\delta-3\gamma-1\}.
\end{equation}
Clearly, since $\hat A_0\in \mathrm{GL}^+(3,\mathbb{R})$, one has 
\begin{equation*}
Y_1(0)\leq C\nu \|\varphi_0\|_{\sA_0,(\mbs)}^2.
\end{equation*}
Note $p_1$ is well defined for $\gamma\in\left(1, \frac{5}{3}\right]$ and $\delta\in(1,\infty)$, and it holds that
\begin{equation}\label{index0}
\begin{aligned}
&2-3\delta<-1 \leq\frac{3-3\gamma}{2}<2-3\delta+p_1<0,\\
&\frac{3\gamma-6\delta-1}{2}\leq \min\Big\{\frac{3-3\gamma}{2},2-3\delta\Big\}<0.
\end{aligned}
\end{equation}

In order to establish the global-in-time well-posedness, we {\it a priori} assume 
\begin{equation}\label{a priori}
X_1(\tau)+Y_1(\tau)+Z(\tau)\leq 10^{-4} \ \ \text{for all }\tau\in (0,\bar\tau],  
\end{equation}
and we will show that \eqref{a priori} can be dominated by a smaller constant later.

\subsubsection{Estimates on $(\phi,\varphi)$}\label{subsub-phi}
\begin{Lemma}\label{phiN-0-4}
It holds that for all $\tau\in (0,\bar\tau]$ and integers $m\in [0, \mbs]$,
\begin{align}\label{phi-m}
\frac{1}{2}\frac{\mathrm{d}}{\mathrm{d}\tau}\absf{\sqrt{J}\nabla_{\sA}^m \phi}_2^2+\mathbf{Q}_\phi^m\leq  C\hat\mu^{\frac{3-3\gamma}{2}}X_1,
\end{align}
where
\begin{equation}\label{def-Q-7-1}
\mathbf{Q}_\phi^m:=\frac{\gamma-1}{2} \int  \phi  \nabla^m_{\sA}\dive_{\sA}W \nabla_\sA^m \phi J\,\dx.
\end{equation}
\end{Lemma}
\begin{proof}
Applying $J\nabla_{\sA}^m \phi\nabla_{\sA}^m$ to both sides of $\eqref{global-tau-case1}_2$ and integrating the resulting equality over $\BB_1$, then one obtains from \eqref{a priori}, Lemmas \ref{sobolev-euler} and \ref{lemma-com}, and H\"older's inequality that
\begin{equation*}
\begin{aligned}
&\frac{1}{2}\frac{\mathrm{d}}{\mathrm{d}\tau}\absf{\sqrt{J}\nabla_{\sA}^m \phi}_2^2+\mathbf{Q}_\phi^m\\
=&-\int J\nabla^{m}_{\sA}\phi [\nabla_\sA^m,\partial_\tau]\phi \,\dx+\frac{1}{2}\int |\nabla_\sA^m \phi|^2 (\dive_{\sA} W) J\,\dx\\
&-\frac{\gamma-1}{2}\int [\nabla^m_{\sA},\phi]  \dive_{\sA}W \nabla_\sA^m \phi J\,\dx\leq C\|W\|_{\sA,(\mbs)}\|\phi\|_{\sA,(\mbs)}^2\leq C\hat\mu^{\frac{3-3\gamma}{2}}X_1.
\end{aligned}
\end{equation*}

The proof of Lemma \ref{phiN-0-4} is completed.
\end{proof}

Similarly to the proof of Lemma \ref{phiN-0-4}, one can derive the estimates for $\varphi$.
\begin{Lemma}\label{varphi}
It holds that for all $\tau\in (0,\bar\tau]$ and integers $m\in[0,\mbs]$,
\begin{equation}
\begin{aligned}\label{vp-m}
&\frac{1}{2}\nu \frac{\mathrm{d}}{\mathrm{d}\tau}\!\big(\hat\mu^{-p_1\delta_{ m}^\mbs}\absf{\sqrt{J}\nabla_{\sA}^m \varphi}_2^2\big)\!+\!\mathbf{D}_1^m
\leq \omega \nu\delta_{m}^\mbs \hat\mu^{3\gamma-3\delta-1}|\sqrt{J}\vp\D_\sA^{m+1}W|_2^2\!+\!C(\omega)\hat\mu^{\frac{3-3\gamma}{2}}Y_1,
\end{aligned}
\end{equation}
where $\omega\in (0,1)$ is an arbitrary constant, and
\begin{equation}\label{D1m}
\mathbf{D}_1^m:=\frac{p_1\delta_{m}^\mbs \nu \hat\mu^{-p_1\delta_{m}^\mbs-1}\hat\mu_\tau}{2} \absf{\sqrt{J}\nabla_{\sA}^m \varphi}_2^2.
\end{equation}
\end{Lemma}
\begin{proof} 
Applying $\nu\hat\mu^{-p_1\delta_{m}^\mbs}J\nabla_{\sA}^m \vp\nabla_{\sA}^m$ to both sides of $\eqref{global-tau-case1}_1$ and integrating the resulting equality over $\BB_1$, then one can get from \eqref{a priori}, Lemmas \ref{sobolev-euler} and \ref{lemma-com}, and H\"older's inequality that
\begin{align}
&\frac{\nu}{2}\frac{\mathrm{d}}{\mathrm{d}\tau}\big(\hat\mu^{-p_1\delta_{m}^\mbs}\absf{\sqrt{J}\nabla_{\sA}^m \varphi}_2^2\big)+\mathbf{D}_1^m\notag\\
=&-\int \nu\hat\mu^{-p_1\delta_{m}^\mbs}J\nabla_{\sA}^m \vp[\D_\sA^m,\pa_\tau]\vp\rmdx+\frac{\nu\hat\mu^{-p_1\delta_{m}^\mbs}}{2}\int|\D_\sA^m \vp|^2\dive_\sA WJ\rmdx\notag\\
&-\underline{\frac{\nu\hat\mu^{-p_1\delta_{m}^\mbs}(\delta-1)}{2}\int \vp\D_\sA^m\vp   \D_\sA^m\dive_\sA W J\rmdx}_{:=\mathbf{Q}_{\vp,p_1}^{m}}\label{vp-start}\\
&-\frac{\nu\hat\mu^{-p_1\delta_{m}^\mbs}(\delta-1)}{2}\int \D_\sA^m\vp [\D_\sA^m,\vp]\dive_\sA W J\rmdx\notag\\
\leq & C\nu\|W\|_{\sA,(\mbs)}\hat\mu^{-p_1\delta_{m}^\mbs}(|\sqrt{J}\D_\sA^m\vp|_2^2+\|\vp\|_{\sA,(m-1)}^2)-\mathbf{Q}_{\vp,p_1}^{m}\leq C\hat\mu^{\frac{3-3\gamma}{2}}Y_1-\mathbf{Q}_{\vp,p_1}^{m}.\notag
\end{align}
For $\mathbf{Q}_{\vp,p_1}^{m}$ ($0\leq m\leq \mbs-1$), it follows from \eqref{a priori},  Lemma \ref{sobolev-euler} and H\"older's inequality that 
\begin{equation}\label{Q-vp-1-3}
|\mathbf{Q}_{\vp,p_1}^{m}|\leq C\|\vp\|_{\sA,(\mbs-1)}^2\|W\|_{\sA,(\mbs)}\leq C\hat\mu^{\frac{3-3\gamma}{2}}Y_1;
\end{equation}
while if $m=\mbs$, it follows from \eqref{p1-special}--\eqref{index0}, H\"older's inequality and Young's inequality that for any $\omega\in(0,1)$,
\begin{equation}\label{Q-vp-4}
\begin{aligned}
|\mathbf{Q}_{\vp,p_1}^{\mbs}|\leq & \omega\nu\hat\mu^{3\gamma-3\delta-1}|\sqrt{J}\vp\D_\sA^{\mbs+1}W|_2^2+C(\omega)\nu\hat\mu^{1+3\delta-3\gamma-2p_1}|\sqrt{J}\D_\sA^\mbs\vp|_2^2\\
\leq &\omega \nu\hat\mu^{3\gamma-3\delta-1}|\sqrt{J}\vp\D_\sA^{\mbs+1}W|_2^2+C(\omega)\hat\mu^{\frac{3-3\gamma}{2}}Y_1. 
\end{aligned}
\end{equation}
Substituting estimates \eqref{Q-vp-1-3}--\eqref{Q-vp-4} into \eqref{vp-start} yields \eqref{vp-m}. 

The proof of Lemma \ref{varphi} is completed.
\end{proof}

\subsubsection{Estimates on $W$}\label{subsub-W-1.1} 

\begin{Lemma} \label{lemma75}
It holds that for all $\tau\in (0,\bar\tau]$ and integers $m\in[0,\mbs]$,
\begin{equation}
\begin{aligned}\label{W-m}
&\frac{1}{2}\frac{\rmd}{\rmd \tau}(\hat\mu^{3\gamma-3}|\sqrt{J}\D_\sA^m W|_{2,\hat\Lambda^{-1}}^2+\varepsilon|\sqrt{J}\D_\sA^m\xi|_2^2)+\frac{\mathfrak{c}_0}{16}\nu\hat\mu^{3\gamma-3\delta-1}|\sqrt{J}\vp\D_\sA^m W|_2^2\\
\leq& -\mathbf{Q}_{W,1}^m-\mathbf{D}_{2}^m+C\hat\mu^{2+p_1-3\delta}(X_1+Y_1),
\end{aligned}
\end{equation}
where the norm $|\cdot|_{2,\hat\Lambda^{-1}}$ and positive constant $\mathfrak{c}_0>0$ are defined as in \eqref{lambda-norm} and Lemma \ref{D_A}, respectively,  and
\begin{equation}\label{7-1-defQ}
\begin{aligned}
\mathbf{Q}_{W,1}^m:= &\frac{\gamma-1}{2}\int J\phi\D_\sA^mW^i\D_\sA^m\pa_{\sA,i}\phi\rmdx,\ \
\mathbf{D}_2^m:=\frac{5-3\gamma}{2}\hat\mu^{3\gamma-4}\hat\mu_\tau\absf{\sqrt{J}\D_\sA^m W}_{2,\hat\Lambda^{-1}}^2.
\end{aligned}
\end{equation}
\end{Lemma}
\begin{proof}
Applying $(\hat\Lambda^{-1})^{is}J\D_\sA^mW^i\D_\sA^m$ to $\eqref{global-tau-case1}_3$ and integrating the resulting equality over $\BB_1$,  then one can gets from \eqref{index0}--\eqref{a priori}, Lemmas \ref{sobolev-euler}, \ref{lemma-com} and \ref{mu-Lambda-Gamma},  and H\"older's inequality that
\begin{align}\label{7-1-W-start}
    &\frac{1}{2}\frac{\rmd}{\rmd \tau}(\hat\mu^{3\gamma-3}|\sqrt{J}\D_\sA^m W|_{2,\hat\Lambda^{-1}}^2+\varepsilon|\sqrt{J}\D_\sA^m\xi|_2^2)+\textbf{D}_2^m\notag\\
    =&\frac{1}{2}\hat\mu^{3\gamma-3}\int (\hat\Lambda^{-1})^{is}\D_\sA^m W^s\D_\sA^mW^i\dive_\sA WJ\rmdx+\frac{1}{2}\hat\mu^{3\gamma-3}\int (\hat\Lambda^{-1})_\tau^{is}\D_\sA^mW^s\D_\sA^mW^iJ\,\dx\notag\\
    &-\hat\mu^{3\gamma-3}\int(\hat\Lambda^{-1})^{is}J\D_\sA^mW^i[\D_\sA^m,\pa_\tau]W^s\rmdx-2\hat\mu^{3\gamma-3}\int(\hat\Lambda^{-1})^{is}J\D_\sA^mW^i\hat\Gamma_j^s\D_\sA^m W^j\rmdx\notag\\
    &-\varepsilon \int J\D_\sA^m\xi^i[\D_\sA^m,\pa_\tau]\xi^i\rmdx+\frac{\varepsilon}{2}\int\dive_\sA W J|\D_\sA^m \xi|_2^2\rmdx\notag\\
    &-\frac{\gamma-1}{2}\int J\D_\sA^mW^i[\D_\sA^m,\phi]\pa_{\sA,i}\phi\rmdx-\mathbf{Q}_{W,1}^m\notag\\
    &+\underline{\nu\hat\mu^{3\gamma-3\delta-1}\int(\hat\Lambda^{-1})^{is}J\D_\sA^mW^i\vp^2L_\sA(\hat\Lambda,\D_\sA^m W)^s\rmdx}_{:=\mathbf{L}_1^m}\notag\\
    &+\underline{\nu\hat\mu^{3\gamma-3\delta-1}\int(\hat\Lambda^{-1})^{is}J\D_\sA^mW^i[\D_\sA^m,\vp^2]L_\sA(\hat\Lambda, W)^s\rmdx}_{:=\mathbf{R}_1^m}\\
    &+\underline{\frac{2\delta\nu\hat\mu^{3\gamma-3\delta-1}}{\delta-1}\int(\hat\Lambda^{-1})^{is}J\D_\sA^mW^i\D_\sA^m(\vp\pa_{\sA,k}\vp\SS_\sA(\hat\Lambda,W)^{sk})\rmdx}_{:=\mathbf{R}_2^m}\notag\\
    &+\underline{\frac{2\delta\nu\hat\mu^{3\gamma-3\delta-1}}{\delta-1}\int(\hat\Lambda^{-1})^{is}J\D_\sA^mW^i\hat\digamma^{sk}\vp\D_\sA^m\pa_{\sA,k}\vp\rmdx}_{:=\mathbf{R}_3^m}\notag\\
    &+\frac{2\delta\nu\hat\mu^{3\gamma-3\delta-1}}{\delta-1}\int(\hat\Lambda^{-1})^{is}J\D_\sA^mW^i\hat\digamma^{sk}[\D_\sA^m,\vp]\pa_{\sA,k}\vp\rmdx\notag\\
    \leq & C\hat\mu^{3\gamma-3}(\|W\|_{\sA,(\mbs)}^3+\hat\mu^{-1}\|W\|_{\sA,(\mbs)}^2)+C(\varepsilon\|\xi\|_{\sA,(\mbs)}^2+\|\phi\|_{\sA,(\mbs)}^2)\|W\|_{\sA,(\mbs)}\notag\\
    &+C\hat\mu^{3\gamma-3\delta-2}\|W\|_{\sA,(\mbs)}\big|[\D_\sA^m,\vp]\D_\sA \vp\big|_2-\mathbf{Q}_{W,1}^m+\mathbf{L}_1^m+\sum_{i=1}^3\mathbf{R}_i^m\notag\\[-6pt]
    \leq& C\hat\mu^{2-3\delta+p_1}(X_1+Y_1)-\mathbf{Q}_{W,1}^m+\mathbf{L}_1^m+\sum_{i=1}^3\mathbf{R}_i^m.\notag
\end{align}

\underline{\textbf{Step 1: Estimates of $\mathbf{L}_1^m$.}} Due to \eqref{a priori}, Lemmas \ref{D_A}, \ref{sobolev-euler}, \ref{green-formula} and \ref{mu-Lambda-Gamma}, H\"older's inequality and Young's inequality, one has
\begin{align}
    \mathbf{L}_1^m =&\al\nu\hat\mu^{3\gamma-3\delta-1}\int(\hat\Lambda^{-1})^{is}J\D_\sA^mW^i\vp^2\hat\Lambda^{qp} \partial_{\sA,q}\partial_{\sA,p}(\D_\sA^m W)^s\rmdx\notag\\
    &+(\alpha+\beta)\nu\hat\mu^{3\gamma-3\delta-1}\int J\D_\sA^mW^i\vp^2  \partial_{\sA,i}\dive_{\sA}\D_\sA^m W\rmdx\notag\\
    =&-\nu\hat\mu^{3\gamma-3\delta-1}\int|\vp^2 D_\sA(\hat\Lambda,\D_\sA^m W)|^2\rmdx\label{L1-m}\\
    &-\al\nu\hat\mu^{3\gamma-3\delta-1}\int(\hat\Lambda^{-1})^{is}J\D_\sA^mW^i\partial_{\sA,q}(\vp^2)\hat\Lambda^{qp} \partial_{\sA,p}\D_\sA^m W^s\rmdx\notag\\
    &-(\alpha+\beta)\nu\hat\mu^{3\gamma-3\delta-1}\int J\D_\sA^mW^i\partial_{\sA,i}(\vp^2)  \dive_{\sA}\D_\sA^m W\rmdx\notag\\
    \leq& -\frac{\mathfrak{c}_0}{2}\nu\hat\mu^{3\gamma-3\delta-1}|\sqrt{J}\vp^2\D_\sA^{m+1} W|_2^2+C\hat\mu^{2-3\delta+p_1}Y_1.\notag
\end{align}

\underline{\textbf{Step 2: Estimates of $\mathbf{R}_1^m$ and $\mathbf{R}_2^m$.}} First, note that $\mathbf{R}_1^0=0$. For $\mathbf{R}_1^m$ ($1\leq m\leq \mbs-1$) and $\mathbf{R}_2^m$ ($0\leq m\leq \mbs-1$), it follows from \eqref{a priori}, Lemmas \ref{sobolev-euler}--\ref{equivalence-euler-lagrange}, \ref{comm1}--\ref{lemma-com} and \ref{mu-Lambda-Gamma}, and H\"older's inequality that
\begin{align}\label{7-1-R1-R2-low}
    \mathbf{R}_1^m\leq& C\nu\hat\mu^{3\gamma-3\delta-1}|\D_\sA^m W|_2|[\D_\sA^m,\vp^2]L_\sA(\hat\Lambda,W)^s|_2\notag\\
    \leq& C\hat\mu^{3\gamma-3\delta-1}|\D_\sA^m W|_2|\D_\sA\vp^2|_{\sA,(\mbs-1)}\|\D_\sA^2 W\|_{\sA,(m-1)}\leq C\hat\mu^{2-3\delta+p_1}Y_1,\\
    \mathbf{R}_2^m\leq&  C\nu\hat\mu^{3\gamma-3\delta-1} \|\vp\|_{\sA,(\mbs)}(|\D_\sA\vp|_\infty|\D_\sA^{m+1} W|_2+|\D_\sA W|_\infty|\D_\sA^m\vp|_2)\leq C\hat\mu^{2-3\delta+p_1}Y_1.\notag
\end{align}

To get the estimates of $(\mathbf{R}_1^\mbs,\mathbf{R}_2^\mbs)$, we first claim that  terms
\[
\mathbf{H}_j:=\nu\hat\mu^{3\gamma-3\delta-1}\int J\D_\sA^\mbs W^i\vp\D_\sA^j\vp\D_\sA^{\mbs+2-j}W^i\rmdx\quad (1\leq j\leq \mbs+1) 
\]
admit the estimates as follows:
\begin{equation}\label{est-H}
|\mathbf{H}_j|\leq \omega_0\mathfrak{c}_0\nu\hat\mu^{3\gamma-3\delta-1}|\sqrt{J}\vp\D_\sA^{\mbs+1} W|_2^2+C(\omega_0)\hat\mu^{2-3\delta+p_1}Y_1,
\end{equation}
for all $\omega_0\in (0,1)$. Indeed, for $j=1$, it follows from \eqref{a priori}, Lemma \ref{sobolev-euler}, H\"older's inequality and Young's inequality that
\begin{equation}\label{H1}
\begin{aligned}
    |\mathbf{H}_1|\leq & \omega_0\mathfrak{c}_0\nu\hat\mu^{3\gamma-3\delta-1}|\vp\D_\sA^{\mbs+1} W|_2^2+C(\omega_0)\hat\mu^{3\gamma-3\delta-1}|\D_\sA \vp|_\infty^2|\D_\sA^\mbs W|_2^2\\
    \leq& \omega_0\mathfrak{c}_0\nu\hat\mu^{3\gamma-3\delta-1}|\vp\D_\sA^{\mbs+1} W|_2^2+C(\omega_0)\hat\mu^{2-3\delta+p_1}Y_1.
\end{aligned}
\end{equation}
Now suppose \eqref{est-H} holds for $j=k$ with integers $k\in[1,\mbs]$, we want to prove that \eqref{est-H} also holds for $j=k+1$. In fact, by Lemma \ref{green-formula}, H\"older's inequality and Young's inequality, one has
\begin{align}
    \mathbf{H}_{k+1}=&-\nu\hat\mu^{3\gamma-3\delta-1}\int \D_\sA^{\mbs+1} W^i \vp\D_{\sA}^{k}\vp\D_\sA^{\mbs-k+1}W^i\rmdx\notag\\
    &-\nu\hat\mu^{3\gamma-3\delta-1}\int \D_\sA^\mbs W^i \D_\sA\vp\D_{\sA}^{k}\vp\D_\sA^{\mbs-k+1}W^i\rmdx\notag\\
    &-\underline{\nu\hat\mu^{3\gamma-3\delta-1}\int \D_\sA^\mbs W^i \vp\D_{\sA}^{k}\vp\D_\sA^{\mbs-k+2}W^i\rmdx}_{:=\tilde{\mathbf{H}}_1^k}\label{start-H}\\
    \leq &\frac{\omega_0}{16}\mathfrak{c}_0\nu\hat\mu^{3\gamma-3\delta-1}|\sqrt{J}\vp\D_\sA^{\mbs+1} W|_2^2+\tilde{\mathbf{H}}_1^k\notag\\
    &+C(\omega_0)\hat\mu^{3\gamma-3\delta-1}\Big(|\D_\sA\vp|_\infty|\D_\sA^\mbs W|_2|\D_\sA^k\vp\D_\sA^{\mbs-k+1}W|_2+ |\D_\sA^k\vp\D_\sA^{\mbs-k+1}W|_2^2\Big). \notag
\end{align}
One obtains from  Lemmas \ref{sobolev-euler} and \ref{lemma-com}, and H\"older's inequality that for all integers $k\in [1,\mbs]$, it holds that
\begin{align*}
    |\D_\sA^k\vp\D_\sA^{\mbs-k+1}W^i|_2\leq& C\delta_{k}^1|\D_\sA\vp|_\infty|\D_\sA^\mbs W|_2+(1-\delta_{k}^1-\delta_{k}^\mbs)|\D_\sA^k\vp|_3|\D_\sA^{\mbs-k+1}W|_6\\
    &+C\delta_{k}^\mbs|\D_\sA^\mbs \vp|_2|\D_\sA W|_\infty\leq  C\|\vp\|_{\sA,(\mbs)}\|W\|_{\sA,(\mbs)},
\end{align*}
substituting which into \eqref{start-H}, and using \eqref{a priori},  Lemma \ref{sobolev-euler}, H\"older's inequality and Young's inequality, one has
\[
\mathbf{H}_{k+1}\leq \frac{\omega_0}{16}\mathfrak{c}_0\nu\hat\mu^{3\gamma-3\delta-1}|\sqrt{J}\vp\D_\sA^{\mbs+1} W|_2^2+\tilde{\mathbf{H}}_1^k+C(\omega_0)\hat\mu^{2-3\delta+p_1}Y_1. \notag
\]
Since $\tilde{\mathbf{H}}_1^k$ has the same form of $\mathbf{H}_k$, one has thus proved the claim \eqref{est-H}.

Based on \eqref{est-H}, we then estimate $\mathbf{R}_1^\mbs$ and $\mathbf{R}_2^\mbs$. For $\mathbf{R}_1^\mbs$, it holds that
\begin{align*}
    \mathbf{R}_1^\mbs=&\sum_{j=1}^\mbs\beta_{j}\nu\hat\mu^{3\gamma-3\delta-1}\int (\hat\Lambda^{-1})^{is}J\D_\sA^\mbs W^i\D_\sA^j(\vp^2)L_\sA(\hat\Lambda,\D_\sA^{\mbs-j} W)^{s}\rmdx\notag\\
    =&\sum_{j=1}^\mbs 2\beta_{j}\nu\hat\mu^{3\gamma-3\delta-1}\int (\hat\Lambda^{-1})^{is}J\D_\sA^\mbs W^i\vp\D_\sA^j\vp L_\sA(\hat\Lambda,\D_\sA^{\mbs-j} W)^{s}\rmdx\\
    &+\sum_{j=1}^\mbs \beta_{j}\nu\hat\mu^{3\gamma-3\delta-1}\int (\hat\Lambda^{-1})^{is}J\D_\sA^\mbs W^i\mathbf{P}_j L_\sA(\hat\Lambda,\D_\sA^{\mbs-j} W)^{s}\rmdx, \notag
\end{align*}
where $\beta_j(1\leq j\leq\mbs)$ are binomial constants and
\begin{equation}\label{def-P}
\mathbf{P}_j:=\D_\sA^j(\vp^2)-2\vp\D_\sA^j\vp, \quad 1\leq j\leq \mbs+1.
\end{equation}
Since $\mathbf{P}_1=0$, and by H\"older's inequality, 
\begin{equation}\label{est-P}
\begin{aligned}
    |\mathbf{P}_2|_\infty\leq & C|\D_\sA \vp|_\infty^2,\quad 
     |\mathbf{P}_j|_3\leq  C\sum_{\ell=1}^{j-1}|\D_\sA^\ell \vp|_6|\D_\sA^{j-\ell}\vp|_6,\quad 3\leq j\leq \mbs, \\
      |\mathbf{P}_{\mbs+1}|_2\leq & C|\D_\sA\vp|_\infty|\D_\sA^\mbs \vp|_2+C\sum_{\ell=2}^{\mbs-1}|\D_\sA^\ell \vp|_3|\D_\sA^{\mbs+1-\ell}\vp|_6.
\end{aligned}
\end{equation}
One gets from \eqref{a priori}, \eqref{est-P}, Lemmas \ref{sobolev-euler}, \ref{green-formula} and \ref{mu-Lambda-Gamma}, H\"older's inequality, Young's inequality and a similar approach in the proof of \eqref{est-H} that
\begin{equation}
\begin{aligned}\label{7-1-R1-3}
    \mathbf{R}_1^\mbs\leq& \frac{\mathfrak{c}_0}{16}\nu\hat\mu^{3\gamma-3\delta-1}|\sqrt{J}\vp\D_\sA^{\mbs+1} W|_2^2+C\hat\mu^{2-3\delta+p_1}Y_1+C\nu\hat\mu^{3\gamma-3\delta-1}|\mathbf{P}_2|_\infty|\D_\sA^\mbs W|_2^2\\
     &+C\nu\hat\mu^{3\gamma-3\delta-1}|\D_\sA^\mbs W|_2\sum_{j=3}^{\mbs}|\mathbf{P}_j|_3|\D_\sA^{\mbs-j+2} W|_6\\
    \leq& \frac{\mathfrak{c}_0}{16}\nu\hat\mu^{3\gamma-3\delta-1}|\sqrt{J}\vp\D_\sA^{\mbs+1} W|_2^2+C\hat\mu^{2-3\delta+p_1}Y_1. 
\end{aligned}
\end{equation}
Let $
\mathbf{R}_2^\mbs=\frac{\delta\nu\hat\mu^{3\gamma-3\delta-1}}{\delta-1}\tilde{\mathbf{R}}_2^\mbs$.
Then one obtains that
\begin{align}
\tilde{\mathbf{R}}_{2}^\mbs=&\sum_{j=0}^\mbs\beta_{j+\mbs+1}\int(\hat\Lambda^{-1})^{is}J\D_\sA^\mbs W^i\D_\sA^j(\D_\sA(\vp^2))\SS_\sA(\hat\Lambda,\D_\sA^{\mbs-j} W)^{sk}\rmdx\notag\\
=&\sum_{j=0}^\mbs\beta_{j+\mbs+1}\int(\hat\Lambda^{-1})^{is}J\D_\sA^\mbs W^i\vp\D_\sA^{j+1}\vp\SS_\sA(\hat\Lambda,\D_\sA^{\mbs-j} W)^{sk}\rmdx\\
&+s\sum_{j=0}^\mbs\beta_{j+\mbs+1}\int(\hat\Lambda^{-1})^{is}J\D_\sA^\mbs W^i\mathbf{P}_{j+1}\SS_\sA(\hat\Lambda,\D_\sA^{\mbs-j} W)^{sk}\rmdx,\notag
\end{align}
where $\beta_j(\mbs+1\leq j\leq 2\mbs+1)$ are binomial constants, $\{\mathbf{P}_j\}_{j=1}^{\mbs+1}$ are defined in \eqref{def-P}. One gets from \eqref{a priori}, \eqref{est-P}, Lemmas \ref{sobolev-euler}, \ref{green-formula} and \ref{mu-Lambda-Gamma}, H\"older's inequality, Young's inequality and the argument in the proof of \eqref{est-H} that 
\begin{equation}\label{7-1-R2-3}
    \begin{aligned}
    \mathbf{R}_2^\mbs\leq& \frac{\mathfrak{c}_0}{16}\nu\hat\mu^{3\gamma-3\delta-1}|\sqrt{J}\vp\D_\sA^{\mbs+1} W|_2^2+C\hat\mu^{2-3\delta+p_1}Y_1\\
    &+C\nu\hat\mu^{3\gamma-3\delta-1}|\mathbf{P}_2|_\infty|\D_\sA^\mbs W|_2^2+C\nu\hat\mu^{3\gamma-3\delta-1}|\D_\sA^\mbs W|_2\sum_{j=3}^{\mbs}|\mathbf{P}_j|_3|\D_\sA^{\mbs-j+2} W|_6\\
    &+C\nu\hat\mu^{3\gamma-3\delta-1}|\D_\sA^\mbs W|_2|\mathbf{P}_{\mbs+1}|_2|\D_\sA W|_\infty\\
    \leq& \frac{\mathfrak{c}_0}{16}\nu\hat\mu^{3\gamma-3\delta-1}|\sqrt{J}\vp\D_\sA^{\mbs+1} W|_2^2+C\hat\mu^{2-3\delta+p_1}Y_1+C\nu\hat\mu^{3\gamma-3\delta-1}\|W\|_{\sA,(\mbs)}^2\|\vp\|_{\sA,(\mbs)}^2\\
    \leq &\frac{\mathfrak{c}_0}{16}\nu\hat\mu^{3\gamma-3\delta-1}|\sqrt{J}\vp\D_\sA^{\mbs+1} W|_2^2+C\hat\mu^{2-3\delta+p_1}Y_1.
\end{aligned}
\end{equation}
Collecting \eqref{7-1-R1-R2-low}, \eqref{7-1-R1-3} and \eqref{7-1-R2-3} gives that for  $0\leq m\leq \mbs$,
\begin{equation}\label{7-1-R1-R2}
    \mathbf{R}_1^m+\mathbf{R}_2^m\leq \frac{\mathfrak{c}_0}{8}\nu\hat\mu^{3\gamma-3\delta-1}|\sqrt{J}\vp\D_\sA^{m+1} W|_2^2+C\hat\mu^{2-3\delta+p_1}Y_1.
\end{equation}

{\underline{\bf{Step 3: Estimate for $\mathbf{R}_3^m$.}}} For $\mathbf{R}_3^m\,(0\leq m\leq \mbs)$, it follows from \eqref{a priori}, Lemmas \ref{sobolev-euler}, \ref{green-formula} and \ref{mu-Lambda-Gamma}, H\"older's inequality and Young's inequality that
\begin{align}
    \mathbf{R}_3^m=&-\frac{2\delta\nu\hat\mu^{3\gamma-3\delta-1}}{\delta-1}\int(\hat\Lambda^{-1})^{is}J\pa_{\sA,k}\D_\sA^mW^i\hat\digamma^{sk}\vp\D_\sA^m\vp\rmdx\notag\\
    &-\frac{2\delta\nu\hat\mu^{3\gamma-3\delta-1}}{\delta-1}\int(\hat\Lambda^{-1})^{is}J\D_\sA^mW^i\hat\digamma^{sk}\pa_{\sA,k}\vp\D_\sA^m\vp\rmdx\notag\\
    \leq & \frac{\mathfrak{c}_0}{16}\nu\hat\mu^{3\gamma-3\delta-1}|\sqrt{J}\vp\D_\sA^{m+1} W|_2^2+C\nu\hat\mu^{3\gamma-3\delta-3}\|\vp\|_{\sA,(\mbs)}^2\label{7-1-R3}\\
    &+C\hat\mu^{3\gamma-3\delta-2}\|W\|_{\sA,(\mbs)}|\D_\sA \vp|_\infty\|\vp\|_{\sA,(\mbs)}\notag\\
    \leq& \frac{\mathfrak{c}_0}{16}\nu\hat\mu^{3\gamma-3\delta-1}|\sqrt{J}\vp\D_\sA^{m+1} W|_2^2+C\hat\mu^{2-3\delta+p_1}Y_1.\notag
\end{align}

Finally, substituting \eqref{L1-m} and \eqref{7-1-R1-R2}--\eqref{7-1-R3} into \eqref{7-1-W-start} yields \eqref{W-m}.

The proof of Lemma \ref{lemma75} is completed.
\end{proof}

\subsubsection{Closing energy estimates}\label{7-1-subsub-close-case1.1}

First, it follows from \eqref{index0}--\eqref{a priori}, Lemmas \ref{sobolev-euler} and \ref{green-formula}, and H\"older's inequality that for all $0<\tau\leq \bar\tau$,
\begin{equation}\label{duichenshuangqu}
\big|\mathbf{Q}_\phi^m+\mathbf{Q}_{W,1}^m\big|\leq C |\D_\sA\phi|_\infty|\D_\sA^m \phi|_2|\D_\sA^m W|_2\leq C\hat\mu^{2-3\delta+p_1}X_1.
\end{equation}
Next, thanks to Lemmas \ref{affine}--\ref{mu-Lambda-Gamma}, there exists a $\tau_0>0$ such that $\hat\mu_\tau\hat\mu^{-1}\geq \frac{1}{2}$ for $\tau\geq \tau_0$ and $|\hat\mu_\tau|+|\hat\mu^{-1}|+|\hat\mu|\leq C$ for $\tau\in(0, \tau_0]$. Without loss of generality, we assume $\tau_0\leq \bar\tau$. Hence, for any $0<\tau\leq \bar\tau$, if $0<\tau\leq \tau_0$, one has
\begin{equation}\label{D1m-est-0}
-\sum_{j=1}^2\int_0^\tau \mathbf{D}_j^m\,\rmd s\leq \sum_{j=1}^2\int_0^{\tau} |\mathbf{D}_j^m|\,\rmd s\leq C\int_0^{\tau}\hat\mu^{2+p_1-3\delta}(X_1+Y_1)\,\rmd s;
\end{equation}
while if $\tau_0<\tau\leq \bar\tau$, one has
\begin{equation}\label{D1m-est}
\begin{aligned}
-\sum_{j=1}^2\int_0^\tau\mathbf{D}_j^m\,\rmd s&=-\sum_{j=1}^2\Big(\int_{\tau_0}^\tau \mathbf{D}_j^m\,\rmd s+ \int_0^{\tau_0}\mathbf{D}_j^m\,\rmd s\Big)\\
&\leq \sum_{j=1}^2\int_0^{\tau_0} |\mathbf{D}_j^m|\,\rmd s\leq C\int_0^{\tau}\hat\mu^{2+p_1-3\delta}(X_1+Y_1)\,\rmd s.
\end{aligned}
\end{equation}

Collecting the estimates in Lemmas \ref{phiN-0-4}--\ref{lemma75}, then choosing $0<\omega<\min\{1,\frac{\mathfrak{c}_0}{16}\}$ and summing the resulting inequality over $0\leq m\leq \mbs$, one obtains from \eqref{index0} and \eqref{duichenshuangqu} that
\begin{align}
&\frac{\rmd}{\rmd \tau}(\widetilde X_1+Y_1)+\sum_{m=0}^\mbs\frac{\mathfrak{c}_0}{16}\nu\hat\mu^{3\gamma-3\delta-1}|\sqrt{J}\vp\D_\sA^{m+1} W|_2^2\notag\\
\leq& C\hat\mu^{2+p_1-3\delta}(\widetilde X_1+Y_1)-\sum_{m=0}^\mbs\sum_{j=1}^2\mathbf{D}_j^m-\sum_{j=0}^\mbs(\mathbf{Q}_\phi^j+\mathbf{Q}_{W,1}^j)\label{mid-7}\\
\leq&  C\hat\mu^{2+p_1-3\delta}(\widetilde X_1+Y_1)-\sum_{m=0}^\mbs\sum_{j=1}^2\mathbf{D}_j^m.\notag
\end{align}
Integrating \eqref{mid-7} over $[0,\tau]$ for any $0<\tau\leq \bar\tau$, along with \eqref{614-0} and \eqref{D1m-est-0}--\eqref{D1m-est}, one obtains that
\begin{equation*}
\begin{aligned}
&X_1(\tau)+Y_1(\tau)+\sum_{m=0}^\mbs\int_0^\tau \frac{\mathfrak{c}_0}{16}\nu\hat\mu^{3\gamma-3\delta-1}|\sqrt{J}\vp\D_\sA^{m+1} W|_2^2\rmd s\\
\leq& C(X_1(0)+Y_1(0))\!-\!\sum_{m=0}^\mbs\sum_{j=1}^2\int_0^\tau \mathbf{D}_j^m\rmd s\!+\!C\!\int_0^\tau \!\hat\mu^{2+p_1-3\delta}(X_1+Y_1)\,\rmd s\\
\leq& C(X_1(0)+Y_1(0))+C\int_0^\tau \hat\mu^{2+p_1-3\delta}(X_1+Y_1)\,\rmd s,
\end{aligned}
\end{equation*}
which, along with \eqref{614}, $\hat A_0\in \mathrm{GL}^+(3,\RR)$, the definition of $(\phi_0,\varphi_0,W_0,\sA_0)$ and Gr\"onwall's inequality, yields that
\begin{equation}\label{7-1-X+Y}
\begin{aligned}
&X_1(\tau)+Y_1(\tau)\leq  C(X_1(0)+Y_1(0))\exp\Big(C\int_0^\tau \hat\mu^{2+p_1-3\delta}\,\rmd s\Big)\\
\leq& C\big(\big\|\big(U_0-\hat A_0'\hat A_0^{-1}\eta_0,\varrho_0^\frac{\gamma-1}{2},\sqrt{\nu}\varrho_0^\frac{\delta-1}{2}\big)\big\|_{\sB_0,(\mbs)}^2\!+\!\varepsilon \big) \leq C\varepsilon,
\end{aligned}    
\end{equation}
provided that
\begin{equation*}
\begin{gathered}
\big\|\big(U_0-\hat A_0'\hat A_0^{-1}\eta_0,\varrho_0^\frac{\gamma-1}{2},\sqrt{\nu}\varrho_0^\frac{\delta-1}{2}\big)\big\|_{\sB_0,(\mbs)}^2\leq \varepsilon.
\end{gathered}
\end{equation*}

Next, for $Z(\tau)$, it follows from $\hat A_0\in\mathrm{GL}^+(3,\RR)$, \eqref{7-1-X+Y} and Lemmas \ref{equivalence} and \ref{mu-Lambda-Gamma} that
\begin{equation}\label{7-1-nabla-xi-case1-1}
Z^\frac{1}{2}(\tau)\leq Z^\frac{1}{2}(0)+\int_0^\tau \absf{\nabla W}_\infty\,\ds\leq |\hat A_0^{-1}\nabla\eta_0-\II_3|_\infty+ C\sqrt{\varepsilon}\int_0^\tau \hat\mu^\frac{3-3\gamma}{2}\,\ds\leq C\sqrt{\varepsilon},
\end{equation}
provided that 
$$|\hat A_0^{-1}\nabla\eta_0-\II_3|_\infty\leq \sqrt{\varepsilon}.$$

Finally, collecting \eqref{7-1-X+Y}--\eqref{7-1-nabla-xi-case1-1} leads to
\begin{equation}\label{7043}
X_1(\tau)+Y_1(\tau)+Z(\tau)\leq C\varepsilon\leq C\varepsilon_0= 10^{-5} \ \ \text{for all }0<\tau\leq \bar\tau,
\end{equation}
provided that 
\begin{equation}\label{7044}
\varepsilon_0=\frac{10^{-5}}{C}.
\end{equation}
Therefore, the estimate \eqref{a priori} is closed. 

\subsubsection{Proof of Theorem \ref{theorem-global-1}\label{proof of global}
under $(C_1)$ and $1<\gamma\leq \frac{5}{3}$} First, we show the global-in-time well-posedness of the problem \eqref{global-tau-case1}. 

Combining with \eqref{a priori} and \eqref{7043}, along with the standard bootstrap arguments, yields that there exists a constant $\varepsilon_0$ which depends only on $(\alpha,\beta,\delta,\gamma,\mbs,\hat A_0,\hat A_0')$, such that if $0<\varepsilon\leq \varepsilon_0$ and 
\begin{equation}\label{init1}
\big\|\big(U_0-\hat A_0'\hat A_0^{-1}\eta_0,\varrho_0^\frac{\gamma-1}{2},\sqrt{\nu}\varrho_0^\frac{\delta-1}{2}\big)\big\|_{\sB_0,(\mbs)}+|\hat A_0^{-1}\!\!\cdot\!\nabla\eta_0-\II_3|_\infty\leq \sqrt{\varepsilon},
\end{equation}
it holds that for all $\tau>0$ ($\tau\leq \tau_{**}$),
\begin{equation}\label{7043'}
X_1(\tau)+Y_1(\tau)+Z(\tau)\leq C\varepsilon
\end{equation}
for some constant $C>0$ which depends only on $(\alpha,\beta,\delta,\gamma,\mbs,\hat A_0,\hat A_0')$ but is independent of $\tau_{**}$. Further, since $|\hat A_0^{-1}\!\!\cdot\!\nabla\eta_0-\II_3|_\infty\leq \sqrt{\varepsilon}\leq \sqrt{\varepsilon_0}$ in \eqref{init1}, based on the same discussions in Lemma \ref{equivalence}, \eqref{init1} can be replaced by
\begin{equation}\label{init1'}
\big\|\big(U_0-\hat A_0'\hat A_0^{-1}\eta_0,\varrho_0^\frac{\gamma-1}{2},\sqrt{\nu}\varrho_0^\frac{\delta-1}{2}\big)\big\|_{\mbs}+|\hat A_0^{-1}\!\!\cdot\!\nabla\eta_0-\II_3|_\infty\leq \sqrt{\varepsilon}.
\end{equation}

Now, suppose that $\bar\tau_{**}$ is the maximal life span of the solution $W$. Of course, $\bar\tau_{**}\geq  \tau_{**}$. We claim that $\bar\tau_{**}=\infty$. Otherwise, if $\bar\tau_{**}<\infty$, letting \eqref{init1'} hold, one can get from \eqref{7043'}, Lemma \ref{equivalence} and the weak convergence arguments that, for any sequence $\{\tau_k\}_{k=1}^\infty\subset [0,\bar \tau_{**})$ such that $\tau_k\to  \bar \tau_{**}$ as $k\to \infty$, there exist a subsequence (still denoted by) $\{\tau_k\}_{k=1}^\infty$ and limits $(\phi(\bar \tau_{**},x),\varphi(\bar \tau_{**},x),W(\bar \tau_{**},x), J(\bar\tau_{**},x),\xi(\bar\tau_{**},x),\sA(\bar\tau_{**},x))$ such that
\begin{equation*}
\begin{aligned}
(\phi,\varphi,W)(\tau_k,x)\rightharpoonup (\phi,\varphi,W)(\bar \tau_{**},x) \ \ &\text{weakly in }H^\mbs,\\
(J,\nabla\xi,\sA)(\tau_k,x)\rightharpoonup (J,\nabla\xi,\sA)(\bar\tau_{**},x) \ \ &\text{weakly* in }L^\infty,
\end{aligned}
\end{equation*}
which, along with the lower semi-continuity of the weak convergence and \eqref{7043'}, leads to
\begin{equation}\label{7043''}
X_1(\bar\tau_{**})+Y_1(\bar\tau_{**})+Z(\bar\tau_{**})\leq C\varepsilon.
\end{equation}
This means that the initial conditions of  Theorem \ref{existence-nonlinear} holds for $\bar T_{**}:=t(\bar\tau_{**})$, and hence, one can find a time $T_0>0$ and let $\tau_0:=\tau(T_0)>0$, such that $W$ becomes the solution to the problem \eqref{global-tau-case1} on time interval $[0,\bar\tau_{**}+\tau_0]$, which contradicts to the maximality of $\bar\tau_{**}$. Therefore, $\bar\tau_{**}=\infty$.

Finally, changing the time variable $\tau\mapsto t$, and using the fact that $\hat\mu(t)\sim (1+t)$ due to \eqref{tau2} and Lemma \ref{mu-Lambda-Gamma}, one gets the global-in-time well-posedness theories for the problem \eqref{lagrange-case1}. Therefore, the global well-posedness to the problem \eqref{dacoro} is established, and one obtains from \eqref{7043'} that the estimates presented in Theorem \ref{theorem-global-1} i) hold.

The proof of Theorem \ref{theorem-global-1} under $(C_1)$ and $1<\gamma\leq \frac{5}{3}$ is completed. 

\subsection{Global well-posedness under \texorpdfstring{$(C_1)$}{} for \texorpdfstring{$\gamma>\frac{5}{3}$}{}}\label{subsection-global-C1-2}
Set
\begin{equation}\label{energy-E-1-2}
\begin{aligned}
Y_2(\tau)&:=\nu  \|\vp(\tau)\|_{\sA,(\mbs-1)}^2+\nu \hat\mu^{-p_2}\absf{\sqrt{J}\nabla_\sA^\mbs \varphi(\tau)}_2^2,
\end{aligned}
\end{equation}
where $p_2>0$ is a constant such that
\begin{equation}\label{p2-special}
0<3\delta-3<p_2<\min\{3\delta-2,6\delta-6\}.    
\end{equation}
Note that $p_2$ is well defined under $\delta>1$, and, since $\gamma>\frac{5}{3}$, one also has
\begin{equation}\label{p2-index}
    \max\big\{3\delta-4-p_2,\frac{3-3\gamma}{2}\big\}<-1<2-3\delta+p_2.
\end{equation}
Of course, one can check that $Y_2(0)\leq C\nu\|\varphi_0\|_{\sA_0,(\mbs)}^2$.

To establish the global-in-time well-posedness, we {\it a priori} assume that
\begin{equation}\label{a priori-case1.2}
X_2(\tau)+Y_2(\tau)+Z(\tau)\leq 10^{-4} \quad \text{for\,\,all}\,\,0<\tau\leq\bar{\tau},
\end{equation}
and we will show that \eqref{a priori-case1.2} can be dominated by a smaller constant.

\subsubsection{Estimates on $(\tilde \phi,\varphi)$}\label{subsub-phi-case1.2} We first have the estimates for $\tilde\phi$.
\begin{Lemma}\label{phi,0-4,case1.2}
It holds that for all $\tau\in (0,\bar\tau]$ and integers $m\in[0,\mbs]$,
\begin{equation}\label{7-2-phi-m}
\frac{1}{2}\frac{\mathrm{d}}{\mathrm{d}\tau}\big(\hat\mu^{(1-\delta_{m}^\mbs)(3\gamma-5)}\absf{\sqrt{J}\nabla_{\sA}^m \tilde\phi}_2^2\big)+\delta_{m}^\mbs\mathbf{Q}_{\tilde\phi}^m+{\mathbf{D}_3^m}\leq C\hat\mu^{-1}X_2,
\end{equation}
where $\mathbf{Q}_{\tilde\phi}^m$ is defined in \eqref{def-Q-7-1} and
\[
\mathbf{D}_3^m:=\frac{3\gamma-5}{2}\hat\mu^{-1}\hat\mu_\tau \delta_{m}^\mbs\absf{\sqrt{J}\nabla_{\sA}^m \tilde\phi}_2^2.
\]
\end{Lemma}
\begin{proof}
Applying $\hat\mu^{(1-\delta_{m}^\mbs)(3\gamma-5)}J\nabla_{\sA}^m \tilde\phi\nabla^m_{\sA}$ to both sides of $\eqref{global-tau-case1-anti}_2$ and integrating the resulting equality over $\BB_1$, then according to \eqref{a priori-case1.2},  Lemmas \ref{sobolev-euler},  \ref{lemma-com} and \ref{mu-Lambda-Gamma}, and H\"older's inequality, one has
\begin{align}
&\frac{1}{2}\frac{\mathrm{d}}{\mathrm{d}\tau}\big(\hat\mu^{(1-\delta_{m}^\mbs)(3\gamma-5)}\absf{\sqrt{J}\nabla_{\sA}^m \tilde\phi}_2^2\big)+\mathbf{D}_3^m+\hat\mu^{(1-\delta_{m}^\mbs)(3\gamma-5)}\mathbf{Q}_{\tilde\phi}^m\nonumber\\
=&-\hat\mu^{(1-\delta_{m}^\mbs)(3\gamma-5)}\int [\partial_{\sA}^{m},\partial_\tau]\tilde\phi \nabla^{m}_{\sA}\tilde\phi J\,\dx+\frac{1}{2}\hat\mu^{(1-\delta_{m}^\mbs)(3\gamma-5)}\int |\nabla_\sA^m\tilde\phi|^2 (\dive_\sA W) J\,\dx \label{7-2-tphi-1}\\
&-\hat\mu^{(1-\delta_{m}^\mbs)(3\gamma-5)}\frac{\gamma-1}{2}\int [\nabla_\sA^m,\tilde\phi](\dive_{\sA}W) (\nabla_{\sA}^m \tilde\phi)J\,\dx\notag\\
\leq& C\hat\mu^{(1-\delta_{m}^\mbs)(3\gamma-5)}\|W\|_{\sA,(\mbs)}\|\tilde\phi\|_{\sA,(\beta^m)}^2\leq C \hat\mu^{-1} X_2,\notag
\end{align}
where $\beta^m=\max\{m,2\}$. For $\mathbf{Q}_{\tilde\phi}^m$ if $m\leq \mbs-1$, it follows from \eqref{a priori-case1.2}, Lemma \ref{sobolev-euler}, and H\"older's inequality that
\begin{equation}\label{7-2-mid-00}
    |\hat\mu^{(1-\delta_{m}^\mbs)(3\gamma-5)}\mathbf{Q}_{\tilde\phi}^m|\leq C\hat\mu^{3\gamma-5}|\tilde\phi|_\infty\|W\|_{\sA,(\mbs)}|\D_\sA^m \tilde\phi|_2\leq C\hat\mu^{-1}X_2.
\end{equation}
Substituting \eqref{7-2-mid-00} into \eqref{7-2-tphi-1} yields \eqref{7-2-phi-m}.

The proof of Lemma \ref{phi,0-4,case1.2} is completed.
\end{proof}

Similarly, we also have estimates for $\varphi$.

\begin{Lemma}\label{7-2-varphi}
It holds that for all $\tau\in (0,\bar\tau]$ and integers $m\in[0,\mbs]$,
\begin{equation}\label{7-2-vp-m}
\begin{aligned}
&\frac{\nu}{2} \frac{\mathrm{d}}{\mathrm{d}\tau}\big(\hat\mu^{-p_2\delta_{m}^\mbs}\absf{\sqrt{J}\nabla_{\sA}^m \varphi}_2^2\big)+\mathbf{D}_4^m
\leq \omega \nu\delta_{m}^\mbs \hat\mu^{4-3\delta}|\sqrt{J}\vp\D_\sA^{m+1}W|_2^2+C(\omega)\hat\mu^{-1}Y_2,
\end{aligned}
\end{equation}
where
\[
\mathbf{D}_4^m:=\frac{p_2\delta_{m}^\mbs\nu \hat\mu^{-p_2\delta_{m}^\mbs-1}\hat\mu_\tau}{2} \absf{\sqrt{J}\nabla_{\sA}^m \varphi}_2^2.
\]
\end{Lemma}
\begin{proof} Analogous to the proof of Lemma \ref{varphi}, with  $p_1$ replaced by $p_2$, applying $\nu \hat\mu^{-p_2\delta_{m}^\mbs}J\nabla_{\sA}^m \vp\nabla_{\sA}^m$ to both sides of $\eqref{global-tau-case1-anti}_1$ and integrating the resulting equality over $\BB_1$, one obtains that
\begin{equation}\label{7-2-vp-start}
\begin{aligned}
&\frac{\nu}{2}\frac{\mathrm{d}}{\mathrm{d}\tau}\big(\hat\mu^{-p_2\delta_{m}^\mbs}\absf{\sqrt{J}\nabla_{\sA}^m \varphi}_2^2\big)+\mathbf{D}_4^m\\
\leq& C\nu\hat\mu^{-p_2\delta_{m}^\mbs}\|W\|_{\sA,(\mbs)}(|\sqrt{J}\D_\sA^m\vp|_2^2+\|\vp\|_{\sA,(\mbs-1)}^2)-\mathbf{Q}_{\vp,p_2}^{m}\leq C\hat\mu^{-1}Y_2-\mathbf{Q}_{\vp,p_2}^{m},
\end{aligned}
\end{equation}
where $\mathbf{Q}_{\vp,p_2}^{m}$ is defined in \eqref{vp-start}. Analogous to \eqref{Q-vp-1-3}--\eqref{Q-vp-4}, one obtains
\begin{equation}\label{7-2-Q-vp}
\begin{aligned}
|\mathbf{Q}_{\vp,p_2}^{m}|\leq & C \|\vp\|_{\sA,(\mbs-1)}^2\|W\|_{\sA,(\mbs)}\leq C\hat\mu^{-1}X_2^{\frac{1}{2}}Y_2,\quad \text{for}\,\,\,m\in[0,\mbs-1],\\
|\mathbf{Q}_{\vp,p_2}^{\mbs}|\leq & \omega\nu \hat\mu^{4-3\delta}|\sqrt{J}\vp\D_\sA^{\mbs+1} W|_2^2+C(\omega)\nu \hat\mu^{3\delta-4-2p_2}|\D_\sA^\mbs \vp|_2^2\\
\leq &\omega\nu \hat\mu^{4-3\delta}|\sqrt{J}\vp\D_\sA^{\mbs+1}W|_2^2+C(\omega)\hat\mu^{-1}Y_2.
\end{aligned}
\end{equation}
Substituting estimates \eqref{7-2-Q-vp} into \eqref{7-2-vp-start} gives \eqref{7-2-vp-m}. 

The proof of Lemma \ref{7-2-varphi} is completed.
\end{proof}

\subsubsection{Estimates on $W$}
\begin{Lemma}\label{W-4order-case1.2}
It holds that for all $\tau\in (0,\bar\tau]$ and integers $m\in[0,\mbs]$,
\begin{equation}\label{7-2-W-m}
\begin{aligned}
&\frac{1}{2}\frac{\mathrm{d}}{\mathrm{d}\tau}\big(\hat\mu^{2}\absf{\sqrt{J}\nabla_{\sA}^m W}_{2,\hat\Lambda^{-1}}^2+\varepsilon\hat\mu^{5-3\gamma}|\sqrt{J}\D_\sA^m\xi|_2^2\big)
+\frac{\mathfrak{c}_0}{16}\nu\hat\mu^{4-3\delta}|\sqrt{J}\vp\D_\sA^{m+1} W|_2^2\\
\leq& -\delta_{m}^\mbs\mathbf{Q}_{W,2}^m-\mathbf{D}_5^m+C\hat\mu^{2+p_2-3\delta}(X_2+Y_2),
\end{aligned}
\end{equation}
where the norm $|\cdot|_{2,\hat\Lambda^{-1}}$ and the constant $\mathfrak{c}_0>0$ are defined as in \eqref{lambda-norm} and Lemma \ref{D_A}, respectively, and 
\begin{equation}
\begin{aligned}\label{QW2}
\mathbf{Q}_{W,2}^m:=&\frac{\gamma-1}{2}\int J\tilde\phi\D_\sA^mW^i\D_\sA^m\pa_{\sA,i}\tilde\phi\rmdx,\quad 
\mathbf{D}_5^m:=\frac{(3\gamma-5)\varepsilon}{2}\hat\mu^{4-3\gamma}\hat\mu_\tau|\sqrt{J}\D_\sA^m\xi|_2^2.
\end{aligned}
\end{equation}
\end{Lemma}
\begin{proof}
Applying $(\hat\Lambda^{-1})^{is}J\nabla_{\sA}^m W^i\nabla_{\sA}^m$ to both sides of $\eqref{global-tau-case1-anti}_3$ and integrating the resulting equality over $\BB_1$, then one gets from \eqref{p2-index}--\eqref{a priori-case1.2}, Lemmas \ref{sobolev-euler}, \ref{lemma-com} and \ref{mu-Lambda-Gamma} that
\begin{align}\label{7-2-W-start}
&\frac{1}{2}\frac{\mathrm{d}}{\mathrm{d}\tau}\big(\hat\mu^{2}\absf{\sqrt{J}\nabla_{\sA}^m W}_{2,\hat\Lambda^{-1}}^2+\varepsilon\hat\mu^{5-3\gamma}|\sqrt{J}\D_\sA^m\xi|_2^2\big)+\mathbf{D}_5^m\notag\\
=&\frac{1}{2}\hat\mu^{2}\int (\hat\Lambda^{-1})^{is}\D_\sA^m W^s\D_\sA^mW^i\dive_\sA WJ\rmdx+\frac{1}{2}\hat\mu^{2}\int (\hat\Lambda^{-1})_\tau^{is}\D_\sA^mW^s\D_\sA^mW^iJ\,\dx\notag\\
&-2\hat\mu^{2}\int(\hat\Lambda^{-1})^{is}J\D_\sA^mW^i\hat\Gamma_j^s\D_\sA^m W^j\rmdx-\hat\mu^{2} \int (\hat\Lambda^{-1})^{is}J\D_\sA^m W^i[\D_\sA^m,\pa_\tau]W^s\rmdx\notag\\
&-\frac{\gamma-1}{2}\int J\D_\sA^mW^i[\D_\sA^m,\tilde\phi]\pa_{\sA,i}\tilde\phi\rmdx\notag\\
&-\frac{\varepsilon\hat\mu^{5-3\gamma}}{2} \int\big( 2J\D_\sA^m\xi^i[\D_\sA^m,\pa_\tau]\xi^i-J\dive_\sA W|\D_\sA^m \xi|_2^2\big)\rmdx-\mathbf{Q}_{W,2}^m\notag\\
&+\underline{\nu\hat\mu^{4-3\delta}\int (\hat\Lambda^{-1})^{is}  \varphi^2 L_\sA(\hat\Lambda, \nabla_{\sA}^m W)^s \nabla_{\sA}^m W^iJ\,\dx}_{:=\mathbf{L}_2^{m}}\notag\\
&+\underline{\nu\hat\mu^{4-3\delta}\int(\hat\Lambda^{-1})^{is}J\D_\sA^mW^i[\D_\sA^m,\vp^2]L_\sA(\hat\Lambda, W)^s\rmdx}_{:=\mathbf{R}_4^m}\\
    &+\underline{\frac{2\delta\nu\hat\mu^{4-3\delta}}{\delta-1}\int(\hat\Lambda^{-1})^{is}J\D_\sA^mW^i\D_\sA^m(\vp\pa_{\sA,k}\vp\SS_\sA(\hat\Lambda,W)^{sk})\rmdx}_{:=\mathbf{R}_5^m}\notag\\
    &+\underline{\frac{2\delta\nu\hat\mu^{4-3\delta}}{\delta-1}\int(\hat\Lambda^{-1})^{is}J\D_\sA^mW^i\hat\digamma^{sk}\vp\D_\sA^m\pa_{\sA,k}\vp\rmdx}_{:=\mathbf{R}_6^m}\notag\\
    &+\frac{2\delta\nu\hat\mu^{4-3\delta}}{\delta-1}\int(\hat\Lambda^{-1})^{is}J\D_\sA^mW^i\hat\digamma^{sk}[\D_\sA^m,\vp]\pa_{\sA,k}\vp\rmdx\notag\\
\leq& \hat\mu^2(\|W\|_{\sA,(\mbs)}^3+\hat\mu^{-1}\|W\|_{\sA,(\mbs)}^2)+C(\|\tilde\phi\|_{\sA,(\beta^m)}^2+\varepsilon\hat\mu^{5-3\gamma}\|\xi\|_{\sA,(\mbs)}^2)\|W\|_{\sA,(\mbs)}\notag\\
&+C\hat\mu^{3-3\delta}\|W\|_{\sA,(\mbs)}\big|[\D_\sA^m,\vp]\D_\sA\vp\big|_2-\mathbf{Q}_{W,2}^m+\mathbf{L}_2^m+\sum_{i=4}^6\mathbf{R}_i^m
\notag\\[-6pt]
\leq& C\hat\mu^{2-3\delta+p_2}(X_2+Y_2)-(1-\delta_{m}^\mbs)\mathbf{Q}_{W,2}^m-\delta_{m}^\mbs\mathbf{Q}_{W,2}^m+\mathbf{L}_2^m+\sum_{i=4}^6\mathbf{R}_i^m.\notag
\end{align}
Analogous to \eqref{7-2-mid-00}, \eqref{L1-m} and \eqref{7-1-R1-R2}--\eqref{7-1-R3}, the estimates for $(1-\delta_{m}^\mbs)\mathbf{Q}_{W,2}^m$,  $\mathbf{L}_2^m$ and $\{\mathbf{R}_j^m\}_{j=4}^6$ can be similarly derived as follows:
\begin{equation}\label{7-2-L-R}
\begin{aligned}
    (1-\delta_{m}^\mbs)\mathbf{Q}_{W,2}^m \leq & C| \tilde\phi|_\infty|\D_\sA^{m}W|_2|\D_\sA^{m+1} \tilde\phi|_2\leq C\hat\mu^{-1} X_2, \\
    \mathbf{L}_2^m\leq& -\frac{\mathfrak{c}_0}{2}\nu\hat\mu^{4-3\delta}|\sqrt{J}\vp^2\D_\sA^{m+1}W|_2^2+C\hat\mu^{2-3\delta+p_2} Y_2,\\[-3pt] 
    \sum_{i=4}^6\mathbf{R}_i^m\leq& \frac{\mathfrak{c}_0}{16}\nu\hat\mu^{4-3\delta}|\sqrt{J}\vp^2\D_\sA^{m+1}W|_2^2+C\hat\mu^{2-3\delta+p_2} Y_2.
\end{aligned}
\end{equation}
Substituting \eqref{7-2-L-R} into \eqref{7-2-W-start} yields \eqref{7-2-W-m}.

The proof of Lemma \ref{W-4order-case1.2} is completed.
\end{proof}

\subsubsection{Closing energy estimates}\label{subsub-close-case1.2} 
First, it follows from \eqref{p2-index}--\eqref{a priori-case1.2}, Lemmas \ref{sobolev-euler} and \ref{green-formula}, and H\"older's inequality that for all $0<\tau<\bar\tau$,
\begin{equation}\label{duichengsq2}
\big|\mathbf{Q}_{\tilde \phi}^\mbs+\mathbf{Q}_{W,2}^\mbs\big|\leq C|\D_\sA\tilde \phi|_\infty|\D_\sA^\mbs \tilde \phi|_2|\D_\sA^\mbs W|_2\leq C\hat\mu^{-1} X_2. 
\end{equation}
Similarly to \eqref{D1m-est-0}--\eqref{D1m-est}, one obtains that for any $0<\tau\leq \bar\tau$,
\begin{equation}\label{D_5-D_6}
-\sum_{m=0}^\mbs \sum_{j=3}^5\int_0^\tau\mathbf{D}_j^m\rmd\tau\leq C\int_0^{\tau}\hat\mu^{2+p_2-3\delta}(X_2+Y_2)\rmd s.
\end{equation}
Collecting the estimates in Lemmas \ref{phi,0-4,case1.2}--\ref{W-4order-case1.2}, choosing $0<\omega<\min\{1,\frac{\mathfrak{c}_0}{16}\}$ and summing for $m\in[0,\mbs]$, one obtains from \eqref{p2-index} and  \eqref{duichengsq2} that 
\begin{align}
&\frac{1}{2}\frac{\rmd}{\rmd \tau}(\tilde X_2+Y_2)+\sum_{j=0}^\mbs \frac{\mathfrak{c}_0}{16}\nu\hat\mu^{4-3\delta}|\sqrt{J}\vp\D_\sA^{j+1} W|_2^2\notag\\
\leq& C\hat\mu^{2+p_2-3\delta}( \tilde X_2+Y_2)-\sum_{m=0}^\mbs\sum_{j=3}^5\mathbf{D}_j^m-(\mathbf{Q}_{\tilde\phi}^\mbs+\mathbf{Q}_{W,2}^\mbs)\label{7.4.3-1}\\
\leq&  C\hat\mu^{2+p_2-3\delta}(\tilde X_2+Y_2)-\sum_{m=0}^\mbs \sum_{j=3}^5\mathbf{D}_j^m.\notag
\end{align}

Combining \eqref{D_5-D_6}--\eqref{7.4.3-1}, one can follow the proof given in \S\ref{7-1-subsub-close-case1.1} to get
\begin{equation*}
X_2(\tau)+Y_2(\tau)+Z(\tau)\leq C\varepsilon\leq C\varepsilon_0=10^{-5} \ \ \text{for all }\tau\in(0,\bar\tau],
\end{equation*}
provided that 
$\eps_0=\frac{10^{-5}}{C}$
and
\begin{equation*}
\begin{gathered}
\big\|\big(U_0-\hat A_0'\hat A_0^{-1}\eta_0,\varrho_0^\frac{\gamma-1}{2},\sqrt{\nu}\varrho_0^\frac{\delta-1}{2}\big)\big\|_{\sB_0,(\mbs)}+|\hat A_0^{-1}\!\!\cdot\!\nabla\eta_0-\II_3|_\infty\leq \sqrt{\varepsilon},
\end{gathered}
\end{equation*}
or, equivalently,
\begin{equation*}
\begin{gathered}
\big\|\big(U_0-\hat A_0'\hat A_0^{-1}\eta_0,\varrho_0^\frac{\gamma-1}{2},\sqrt{\nu}\varrho_0^\frac{\delta-1}{2}\big)\big\|_{\mbs}+|\hat A_0^{-1}\!\!\cdot\!\nabla\eta_0-\II_3|_\infty\leq \sqrt{\varepsilon}.
\end{gathered}
\end{equation*}

Therefore, the estimate \eqref{a priori-case1.2} is closed.

\subsubsection{Proof of Theorem \ref{theorem-global-1} under $(C_1)$ and $\gamma> \frac{5}{3}$} This part of the proof follows the same argument as in \S \ref{proof of global}. Hence we omit the details for brevity and leave the proof to readers.

\section{Global existence to the nonlinear problem for general cases}\label{section-global-uniform-c2} 

\subsection{Reformulation via affine motions}\label{s8.1} In this section, we study the global well-posedness to the problem \eqref{dacoro} for the case $(C_2)$. When $1<\gamma\leq \frac{5}{3}$, according to a similar process given in \S \ref{subsection-perturb-c1}, the formulations and notations \eqref{aA-J}--\eqref{notation2} and \eqref{notation3}--\eqref{W0-xi0} given in \S \ref{section-global-uniform}, one can get from \eqref{lagrange-case2} and the definition of $b$ that
\begin{equation}\label{global-tau-case2}
\begin{cases}
\displaystyle\quad \phi_\tau+\frac{\gamma-1}{2}\phi \dive_\sA W=0&\!\!\!\!\!\text{in }(0,\bar\tau]\times \BB_1,\\
\displaystyle\quad\hat\mu^{3\gamma-3}\big(W_\tau^s +\hat\mu^{-1}\hat\mu_\tau W^s+2\hat\Gamma^s_j W^j\big)+\varepsilon \hat\Lambda^{sj}\xi^j+ \frac{\gamma-1}{2} \hat\Lambda^{sk}\phi \partial_{\sA,k}\phi\\
\displaystyle=b^*\nu  \hat\mu^{3\gamma-3\delta-1} \phi^{2b} L_{\sA}(\hat\Lambda,W)^s+b^*\nu  \hat\mu^{3\gamma-3\delta-1} \frac{2\delta}{\gamma-1}\phi^{2b-1}\partial_{\sA,k}\phi \SS_{\sA}(\hat\Lambda,W)^{sk}\\
\displaystyle\quad+ \frac{2\delta b^*\nu }{\gamma-1}\hat\mu^{3\gamma-3\delta-1} (2\alpha+3\beta)\hat\mu^{-1}\hat\mu_\tau\hat\Lambda^{sk}\phi^{2b-1}\partial_{\sA,k}\phi\\
\displaystyle\quad+ \frac{2\delta b^*\nu }{\gamma-1}\hat\mu^{3\gamma-3\delta-1} + \hat\digamma^{sk}\phi^{2b-1}\partial_{\sA,k}\phi&\!\!\!\!\!\text{in }(0,\bar\tau]\times \BB_1,\\
\quad \xi_\tau=W&\!\!\!\!\!\text{in }(0,\bar\tau]\times \BB_1,\\
\quad (\phi,W,\xi)|
_{\tau=0}=(\phi_0,W_0,\xi_0)&\!\!\!\!\! \text{on } \BB_1.
\end{cases}
\end{equation}

For $\gamma>\frac{5}{3}$, we multiply both sides of $\eqref{global-tau-case2}_1$ and $\eqref{global-tau-case2}_2$ by $\hat\mu^{\frac{5-3\gamma}{2}}$ and $\hat\mu^{5-3\gamma}$, respectively, to get
\begin{equation}\label{global-tau-case2-anti}
\begin{cases}
\displaystyle\quad \tilde\phi_\tau +\frac{3\gamma-5}{2}\hat\mu^{-1}\hat\mu_\tau\tilde\phi+\frac{\gamma-1}{2}\tilde\phi \dive_{\sA}W=0& \text{in }(0,\bar\tau]\times \BB_1,\\
\displaystyle\quad\hat\mu^2\big(W_\tau^s +\hat\mu^{-1}\hat\mu_\tau W^s+2\hat\Gamma^s_j W^j\big)+\varepsilon \hat\Lambda^{sj}\hat\mu^{5-3\gamma}\xi^j+ \frac{\gamma-1}{2}\hat\Lambda^{sk}\tilde\phi \partial_{\sA,k}\tilde\phi\\
\displaystyle=  b^* \nu \hat\mu^{1-2b} \tilde\phi^{2b} L_{\sA}(\hat\Lambda,W)^s +b^* \nu \hat\mu^{1-2b} \frac{2\delta}{\gamma-1}\tilde\phi^{2b-1}\partial_{\sA,k}\tilde\phi \SS_{\sA}(\hat\Lambda,W)^{sk}\\
\displaystyle\quad+ \frac{2\delta b^*\nu}{\gamma-1}\hat\mu^{1-2b} (2\alpha+3\beta)\hat\mu^{-1}\hat\mu_\tau\hat\Lambda^{sk}\tilde\phi^{2b-1}\partial_{\sA,k}\tilde\phi\\
\displaystyle\quad+ \frac{2\delta b^*\nu}{\gamma-1}\hat\mu^{1-2b} \hat\digamma^{sk}\tilde\phi^{2b-1}\partial_{\sA,k}\tilde\phi&\text{in }(0,\bar\tau]\times \BB_1,\\
\quad \xi_\tau=W&\text{in }(0,\bar\tau]\times \BB_1,\\
\quad (\tilde\phi,W,\xi)|_{\tau=0}=(\tilde\phi_0,W_0,\xi_0)&\text{on }\BB_1.
\end{cases}
\end{equation}

Similarly to the statements in \S \ref{subsection-perturb-c1}, according to Theorem \ref{existence-nonlinear}, there exists a time $T_{**}>0$ such that the problem \eqref{lagrange-case2} admits a unique classical solution $U$ in $[0,T_{**}]\times \BB_1$, and $(\Phi,\sJ,\sB,\eta)$ can be naturally defined. Hence, based on the time rescaling $t\mapsto \tau$, there exists a unique time $\tau_{**}=\tau(T_{**})$, such that the problem \eqref{global-tau-case2} or \eqref{global-tau-case2-anti} holds in $[0,\tau_{**}]\times \BB_1$. Therefore, hereinafter, we always let $\bar\tau$ be any positive time satisfying  $\bar\tau\in (0,\tau_{**}]$.

In summary, the rest of \S \ref{section-global-uniform-c2} is organized as follows:
\begin{enumerate}
\item global  well-posedness to \eqref{global-tau-case2} for $\gamma\in \left(1,\frac{5}{3}\right]$ under $(C_2)$ (\S \ref{subsection-global-C2-1});
\item global well-posedness to \eqref{global-tau-case2-anti} for $\gamma\in \left(\frac{5}{3},\infty\right)$ under $(C_2)$ (\S \ref{subsection-global-C2-2}).
\end{enumerate}

\subsection{Global well-posedness under \texorpdfstring{$(C_2)$}{} for \texorpdfstring{$1<\gamma\leq \frac{5}{3}$}{}}\label{subsection-global-C2-1} In this subsection, we {\it a priori} assume that
\begin{equation}\label{a priori-case2.1}
X_1(\tau)+Z(\tau)\leq 10^{-4} \ \ \text{for all }0<\tau\leq \bar\tau,  
\end{equation}
where $(X_1,Z)$ are defined by \eqref{def-X1,X2,Z} in \S \ref{section6-useful lemma}. Later, we will show that \eqref{a priori-case2.1} can be dominated by a smaller constant. Besides, since the estimates for $\phi$ are exactly the same as Lemma \ref{phiN-0-4} in \S \ref{subsub-phi}, we only focus on $W$. Note that under condition ($C_2$) when $1<\gamma\leq \frac{5}{3}$, it holds that
\begin{equation}\label{index-case2-1.1}
    2-3\delta<-1\leq\frac{3-3\gamma}{2}.
\end{equation}
In particular, one has
\begin{equation}\label{index-case2-1.2}
\begin{aligned}
3\gamma-3\delta-1&=-1<0 \ \ \text{for }b=1,  \\
3\gamma-3\delta-1&=(3-3b)(\gamma-1)-1<0 \ \ \text{for }b>1.
\end{aligned}
\end{equation}
\subsubsection{Estimates on $W$}

Let $|\cdot|_{2,\hat\Lambda^{-1}}$ be defined as in \eqref{lambda-norm}.
\begin{Lemma}\label{lemma-0order-case2.1}
It holds that for all $\tau\in (0,\bar\tau]$ and integers $m\in[0,\mbs]$,
\begin{equation}\label{8-1-W-m}
\begin{aligned}
&\frac{1}{2}\frac{\rmd}{\rmd \tau}(\hat\mu^{3\gamma-3}|\sqrt{J}\D_\sA^m W|_{2,\hat\Lambda^{-1}}^2+\varepsilon|\sqrt{J}\D_\sA^m\xi|_2^2)
+\frac{b^*\mathfrak{c}_0}{16}\nu \hat\mu^{3\gamma-3\delta-1}|\sqrt{J}\phi^{b}\D_\sA^{m}W|_2^2\\
\leq & C\hat\mu^{-p_3}X_1-\mathbf{Q}_{W,1}^m-\mathbf{D}_2^m,
\end{aligned}
\end{equation}
where $\mathbf{Q}_{W,1}^m$ and $\mathbf{D}_2^m$ are defined in \eqref{7-1-defQ}, $|\cdot|_{2,\hat\Lambda^{-1}}$ and $\mathfrak{c}_0>0$ are defined as in \eqref{lambda-norm} and Lemma \ref{D_A}, respectively,  and
\begin{equation}\label{p3}
\begin{aligned}
    p_3=&\min\Big\{\frac{3\gamma-3}{2},3\delta-3\gamma+1\Big\}.
\end{aligned}
\end{equation}
\end{Lemma}
\begin{proof}
Applying $(\hat\Lambda^{-1})^{is}J\D_\sA^mW^i\D_\sA^m$ to $\eqref{global-tau-case2}_2$ and integrating the resulting equality over $\BB_1$,  then by \eqref{a priori-case2.1}--\eqref{index-case2-1.1}, \eqref{p3},  Lemmas \ref{sobolev-euler}, \ref{lemma-com} and \ref{mu-Lambda-Gamma}, and H\"older's inequality, one has
\begin{align}\label{8-1-W-start}
    &\frac{1}{2}\frac{\rmd}{\rmd \tau}(\hat\mu^{3\gamma-3}|\sqrt{J}\D_\sA^m W|_{2,\hat\Lambda^{-1}}^2+\varepsilon|\sqrt{J}\D_\sA^m\xi|_2^2)+\mathbf{D}_2^m\notag\\
    =&\frac{1}{2}\hat\mu^{3\gamma-3}\int (\hat\Lambda^{-1})^{is}\D_\sA^m W^s\D_\sA^mW^i\dive_\sA WJ\rmdx+\frac{1}{2}\hat\mu^{3\gamma-3}\int (\hat\Lambda^{-1})_\tau^{is}\D_\sA^mW^s\D_\sA^mW^iJ\,\dx\notag\\
    &-\hat\mu^{3\gamma-3}\int(\hat\Lambda^{-1})^{is}J\D_\sA^mW^i[\D_\sA^m,\pa_\tau]W^s\rmdx-2\hat\mu^{3\gamma-3}\int(\hat\Lambda^{-1})^{is}J\D_\sA^mW^i\hat\Gamma_j^s\D_\sA^m W^j\rmdx\notag\\
    &-\varepsilon \int J\D_\sA^m\xi^i[\D_\sA^m,\pa_\tau]\xi^i\rmdx+\frac{\varepsilon}{2}\int\dive_\sA W J|\D_\sA^m \xi|_2^2\rmdx\\
    &-\frac{\gamma-1}{2} \int J\D_\sA^mW^i[\D_\sA^m,\phi]\pa_{\sA,i}\phi\rmdx-\mathbf{Q}_{W,1}^m+\sum_{i=7}^{12}\mathbf{R}_i^m\notag\\
    &+\underline{ b^*\nu \hat\mu^{3\gamma-3\delta-1}\int(\hat\Lambda^{-1})^{is}J\D_\sA^mW^i\phi^{2b}L_\sA(\hat\Lambda,\D_\sA^m W)^s\rmdx}_{:=\mathbf{L}_3^m}\notag\\
    \leq & C\hat\mu^{3\gamma-3}(\|W\|_{\sA,(\mbs)}^3+\hat\mu^{-1}\|W\|_{\sA,(\mbs)}^2)+C(\varepsilon\|\xi\|_{\sA,(\mbs)}^2+\|\phi\|_{\sA,(\mbs)}^2)\|W\|_{\sA,(\mbs)}\notag\\
    &-\mathbf{Q}_{W,1}^m+\mathbf{L}_3^m+\sum_{i=7}^{12}\mathbf{R}_i^m\leq  C\hat\mu^{-p_3}(X_1+Y_1)-\mathbf{Q}_{W,1}^m+\mathbf{L}_3^m+\sum_{i=7}^{12}\mathbf{R}_i^m,\notag
\end{align}
where
\begin{align*}
     \mathbf{R}_7^m&:= b^*\nu \hat\mu^{3\gamma-3\delta-1}\int(\hat\Lambda^{-1})^{is}J\D_\sA^mW^i[\D_\sA^m,\phi^{2b}]L_\sA(\hat\Lambda, W)^s\rmdx,\\
    \mathbf{R}_8^m&:=\frac{2\delta b^*\nu \hat\mu^{3\gamma-3\delta-1}}{\gamma-1}\int(\hat\Lambda^{-1})^{is}J\D_\sA^mW^i\D_\sA^m(\phi^{2b-1}\pa_{\sA,k}\phi\SS_\sA(\hat\Lambda,W)^{sk})\rmdx,\\
    \mathbf{R}_9^m&:=\frac{2\delta b^*\nu \hat\mu^{3\gamma-3\delta-1}}{\gamma-1}\int J\D_\sA^mW^k(2\al+3\beta)\hat\mu^{-1}\hat\mu_\tau\phi^{2b-1}\D_\sA^m\pa_{\sA,k}\phi\rmdx,\notag\\
    \mathbf{R}_{10}^m&:=\frac{2\delta b^*\nu \hat\mu^{3\gamma-3\delta-1}}{\gamma-1}\int(\hat\Lambda^{-1})^{is}J\D_\sA^mW^i\hat\digamma^{sk}\phi^{2b-1}\D_\sA^m\pa_{\sA,k}\phi\rmdx,\notag\\
    \mathbf{R}_{11}^m&:=\frac{2\delta b^*\nu \hat\mu^{3\gamma-3\delta-1}}{\gamma-1}\int J\D_\sA^mW^k(2\al+3\beta)\hat\mu^{-1}\hat\mu_\tau[\D_\sA^m,\phi^{2b-1}]\pa_{\sA,k}\phi\rmdx,\notag\\
    \mathbf{R}_{12}^m&:=\frac{2\delta b^*\nu \hat\mu^{3\gamma-3\delta-1}}{\gamma-1}\int(\hat\Lambda^{-1})^{is}J\D_\sA^mW^i\hat\digamma^{sk}[\D_\sA^m,\phi^{2b-1}]\pa_{\sA,k}\phi\rmdx.\notag
\end{align*}
\underline{\textbf{Step 1: Estimates of $\mathbf{L}_3^m$.}} Similarly to the proof of \eqref{L1-m}, according to \eqref{a priori-case2.1}--\eqref{index-case2-1.1} and \eqref{p3}, Lemmas \ref{D_A}--\ref{equivalence},  \ref{sobolev-euler}, \ref{green-formula} and \ref{mu-Lambda-Gamma}, H\"older's inequality and Young's inequality, one obtains that
 \begin{align}\label{L3-m}
\mathbf{L}_{3}^m\leq & - b^*\mathfrak{c}_0\nu \hat\mu^{3\gamma-3\delta-1}|\sqrt{J}\phi^{b}\D_\sA^{m+1}W|_2^2\notag\\
& + 2bb^*\nu \alpha  \hat\mu^{3\gamma-3\delta-1} \int \hat\Lambda^{qp}(\hat\Lambda^{-1})^{si}\phi^{2b-1}\partial_{\sA,q} \phi \partial_{\sA,p} \D_\sA^m W^s \D_\sA^m W^i J\,\dx\notag\\
& +  2bb^*\nu (\alpha+\beta) \hat\mu^{3\gamma-3\delta-1} \int \phi^{2b-1}\partial_{\sA,i} \phi (\dive_{\sA} \D_\sA^m W^s) \D_\sA^m W^i J\,\dx\notag\\
\leq & -\frac{b^*\mathfrak{c}_0}{2}\nu \hat\mu^{3\gamma-3\delta-1}|\sqrt{J}\phi^{b}\D_\sA^{m+1}W|_2^2+C\nu \hat\mu^{3\gamma-3\delta-1}\absf{\sqrt{J}\phi}_\infty^{2b-2}\absf{\sqrt{J}\nabla_\sA\phi}_\infty^2\| W\|_{\sA,(\mbs)}^2 \\
\leq& -\frac{b^*\mathfrak{c}_0}{2}\nu \hat\mu^{3\gamma-3\delta-1}|\sqrt{J}\phi^{b}\D_\sA^{m+1}W|_2^2+C\hat\mu^{2-3\delta}X_1^{b+1}\notag\\
\leq& -\frac{b^*\mathfrak{c}_0}{2}\nu \hat\mu^{3\gamma-3\delta-1}|\sqrt{J}\phi^{b}\D_\sA^{m+1}W|_2^2+C\hat\mu^{-p_3}X_1.\notag
\end{align}

\underline{\textbf{Step 2: Estimates of $\mathbf{R}_7^m$ and $\mathbf{R}_8^m$.}} First, note that $\mathbf{R}_7^0=0$. For $\mathbf{R}_7^m$ $(1\leq m\leq \mbs-1)$ and $\mathbf{R}_8^m$ $(0\leq m\leq \mbs-1)$, it follows from \eqref{a priori-case2.1}--\eqref{index-case2-1.1}, \eqref{p3} and Lemmas \ref{sobolev-euler}--\ref{equivalence-euler-lagrange} and \ref{comm1}--\ref{fklem} that
\begin{align}
\mathbf{R}_7^m\leq & C\nu\hat\mu^{3\gamma-3\delta-1}|\D_\sA^m W|_2|[\D_\sA^m,\phi^{2b}]L_\sA(\hat\Lambda,W)^s|_2\notag\\
\leq& C\nu\hat\mu^{3\gamma-3\delta-1}|\D_\sA^m W|_2\|\phi^{2b}\|_{\sA,(\mbs)}\|\D_\sA^2 W\|_{\sA,(m-1)}\notag\\
\leq& C\nu\hat\mu^{3\gamma-3\delta-1}\|\phi\|_{\sA,(\mbs)}^{2b}\|W\|_{\sA,(\mbs)}^2\leq C\hat\mu^{-p_3}X_1^{b+1},\label{8-1-R7-R8-low}\\
\mathbf{R}_8^m\leq & C\nu\hat\mu^{3\gamma-3\delta-1}|\D_\sA^m W|_2|\D_\sA^m(\phi^{2b-1}\pa_{\sA,k}\phi\SS_\sA(\hat\Lambda,W)^{sk})|_2\notag\\
\leq& C\nu\hat\mu^{3\gamma-3\delta-1}\|\phi\|_{\sA,(\mbs)}^{2b}\|W\|_{\sA,(\mbs)}^2\leq C\hat\mu^{-p_3}X_1^{b+1}.\notag
\end{align}

Similarly as \eqref{est-H}, one can prove that the terms of the following type
\[
\mathbf{F}_j:=\nu\hat\mu^{3\gamma-3\delta-1}\int J\D_\sA^\mbs W^i\phi^{2b-1}\D_\sA^j\phi\D_\sA^{\mbs+2-j}W^i\rmdx, \quad 1\leq j\leq\mbs+1, 
\]
admit the estimate 
\begin{equation}\label{est-F}
|\mathbf{F}_j|\leq \omega_0'\mathfrak{c}_0\nu\hat\mu^{3\gamma-3\delta-1}|\sqrt{J}\phi^b\D_\sA^{\mbs+1} W|_2^2+C(\omega_0')\hat\mu^{2-3\delta}X_1^{b+1},
\end{equation}
for all $\omega_0'\in (0,1)$ and $b\in\{1,\frac{3}{2},\cdots,\frac{\mbs}{2}\}\cup[\frac{\mbs+1}{2},\infty)$, which ensures that $\|\phi^{2b-1}\|_{\sA,(\mbs)}$ is bounded.  We omit the details of proof for brevity. 

Based on \eqref{est-F}, we then estimate $\mathbf{R}_7^\mbs$ and $\mathbf{R}_8^\mbs$. For $\mathbf{R}_7^\mbs$, it holds that
\begin{align}
    \tilde{\mathbf{R}}_7^\mbs:=\frac{1}{b^*\nu\hat\mu^{3\gamma-3\delta-1}}\mathbf{R}_7^\mbs
    =&\sum_{j=1}^\mbs\beta_{j}\int (\hat\Lambda^{-1})^{is}J\D_\sA^\mbs W^i\D_\sA^j(\phi^{2b})L_\sA(\hat\Lambda,\D_\sA^{\mbs-j} W)^{s}\rmdx\notag\\[-4pt]
    =&\sum_{j=1}^\mbs 2b\beta_{j}\int (\hat\Lambda^{-1})^{is}J\D_\sA^\mbs W^i\phi^{2b-1}\D_\sA^j\phi L_\sA(\hat\Lambda,\D_\sA^{\mbs-j} W)^{s}\rmdx\label{R7,3start}\\[-4pt]
    &+\sum_{j=1}^\mbs \beta_{j}\int (\hat\Lambda^{-1})^{is}J\D_\sA^\mbs W^i\mathbf{S}_j^b L_\sA(\hat\Lambda,\D_\sA^{\mbs-j} W)^{s}\rmdx, \notag
\end{align}
where $\beta_j(1\leq j\leq \mbs)$ are binomial constants and for $1\leq j\leq \mbs+1$, 
\begin{equation}\label{def-S}
\mathbf{S}_j^b:=\D_\sA^j(\phi^{2b})-2b\phi^{2b-1}\D_\sA^j\phi=[\D_\sA^{j-1},2b\phi^{2b-1}]\D_\sA\phi,
\end{equation}
which are treated as follows. Since $\mathbf{S}_1^b=0$, we only consider $j\geq 2$. By Lemmas \ref{sobolev-euler}--\ref{equivalence-euler-lagrange}, \ref{comm1} and \ref{fklem}, and H\"older's inequality, one obtains that
\begin{equation}\label{est-Sb-1}
\begin{aligned}
|\mathbf{S}_2^b|_\infty\leq & C|\phi^{2b-2}|_\infty |\D_\sA \phi|_\infty^{2},\\
|\mathbf{S}_j^b|_6\leq & C|\D\phi^{2b-1}|_\infty|\D^{j-2}\D\phi|_6+|\D\phi|_\infty|\D^{j-1}\phi^{2b-1}|_6\\
\leq& C|\phi^{2b-2}|_\infty|\D_\sA\phi|_\infty\|\D^{j-1}\phi\|_1+|\D_\sA\phi|_\infty\|\D^{j-1}\phi^{2b-1}\|_1\\
\leq & C|\phi^{2b-2}|_\infty|\D_\sA\phi|_\infty\|\phi\|_{\sA,(\mbs)}+|\D_\sA\phi|_\infty\|\phi^{2b-1}\|_{\sA,(\mbs)}\leq C\|\phi\|_{\sA,(\mbs)}^{2b},\quad 3\leq j\leq \mbs,\\
|\mathbf{S}_{\mbs+1}^b|_2\leq& C\|\D\phi^{2b-1}\|_{\sA,(\mbs-1)}\|\D_\sA \phi\|_{\sA,(\mbs-1)}\leq C\|\phi\|_{\sA,(\mbs)}^{2b},
\end{aligned}
\end{equation}
which implies that
\begin{equation}\label{est-S}
    \mathbf{S}_1^b=0, \quad |\mathbf{S}_2^b|_\infty+\sum_{j=3}^{\mbs}|\mathbf{S}_j^b|_6+|\mathbf{S}_{\mbs+1}^b|_2\leq C\|\phi\|_{\sA,(\mbs)}^{2b}.
\end{equation}

Via an approach similar to that of \eqref{est-F}, one gets from \eqref{a priori-case2.1}--\eqref{index-case2-1.1}, \eqref{p3}, \eqref{est-S}, Lemmas \ref{sobolev-euler}, \ref{green-formula} and \ref{mu-Lambda-Gamma}, H\"older's and  Young's inequalities that 
\begin{equation}
\begin{aligned}\label{8-1-R7-3}
    \mathbf{R}_7^\mbs\leq& \frac{b^*\mathfrak{c}_0}{16}\nu\hat\mu^{3\gamma-3\delta-1}|\sqrt{J}\phi^b\D_\sA^{\mbs+1} W|_2^2+C\hat\mu^{2-3\delta}X_1^{b+1}\\[-4pt]
    &+C\nu\hat\mu^{3\gamma-3\delta-1}|\mathbf{S}_2^b|_\infty|\D_\sA^\mbs W|_2^2+C\nu\hat\mu^{3\gamma-3\delta-1}|\D_\sA^\mbs W|_2\sum_{j=3}^\mbs |\mathbf{S}_j^b|_6|\D_\sA^{\mbs-j+2} W|_3\\[-4pt]
    \leq& \frac{b^*\mathfrak{c}_0}{16}\nu\hat\mu^{3\gamma-3\delta-1}|\sqrt{J}\phi\D_\sA^{\mbs+1} W|_2^2+C\hat\mu^{-p_3}X_1. 
\end{aligned}
\end{equation}
For $\mathbf{R}_8^\mbs$, it holds that
\begin{align*}
\tilde{\mathbf{R}}_{8}^\mbs:=&\frac{\gamma-1}{b^*\delta\nu\hat\mu^{3\gamma-3\delta-1}}\mathbf{R}_{8}^\mbs
=\sum_{j=0}^\mbs \beta_{j+\mbs+1}\int(\hat\Lambda^{-1})^{is}J\D_\sA^\mbs W^i\D_\sA^j(\D_\sA(\phi^{2b}))\SS_\sA(\hat\Lambda,\D_\sA^{\mbs-j} W)^{sk}\rmdx\notag\\[-4pt]
=&\sum_{j=0}^\mbs2b\beta_{j+\mbs+1}\int(\hat\Lambda^{-1})^{is}J\D_\sA^\mbs W^i\phi^{2b-1}\D_\sA^{j+1}\phi\SS_\sA(\hat\Lambda,\D_\sA^{\mbs-j} W)^{sk}\rmdx\\[-4pt]
&+\sum_{j=0}^\mbs\beta_{j+\mbs+1}\int(\hat\Lambda^{-1})^{is}J\D_\sA^\mbs W^i\mathbf{S}_{j+1}^b \SS_\sA(\hat\Lambda,\D_\sA^{\mbs-j} W)^{sk}\rmdx,\notag
\end{align*}
where $\{\beta_j\}_{j=\mbs+1}^{2\mbs+1}$ are binomial constants and $\{\mathbf{S}_j^b\}_{j=1}^{\mbs+1}$ are defined in \eqref{def-S}. Via an  approach similar to that of \eqref{est-F}, one gets from \eqref{a priori-case2.1}--\eqref{index-case2-1.1}, \eqref{p3}, \eqref{est-S}, Lemmas \ref{sobolev-euler}, \ref{green-formula} and \ref{mu-Lambda-Gamma}, H\"older's and Young's inequalities that 
\begin{align}\label{8-1-R8-3}
\mathbf{R}_8^\mbs\leq& \frac{b^*\mathfrak{c}_0}{16}\nu\hat\mu^{3\gamma-3\delta-1}|\sqrt{J}\phi^b\D_\sA^{\mbs+1} W|_2^2+C\hat\mu^{2-3\delta}X_1^{b+1}\notag\\[-4pt]
&+C\nu\hat\mu^{3\gamma-3\delta-1}|\mathbf{S}_2^b|_\infty|\D_\sA^\mbs W|_2^2+C\sum_{j=3}^\mbs\nu\hat\mu^{3\gamma-3\delta-1} |\D_\sA^\mbs W|_2|\mathbf{S}_j^b|_6|\D_\sA^{\mbs-j+2} W|_3)\\[-4pt]
&+C\nu\hat\mu^{3\gamma-3\delta-1}|\D_\sA^\mbs W|_2|\mathbf{S}_{\mbs+1}^b|_2|\D_\sA W|_\infty\leq \frac{b^*\mathfrak{c}_0}{16}\nu\hat\mu^{3\gamma-3\delta-1}|\sqrt{J}\phi^b\D_\sA^{\mbs+1} W|_2^2+C\hat\mu^{-p_3}X_1.\notag
\end{align}

Collecting \eqref{8-1-R7-R8-low} and \eqref{8-1-R7-3}--\eqref{8-1-R8-3} gives that for  $0\leq m\leq \mbs$,
\begin{equation}\label{8-1-R7-R8}
    \mathbf{R}_7^m+\mathbf{R}_8^m\leq \frac{b^*\mathfrak{c}_0}{16}\delta_\mbs^m\nu\hat\mu^{3\gamma-3\delta-1}|\sqrt{J}\phi^b\D_\sA^{\mbs+1} W|_2^2+C\hat\mu^{-p_3}X_1.
\end{equation}

\underline{\textbf{Step 3: Estimates of $\{\mathbf{R}_j^m\}_{j=9}^{12}$.}} For $\mathbf{R}_9^m$, one first gets from \eqref{a priori-case2.1}--\eqref{index-case2-1.2}, \eqref{p3}, Lemmas \ref{sobolev-euler}, \ref{green-formula} and \ref{mu-Lambda-Gamma}, H\"older's and Young's inequalities that
\begin{equation*}
\begin{aligned}
\mathbf{R}_9^m=&-\frac{2(2\al+3\beta)\delta\nu b^* \hat\mu^{3\gamma-3\delta-2}\hat\mu_\tau}{\gamma-1}\int J\pa_{\sA,k}(\D_\sA^m W^k\phi^{2b-1})\D_\sA^m\phi\rmdx\\
\leq& \frac{b^*\mathfrak{c}_0}{16}\nu \hat\mu^{3\gamma-3\delta-1}|\sqrt{J}\phi^{b}\D_\sA^{m+1}W|_2^2\!+\!C\nu \hat\mu^{3\gamma-3\delta-2}\|\phi\|_{\sA,(\mbs)}^{2b}(1\!+\!\|W\|_{\sA,(\mbs)})\\
\leq & \frac{b^*\mathfrak{c}_0}{16}\nu \hat\mu^{3\gamma-3\delta-1}|\sqrt{J}\phi^{b}\D_\sA^{m+1}W|_2^2+C\hat\mu^{-p_3}X_1,\\
\mathbf{R}_{11}^{m}\leq& C\hat\mu^{3\gamma-3\delta-2}|\D_\sA^m W|_2\big|[\D_\sA^m,\phi^{2b-1}]\pa_{\sA,k}\phi\big|_2\leq C\hat\mu^{3\gamma-3\delta-2}|\D_\sA^m W|_2\|\phi\|_{\sA,(\mbs)}^{2b}\leq C\hat\mu^{-p_3}X_1.
\end{aligned}
\end{equation*}
The estimate for $\mathbf{R}_{10}^{m}$ is similar to that of $\mathbf{R}_{9}^{m}$ and the estimate for $\mathbf{R}_{12}^{m}$ is similar to that of $\mathbf{R}_{11}^{m}$. Hence one concludes
\begin{equation}\label{8-1-R9-12}
\sum_{i=9}^{12}\mathbf{R}_i^m\leq\frac{b^*\mathfrak{c}_0}{8}\nu \hat\mu^{3\gamma-3\delta-1}|\sqrt{J}\phi^{b}\D_\sA^{m+1}W|_2^2+C\hat\mu^{-p_3}X_1.
\end{equation}
Substituting \eqref{L3-m} and \eqref{8-1-R7-R8}--\eqref{8-1-R9-12} into \eqref{8-1-W-start} yields \eqref{8-1-W-m}.

The proof of Lemma \ref{W-4order-case2.2} is completed.
\end{proof}

\subsubsection{Closing energy estimates} Similar to \eqref{duichenshuangqu}--\eqref{D1m-est}, for all $0<\tau\leq \bar\tau$,
\begin{equation}\label{mid-8-1}
|\mathbf{Q}_\phi^m+\mathbf{Q}_{W,1}^m|\leq C\hat\mu^{-p_3}X_1, \quad  -\sum_{m=0}^\mbs\int_0^\tau\mathbf{D}_2^m\,\rmd\tau\leq C\int_0^\tau\hat\mu^{-p_3}X_1\,\rmd s.
\end{equation}

Collecting the estimates in Lemmas \ref{phiN-0-4} and \ref{lemma-0order-case2.1} and summing the resulting inequality for $0\leq m\leq \mbs$, one gets from \eqref{mid-8-1} that
\begin{equation}\label{mid-8-2}
\frac{\mathrm{d}}{\mathrm{d}\tau}\tilde X_1+ \frac{b^*\mathfrak{c}_0}{16}\nu \hat\mu^{3\gamma-3\delta-1}\sum_{j=0}^\mbs\absb{\sqrt{J}\phi^b \nabla_{\sA}^{j+1} W}_2^2+\mathbf{D}_2^m \leq C\hat\mu^{-p_3} X_1,
\end{equation}
with $p_3$ defined in \eqref{p3}. Hence, combining \eqref{mid-8-1}--\eqref{mid-8-2}, one can follow the proof given in \S \ref{7-1-subsub-close-case1.1} to get
\begin{equation}
X_1(\tau) +Z(\tau)\leq C\varepsilon \leq C\varepsilon_0=10^{-5} \ \ \text{for all }0<\tau\leq \bar\tau,
\end{equation}
provided that $\eps_0=\frac{10^{-5}}{C}$,
\begin{equation*}
\begin{gathered}
\big\|\big(U_0-\hat A_0'\hat A_0^{-1}\eta_0,\varrho_0^\frac{\gamma-1}{2}\big)\big\|_{\sB_0,(\mbs)}\leq \sqrt{\varepsilon}, \quad \text{or} \quad \big\|\big(U_0-\hat A_0'\hat A_0^{-1}\eta_0,\varrho_0^\frac{\gamma-1}{2}\big)\big\|_{\mbs}\leq \sqrt{\varepsilon}.
\end{gathered}
\end{equation*}
Therefore, the estimate \eqref{a priori-case2.1} is closed.

\subsubsection{Proof of Theorem \ref{theorem-global-1} under $(C_2)$ and $\gamma\in(1,\frac{5}{3}]$} This part of the proof follows the same argument as in \S \ref{proof of global} and we omit the details for brevity.

\subsection{Global well-posedness under \texorpdfstring{$(C_2)$}{} for \texorpdfstring{$\gamma> \frac{5}{3}$}{}}\label{subsection-global-C2-2} In this subsection, we {\it a priori} assume that
\begin{equation}\label{a priori-case2.2}
X_2(\tau)+Z(\tau)\leq 10^{-4} \ \ \text{for all }0<\tau\leq \bar\tau,  
\end{equation}
where $(X_2,Z)$ are defined as in \S \ref{section6-useful lemma}. Later, we will show that \eqref{a priori-case2.2} can be dominated by a smaller constant. Besides, since the estimates for $\tilde\phi$ are the same as Lemma \ref{phi,0-4,case1.2} in \S \ref{subsub-phi-case1.2}, we only focus on the estimates for $W$.

\subsubsection{Estimates on $W$}
\begin{Lemma}\label{W-4order-case2.2}
It holds that for all $\tau\in (0,\bar\tau]$ and integers $m\in[0,\mbs]$,
\begin{align*}
&\frac{1}{2}\frac{\mathrm{d}}{\mathrm{d}\tau}\big(\hat\mu^{2}\absf{\sqrt{J}\nabla_{\sA}^m W}_{2,\hat\Lambda^{-1}}^2\!\!\!+\!\varepsilon\hat\mu^{5-3\gamma}|\sqrt{J}\D_\sA^m\xi|_2^2\big)\!+\!\frac{b^*\mathfrak{c}_0}{16}\nu \hat\mu^{1-2b}|\sqrt{J}\tilde\phi^{b}\D_\sA^m W|_2^2\\
\leq& -\delta_{m}^\mbs\mathbf{Q}_{W,2}^m-\mathbf{D}_5^m+C\hat\mu^{-1}X_2,
\end{align*}
where $\mathbf{Q}_{W,2}^m$ and $\mathbf{D}_5^m$ are defined in \eqref{QW2}, $|\cdot|_{2,\hat\Lambda^{-1}}$ and $\mathfrak{c}_0>0$ are defined as in \eqref{lambda-norm} and Lemma \ref{D_A}, respectively.
\end{Lemma}
\begin{proof}
Applying $(\hat\Lambda^{-1})^{is}J\nabla_{\sA}^m W^i\nabla_{\sA}^m$ to both sides of $\eqref{global-tau-case2-anti}_3$ and integrating the resulting equality over $\BB_1$, then one can get from \eqref{a priori-case2.2}, Lemmas \ref{sobolev-euler}, \ref{lemma-com} and \ref{mu-Lambda-Gamma}, and H\"older's inequality that
\begin{align}\label{8-2-W-start}
&\frac{1}{2}\frac{\mathrm{d}}{\mathrm{d}\tau}\big(\hat\mu^{2}\absf{\sqrt{J}\nabla_{\sA}^m W}_{2,\hat\Lambda^{-1}}^2+\varepsilon\hat\mu^{5-3\gamma}|\sqrt{J}\D_\sA^m\xi|_2^2\big)+\mathbf{D}_5^m\notag\\
=&\frac{1}{2}\hat\mu^{2}\int (\hat\Lambda^{-1})^{is}\D_\sA^m W^s\D_\sA^mW^i\dive_\sA WJ\rmdx+\frac{1}{2}\hat\mu^{2}\int (\hat\Lambda^{-1})_\tau^{is}\D_\sA^mW^s\D_\sA^mW^iJ\,\dx\notag\notag\\
&-2\hat\mu^{2}\int(\hat\Lambda^{-1})^{is}J\D_\sA^mW^i\hat\Gamma_j^s\D_\sA^m W^j\rmdx-\hat\mu^{2} \int (\hat\Lambda^{-1})^{is}J\D_\sA^m W^i[\D_\sA^m,\pa_\tau]W^s\dx\notag\\
&-\frac{\gamma-1}{2}\int J\D_\sA^mW^i[\D_\sA^m,\tilde\phi]\pa_{\sA,i}\tilde\phi\dx\\
&-\frac{\varepsilon\hat\mu^{5-3\gamma}}{2} \int\big( 2J\D_\sA^m\xi^i[\D_\sA^m,\pa_\tau]\xi^i-J\dive_\sA W|\D_\sA^m \xi|_2^2\big)\rmdx-\mathbf{Q}_{W,2}^m\notag\\
&+\underline{ b^*\nu\hat\mu^{1-2b}\int (\hat\Lambda^{-1})^{is}  \tilde \phi^{2b} L_\sA(\hat\Lambda, \nabla_{\sA}^m W)^s \nabla_{\sA}^m W^iJ\,\dx}_{:=\mathbf{L}_4^{m}}+\sum_{i=13}^{16}\mathbf{R}_{i}^m\notag\\
\leq& \hat\mu^2(\|W\|_{\sA,(\mbs)}^3+\hat\mu^{-1}\|W\|_{\sA,(\mbs)}^2)+C(\|\tilde\phi\|_{\sA,(m)}^2+\varepsilon\hat\mu^{5-3\gamma}\|\xi\|_{\sA,(\mbs)}^2)\|W\|_{\sA,(\mbs)}\notag\\
&-\mathbf{Q}_{W,2}^m+\mathbf{L}_4^m+\sum_{i=13}^{16}\mathbf{R}_{i}^m \leq C\hat\mu^{-1}X_2-\mathbf{Q}_{W,2}^m+\mathbf{L}_4^m+\sum_{i=13}^{16}\mathbf{R}_{i}^m, \notag
\end{align}
where 
\begin{align*}
\mathbf{R}_{13}^m:=&b^*\nu\hat\mu^{1-2b}\int(\hat\Lambda^{-1})^{is}J\D_\sA^mW^i[\D_\sA^m,\tilde\phi^{2b}]L_\sA(\hat\Lambda, W)^s\rmdx,\notag\\
\mathbf{R}_{14}^m:=&\frac{2\delta b^*\nu}{\gamma-1}\hat\mu^{1-2b}\int(\hat\Lambda^{-1})^{is}J\D_\sA^mW^i\D_\sA^m(\tilde\phi^{2b-1}\pa_{\sA,k}\tilde\phi\SS_\sA(\hat\Lambda,W)^{sk})\rmdx,\notag\\
\mathbf{R}_{15}^m:=&\frac{2\delta b^*\nu(2\al+3\beta)}{\gamma-1}\hat\mu^{-2b}\hat\mu_\tau\int(\hat\Lambda^{-1})^{is}J\D_\sA^mW^i\tilde\phi^{2b-1}\D_\sA^m\pa_{\sA,k}\tilde\phi\rmdx\notag\\
&+\frac{2\delta b^*\nu}{\gamma-1}\hat\mu^{1-2b}\int(\hat\Lambda^{-1})^{is}J\D_\sA^mW^i\hat\digamma^{sk}\tilde\phi^{2b-1}\D_\sA^m\pa_{\sA,k}\tilde\phi\rmdx,\notag\\
\mathbf{R}_{16}^m:=&\frac{2\delta b^*\nu(2\al+3\beta)}{\gamma-1}\hat\mu^{-2b}\hat\mu_\tau\int(\hat\Lambda^{-1})^{is}J\D_\sA^mW^i[\D_\sA^m,\tilde\phi^{2b-1}]\pa_{\sA,k}\tilde\phi\rmdx\notag\\
&+\frac{2\delta b^*\nu}{\gamma-1}\hat\mu^{1-2b}\int(\hat\Lambda^{-1})^{is}J\D_\sA^mW^i\hat\digamma^{sk}[\D_\sA^m,\tilde\phi^{2b-1}]\pa_{\sA,k}\tilde\phi\rmdx.\notag
\end{align*}
Analogous to \eqref{7-2-L-R}, \eqref{L3-m} and \eqref{8-1-R7-R8}--\eqref{8-1-R9-12},  $\mathbf{L}_4^m$, $\mathbf{R}_{13}^m$--$\mathbf{R}_{16}^m$ can be estimated as follows:
\begin{align}\label{8-2LR13}
(1-\delta_{m}^\mbs)\mathbf{Q}_{W,2}^m \leq & C| \tilde\phi|_\infty|\D_\sA^{m}W|_2|\D_\sA^{m+1} \tilde\phi|_2\leq C\hat\mu^{-1} X_2, \notag\\
\mathbf{L}_4^m\leq& -\frac{b^*\mathfrak{c}_0}{2}\nu\hat\mu^{1-2b}|\sqrt{J}\tilde\phi^{b}\D_\sA^{m+1}W|_2^2+C\hat\mu^{-1-2b} X_2^{b+1}\notag\\
\leq&-\frac{b^*\mathfrak{c}_0}{2}\nu\hat\mu^{1-2b}|\sqrt{J}\tilde\phi^{b}\D_\sA^{m+1}W|_2^2+C\hat\mu^{-1} X_2,\\
\mathbf{R}_{13}^m\leq & \frac{b^*\mathfrak{c}_0}{16}\nu\hat\mu^{1-2b}|\sqrt{J}\tilde\phi^{b}\D_\sA^{m+1}W|_2^2+C\hat\mu^{1-2b}\|\tilde\phi^{2b}\|_{\sA,(\mbs)}\|W\|_{\sA,(\mbs)}^2\notag\\
\leq &\frac{b^*\mathfrak{c}_0}{16}\nu\hat\mu^{1-2b}|\sqrt{J}\tilde\phi^{b}\D_\sA^{m+1}W|_2^2+C\hat\mu^{-1}X_2,\notag\\
\sum_{i=14}^{16}\mathbf{R}_{i}^m\leq & \frac{b^*\mathfrak{c}_0}{16}\nu\hat\mu^{1-2b}|\sqrt{J}\tilde\phi^{b}\D_\sA^{m+1}W|_2^2+C\hat\mu^{-1}X_2.\notag
\end{align}
Substituting \eqref{8-2LR13} into \eqref{8-2-W-start} yields the desired result of this lemma.

The proof of Lemma \ref{W-4order-case2.2} is completed.
\end{proof}

\subsubsection{Closing energy estimates} Similarly to \eqref{duichenshuangqu}--\eqref{D1m-est}, for $0<\tau\leq \bar\tau$,
\begin{equation}\label{mid-8-3}
|\mathbf{Q}_{W,2}^\mbs+ \mathbf{Q}_{\tilde\phi}^\mbs|\leq C\hat\mu^{-1}X_2,\quad -\sum_{m=0}^\mbs\int_0^\tau (\mathbf{D}_3^m+\mathbf{D}_5^m)\,\rmd\tau\leq C\int_0^\tau\hat\mu^{-1}X_2\,\rmd s,
\end{equation}
where $\mathbf{D}_3^m$ is defined as in Lemma \ref{phi,0-4,case1.2}.

Collecting the estimates in Lemmas \ref{phi,0-4,case1.2} and \ref{W-4order-case2.2}, using \eqref{mid-8-3} and summing the resulting inequality for $0\leq m\leq \mbs$, one can get that
\begin{equation}\label{mid-8-4}
\frac{\mathrm{d}}{\mathrm{d}\tau}\tilde X_2+ \frac{b^*\mathfrak{c}_0}{16}\nu\hat\mu^{1-2b}\sum_{m=1}^{\mbs+1}\absb{\sqrt{J}\tilde\phi^b \nabla_{\sA}^m W}_2^2+\mathbf{D}_3^m+\mathbf{D}_5^m\leq C\hat\mu^{-1} X_2.
\end{equation}

Combining \eqref{mid-8-3}--\eqref{mid-8-4}, one can follow the proof given in \S\ref{7-1-subsub-close-case1.1} to get
\begin{equation*}
X_2(\tau) +Z(\tau)\leq C\varepsilon\leq C\varepsilon_0=10^{-5} \ \ \text{for all }0<\tau\leq \bar\tau,
\end{equation*}
provided
\begin{equation*}
\begin{gathered}
\big\|\big(U_0-\hat A_0'\hat A_0^{-1}\eta_0,\varrho_0^\frac{\gamma-1}{2}\big)\big\|_{\sB_0,(\mbs)}\leq \sqrt{\varepsilon}, \quad \eps_0=\frac{10^{-5}}{C},
\end{gathered}
\end{equation*}
or, equivalently,
\begin{equation*}
\begin{gathered}
\big\|\big(U_0-\hat A_0'\hat A_0^{-1}\eta_0,\varrho_0^\frac{\gamma-1}{2}\big)\big\|_{\mbs}\leq \sqrt{\varepsilon}, \quad \eps_0=\frac{10^{-5}}{C}.
\end{gathered}
\end{equation*}

Therefore, the estimate \eqref{a priori-case2.2} is closed.

\subsubsection{Proof of Theorem \ref{theorem-global-1} under $(C_2)$ and $\gamma> \frac{5}{3}$} This part of the proof follows the same argument as in \S \ref{proof of global} and we omit the details for brevity. 

\section{Global existence to the compressible Euler equations}\label{section9-old}

In this section, we prove Theorems \ref{theorem-global-conv}--\ref{theorem-global-ce}. Suppose that $(\varrho_0,U_0,\gamma)$ is independent of $\nu$ satisfying the conditions in Theorem \ref{theorem-global-1} and \ref{theorem-global-conv}--\ref{theorem-global-ce}. Let $(\varrho^\nu,U^\nu,\eta^\nu)$ be the unique classical solution  to \eqref{dacoro} obtained in Theorem \ref{theorem-global-1}. The superscript $\nu$ is to indicate the $\nu$-dependence of the solution.
\subsection{Global-in-time convergence analysis as \texorpdfstring{$\nu\to 0$}{}} We first prove Theorem \ref{theorem-global-conv} on the global-in-time convergence of \eqref{dacoro} as $\nu \to 0$. For simplicity, we only treat the case $(C_1)$. The other case can be dealt with analogously. 

Before proceeding, one has the following $\nu$-uniform estimates on $\vp^\nu=(\varrho^\nu)^{\frac{\delta-1}{2}}$.
\begin{Lemma}\label{lem10.0vpnu} For any $\tau\in[0,T]$ and integers $0\leq m\leq \mbs-1$, it holds that
\begin{equation}\label{s9-est-vp}
\|\vp^\nu(\tau)\|_{\sA,(\mbs-1)}^2\leq \|\vp^\nu(0)\|_{\sA,(\mbs-1)}^2\exp\Big(\int_0^T \|W^\nu(s)\|_{\sA,(\mbs)}\rmd s\Big).
\end{equation}
\end{Lemma}
\begin{proof} 

Applying $J^\nu\nabla_{\sA}^m \vp^\nu\nabla_{\sA}^m$ to both sides of $\eqref{global-tau-case1}_1$ and integrating the resulting equality over $\BB_1$, then one can get from Lemmas \ref{sobolev-euler}--\ref{equivalence-euler-lagrange} and \ref{comm1}--\ref{lemma-com}, and H\"older's inequality that
\begin{equation}\label{start-10-vp}
\begin{aligned}
&\frac{1}{2}\frac{\mathrm{d}}{\mathrm{d}\tau}\absf{\sqrt{J^\nu}\nabla_{\sA}^m \varphi^\nu}_2^2\\
=&-\int J^\nu\nabla_{\sA}^m \vp^\nu[\D_\sA^m,\pa_\tau]\vp^\nu\rmdx+\int|\D_\sA^m \vp^\nu|^2\dive_\sA W^\nu J^\nu\rmdx\\
&-\frac{\delta-1}{2}\int \D_\sA^m\vp^\nu   \D_\sA^m(\vp^\nu\dive_\sA W^\nu) J^\nu\rmdx\\
\leq & C\|W^\nu\|_{\sA,(\mbs)}\|\vp^\nu\|_{\sA,(\mbs-1)}^2+C|\D_\sA^m\vp^\nu|_2(|\vp^\nu|_\infty|\D_\sA^{m+1}W^\nu|_2+|\D_\sA W^\nu|_\infty|\D_\sA^m \vp^\nu|_2)\\
\leq& C\|W^\nu\|_{\sA,(\mbs)}\|\vp^\nu\|_{\sA,(\mbs-1)}^2. 
\end{aligned}
\end{equation}
Summing \eqref{start-10-vp} over $ m\in[0,\mbs-1]$, and using Gr\"onwall's inequality, one has
\[
\|\vp^\nu(\tau)\|_{\sA,(\mbs-1)}^2\leq \|\vp^\nu(0)\|_{\sA,(\mbs-1)}^2\exp\Big(\int_0^\tau \|W^\nu(s)\|_{\sA,(\mbs)}\rmd s\Big),
\]
for all $\tau\in[0,T]$. The proof of Lemma \ref{lem10.0vpnu} is completed. 
\end{proof}
We then carry out the global-in-time convergence analysis of \eqref{dacoro} as $\nu\to 0$. Let $T>0$ be arbitrarily given. Due to the $\nu$-uniform estimates \eqref{theorem-global-i}$_1$--\eqref{theorem-global-i}$_3$, one gets that $\{(\sJ^\nu,\sB^\nu)\}_{\nu>0} $ is bounded in $ L^\infty([0,T];H^{\mbs-1})$.  Consequently, there exists a subsequence of solutions (still denoted by) $(\varrho^\nu,U^\nu,\sB^\nu,\eta^\nu,\sJ^\nu)$ that converges to a limit $(\varrho,U,\sB,\eta,\sJ)$ in the following sense
\begin{equation}\label{w-conv}
\begin{aligned}
((\varrho^\nu)^{\frac{\gamma-1}{2}},U^\nu,\eta^\nu) \rightharpoonup& (\varrho^{\frac{\gamma-1}{2}}, U,\eta)  \quad \text{weakly*\,\,in}\,\,L^\infty([0,T];H^\mbs),\\
(\sJ^\nu,\sB^\nu) \rightharpoonup&(\sJ,\sB)  \,\,\,\,\,\,\,\quad\,\,\,\text{weakly*\,\,in}\,\,L^\infty([0,T];H^{\mbs-1}).
\end{aligned}
\end{equation}
Besides, one obtains from \eqref{dacoro} that sequences $\{\pt((\varrho^{\frac{\gamma-1}{2}}, U,\eta))\}_{\nu>0}$ and $\{\pt(\sJ^\nu,\sB^\nu)\}_{\nu>0}$ are bounded in $ L^2([0,T];H^{\mbs-1})$ and $ L^2([0,T];H^{\mbs-2})$, respectively. By Lemma \ref{Ablemma}, there exists a subsequence of solutions (still denoted by) $((\varrho^\nu)^{\frac{\gamma-1}{2}},U^\nu,\eta^\nu)$ and $(\sJ^\nu,\sB^\nu)$ converging to the same limit $(\varrho^{\frac{\gamma-1}{2}}, U,\eta)$ and $(\sJ,\sB)$ in the following strong sense
\begin{equation}\label{s-conv}
\begin{aligned}
(\sJ^\nu,\sB^\nu) \to & (\sJ,\sB)  \qquad\,\,\,\,\text{in }\,\,C([0,T];H^{\mbs-2+s'}),\\
((\varrho^\nu)^{\frac{\gamma-1}{2}},U^\nu,\eta^\nu) \to & (\varrho^{\frac{\gamma-1}{2}}, U,\eta)  \quad \text{in}\,\,\,\,C([0,T];H^{\mbs-1+s'}),
\end{aligned}
\end{equation}
for any $s'\in[0,1)$. From the lower semi-continuity of norms in the weak convergence, one obtains that $(\varrho^{\frac{\gamma-1}{2}}, U,\eta)$ still satisfies \eqref{theorem-global-i}$_1$--\eqref{theorem-global-i}$_3$.

Now we are going to show that $(\varrho, U,\eta)$ is one classical solution to the problem \eqref{inviscid-lagrange}. Notice
\begin{equation*} 
\begin{aligned}
&(U^\nu)_t^i+\frac{\gamma}{\gamma-1}\pa_{\sB^\nu,i}((\varrho^\nu)^{\gamma-1})
=\nu(\varrho^\nu)^{\delta-1}L_{\sB^\nu}(U^\nu)^i+\nu\frac{\delta}{\delta-1}\pa_{\sB^\nu,\ell}((\varrho^\nu)^{\delta-1})\SS_{\sB^\nu}(U^\nu)_\ell^i.
\end{aligned}
\end{equation*}
Set a test function $\chi=(\chi^1,\chi^2,\chi^3)\in C_c^\infty([0,T)\times\BB_1)$. Multiplying above with $\chi^i$ on both sides, and then integrating over $[0,T]\times\BB_1$, one has
\begin{align}\label{mid-9-1}
    0=&\int_0^T\int (U^\nu)^i(\chi^i)_t-\frac{2\gamma}{\gamma-1}\varrho^{\frac{\gamma-1}{2}}\pa_{\sB^\nu,i}((\varrho^\nu)^{\frac{\gamma-1}{2}})\chi^i \rmdx\rmd t\notag\\
    &+\int_0^T\int \chi^i\nu((\varrho^\nu)^{\frac{\delta-1}{2}})^2 L_{\sB^\nu}(U^\nu)^i \rmdx\rmd t\\
     &+\int_0^T\int \chi^i\nu\frac{2\delta}{\delta-1}\varrho^{\frac{\delta-1}{2}}\pa_{\sB^\nu,\ell}(\varrho^{\frac{\delta-1}{2}})\SS_{\sB^\nu}(U^\nu)_\ell^i\rmdx\rmd t.\notag
\end{align}
Combining the uniform estimates \eqref{theorem-global-i}$_1$--\eqref{theorem-global-i}$_3$ and \eqref{s9-est-vp}, the strong convergences in \eqref{s-conv}, and the weak convergences in \eqref{w-conv} and  then letting $\nu\to 0$ in \eqref{mid-9-1} gives
\begin{align*}
0=&\int_0^T\int  U^i(\chi^i)_t-\frac{2\gamma}{\gamma-1} \varrho^{\frac{\gamma-1}{2}}\pa_{\sB,i}(\varrho^{\frac{\gamma-1}{2}})\chi^i \rmdx\rmd t
=\int_0^T\int \chi^i( U_t^i+\frac{\gamma}{\gamma-1}\pa_{\sB,i}(\varrho^{\gamma-1}))\rmdx\rmd t.
\end{align*}
Similarly, one can use the same argument to show that in the sense of distributions, $\varrho$, $\eta$ and the initial data of $(\varrho, U,\eta)$ also satisfy \eqref{inviscid-lagrange}$_1$, \eqref{inviscid-lagrange}$_3$ and \eqref{inviscid-lagrange}$_4$, respectively. Hence the classical solution to \eqref{inviscid-lagrange} is obtained. 

The proof of Theorem \ref{theorem-global-conv} is completed. \qed

\subsection{Global-in-time well-posedness of VFBP for the compressible Euler equations.} We then prove Theorem \ref{theorem-global-ce} concerning the global-in-time well-posedness of problem \eqref{inviscid-lagrange} by applying the vanishing viscosity limit to \eqref{dacoro} with the specific choice of $(\delta,\al,\beta,b)$ as follows: 
\begin{equation}\label{spe.ini.s9}
    \alpha_0>0,\quad  2\alpha_0+3\beta_0>0, \quad b_0=1,\quad \delta_0=\gamma.
\end{equation}
Hence, since $(\alpha_0,\beta_0,\delta_0)$ are fixed, according to Theorem \ref{theorem-global-1}, \textbf{one can find a constant $\varepsilon_0>0$ depending only on $(\gamma,\mbs,\hat A_0,\hat A_0',\Omega_0)$ such that  if  $0<\varepsilon\leq\varepsilon_0$ and $(\varrho_0,U_0,\eta_0)$ satisfy \eqref{small-c2}}, then for each $0<\nu<1$, there exists a unique classical solution $(\varrho^\nu,U^\nu,\eta^\nu)$ in $[0,\infty)\times \bar\BB_1$ to \eqref{dacoro}, which takes the initial data $(\varrho_0,U_0,\eta_0)$, satisfying the uniform estimates \eqref{theorem-global-i}$_1$--\eqref{theorem-global-i}$_3$, and $(\sJ^\nu,\sB^\nu)$ can be naturally defined. According to Theorem \ref{theorem-global-conv}, $(\varrho^\nu,U^\nu,\eta^\nu,\sJ^\nu,\sB^\nu)$ converges to $(\varrho,U,\eta,\sJ,\sB)$ in the senses of \eqref{w-conv}--\eqref{s-conv}, where $(\varrho,U,\eta)$ is one classical solution to the problem \eqref{inviscid-lagrange}. Note that, in this case, the bold statement in the above is the same as
\begin{equation*}
\begin{aligned}
&\textit{``one can find a constant $\varepsilon_0>0$ depending only on $(\gamma,\mbs,\hat A_0,\hat A_0',\Omega_0)$}\\
&\textit{ such that if  $0<\varepsilon\leq\varepsilon_0$ and $(\varrho_0,U_0,\eta_0)$ satisfy \eqref{initial-small-coro1.1}...''} 
\end{aligned}
\end{equation*}
since $(\varrho_0,U_0,\eta_0)$ is independent of $\nu$. 

The time-continuity of $(\varrho,U,\eta)$ at $t=0$ can be obtained via the same arguments as those in Majda \cite{Majda1984} for hyperbolic conservation laws. It remains to prove the uniqueness of solutions to \eqref{inviscid-lagrange}. Now we let $\mbs\geq 4$. Let $(\varrho_1, U_1,\eta_1)$ and $(\varrho_2, U_2,\eta_2)$ be two solutions to \eqref{inviscid-lagrange} satisfying the uniform {\it a priori} estimates \eqref{theorem-global-i-ce} with $(\eta_i, \sB_i,\sJ_i)(i=1,2)$ naturally defined. Set
\begin{align*}
    \Phi_i&=\frac{2\sqrt{\gamma}}{\gamma-1}\varrho_i^{\frac{\gamma-1}{2}}(i=1,2).
\end{align*}
Then for integers $m=0,1$, one obtains from \eqref{inviscid-lagrange} that for $q=1,2$,
\begin{equation}\label{s9-1thd}
\begin{cases}
\displaystyle\quad(\D_{\sB_q}^m\Phi_q)_t+\frac{\gamma-1}{2}\Phi_q\dive_{\sB_q}\D_{\sB_q}^m U_q\\
\displaystyle=-[\D_{\sB_q}^m,\pa_t]\Phi_q-\frac{\gamma-1}{2}[\D_{\sB_q}^m,\Phi_q]\dive_{\sB_q} U_q&\text{in }(0,T]\times\BB_1,\\
\displaystyle\quad (\D_{\sB_q}^m U_q^i)_t+ \frac{\gamma-1}{2} \Phi_q\pa_{ \sB_q,i}\D_{\sB_q}^m\Phi_q\\
\displaystyle=-[\D_{\sB_q}^m,\pt] U_q^i-\frac{\gamma-1}{2}[\D_{\sB_q}^m, \Phi_q]\pa_{ \sB_q,i}\Phi_q &\text{in }(0,T]\times\BB_1,\\
\quad (\D^m\eta_q)_t=\D^m  U_q&\text{in }(0,T]\times\BB_1,\\
\displaystyle\quad  (\Phi_q, U_q, \eta_q)|_{t=0}=\Big(\frac{2\sqrt{\gamma}}{\gamma-1}\varrho_0^{\frac{\gamma-1}{2}},U_0,\eta_0\Big)&\text{on }\BB_1.
\end{cases}
\end{equation}
For $m=0,1$, we introduce the following notations:
\begin{align*}
    \twb{f}_{\sB,(m)}:=\D_{\sB_1}^m {f}_1-\D_{\sB_2}^m f_2, \quad \twb{f}:=\twb{f}_{ \sB,(0)},\quad \|f\|_{\sB,[s]}^2:=\sum_{j=0}^s|\sJ_1^{\frac12}(\D_{\sB_1}^m {f}_1-\D_{\sB_2}^m f_2)|_2^2.
\end{align*}
Then one obtains from \eqref{s9-1thd} that in $(0,T]\times \BB_1$, $(\twb{\Phi}_{\sB,(m)},\twb{U}_{\sB,(m)})$ satisfies
\begin{align}\label{s9-error-phi}
    &(\twb{\Phi}_{\sB,(m)})_t+\frac{\gamma-1}{2}\Phi_1\dive_{\sB_1}\twb{U}_{\sB,(m)}+([\D_{\sB_1}^m,\pa_t]\Phi_1-[\D_{\sB_2}^m,\pa_t]\Phi_2)\notag\\
=&-\frac{\gamma-1}{2}\twb{\Phi}\dive_{\sB_1}\D_{\sB_2}^m U_2-\frac{\gamma-1}{2}\Phi_2\dive_{\sB_1-\sB_2}\D_{\sB_2}^m U_2\\
&-\frac{\gamma-1}{2}\Big([\D_{\sB_1}^m,\Phi_1]\dive_{\sB_1} U_1-[\D_{\sB_2}^m,\Phi_2]\dive_{\sB_2} U_2\Big),\notag
\end{align}
and
\begin{align}\label{s9-error-u}
    &(\twb{U}_{\sB,(m)}^i)_t+ \frac{\gamma-1}{2} \Phi_1\pa_{ \sB_1,i}\twb{\Phi}_{\sB,(m)}+([\D_{\sB_1}^m,\pt] U_1^i-[\D_{\sB_2}^m,\pt] U_2^i)\notag\\
=&-\frac{\gamma-1}{2}\twb{\Phi}\pa_{ \sB_1,1}\D_{\sB_2}^m\Phi_2-\frac{\gamma-1}{2} \Phi_2\pa_{ \sB_1-\sB_2,i}\D_{\sB_2}^m\Phi_2\\
&-\frac{\gamma-1}{2}\Big([\D_{\sB_1}^m, \Phi_1]\pa_{ \sB_1,i}\Phi_1-[\D_{\sB_2}^m, \Phi_2]\pa_{ \sB_2,i}\Phi_2\Big). \notag
\end{align}
Applying $\sJ_1\twb{\Phi}_{\sB,(m)}$ and $\sJ_1\twb{U}_{\sB,(m)}^i$ to both sides of \eqref{s9-error-phi}--\eqref{s9-error-u}, respectively, and integrating the resulting equations over $\BB_1$, by using \eqref{theorem-global-i}$_1$--\eqref{theorem-global-i}$_3$, Lemmas \ref{sobolev-euler} and \ref{green-formula}, and H\"older's inequality, one obtains that 
\begin{equation}\label{s9-error-start}
\begin{aligned}
    &\frac{1}{2}\frac{\rmd}{\rmd t}|\sJ_1^{\frac{1}{2}}(\twb{\Phi}_{\sB,(m)},\twb{U}_{\sB,(m)})|_2^2+\sum_{j=1}^4 \twb{R}_j^{(m)}\\
    =&\frac{1}{2}\int|\sJ_1^{\frac{1}{2}}(\twb{\Phi}_{\sB,(m)},\twb{U}_{\sB,(m)})|_2^2\dive_{\sB_1} U_1\rmdx+\frac{\gamma-1}{2}\int\pa_{\sB_1,i}\Phi_1\sJ_1\twb{U}_{\sB,(m)}^i\twb{\Phi}_{\sB,(m)}\rmdx\\
\leq& C(|\dive_{\sB_1} U_1|_\infty+|\D_{\sB_1}\Phi_1|_\infty)\|(\Phi,U)\|_{\sB,[1]}^2\leq C\|(\Phi,U)\|_{\sB,[1]}^2,
\end{aligned}
\end{equation}
where
\begin{align}
\twb{R}_1^{(m)}:=& \int\sJ_1\twb{\Phi}_{\sB,(m)}([\D_{\sB_1}^m,\pa_t]\Phi_1-[\D_{\sB_2}^m,\pa_t]\Phi_2)+\sJ_1\twb{U}_{\sB,(m)}^i([\D_{\sB_1}^m,\pt] U_1^i-[\D_{\sB_2}^m,\pt] U_2^i)\rmdx,\notag\\
\twb{R}_2^{(m)}:=&\frac{\gamma-1}{2}\int\sJ_1\twb{\Phi}_{\sB,(m)}\twb{\Phi}\dive_{\sB_1}\D_{\sB_2}^m U_2\rmdx+\frac{\gamma-1}{2}\int\sJ_1\twb{U}_{\sB,(m)}^i\twb{\Phi}\pa_{ \sB_1,i}\D_{\sB_2}^m\Phi_2\rmdx,\notag\\
\twb{R}_3^{(m)}:=&\frac{\gamma-1}{2}\int\sJ_1\twb{\Phi}_{\sB,(m)}\Phi_2\dive_{\sB_1-\sB_2}\D_{\sB_2}^m U_2\rmdx+\frac{\gamma-1}{2}\int\sJ_1\twb{U}_{\sB,(m)}^i \Phi_2\pa_{ \sB_1-\sB_2,i}\D_{\sB_2}^m\Phi_2\rmdx,\notag\\
\twb{R}_4^{(m)}:=&\frac{\gamma-1}{2}\int\sJ_1\twb{\Phi}_{\sB,(m)}\Big([\D_{\sB_1}^m,\Phi_1]\dive_{\sB_1} U_1-[\D_{\sB_2}^m,\Phi_2]\dive_{\sB_2} U_2\Big)\rmdx\notag\\
&+\frac{\gamma-1}{2}\int\sJ_1\twb{U}_{\sB,(m)}^i\Big([\D_{\sB_1}^m, \Phi_1]\pa_{ \sB_1,i}\Phi_1-[\D_{\sB_2}^m, \Phi_2]\pa_{ \sB_2,i}\Phi_2\Big)\rmdx.\notag
\end{align}
Since $\twb{R}_1^{(0)}=0$, we only consider $\twb{R}_1^{(1)}$. By \eqref{theorem-global-i-ce}, \eqref{patau} and H\"older's inequality, one gets
\begin{align}\label{s9-R12}
    |\twb{R}_1^{(1)}|\leq& C|\twb{\Phi}_{\sB,(1)}|_2(|\twb{U}_{\sB,(1)}|_2|\D_{\sB_1}\Phi_1|_\infty+|\twb{\Phi}_{\sB,(1)}|_2|\D_{\sB_2} U_2|_\infty)\\
    &+C|\twb{U}_{\sB,(1)}|_2^2(|\D_{\sB_1}U_1|_\infty+|\D_{\sB_2}U_2|_\infty)\leq C\|(\Phi,U)\|_{\sB,[1]}^2.\notag
\end{align}
For $\twb{R}_2^{(m)}$, one obtains from \eqref{theorem-global-i-ce} and H\"older's inequality that
\begin{equation}
\begin{aligned}\label{s9-R34}
    |\twb{R}_2^{(m)}|
    \leq &C|\twb{\Phi}|_2|(\twb{\Phi}_{\sB,(m)},\twb{U}_{\sB,(m)})|_2|(\dive_{\sB_1}\D_{\sB_2}^m U_2,\pa_{\sB_1,i}\D_{\sB_2}^m\Phi_2)|_\infty\\
    \leq& C\|(\Phi,U)\|_{\sB,[1]}^2\|\D_{\sB_2}^{m+1}( U_2, \Phi_2)\|_{\mbs-2}\leq C\|(\Phi,U)\|_{\sB,[1]}^2.
\end{aligned}
\end{equation}
For $\twb{R}_3^{(m)}$, it follows from $|\sB_1-\sB_2|\leq |\sB_1(\D\twb\eta)\sB_2|$, \eqref{theorem-global-i-ce} and H\"older's inequality that
\begin{equation}\label{s9-R56}
\begin{aligned}
|\twb{R}_3^{(m)}|\leq& C|(\twb{\Phi}_{\sB,(m)},\twb{U}_{\sB,(m)})|_2|\Phi_2|_\infty|\sB_1-\sB_2|_2|\D\D_{\sB_2}^m( U_2,\Phi_2)|_\infty\\
\leq & C|(\twb{\Phi}_{\sB,(m)},\twb{U}_{\sB,(m)})|_2|\D\twb\eta|_2\|\D_{\sB_2}^{m+1}( U_2, \Phi_2)\|_{\mbs-2}\leq C(\|(\Phi,U)\|_{\sB,[1]}^2\!+\!\|\twb{\eta}\|_1^2).
\end{aligned}
\end{equation}
Since $\twb{R}_4^{(0)}=0$, we only consider $\twb{R}_4^{(1)}$. By \eqref{theorem-global-i-ce} and H\"older's inequality, one gets
\begin{equation}
\begin{aligned}\label{s9-R78}
    |\twb{R}_4^{(1)}|
    \leq& C|\twb{\Phi}_{\sB,(m)}|_2(|\twb{\Phi}_{\sB,(1)}|_2|\dive_{\sB_1} U_1|_\infty+|\D_{\sB_2}\Phi_2|_\infty|\twb{U}_{\sB,(1)}|_2)\\
    &+ C|\twb{U}_{\sB,(m)}|_2|\twb{\Phi}_{\sB,(1)}|_2(|\D_{\sB_1} \Phi_1|_\infty+|\D_{\sB_2}\Phi_2|_\infty)\leq C\|(\Phi,U)\|_{\sB,[1]}^2.
\end{aligned}
\end{equation}
Collecting estimates \eqref{s9-R12}--\eqref{s9-R78} and substituting them into \eqref{s9-error-start}, one has
\begin{equation}\label{s9-error-result1}
\frac{1}{2}\frac{\rmd}{\rmd t}|\sJ_1^{\frac{1}{2}}(\twb{\Phi}_{\sB,(m)},\twb{U}_{\sB,(m)})|_2^2\leq C\|(\Phi,U)\|_{\sB,[1]}^2+C\|\twb{\eta}\|_1^2.
\end{equation}

Next, applying $\D^m\eta$ to both sides of the error equation of \eqref{s9-error-start}$_3$, namely $\pt\D^m\twb{\eta}=\D^m\twb{U}$, and integrating the resulting equations over $\BB_1$, by using \eqref{theorem-global-i-ce}$_1$ and H\"older's inequality, one has 
\begin{equation}\label{s9-error-result2}
\begin{aligned}
\frac{1}{2}\frac{\rmd}{\rmd t}|\D^m\twb{\eta}|_2^2\leq C|\D^m\twb{\eta}|_2|\D^m\twb{U}|_2
\leq&C\delta_{m}^1|\D\twb{\eta}|_2(|\D\twb{\eta}|_2|\D_{\sB_1}{U}|_2+|\D\eta_2|_\infty|\twb{U}_{\sB,(1)}|_2\\
&+C(1-\delta_m^1)|\twb{\eta}|_2|\twb{U}|_2^2)\leq  C\|\twb{\eta}\|_1^2+C\|U\|_{\sB,[1]}^2.
\end{aligned}
\end{equation}

Collecting \eqref{s9-error-result1}--\eqref{s9-error-result2}, and adding the resulting estimates for $m=0,1$, one obtains that
\[
\frac{1}{2}\frac{\rmd}{\rmd t}(\|(\Phi,U)\|_{\sB,[1]}^2+|\D^m\twb{\eta}|_2^2)\leq C(\|(\Phi,U)\|_{\sB,[1]}^2+|\D^m\twb{\eta}|_2^2),
\]
which, along with Gr\"onwall's inequality, implies  that $(\twb{\Phi},\twb{U},\twb{\eta})=(0,0,0)$. Hence the uniqueness is proved.

\underline{\textbf{Step 3: Time continuity.}} The time-continuity can be obtained via the same arguments as those in Majda \cite{Majda1984} for hyperbolic conservation laws. We omit its details for brevity.

The proof of Theorem \ref{theorem-global-ce} is completed. \hfill $\square$

\section{Non-existence of global solutions with \texorpdfstring{$L^\infty$}{}-decay on the velocity}\label{section9}

This section will be devoted to providing   the  proof for   Theorem \ref{theorem-non-existence}.  Let $T>0$ and $(\varrho,U,\eta)(t,x)$ be the global classical solution obtained in Theorem \ref{theorem-global-1} and $(\sJ,\sB)$ be naturally defined as in \eqref{not-1}. We  introduce some physical quantities that will be used in the  proof:
\begin{alignat*}{2}
\cM(t)&=\int \sJ(t,x)\varrho(t,x)\,\dx \ \ &&\textrm{(total mass)},\\ 
\cP(t)&=\int \sJ(t,x)\varrho(t,x) U(t,x)\,\dx\ \ &&\textrm{(momentum)},
\end{alignat*}
and we let $\cP(t)=(\cP^1(t),\cP^2(t),\cP^3(t))^\top$.

First, we show that $ (\varrho,U,\eta)$ satisfies  the conservation of total mass and total momentum.
\begin{Lemma}\label{conservation}
\label{lemmak} For any $T>0$, it holds that for all $0\leq t\leq T$, 
$$\cM(t)=\cM(0),\quad   \cP(t)=\cP(0).$$
\end{Lemma}
\begin{proof}
First, multiplying $\eqref{dacoro}_2$ by $\sJ$ and integrating the resulting equality over $\BB_1$, then by \eqref{ptptpt}, $\eqref{dacoro}_1$, \eqref{LL-SS}, Lemma \ref{green-formula}, and the fact that $\varrho(t,\cdot)|_{\partial\BB_1}=0$ and $\varrho U(t,\cdot)\in W^{1,1}$ for each $0\leq t\leq T$, one gets that 
\begin{equation*}
\begin{aligned} 
\frac{\mathrm{d}}{\dt}\cP^i(t)&=\int\Big((\sJ\varrho)_t U^i - \sJ\partial_{\sB,i}(\varrho^\gamma) + \nu \sJ \varrho^\delta \partial_{\sB,\ell}\SS_{\sB}(U)^i_\ell + \nu \sJ\partial_{\sB,\ell}(\varrho^\delta) \SS_{\sB}(U)^i_\ell\Big) \,\dx\\
&=\int (\sJ\varrho)_t U^i\,\dx=\int (\sJ\dive_\sB U+\varrho_t) U^i\,\dx=0,
\end{aligned}
\end{equation*}
for $i=1,2,3$. Integrating above over $[0,t]$, one gets $\cP(t)=\cP(0)$ for all $0\leq t\leq T$. The conservation of the total mass can be obtained via the similar argument. 

The proof of Lemma \ref{conservation} is completed.
\end{proof}

Now, we come to prove Theorem \ref{theorem-non-existence}. It  follows from Lemma \ref{lemmak}  that
\begin{align*}
|\cP(0)|=|\cP(t)|\leq& \int \sJ(t,x)\varrho(t,x) |U(t,x)|\,\dx
\leq  \cM(t)|U(t)|_\infty=\cM(0)|U(t)|_\infty,
\end{align*}
which, along with $\cM(0)>0$ (since $\sJ_0\varrho_0>0$ in $\BB_1$) and $\cP(0)>0$, implies 
\begin{equation*}
|U(t)|_\infty\geq \frac{|\cP(0)|}{\cM(0)}>0   \ \ \text{for all}  \ \ 0\leq t\leq T.   
\end{equation*} 

The proof of Theorem \ref{theorem-non-existence} is completed.

\appendix
\section{Basic lemmas}\label{appendix A}

For convenience, we  list some basic facts which have been  used frequently in this paper.  The first lemma is the classical  Sobolev embedding theorem.
\begin{Lemma}\label{sobolev-embedding}\textrm{\cite{adams}}
For all $F\in C^\infty(\bar \BB_1)$, it holds that
\begin{equation*}
\begin{gathered}
\abs{F}_{q} \leq C(q)\norm{F}_{1}  \ \ \text{for }1<q\leq 6,\\
\abs{F}_\infty \leq C(p)\normf{F}_{1,p} \ \ \text{for }3<p\leq \infty,\quad \absf{F}_\infty\leq C\norm{F}_{2}.
\end{gathered}
\end{equation*}
In particular, $H^1\into L^q$ and  $W^{1,p},H^2\into C(\bar \BB_1)$ continuously. 
\end{Lemma}

Next, we extend the above Sobolev embedding theorem to the Eulerian derivatives case.
\begin{Lemma}\label{sobolev-euler}
Let $M\in \mathrm{GL}^+(3,\RR)$, $J_M=\det M$. Then for all $F\in C^\infty(\bar\BB_1)$, it holds that
\begin{equation}\label{sobolev-ineq-sB}
\begin{aligned}
\absb{J_M^\frac{1}{p} F}_p&\leq C(p,M)\big(\absb{J_M^\frac{1}{2}F}_2+\absb{J_M^\frac{1}{2}\nabla_{M}F}_2\big)  \ \ \text{for }2\leq p\leq 6,\\
\absb{J_M^\frac{1}{2}F}_\infty&\leq C(p,M) \big(\absb{J_M^\frac{1}{p}F}_p+\absb{J_M^\frac{1}{p}\nabla_{M}F}_p\big) \ \ \text{for }3<p\leq \infty,\\
\absf{F}_\infty&\leq C(M) \big(\absb{J_M^\frac{1}{2}F}_2+\absb{J_M^\frac{1}{2}\nabla_{M}F}_2+\absb{J_M^\frac{1}{2}\nabla_{M}^2 F}_2\big).
\end{aligned}
\end{equation}
\end{Lemma}
\begin{proof}
We only give the proof for $\eqref{sobolev-ineq-sB}_3$, and the others can be proved similarly. It follows from the formula 
\begin{equation}\label{gongshi+1}
\nabla F= M^{-\top}\!\!\cdot \nabla_{M} F
\end{equation}
and  Lemma \ref{sobolev-embedding} that 
\begin{equation*} 
\begin{aligned}
\absf{F}_\infty&\leq C(\absf{F}_6+\absf{\nabla F}_6)\leq C(M)(\absf{F}_6+\absf{\nabla_{M} F}_6)\\
&\leq C(M)(\absf{F}_2+\absf{\nabla F}_2+\absf{\nabla_{M} F}_2+\absf{\nabla(\nabla_{M} F)}_2)\\
&\leq C(M)(\absf{F}_2+\absf{\nabla_{M} F}_2+\absf{\nabla_{M}^2 F}_2),
\end{aligned}
\end{equation*}
which, along with the fact that $J_M>0$, yields $\eqref{sobolev-ineq-sB}_3$.
\end{proof}

Besides, the following lemma indicates the relations between $\nabla$ and $\nabla_M$.
\begin{Lemma}\label{equivalence-euler-lagrange}
Let $M\in C^\infty(\BB_1;\mathrm{GL}^+(3,\RR))$ and $F\in C^\infty(\BB_1)$. Then
\begin{equation}
\begin{gathered}
\absf{\nabla_{M}^k F}\leq C(|M|_\infty)\sum_{j=0}^{k-1}\Big(\sum_{\varsigma(j)}\prod_{\ell=0}^j \absf{\nabla^\ell M}^{\varsigma_\ell}\Big)\absf{\nabla^{k-j} F},\\
\absf{\nabla^k F}\leq C(|M^{-1}|_\infty)\sum_{j=0}^{k-1}\Big(\sum_{\varsigma(j)}\prod_{\ell=0}^j \absf{\nabla^\ell M}^{\varsigma_\ell}\Big)\absf{\nabla_M^{k-j} F},
\end{gathered}
\end{equation}
where 
\begin{equation*}
\sum_{\varsigma(j)}: \ \text{sum over }\varsigma=(\varsigma_0=0,\varsigma_1,\cdots,\varsigma_j)\text{ such that }\sum_{\ell=1}^j \ell\varsigma_\ell=j.
\end{equation*}

\end{Lemma}
\begin{proof}
The proof is based on the chain rule, \eqref{gongshi+1} and the following 
\begin{equation}
\partial_\ell (M^{-1})^i_j=(M^{-1})^i_k M^k_{m,\ell} (M^{-1})^m_j.
\end{equation}
We leave the detailed proof to readers.
\end{proof}

We define  that two operators $P_1$ and $P_2$ are commutative if $[P_1,P_2]=0$. 
\begin{Lemma}\label{commutative-derivatives}
Let $M(x)=[M^i_j(x)]\in C^1(\BB_1;\mathrm{GL}^+(3;\RR))$. Then $\partial_{M^{-1},i}$ and $\partial_{M^{-1},j}$ with $i,j=1,2,3$, are commutative if and only if
\begin{equation}\label{M}
M^i_{j,k}=M^i_{k,j} \ \ \text{for }i,j,k=1,2,3.    
\end{equation}
In particular, if $M^i_j(x)=g^i_{,j}(x)$ with a vector function $g=(g^1,g^2,g^3)$ defined on $\BB_1$, then $\partial_{M^{-1},i}$ and $\partial_{M^{-1},j}$ with $i,j=1,2,3$, are commutative.
\end{Lemma}
\begin{proof}
According to the identity
\begin{equation}
\partial_\ell(M^{-1})^k_{j}=(M^{-1})^k_{p} M^p_{q,\ell} (M^{-1})^q_{j},
\end{equation}
for any $f\in C^1$, one has
\begin{align*}
\partial_{M^{-1},i}\partial_{M^{-1},j}f&=(M^{-1})_i^\ell((M^{-1})_j^k f_{,k})_{,\ell}\\
&=(M^{-1})_i^\ell(M^{-1})_j^k f_{,k\ell}+(M^{-1})_i^\ell\partial_\ell(M^{-1})_{j}^k f_{,k}\\
&=(M^{-1})_j^k((M^{-1})_i^\ell f_{,\ell})_{,k}+(M^{-1})_i^\ell\partial_\ell(M^{-1})_{j}^k f_{,k} -(M^{-1})_{j}^k \partial_k(M^{-1})_{i}^\ell f_{,\ell}\\
&=\partial_{M^{-1},j}\partial_{M^{-1},i}f+\big((M^{-1})_i^\ell\partial_\ell(M^{-1})_{j}^k-(M^{-1})_{j}^\ell \partial_\ell(M^{-1})_{i}^k\big) f_{,k}.
\end{align*}
Hence, it follows from \eqref{M} that
\begin{align*}
[\partial_{M^{-1},i},\partial_{M^{-1},j}]f&=  \big((M^{-1})_i^\ell\partial_\ell(M^{-1})_{j}^k-(M^{-1})_{j}^\ell \partial_\ell(M^{-1})_{i}^k\big) f_{,k}\\
&=(M^{-1})_i^\ell(M^{-1})^q_{j}(M^{-1})^k_{p}(M^p_{q,\ell}-M^p_{\ell,q}) f_{,k}=0,
\end{align*}
which completes the proof.
\end{proof}

Next, the following Green's formula holds.
\begin{Lemma}\label{green-formula}
Suppose that $M$ is defined as in Lemma \ref{commutative-derivatives} taking the form $M^i_j(x)=g^i_{,j}(x)$, so that $(\partial_{M^{-1},i},\partial_{M^{-1},j})$ are commutative. Denote by $J_M=\det M$ and $\mathbf{n}=(\mathbf{n}^1,\mathbf{n}^2,\mathbf{n}^3)$ the outward unit  normal vector of $\partial\BB_1$. Then for any $f,h\in C^1(\bar\BB_1)$, it holds that for $i=1,2,3$,
\begin{equation*}
\int (\partial_{M^{-1},i}f) h J_M\,\dx= \int_{\partial\BB_1} \textbf{n}^k(M^{-1})_i^kf h J_M\,\mathrm{d}S-\int f(\partial_{M^{-1},i} h) J_M\rmdx.
\end{equation*}
\end{Lemma}
\begin{proof}
Denote by $\mathfrak{m}=J_M M^{-1}$ the cofactor matrix of $M$. Since $M^i_j=g^i_{,j}$, one can obtain from the Piola formula, {\it i.e.}, $\mathfrak{m}^k_{i,k}=0$ for $i=1,2,3$, that
\begin{equation*}
\begin{aligned}
\int (\partial_{M^{-1},i}f) h J_M\,\dx&= \int \mathfrak{m}^k_{i} f_{,k} h \,\dx= \int (\mathfrak{m}_i^k f)_{,k}h\,\dx
=\int_{\partial\BB_1} \textbf{n}^k\mathfrak{m}_i^k f h\,\mathrm{d}S-\int  f \mathfrak{m}_i^kh_{,k}\,\dx\\
&=\int_{\partial\BB_1} \textbf{n}^k(M^{-1})_i^k f h J_M\,\mathrm{d}S-\int f(\partial_{M^{-1},i}h) J_M\,\dx,
\end{aligned}
\end{equation*}
which completes the proof.
\end{proof}

The next lemma is a special form of the Faà di Bruno formula.
\begin{Lemma}\cite{chemin}\label{chain rule}
Let $m\in \NN^*$, $\varsigma=(\varsigma_1,\varsigma_2,\cdots,\varsigma_m)\in \NN^m$ and $\kappa \in \NN^*$ or $\kappa>m$. Then for any function $f\in C^m(\BB_1)$,
\begin{equation}
\absf{\nabla^m(f^\kappa)}\leq C(m)\sum_{\varsigma}\bigg(\Big|\frac{\mathrm{d}^{|\varsigma|}(f^\kappa)}{\mathrm{d}f^{|\varsigma|}}\Big|\cdot\prod_{\ell=1}^m\absf{\nabla^\ell f}^{\varsigma_\ell}\bigg), 
\end{equation} 
where the sum is taken over the $\varsigma$ such that $\sum_{\ell=1}^m \ell\varsigma_\ell=m$. Certainly, the above conclusion also holds for $\nabla_M$ with $M\in \mathrm{GL}^+(3,\RR)$.
\end{Lemma}

\begin{Lemma}\label{detA-detB}
It holds that for any $A,B\in \MM^3$,
\begin{equation*}
|\det A-\det B|\leq 9\big(|A|^2+|B|^2)|A-B|.
\end{equation*}
\end{Lemma}
\begin{proof}
Noting that, since
\begin{align*}
&\det A- \det B= \det\begin{pmatrix}
A^1_1& A^1_2 & A^1_3\\
A^2_1& A^2_2 & A^2_3\\
A^3_1& A^3_2 & A^3_3
\end{pmatrix}-\det\begin{pmatrix}
B^1_1& B^1_2 & B^1_3\\
B^2_1& B^2_2 & B^2_3\\
B^3_1& B^3_2 & B^3_3
\end{pmatrix}\\
= &\det\begin{pmatrix}
A^1_1-B^1_1& A^1_2 & A^1_3\\
A^2_1-B^2_1& A^2_2 & A^2_3\\
A^3_1-B^3_1& A^3_2 & A^3_3
\end{pmatrix}+\det\begin{pmatrix}
B^1_1& A^1_2- B^1_2& A^1_3\\
B^2_1& A^2_2 -B^2_2& A^2_3\\
B^3_1& A^3_2-B^3_2 & A^3_3
\end{pmatrix}+\det\begin{pmatrix}
B^1_1& B^1_2 & A^1_3-B^1_3\\
B^2_1& B^2_2 & A^2_3-B^2_3\\
B^3_1& B^3_2 & A^3_3-B^3_3
\end{pmatrix},
\end{align*}
one can obtain from Cauchy's inequality that 
\begin{align*}
|\det A- \det B|&\leq |A^2_2A^3_3-A^2_3A^3_2||A^1_1-B^1_1|+|A^1_2A^3_3-A^1_3A^3_2||A^2_1-B^2_1|\\
&\quad +|A^1_2A^2_3-A^1_3A^2_2||A^3_1-B^3_1|+|A^3_3B^2_1-A^2_3B^3_1||A^1_2-B^1_2|\\
&\quad +|A^3_3B^1_1-A^1_3B^3_1||A^2_2-B^2_2|+|A^2_3B^1_1-A^1_3B^2_1||A^3_2-B^3_2|\\
&\quad +|B^2_1B^3_2-B^2_2B^3_1||A^1_3-B^1_3|+|B^1_1 B^3_2-B^3_1 B^1_2||A^2_3-B^2_3|\\
&\quad +|B^1_1B^2_2-B^1_2B^2_1||A^3_3-B^3_3|\\
&\leq 6|A|^2|A-B|+3(|A|^2+|B|^2)|A-B|+6|B|^2|A-B|\\
&\leq 9(|A|^2+|B|^2)|A-B|,
\end{align*}
which concludes the proof.
\end{proof}

Besides, one needs the following evolution triple embedding Lemma and the Aubin-Lions Lemma.
\begin{Lemma}\cite{evans}\label{Aubin}
Suppose that $\cH$ is a Hilbert space satisfying $\cH\subset L^2\subset \cH^*$. Let $T>0$, $F\in L^2([0,T];\cH)$ and  $F_t\in L^2([0,T];\cH^*)$. Then, $F\in C([0,T];L^2)$, and the mapping $t\mapsto \absf{F(t)}_2^2$ is absolutely continuous, with 
\begin{equation*}
\frac{\mathrm{d}}{\dt} \absb{F(t)}_2^2=2\left<F_t, F\right>_{\cH^*\times \cH}.
\end{equation*}
Furthermore, it holds that
\begin{equation*}
\|F\|_{C_t(L^2)}\leq \norm{F}_{L^2_t(\cH)}+(1+T^{-1})\norm{F_t}_{L^2_t(\cH^*)}.
\end{equation*}
\end{Lemma}

\begin{Lemma}\label{Ablemma}\cite{jm}
Let $\cB_0 \subset \cB \subset \cB_1$ be three Banach spaces. Suppose that $\cB_0$ is compactly embedded in $\cB$, and $\cB$ is continuously embedded in $\cB_1$. Then the following statements hold:
\begin{enumerate}
\item[$\mathrm{i)}$] if $F$ is bounded in $L^p([0,T];\cB_0)$ for $1\leq p<\infty$, and $F_t$ is bounded in $L^1([0,T];\cB_1)$, then $F$ is relatively compact in $L^p([0,T];\cB)$;
\item[$\mathrm{ii)}$] if $F$ is bounded in $L^\infty([0,T];\cB_0)$, and $F_t$ is bounded in $L^p([0,T];\cB_1)$ for $p>1$, then $F$ is relatively compact in $C([0,T];\cB)$.
\end{enumerate}
\end{Lemma}

In \S\ref{section3}, one needs  some basic  properties of  the Hilbert basis $\{l_j\}_{j=1}^\infty$ of $H^1$,  and the corresponding proof can be found in Chapter 9 of \cite{Sayas}.

\begin{Lemma}\cite{Sayas}\label{hilbert}
Let   $\{l_j\}_{j=1}^\infty$ be  the Hilbert basis of $H^1$, which is constructed by solving the eigenvalue problem $-\Delta l +l =\lambda l$ with Neumann boundary condition $n\cdot\nabla l|_{x\in \partial\BB_1}=0$. Then $\{l_j\}_{j=1}^\infty$ is orthonormal in $L^2$ and orthogonal in $H^1$,  $l_j\in C^\infty(\bar \BB_1)$ for $j\in \NN^*$, and 
\begin{enumerate}
\item[$\mathrm{i)}$]  for all $f\in L^2$, one has
\begin{equation*}
\sum_{j=1}^n (f,l_j)l_j \to f \ \ \text{in }L^2;
\end{equation*}
\item[$\mathrm{ii)}$]  for all $f\in H^1$, one has
\begin{equation*}
\sum_{j=1}^n (f,l_j)l_j \to f \ \ \text{in }H^1.
\end{equation*}
\end{enumerate}
Here, $(f,g)$ stands for the $L^2$-inner product of functions $f$ and $g$, {\it i.e.}, \[(f,g):=\int fg \,\dx.\]
\end{Lemma}

The properties of the commutators are useful in obtaining the global-in-time existence and vanishing viscosity limit of solutions. The next lemma is the famous Moser-type calculus inequality concerning the product estimate.
\begin{Lemma} \cite{Majda1984} \label{comm1}Let $\beta$ be a multi-index and $r>1$. If $f,g\in L^\infty\cap W^{|\beta|,r}$, then there exists a constant $C_\beta$ depending only on $\beta$, such that
	\begin{align}
	|\nabla^\beta(fg)|_r\leq & C_\beta(|f|_\infty|\D^{|\beta|} g|_r+ |g|_\infty|\D^{|\beta|} f|_r),\\
 |[\D^\beta,f]g|_r\leq& C_\beta(|\D f|_\infty|\D^{|\beta|-1} g|_r+ |g|_\infty|\D^{|\beta|} f|_r).
	\end{align}
	
\end{Lemma}
In the rest of this section, $\sA$, $\xi$ and $\tau$ are of the same meaning as those in \S \ref{section-global-uniform}--\S\ref{section9-old}. 
Then one has the following Lemmas.
\begin{Lemma}\label{lemma-com}
Let $\mbs$ and $m$ be integers such that $\mbs\geq 3$ and $m\in[1,\mbs]$. Then
\begin{align}\label{com1}
          |[\D_\sA^m, \pa_\tau] f|_2\leq & C\|W\|_{\sA,(\mbs)}\|f\|_{\sA,(m)},\\
       \label{com2}|[\D_\sA^m, f]g|_2\leq & C\|\D_\sA f\|_{\sA,(\beta^m-1)}\|g\|_{\sA,(m-1)},\\
       \label{com3}|\D_\sA^m(fg)|_2\leq &C\|f\|_{\sA,(\beta^m)}\|g\|_{\sA,(m)},
\end{align}
where \[
\beta^m=\begin{cases}
    2&m\leq2,\\
    m&m\geq 3.
\end{cases}
\]
\end{Lemma}

\begin{proof} Without loss of generality, we assume $f$ is a  scalar function. Notice
\begin{equation}
\begin{aligned}\label{patau}
\pa_{\sA,j} f_\tau=\sA_j^k \pa_\tau f_{,k}=&\pa_\tau(\pa_{\sA,j} f)-\pa_\tau \sA_j^k f_{,k}
=\pa_\tau(\pa_{\sA,j} f)+\pa_{\sA,j} W^\ell \pa_{\sA,\ell }f.
\end{aligned}
\end{equation}
Inductively, one obtains that $[\D_\sA^m,\pa_\tau]f$ is composed of terms of the type
\begin{equation}\label{pt-commu-eplct-fml}
\D_\sA^j W\D_\sA^{m-j+1}f,\quad 1\leq j\leq m.
\end{equation}
By using  Lemmas \ref{sobolev-euler} and \ref{equivalence-euler-lagrange}, and H\"older's inequality, one obtains
\begin{align*}
    |[\D_\sA, \pa_\tau] f|_2\leq & C|\D_\sA W|_\infty|\D_\sA f|_2\leq C\|W\|_{\sA,(\mbs)}\|f\|_{\sA,(1)},\\
    |[\D_\sA^2, \pa_\tau] f|_2\leq & C|\D_\sA W|_\infty|\D_\sA^2 f|_2+C|\D_\sA^2 W|_3|\D_\sA f|_6\leq C\|W\|_{\sA,(\mbs)}\|f\|_{\sA,(2)},\\
    |[\D_\sA^m,\pa_\tau]f|_2\leq& C|\D_\sA W|_\infty|\D_\sA^{m-j+1}f|_2+C\sum_{j=2}^{m-1}|\D_\sA^j W|_3|\D_\sA^{m-j+1} f|_6\\
    &+C|\D_\sA^m W|_2|\D_\sA f|_\infty\leq  C\|W\|_{\sA,(\mbs)}\|f\|_{\sA,(m)},
\end{align*}
which yields \eqref{com1}. To prove \eqref{com2}, by using Lemmas \ref{sobolev-euler} and \ref{equivalence-euler-lagrange}, and H\"older's inequality, one gets
\begin{equation*}
    \begin{aligned}
        |[\D_\sA, f]g|_2\leq & C|\D_\sA f|_\infty|g|_2\leq C\|\D_\sA f\|_{\sA,(2)}\|g\|_{\sA,(0)},\\
        |[\D_\sA^2, f]g|_2\leq & C|\D_\sA f|_\infty|\D_\sA g|_2+C|\D_\sA^2 f|_3|g|_6\leq C\|\D_\sA f\|_{\sA,(2)}\|g\|_{\sA,(1)},\\
|[\D_\sA^m,f]g|_2\leq& C|\D_\sA f|_\infty|\D_\sA^{m-1}g|_2+C\sum_{j=2}^{m-1}|\D_\sA^j f|_3|\D_\sA^{m-j} g|_6+C|\D_\sA^m f|_2|g|_\infty\\
    \leq& C\|\D f\|_{\sA,(m-1)}\|g\|_{\sA,(m-1)},
    \end{aligned}
\end{equation*}
which implies \eqref{com2}. The estimate \eqref{com3} follows from \eqref{com2} and 
\[
\D_\sA^m(fg)=f\D_\sA^mg+[\D_\sA^m,f]g.
\]
Hence the proof is completed.
\end{proof}
The last lemma concerns estimates for power functions.

\begin{Lemma}\label{fklem} Let $\kappa\in\{1,2,\cdots,\mbs-1\}\cup[\mbs,\infty)$. It holds that
\begin{align}
    \label{fk-1}\|f^\kappa\|_{\sA,(m)}\leq  \begin{cases}
        C\|f\|_{\sA,(m)}^\kappa, &m\leq \mbs-1,\\
         C\|f\|_{\sA,(\mbs-1)}^\kappa+C\|f\|_{\sA,(\mbs-1)}^{\kappa-1}|\D_\sA^\mbs f|_2, &m=\mbs.\\
    \end{cases}
\end{align}
Furthermore, when $m\leq \mbs$, it holds that
\begin{equation}\label{fk-2}
     |[\D_\sA^m,f^\kappa]\D_\sA f|_2\leq C\|f\|_{\sA,(\mbs)}^{\kappa+1}.
\end{equation}
In particular, when $m=\mbs$, it holds that
\begin{equation}\label{fk-3}
    \begin{aligned}
    |[\D_\sA^\mbs,f^{\kappa}]\D_\sA f|_2\leq& C\|f^\kappa\|_{\sA,(\mbs)}\|\D_\sA f\|_{\sA,(\mbs-1)}
    \leq C(\|f\|_{\sA,(\mbs-1)}^{\kappa+1}+\|f\|_{\sA,(\mbs-1)}^{\kappa-1}|\D_\sA^\mbs f|_2^2).
\end{aligned}
\end{equation}

\end{Lemma}
\begin{proof} We first prove \eqref{fk-1}. The case $\kappa=1$ is trivial. If $\kappa$ is a positive integer, it is sufficient to apply \eqref{com3} several times to get the desired result. For $\kappa\geq \mbs $, it follows from Lemmas \ref{sobolev-euler}, \ref{equivalence-euler-lagrange}, and H\"older's inequality that
\begin{align*}
|f^\kappa|_2\leq & C|f|_\infty^{\kappa-1}|f|_2,\quad |\D_\sA f^\kappa|_2\leq  C|f|_\infty^{\kappa-1}|\D_\sA f|_2\leq C\|f\|_{\sA,(1)}^{\kappa},\notag\\
|\D_\sA^2 f^\kappa|_2\leq & C|f|_\infty^{\kappa-2}|\D_\sA f|_3|\D_\sA f|_6+C|f|_\infty^{\kappa-1}|\D_\sA^2 f|_2\leq C\|f\|_{\sA,(2)}^{\kappa},\notag\\
|\D_\sA^3 f^\kappa|_2\leq & C|f|_\infty^{\kappa-3}|\D_\sA f|_6^3+C|f|_\infty^{\kappa-2}|\D_\sA^2 f|_3|\D_\sA f|_6+C|f|_\infty^{\kappa-1}|\D_\sA^3 f|_2\leq C\|f\|_{\sA,(3)}^\kappa,\notag\\
|\D_\sA^4 f^\kappa|_2\leq & C|f|_\infty^{\kappa-4}|\D_\sA f|_\infty^3|\D_\sA f|_2+C|f|_\infty^{\kappa-3}|\D_\sA f|_\infty^2|\D_\sA^2 f|_3|\D_\sA f|_6\\
&+C|f|_\infty^{\kappa-2}|\D_\sA f|_\infty|\D_\sA^3 f|_2+C|f|_\infty^{\kappa-2}|\D_\sA^2 f|_3|\D_\sA^2 f|_6\\
&+C|f|_\infty^{\kappa-1}|\D_\sA^4 f|_2\leq  C\|f\|_{\sA,(3)}^\kappa+C\|f\|_{\sA,(3)}^{\kappa-1}|\D_\sA^4f|_2.
\end{align*}
For $5\leq m\leq \mbs$, one first notices that
\begin{equation}\label{mid-a1}
    |\D_\sA^{\mbs-2}f|_\infty\leq C\|f\|_{\sA,(\mbs)}.
\end{equation}
Hence, by the Faà di Bruno formula in Lemma \ref{chain rule}, one only needs to focus on the terms that contain $\D_\sA^{\mbs}f$, $\D_\sA^{\mbs-1} f$ or $\D_\sA^{\mbs-2}f$, {\it i.e.},
\[
f^{\kappa-1}\D_\sA^{\mbs} f, \,\, f^{\kappa-2}\D_\sA f\D_\sA^{\mbs-1}f,\,\, f^{\kappa-3}\D_\sA^{\mbs-2}f\D_\sA^2f \,\,\text{and} \,\, f^{\kappa-3}(\D_\sA f)^2\D_\sA^{\mbs-2}f,
\]
of which their $L^2$-norms are estimated as
\begin{equation}
\begin{aligned}
    &|f^{\kappa-1}\D_\sA^{\mbs} f|\leq C|f|_\infty^{\kappa-1}|\D_\sA^\mbs f|_2\leq  \!C\|f\|_{\sA,(\mbs-1)}^{\kappa-1}|\D_\sA^\mbs f|_2,\\
    &|f^{\kappa-2}\D_\sA f\D_\sA^{\mbs-1}f|_2\leq C|f|_\infty^{\kappa-2}|\D_\sA f|_\infty|\D_\sA^{\mbs-1} f|_2\leq C\|f\|_{\sA,(\mbs-1)}^\kappa,\label{mid-a2}\\
    &|f^{\kappa-3}\D_\sA^{\mbs-2}f\D_\sA^2f|_2\leq  C|f|_\infty^{\kappa-3}|\D_\sA^2 f|_\infty|\D_\sA^{\mbs-2} f|_2\leq C\|f\|_{\sA,(\mbs-1)}^\kappa,\\
    &|f^{\kappa-3}(\D_\sA f)^2\D_\sA^{\mbs-2}f|_2\leq C|f|_\infty^{\kappa-3}|\D_\sA f|_\infty^2|\D_\sA^{\mbs-2} f|_2\leq C\|f\|_{\sA,(\mbs-1)}^\kappa.
\end{aligned}
\end{equation}
For the rest of the terms that do not contain the higher than $\mbs-2$ order derivatives of $f$, according to the Fa\`a di Bruno formula, they are of the forms
\[
\mathbb{Q}_{q_1,q_2,\cdots,q_{\mbs-3}}:=f^{\kappa-i}(\D_\sA f)^{q_1}(\D_\sA^2 f)^{q_2}\cdots(\D_\sA^{\mbs-3} f)^{q_{\mbs-3}},
\]
where $i$ and $\{q_j\}_{j=1}^{\mbs-3}$ are all positive integers such that $i=\sum_{j=1}^{\mbs-3}q_j.$ Without loss of generality, one may assume that $q_{j_0}\neq 0$ for some positive integer $1\leq j_0\leq \mbs-3$. By the embedding \eqref{mid-a1}, one immediately has
\begin{align*}
|\mathbb{Q}_{q_1,q_2,\cdots,q_{\mbs-3}}|_2&\leq  C|f|_\infty^{\kappa-i}|\D_\sA f|_\infty^{q_1} \cdots|\D_\sA^{j_0} f|_\infty^{q_{j_0}-1}\cdots|\D_\sA^{\mbs-3} f|_\infty^{q_{\mbs-3}}|\D_\sA^{j_0} f|_2
\leq  C\|f\|_{\sA,(\mbs-1)}^\kappa,
\end{align*}
which, along with \eqref{mid-a2}, implies \eqref{fk-1}.  

Finally, \eqref{fk-2} and \eqref{fk-3} follow from \eqref{com2} and  \eqref{fk-1}.
\end{proof}

\section{Affine motions to the \textbf{VFBP} of the Euler equations}\label{appendix-affine solutions}
This appendix is devoted to showing some properties of the affine solutions of the inviscid flows. Consider affine motions with the parameter $\varepsilon\in (0,1)$,
\begin{equation}\label{B.1}
y_{(\varepsilon)}=\hat\eta_{(\varepsilon)}(t,x)=\hat A_{(\varepsilon)}(t)x \ \ \text{for }x\in \BB_1,
\end{equation}
with $\hat A_{(\varepsilon)}(t)\in \mathrm{GL}^+(3,\RR)$ for $t\geq 0$ and $\varepsilon\in (0,1)$. Set $\hat A_{(\varepsilon)}(0)=\hat A_0\in \mathrm{GL}^+(3,\RR)$ independent of $\varepsilon$. The image of the reference domain $\BB_1$ under the affine motion $\hat\eta_{(\varepsilon)}(t,\cdot)$ is denoted by $\hat\Omega_{(\varepsilon)}(t)=\{\hat\eta_{(\varepsilon)}(t,x)=\hat A_{(\varepsilon)}(t) x\in \RR^3:x\in \BB_1\}$, and $\hat\Omega_0:=\hat \Omega_{(\varepsilon)}(0)=\hat A_0\BB_1$ denotes the initial domain.

Let $\partial_t\hat\eta_{(\varepsilon)}(t,x)=\hat u_{(\varepsilon)}(t,\hat\eta_{(\varepsilon)}(t,x))$. Substituting \eqref{B.1} into the affine motion \eqref{inviscid} to derive the solution $(\hat\rho_{(\varepsilon)},\hat u_{(\varepsilon)})(t,y_{(\varepsilon)})$ with $(\hat\rho_{(\varepsilon)},\hat u_{(\varepsilon)})|_{t=0}=(\hat\rho_0,\hat u_0)$, and setting 
\begin{equation}\label{B.3}
\begin{aligned}
\hat\varrho_{(\varepsilon)}(t,x)&=\hat \rho_{(\varepsilon)}(t,\hat\eta_{(\varepsilon)}(t,x)),\quad 
\hat U_{(\varepsilon)}(t,x)&=\hat u_{(\varepsilon)}(t,\hat\eta_{(\varepsilon)}(t,x))=\hat A'_{(\varepsilon)}(t)x,
\end{aligned}
\end{equation}
then one can get from \eqref{B.1}--\eqref{B.3} that
\begin{equation}\label{density-pr}
\hat\varrho_{(\varepsilon)}(t,x)=\frac{\hat\rho_0(\hat A_0x)\det \hat A_0}{\det \hat A_{(\varepsilon)}(t)},
\end{equation}
and
\begin{equation}\label{B.5}
\hat A_{(\varepsilon)}''(t)x+ \frac{\gamma}{\gamma-1}\frac{(\det \hat A_0)^{\gamma-1}}{(\det \hat A_{(\varepsilon)}(t))^{\gamma-1}}\hat A_{(\varepsilon)}(t)^{-\top}\cdot \nabla (\hat\rho_0(\hat A_0x))^{\gamma-1}=0.
\end{equation}

Next, based on the separation of variables, \eqref{B.5} can be split into the following two equations with respect of the parameter $\varepsilon$:
\begin{equation}\label{eq:A(t)}
\begin{cases}
\hat A_{(\varepsilon)}''(t) =\varepsilon(\det\hat A_{(\varepsilon)}(t))^{1-\gamma}\hat A_{(\varepsilon)}(t)^{-\top},\\
(\hat A_{(\varepsilon)}(0),\hat A_{(\varepsilon)}'(0))=(\hat A_0,\hat A_0')\in \mathrm{GL}^+(3,\RR)\times \MM^3,
\end{cases}
\end{equation}
and
\begin{equation}\label{B.7}
\varepsilon x + \frac{\gamma}{\gamma-1}(\det \hat A_0)^{\gamma-1}\nabla (\hat\rho_0(\hat A_0x))^{\gamma-1}=0.
\end{equation}
Of course, one can solve the equation \eqref{B.7} to get
\begin{equation}\label{h_0}
\hat\rho_0(\hat A_0x) = \frac{(\varepsilon h_0(x))^{\frac{1}{\gamma-1}}}{\det \hat A_0},\quad h_0(x):= \frac{\gamma-1}{2\gamma}(1-|x|^2),
\end{equation}
which, along with \eqref{density-pr}, leads to the density profile
\begin{equation}
\hat\varrho_{(\varepsilon)}(t,x)=\frac{(\varepsilon h_0(x))^\frac{1}{\gamma-1}}{\det\hat A_{(\varepsilon)}}.
\end{equation}

\begin{Lemma} \cite{sideris2}\label{well-posed-affine} 
For each $\varepsilon>0$ and $(\hat A_0, \hat A_0')\in \mathrm{GL}^+(3,\RR)\times \MM^3$,  \eqref{eq:A(t)} admits a unique  global solution $\hat A_{(\varepsilon)}(t) \in C(\RR;\mathrm{GL}^+(3,\RR))\cap C^\infty (\RR;\MM^3)$, which is the so-called deformation gradient.
\end{Lemma}

Now, to study the asymptotic behavior of deformation gradient $\hat A_{(\varepsilon)}(t)$, we define a special class of matrices $\cA_\gamma$ for each $\gamma>1$.
\begin{Definition}\label{A-gamma}
We say that $(\hat A_0, \hat A_0')\in \cA_\gamma$, if the following properties hold:
\begin{enumerate}
\item [$\mathrm{i)}$] $(\hat A_0, \hat A_0')\in \mathrm{GL}^+(3,\RR)\times \MM^3$;
\item [$\mathrm{ii)}$] there exists a constant $C>1$ which depends only on $(\hat A_0,\hat A_0',\gamma)$, such that the obtained solution $\hat A_{(\varepsilon)}(t)$ to the problem \eqref{eq:A(t)} satisfies
\begin{equation}\label{B1-2}
C^{-1}(1+t^3)\leq \det \hat A_{(\varepsilon)}(t)\leq C(1+t^3) \ \ \text{for all }t\geq 0\text{ and all }\varepsilon>0.
\end{equation}
\end{enumerate}    
\end{Definition}

Roughly speaking,  $\cA_\gamma$ contains all possible initial values for \eqref{eq:A(t)}, such that $\det\hat A_{(\varepsilon)}(t)^\frac{1}{3}$ increasing linearly as $t\to \infty$, and the growth rate is independent of  $\varepsilon>0$.
The next  lemma tells us that $\cA_\gamma\neq \varnothing$ and studied  the asymptotic behavior of $\hat A_{(\varepsilon)}(t)$ when $1<\gamma\leq \frac{4}{3}$.
\begin{Lemma}\cite{sideris,sideris2}\label{affine}
Let $1<\gamma\leq \frac{4}{3}$, $(\hat A_0,\hat A_0')\in \mathrm{GL}^+(3,\RR)\times \MM^3$ and $\hat A_{(\varepsilon)}(t)$ is the solution to the problem \eqref{eq:A(t)}. Then the following conclusions hold:
\begin{enumerate}
\item [$\mathrm{i)}$] it holds that for all $t\geq 0$,
\begin{equation}\label{B1-1}
C^{-1}(1+ t)\leq |\hat A_{(\varepsilon)} (t)|\leq C(1+ t),
\end{equation}
where $C>1$ is a constant depending only on $(\hat A_0,\hat A_0',\gamma)$;
\item [$\mathrm{ii)}$] $\cA_\gamma\neq \varnothing$;
\item [$\mathrm{iii)}$] if $(\hat A_0,\hat A_0')\in \cA_\gamma$, it holds that for all $t\geq 0$,
\begin{equation}\label{B1-3} 
|\hat A_{(\varepsilon)}''(t)|\leq C\varepsilon(1+t)^{2-3\gamma},
\end{equation}
and there exists a unique positive definite matrix $B_1$ such that for all $t\geq 0$,
\begin{align}
&|\hat A_{(\varepsilon)}'(t)-B_1|\leq C(1+t)^{3-3\gamma},\label{B1-5}\\
&|\hat A_{(\varepsilon)}(t)-B_1t|\leq
\begin{cases}
C(1+t)^{4-3\gamma}  \ \ &\text{for }\gamma\neq \frac{4}{3},\\
C\log(e+t) \ \ &\text{for }\gamma=\frac{4}{3},
\end{cases}\label{B1-6}
\end{align}
and
\begin{equation}\label{B1-4}
\lim_{t\to\infty} \frac{\det\hat A_{(\varepsilon)}(t)}{(\det B_1)t^3}=1,\quad C^{-1} \leq \det B_1\leq C,
\end{equation}
where $C>1$ is a constant depending only on $(\hat A_0,\hat A_0',\gamma)$.
\end{enumerate}
\end{Lemma}
\begin{proof} 
\eqref{B1-1} follows from Theorem 3 in \cite{sideris2}, and \eqref{B1-3} is the direct consequence of \eqref{B1-2}--\eqref{B1-1} and the equation \eqref{eq:A(t)}. \eqref{B1-5}--\eqref{B1-6} follow from Lemma 1 in \cite{sideris}. 

To show that $\cA_\gamma\neq \varnothing$ for $1<\gamma\leq \frac{4}{3}$, set
\begin{equation*}
\hat A_0=\hat a_0\II_3,\quad \hat A_0'=\hat a_1\II_3, \quad \hat a_0,\hat a_1>0.
\end{equation*}
Then one can check that $\hat A_{(\varepsilon)}(t)=\hat a_{(\varepsilon)}(t)\II_3$, where $\hat a_{(\varepsilon)}$ solves
\begin{equation*}
\hat a_{(\varepsilon)}''(t)=\varepsilon \hat a_{(\varepsilon)}(t)^{2-3\gamma} \ \ \text{for }t> 0.  
\end{equation*}
Of course, it follows from \eqref{B1-1} that
\begin{equation*}
C^{-1}(1+ t)\leq  \hat a_{(\varepsilon)} (t) \leq C(1+ t),
\end{equation*}
which gives $C^{-1}(1+ t^3)\leq\det \hat A_{(\varepsilon)}(t)=\hat a_{(\varepsilon)}^3(t)\leq C(1+ t^3)$.

To get \eqref{B1-4}, supposing that the matrix $B_1$ has been found, such that \eqref{B1-5}--\eqref{B1-6} hold, then  we can set $M(t)=\hat A_{(\varepsilon)}(t)-B_1t$, and hence,
\begin{equation}\label{detA,detA_1}
\det \hat A_{(\varepsilon)}(t)=\det(B_1t+M(t))=t^3 \det\Big(B_1+\frac{M(t)}{t}\Big).
\end{equation}
Next, according to \eqref{B1-1}, \eqref{B1-6} and Lemma \ref{detA-detB}, it holds that 
\begin{equation}\label{A0MA_1}
\begin{aligned}
&\lim_{t\to\infty}\absB{\det\Big(B_1+\frac{M(t)}{t}\Big)-\det B_1}
\leq \lim_{t\to\infty}C\Big(\frac{|\hat A_{(\varepsilon)}(t)|^2}{t^2}+|B_1|^2\Big)\frac{|M(t)|}{t}=0,
\end{aligned}
\end{equation}
which, along with \eqref{detA,detA_1}, leads to \eqref{B1-4}.
\end{proof}

Next, following by Lemma 1 in \cite{sideris}, Lemma 6 and Theorems 5-6 in \cite{sideris2}, one can directly obtain the asymptotic behavior of $\hat A_{(\varepsilon)}(t)$ for $\gamma>\frac{4}{3}$.
\begin{Lemma}\cite{sideris,sideris2}\label{affine->5/3}
Let $\gamma>\frac{4}{3}$ and $(B_0, B_1)\in \MM^3\times\mathrm{GL}^+(3,\RR)$ be any given matrices. Then for each $\varepsilon>0$, there exists a unique global solution $\hat A_{(\varepsilon)}(t)$ to \eqref{eq:A(t)}, such that \eqref{B1-1}{\rm--}\eqref{B1-5} hold, and also for all $t\geq 0$, 
\begin{gather*}
C^{-1}(1+ t^3)\leq \det \hat A_{(\varepsilon)} (t) \leq C(1+t^3),\\
|\hat A_{(\varepsilon)}(t)-(B_1t+B_0)|\leq C(1+t)^{4-3\gamma},
\end{gather*}
where $C>1$ is a constant depending only on $(B_0,B_1,\gamma)$. Moreover, in this case, $\hat A_{(\varepsilon)}(t)$ can be uniquely written as
\begin{equation}
\hat A_{(\varepsilon)}(t)=B_1t+B_0+\int_t^\infty\int_s^\infty  \hat A_{(\varepsilon)}''(r)\,\dr\ds,   
\end{equation}
in which,
\begin{equation}
\hat A_0=B_0+\int_0^\infty\int_s^\infty \hat A_{(\varepsilon)}''(r)\,\dr\ds,\quad \hat A_0'=B_1-\int_0^\infty \hat A_{(\varepsilon)}''(r)\,\dr,
\end{equation}
and hence, $(\hat A_0,\hat A_0')\in \cA_\gamma$. In particular, when $\frac{4}{3}<\gamma<2$, the mapping 
$$\mathcal{F}: \mathrm{GL}^+(3,\RR)\times\MM^3 \to \mathrm{GL}^+(3,\RR)\times\MM^3,\quad \mathcal{F}(B_1, B_0) = (\hat A_0, \hat A_0')$$
is a bijection, and hence, $\cA_\gamma=\mathrm{GL}^+(3,\RR)\times\MM^3$.
\end{Lemma}

\begin{Remark}
We note  that,  for the case  $1<\gamma\leq \frac{4}{3}$, if letting $(\hat A_0, \hat A_0')\in \mathrm{GL}^+(3,\RR)\times\MM^3$, then following the proof of Theorem 3 in \cite{sideris}, one only has 
\begin{equation}\label{B199}
C^{-1}(1+\varepsilon^\frac{1}{\gamma-1}t^3)\leq \det\hat A_{(\varepsilon)}(t)\leq C(1+t^3),
\end{equation}
in which the lower bound  depends on $\varepsilon>0$. Unfortunately, such lower bound in \eqref{B199}  may bring some troubles in our analysis, and it seems hard to refine  \eqref{B199}. Therefore, to avoid such a problem, we introduce the class $\cA_\gamma$ to impose that \eqref{B1-2} holds.
\end{Remark}

Finally, let $(\tau,\hat\mu,\hat\Lambda,\hat\Gamma,\hat\digamma)$ be defined as in \S 7.1 and \S 8.1. Then following the proof of Lemma A.1 in \cite{jang}, one has the following results.
\begin{Lemma}\cite{jang}\label{mu-Lambda-Gamma}
Let Lemma \ref{affine} or \ref{affine->5/3} hold and set $\mu_1=(\det B_1)^\frac{1}{3}$. Then 
\begin{equation}
\lim_{\tau\to\infty}\hat \mu(\tau) e^{-\mu_1\tau}=1.\label{asym-mu}
\end{equation}
Moreover, it holds that for all $\tau\geq 0$,
\begin{gather}
|\hat\Lambda|+|\hat\Lambda^{-1}|+\sum_{\ell=1}^3 (\lambda_\ell+\lambda_\ell^{-1})\leq C,\label{bound-Lambda}\\
|\hat\Lambda_\tau|+|(\hat\Lambda^{-1})_\tau|+|\hat\Gamma|+|\hat\digamma|\leq C\hat\mu^{-1},\label{aym-digamma}
\end{gather}
where $\lambda_\ell$, $\ell=1,2,3$, are the eigenvalues of $\hat\Lambda$, the constant $C>0$ depends on $(\hat A_0,\hat A_0',\gamma)$ for $1<\gamma\leq \frac{4}{3}$, or on $(B_0,B_1,\gamma)$ for $\gamma> \frac{4}{3}$. 
\end{Lemma}

\bigskip

{\bf Acknowledgement:}  This research is partially supported by National Key R$\&$D Program of China (No.2022YFA1007300),  National Natural Science Foundation of China under the  Grant  12471212, and The Royal Society (UK)-Newton International Fellowships Alumni AL/201021. 
\smallskip

{\bf Conflict of Interest:} The authors declare  that they have no conflict of
interest.

\smallskip

{\bf Data availability:}
Data sharing is  not applicable to this article as no data sets were generated or analysed during the current study.

\end{document}